\documentclass[11pt]{amsart}
\usepackage[T1]{fontenc}
\usepackage{lmodern}
\usepackage[a4paper,left=27mm,right=27mm,top=27mm,bottom=29mm]{geometry}
\usepackage{amsmath,amssymb,amsthm,mathrsfs,mathtools}
\usepackage{xcolor}
\usepackage{array,longtable}
\usepackage{tikz}
\usepackage[export]{adjustbox}
\usetikzlibrary{arrows.meta,calc,positioning,decorations.pathreplacing}
\definecolor{acInk}{HTML}{193648}
\definecolor{acFocus}{HTML}{A43E21}
\definecolor{acCtrl}{HTML}{006967}
\definecolor{acGold}{HTML}{926217}
\definecolor{acPale}{HTML}{EFF4F6}
\usepackage[section]{placeins}
\usepackage[unicode,hidelinks,bookmarksnumbered=true]{hyperref}
\hypersetup{pdftitle={Acoustic Focusing and Endpoint Norm Inflation for the Three-Dimensional Irrotational Isentropic Euler Equations},
  pdfauthor={Wenjie Deng and Kerun Shao},pdfsubject={Irrotational isentropic Euler equations on R3}}

\newcommand{\cU}{\mathcal U}
\makeatletter
\def\l@section{\@tocline{1}{1.5pt}{1pc}{}{\bfseries}}
\def\l@subsection{\@tocline{2}{0pt}{2.5pc}{3.3pc}{\small}}
\def\section{\@startsection{section}{1}\z@{1.6\linespacing \@plus \linespacing}{.75\linespacing}{\normalfont\large\bfseries\centering}}
\makeatother

\theoremstyle{plain}
\newtheorem{thm}{Theorem}[section]
\newtheorem{lem}[thm]{Lemma}
\newtheorem{basiclem}{Lemma}

\newtheorem{prop}[thm]{Proposition}
\newtheorem{cor}[thm]{Corollary}

\newenvironment{derivation}
  {\begingroup\begin{proof}[Proof]}
  {\end{proof}\endgroup}
\newtheorem{alphthm}{Theorem}

\theoremstyle{definition}
\newtheorem{defn}[thm]{Definition}
\theoremstyle{remark}
\newtheorem{rem}[thm]{Remark}

\numberwithin{equation}{section}
\allowdisplaybreaks[2]
\newcommand{\R}{\mathbb R}

\newcommand{\cb}{\bar c}
\newcommand{\rb}{\bar\rho}
\newcommand{\dd}{\,\mathrm d}
\newcommand{\ii}{\mathrm i}

\newcommand{\sH}{\mathcal H}
\newcommand{\fh}{\mathfrak h}
\newcommand{\fb}{\mathfrak b}
\newcommand{\cA}{\mathcal A}
\newcommand{\cB}{\mathcal B}
\newcommand{\cD}{\mathcal D}
\newcommand{\cE}{\mathcal E}
\newcommand{\cF}{\mathcal F}
\newcommand{\cG}{\mathcal G}
\newcommand{\cI}{\mathcal I}
\newcommand{\cL}{\mathcal L}
\newcommand{\cN}{\mathcal N}
\newcommand{\cO}{\mathcal O}
\newcommand{\cQ}{\mathcal Q}
\newcommand{\cR}{\mathcal R}

\newcommand{\cT}{\mathcal T}
\newcommand{\cW}{\mathcal W}
\newcommand{\cX}{\mathcal X}
\newcommand{\bfe}{\mathbf e}
\newcommand{\bfone}{\mathbf 1}
\newcommand{\Hs}{H^\infty}
\newcommand{\ord}{\mathrm{ord}}
\newcommand{\inm}{\mathrm{in}}
\newcommand{\ap}{\mathrm{ap}}

\newcommand{\ph}{\varphi}

\DeclareMathOperator{\Div}{div}
\DeclareMathOperator{\diag}{diag}
\DeclareMathOperator{\supp}{supp}

\DeclareMathOperator{\curl}{curl}

\DeclareMathOperator{\Id}{Id}

\title[Acoustic Focusing and Endpoint Norm Inflation]{Acoustic Focusing and Endpoint Norm Inflation for the Three-Dimensional Irrotational Isentropic Euler Equations}
\author{Wenjie Deng}
\author{Kerun Shao}
\thanks{Department of Mathematical Sciences, Tsinghua University, Beijing 100084, China.
Author emails are \href{mailto:detective2028@qq.com}{\texttt{detective2028@qq.com}} (W.~D.) and \href{mailto:shaokr@163.com}{\texttt{shaokr@163.com}} (K.~S.)}
\date{}

\begin{document}

\begin{abstract}
We prove $H^2$ ill-posedness at the rest state for the three-dimensional irrotational isentropic Euler equations under a generalized polytropic pressure law. Norm inflation is realized by a sequence of classical solutions for which the $H^2$ distance to the rest state tends to zero initially and diverges at observation times tending to zero. The construction uses wave packets at multiple scales, transported along the acoustic Hamiltonian flow. Transverse focusing enhances the cumulative longitudinal compression, and a final packet converts the frequency growth into an $H^2$ lower bound.
\end{abstract}

\maketitle
\begin{center}
\small\itshape Research announcement and working draft
\end{center}
{\linespread{1.02}\selectfont\tableofcontents}
\clearpage
\section{Introduction}\label{sec:intro}

\subsection{The Endpoint Problem and Main Result}

We study the Cauchy problem for the three-dimensional irrotational isentropic Euler equations at the Sobolev endpoint $H^2$. For a generalized polytropic pressure law with $\gamma>-1$, arbitrarily small smooth perturbations of the rest state can generate arbitrarily large $H^2$ norms in arbitrarily short time. All observations are made during classical existence. The construction exploits the effect of the pressure law on the acoustic flow.

For context, Tataru developed an FBI-transform approach to wave propagation with rough coefficients \cite{Tataru1999}. Smith and Tataru used wave-packet parametrices and Strichartz estimates to prove local well-posedness for a class of three-dimensional quasilinear wave equations with data in $H^s\times H^{s-1}$, $s>2$ \cite[Theorem 1.2]{SmithTataru2005}. Wang recovered that threshold by a vector-field method \cite{Wang2017}. The irrotational isentropic Euler equations have this wave structure. In particular, with sound speed initially bounded below by a positive constant, the local theory applies to velocity $u$ and logarithmic density $\varrho=\log(\rho/\rb)$ with initial data in $H^s\times H^s$ for $s>2$ \cite[Section 1]{Wang2022}. Near the rest state the logarithmic and physical density perturbations are related by a smooth invertible change of variables.

\begin{defn}[Sequential discontinuity at the rest state]\label{defn:sequential}
Set
\[
 \mathcal X_2=H^2(\R^3;\R^3)\times H^2(\R^3),\qquad
 A(t)=(u(t),\rho(t)-\rb),\qquad U=A(0).
\]
For the classical solutions in Definition ~\ref{defn:classical}, short-time sequential discontinuity at $U_0\in\mathcal X_2$ means that
\begin{equation}\label{eq:seqdefinition}
 \begin{gathered}
 \exists\,c_0>0,\ (U_n)_{n\ge1}\subset\mathcal X_2,\
 (t_n,T_n)_{n\ge1},\\
 A_0(0)=U_0,\quad A_n(0)=U_n,\quad
 A_0,\ A_n\ \text{are classical on }[0,T_n],\\
 \|U_n-U_0\|_{\mathcal X_2}\longrightarrow0,\qquad
 0<t_n<T_n,\quad t_n\downarrow0,\qquad
 \liminf_{n\to\infty}\|A_n(t_n)-A_0(t_n)\|_{\mathcal X_2}\ge c_0 .
 \end{gathered}
\end{equation}
If the final norm tends to $+\infty$, we call the phenomenon short-time norm inflation.
\end{defn}

Theorem~\ref{thm:sequential} establishes both conclusions at $A_0(t)\equiv U_0=0$ with smooth compactly supported perturbations $U_n$. The starting observation was that $\gamma$ changes the acoustic characteristics themselves. The question is how to accumulate that change along a packet trajectory with arbitrarily small initial $H^2$ cost. We first identify the relevant coefficient in the one-dimensional equations, then explain how transverse focusing enhances its effect in three dimensions.

\subsection{From characteristic steepening to three-dimensional focusing}\label{sec:intro-mechanism}

We first examine how the pressure law changes the spacing of characteristics of the same family in planar one-dimensional flow. Set $\alpha=(\gamma-1)/2$ and $\beta=(\gamma+1)/2$, and let $z$ be the acoustic variable determined by $\dd z/\dd\rho=c/\rho$ and $z(\rb)=0$. The sound speed satisfies $c=\cb+\alpha z$. Adding and subtracting the equations for $u_1$ and $z$ gives the Riemann invariants and their characteristic speeds:
\[
 r_\pm=u_1\pm z,\qquad
 \lambda_\pm=u_1\pm c,\qquad
 (\partial_t+\lambda_\pm\partial_{x_1})r_\pm=0,\qquad
 \partial_{r_+}\lambda_+=\frac{\beta}{2}=\frac{\gamma+1}{4}.
\]
In a right-going simple wave, $r_-$ is constant. Differentiate the transport equation for $r_+$ by $\partial_{x_1}$ and evaluate along the forward characteristic $X_+(t,a)$. The slope $q_+=\partial_{x_1}r_+$ satisfies
\[
 \frac{\dd}{\dd t}q_+(t,X_+)
 =-(\partial_{x_1}\lambda_+)q_+(t,X_+)
 =-\frac{\gamma+1}{4}q_+(t,X_+)^2 .
\]
Since $\lambda_+$ is constant along that characteristic, $X_+(t,a)=a+t\lambda_+(0,a)$. Differentiation of this identity and $r_+(t,X_+(t,a))=r_+(0,a)$ with respect to the label gives
\[
 \partial_a X_+=1+\frac{\gamma+1}{4}tq_+(0,a),\qquad
 q_+(t,X_+)=\frac{q_+(0,a)}{\partial_aX_+}.
\]
For $\gamma>-1$, a negative slope therefore reduces the characteristic spacing. As the spacing at a compressive point tends to zero, the gradient diverges. This is the Riccati steepening mechanism for a simple wave \cite{Lax1964}.

The same compression can be expressed through the acoustic Hamiltonian flow in three dimensions. The phase description of rays goes back to Hamilton's geometrical optics \cite{Hamilton1828}, and its formulation in terms of an acoustic metric appears in Christodoulou's work on shock formation in three-dimensional relativistic fluids \cite{Christodoulou2007}. In the construction coordinates $(t,x)$, we launch forward acoustic rays from $x=e_1+a$ with covector $e_1$, and subsequently perform the physical scaling $(\tau,y)=(dt,dx)$. The ray equations are
\[
 H_+(t,x,\xi)=u(t,x)\cdot\xi+c(t,x)|\xi|,
 \qquad (\dot X,\dot P)=(\partial_\xi H_+,-\partial_xH_+)(t,X,P)
\]
The phase preserves the initial label, so
\[
 \varphi(t,X(t,a))=a_1,\qquad
 P=(D_aX)^{-\mathsf T}e_1,\qquad
 D_aX(t,0)=\diag(k^{-1},J,J).
\]
At the center, $k^{-1}$ measures the longitudinal spacing between wave fronts. The corresponding quantity in acoustic shock analysis is the inverse foliation density $\mu_{\rm fol}$ \cite[Section 2.3]{Speck2016}. In the metric convention of Definition ~\ref{defn:classical}, substitution of the forward eikonal equation $D_t\varphi=-c|\nabla_x\varphi|$ into the definition gives
\[
 \mu_{\rm fol}=-\bigl[\mathbf g^{-1}(\dd t,\dd(-\varphi))\bigr]^{-1}
 =\frac{1}{c|\nabla_x\varphi|}.
\]
The decrease in longitudinal spacing and the growth of the covector magnitude are two descriptions of the same effect. A three-dimensional ray bundle can also narrow tangentially to the wave front. Here $J$ is the transverse length factor, and the transverse area and volume scale by $J^2$ and $J^2/k$, respectively. The construction below uses transverse narrowing to enhance longitudinal compression and takes the observation while both variations remain positive.

\begin{figure}[!htbp]
\centering
\begin{adjustbox}{max width=\linewidth}
\begin{tikzpicture}[x=1cm,y=1cm,font=\small,text=acInk,
 rayguide/.style={draw=acInk!26,thin,densely dashed},
 rayplain/.style={line width=.75pt,-{Stealth[length=1.8mm]}},
 rayhi/.style={line width=1.23pt,-{Stealth[length=2.05mm]}},
 raycenter/.style={acInk!72,densely dashed,line width=.64pt,-{Stealth[length=1.8mm]}},
 raydim/.style={<->,thin}]
 \foreach \xx/\tt in {2.37/0,7.10/t_1,11.45/L}{
   \draw[rayguide] (\xx,.32)--(\xx,5.27);
   \node[fill=white,inner sep=2pt] at (\xx,5.46) {$t=\tt$};
 }
 \node[anchor=west,align=left,font=\small\bfseries,text=acFocus] at (0,4.19) {Focusing $f$};
 \node[anchor=west,align=left,font=\small\bfseries,text=acCtrl] at (0,1.39) {Control $g$};
 \begin{scope}[shift={(0,4.12)}]
  \draw[raycenter] (2.37,0)--(11.45,0);
  \foreach \r in {-1,-.54,.54}{
   \draw[rayplain,acFocus!64]
    (2.37,{.86*\r}) .. controls (5.59,{.86*\r}) and (8.62,{.37*\r}) ..
    (11.45,{.20*\r});
  }
  \draw[rayhi,acFocus]
    (2.37,.86) .. controls (5.59,.86) and (8.62,.37) .. (11.45,.20);
  \fill[acFocus] (2.37,.86) circle[radius=1.9pt];
  \node[left,text=acFocus,fill=white,inner sep=2pt] at (2.31,.86) {$a_2=r_0$};
  \draw[raydim,acFocus] (11.84,0)--(11.84,.205);
  \node[right,text=acFocus,inner sep=2pt] at (11.95,.32) {$J_f(L)r_0$};
 \end{scope}
 \begin{scope}[shift={(0,1.32)}]
  \draw[raycenter] (2.37,0)--(11.45,0);
  \foreach \r in {-1,-.54,.54}{
    \draw[rayplain,acCtrl!64] (2.37,{.86*\r})--(11.45,{.86*\r});
  }
  \draw[rayhi,acCtrl] (2.37,.86)--(11.45,.86);
  \fill[acCtrl] (2.37,.86) circle[radius=1.9pt];
  \node[left,text=acCtrl,fill=white,inner sep=2pt] at (2.31,.86) {$a_2=r_0$};
  \draw[raydim,acCtrl] (11.84,0)--(11.84,.86);
  \node[right,text=acCtrl,inner sep=2pt] at (11.95,.43) {$J_g(L)r_0$};
 \end{scope}
 \draw[acInk!70,-{Stealth[length=1.9mm]}] (.12,.41)--(1.34,.41) node[right] {$x_1$};
 \draw[acInk!70,-{Stealth[length=1.9mm]}] (.12,.41)--(.12,.89) node[above] {$x_2$};
 \node[below,align=center] at (7.35,.29)
    {Arrows trace the rays; dashed lines mark the center ray and observation sections};
\end{tikzpicture}
\end{adjustbox}
\caption{The same transverse labels are transported by the two Hamiltonian flows. The heavy curves track the rays launched at $a_2=r_0$. Near the center, their distance from the axis is $r_0J_i(t)$ to first order. Nearby rays converge on the focusing branch and remain approximately equidistant on the control branch. Each axial section is centered on its own branch.}
\label{fig:intro-characteristics}
\end{figure}
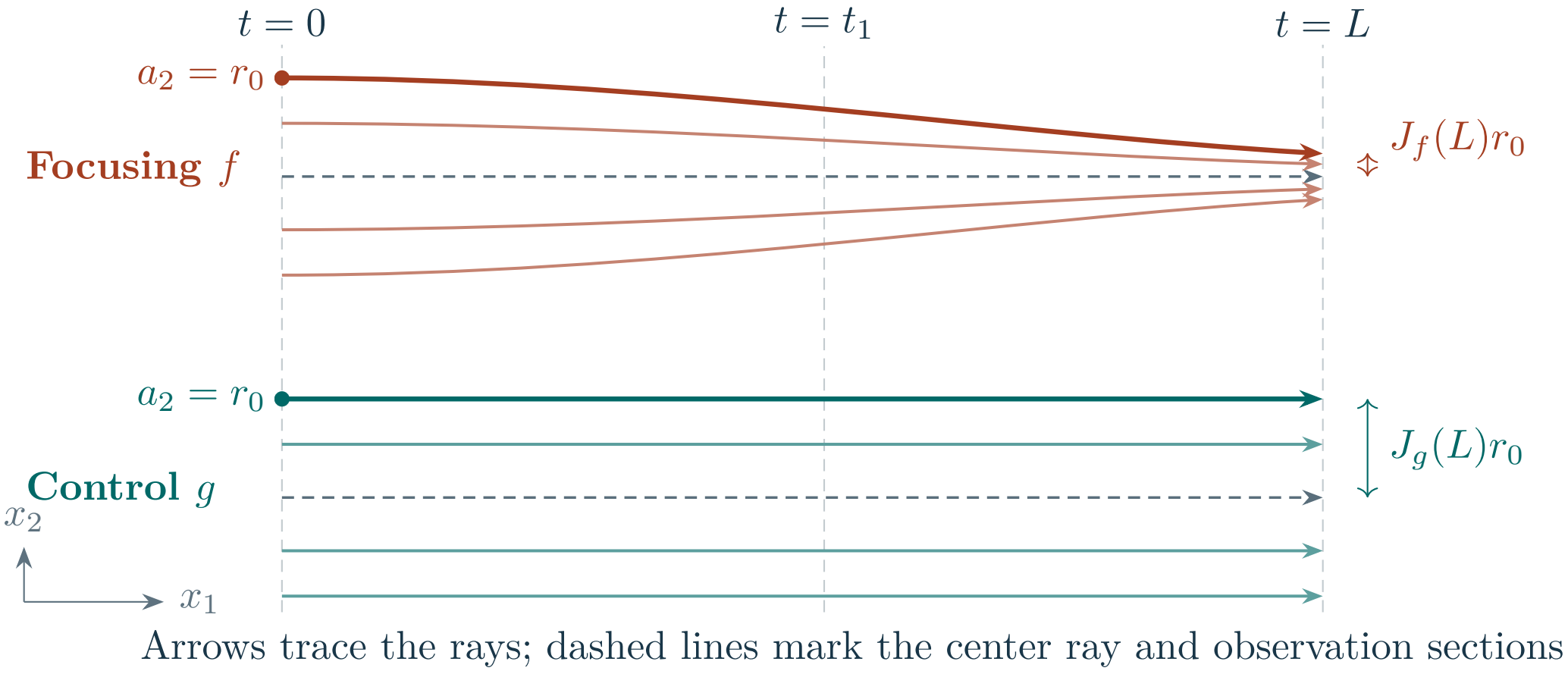

To separate the two effects, we first construct two radial backgrounds $B_{b,f},B_{b,g}$. Both have the same initial acoustic variable $z=\epsilon F$, and their initial radial velocities are $0$ and $\epsilon\nabla V$, respectively. Here $\epsilon=\eta^2$, and $F,V$ are given by \eqref{eq:radialprofiles}. The transverse variational equation contains the term $-\beta\partial_{22}\mathcal H(z)J$, where $\mathcal H'(z)=c(z)$, as in \eqref{eq:acceleration}. For the chosen launch data, both branches initially satisfy $J''(0)=-\beta\epsilon\bar c<0$. They evolve along different flows, and the difference between their radial velocity profiles leads to different accumulated contractions. Set $A_f=\beta/2,\ \omega=\log(1/\eta),\ L=(1-\eta)/(\epsilon A_f)$. Lemma ~\ref{lem:radialpair} gives
\[
 \begin{aligned}
 J_{b,f}(t)&=1-\epsilon A_ft+O(\epsilon\omega),&
 J_{b,g}(t)&=1+O(\epsilon),\\
 J_{b,f}(L)&\sim\eta,& J_{b,g}(L)&\sim1 .
 \end{aligned}
\]
Figure ~\ref{fig:intro-characteristics} follows the same launch labels. We next show how inserting one thin layer changes the axial spacing of this ray bundle.

\FloatBarrier
\subsection{Wave packets with small Sobolev cost}

Given two backgrounds with different transverse deformations, we now design a thin layer that changes the characteristic speed within one family. Smith and Tataru observed that small perturbations of the background can change the Hamiltonian flow and hence high-frequency propagation \cite{SmithTataru2005}. Here we track position, local frequency, and amplitude. For a packet with phase $\varphi/\lambda$, its central covector $\xi_{\rm loc}=P/\lambda$ satisfies $\dot\xi_{\rm loc}=-\nabla_xH_+(t,X,\xi_{\rm loc})$. This follows from $\dot P=-\nabla_xH_+(t,X,P)$ and the degree-one homogeneity of $H_+$. See Remark ~\ref{rem:paraxial-bands} for diffraction and frequency coupling within one layer.

\begin{figure}[!htbp]
\centering
\begin{adjustbox}{max width=\linewidth}
\begin{tikzpicture}[x=1cm,y=1cm,font=\small,text=acInk,
 snapshot box/.style={draw=acInk!22,rounded corners=4pt,fill=acPale!43},
 snapshot axis/.style={draw=acInk!70,thin,-{Stealth[length=1.9mm]}},
 snapshot guide/.style={draw=acInk!35,densely dashed,thin}]
 \foreach \sx/\sy/\titletext/\subtext in {
  0/3.08/{Common launch position $t=0$}/{Three concentric cores},
  7.01/3.08/{Focusing branch $f$ at $t=t_1$}/{Centers advance along the axis},
  0/0/{Focusing branch $f$ at $t=L$}/{Axial and transverse compression},
  7.01/0/{Control branch $g$ at $t=L$}/{Smaller changes in both widths}}{
  \begin{scope}[shift={(\sx,\sy)}]
   \draw[snapshot box] (0,0) rectangle (6.76,2.91);
   \node[anchor=west,font=\small\bfseries] at (.24,2.65) {\titletext};
   \node[anchor=east] at (6.52,.31) {\subtext};
   \draw[snapshot guide] (3.02,.47)--(3.02,2.34);
   \draw[snapshot axis] (.79,1.44)--(5.99,1.44) node[right] {$x_1$};
  \end{scope}
 }
 \newcommand{\drawsnapshotlayer}[4]{
   \begin{scope}[shift={(#1,0)}]
    \path[draw=#4!72,fill=#4!20,fill opacity=.54,line width=.6pt]
      plot[domain=14.57:194.57,samples=30]
        ({-(#2)-.50*(#3)*sin(\x)},{(#3)*(cos(\x)+.26*sin(\x))})
      -- plot[domain=194.57:14.57,samples=30]
        ({(#2)-.50*(#3)*sin(\x)},{(#3)*(cos(\x)+.26*sin(\x))}) -- cycle;
    \path[draw=#4,fill=#4!12,fill opacity=.55,line width=.79pt]
        plot[domain=0:360,samples=48]
        ({(#2)-.50*(#3)*sin(\x)},{(#3)*(cos(\x)+.26*sin(\x))}) -- cycle;
   \end{scope}
 }
 \foreach \sx/\sy/\axscale/\trscale/\offa/\offb/\offc in {
  0/3.08/1/1/0/0/0, 7.01/3.08/.79/.74/.03/.15/.22,
  0/0/.44/.43/.07/.18/.24, 7.01/0/.97/.96/-.04/.09/.15}{
  \begin{scope}[shift={(\sx,\sy)},shift={(3.02,1.44)}]
   \drawsnapshotlayer{\offa}{.78*\axscale}{.84*\trscale}{acCtrl}
   \drawsnapshotlayer{\offb}{.36*\axscale}{.52*\trscale}{acGold}
   \drawsnapshotlayer{\offc}{.16*\axscale}{.32*\trscale}{acFocus}
   \draw[snapshot axis] (.89,0)--(2.97,0);
   \fill[acCtrl] (\offa,0) circle[radius=1.6pt];
   \fill[acGold] (\offb,0) circle[radius=1.6pt];
   \fill[acFocus] (\offc,0) circle[radius=1.6pt];
  \end{scope}
 }
 \foreach \xx/\clr/\idx in {.19/acCtrl/j,2.31/acGold/j+1,4.66/acFocus/j+2}{
    \draw[\clr,fill=\clr!16] (\xx,-.39) rectangle ++(.23,.18);
    \node[right,inner sep=2pt] at ({\xx+.28},-.30) {Layer $\idx$};
 }
 \node[anchor=east] at (13.58,-.30) {Dashed lines mark the centers};
\end{tikzpicture}
\end{adjustbox}
\caption{Snapshots of three principal packets with a common initial center, transported by their respective previous flows. Each panel is centered near the corresponding background center, with dots marking the packet centers on the axis. The envelopes depict the linearized deformation near the center. Axial thicknesses and interlayer displacements are exaggerated; the order of the dots is illustrative.}
\label{fig:intro-layer-snapshots}
\end{figure}
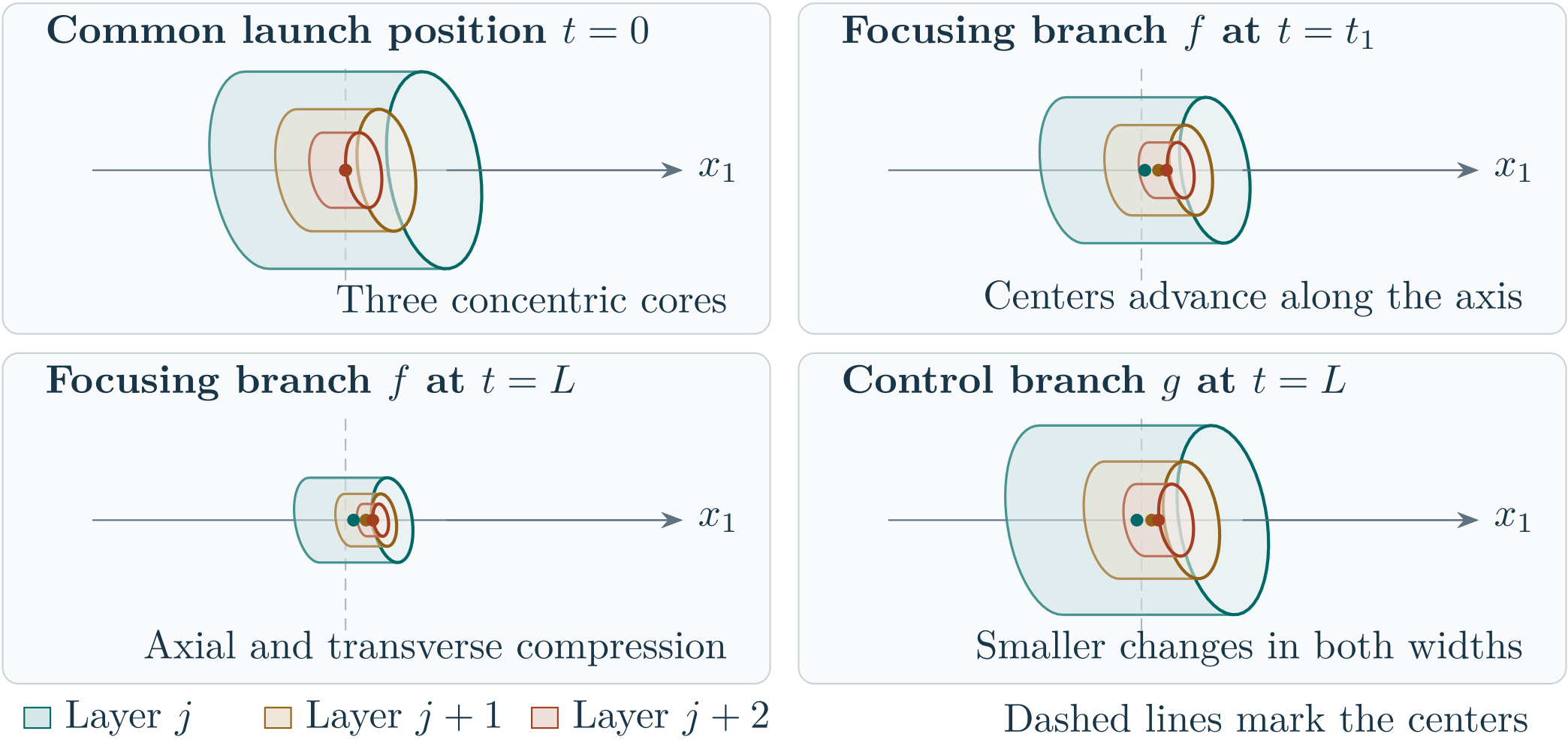

Let $M$ be the total layer strength, to be determined later by the accumulated effect on the two backgrounds. Take $n$ layers and set $\delta=M/n$ and $K=\sqrt n$. All layers are inserted at $t=0$ with the same launch center, using identical initial increments on the two branches. On either branch, $B_j$ denotes the exact solution after the first $j$ layers have been included. Layer $j$ is transported by the Hamiltonian flow of $B_j$. Its core has axial half-thickness and transverse radius as follows:
\[
 |a_1|\lesssim\mu_j^2,\qquad |a_\perp|\lesssim\mu_j\sqrt K .
\]
As $\mu_j$ decreases, the axial half-thickness shrinks faster than the transverse radius. At each step we fix the previous solution and then choose $\mu_j$ sufficiently small. Figure ~\ref{fig:intro-layer-snapshots} shows the deformation of coaxial packets on their respective previous flows, and Figure ~\ref{fig:intro-3d-layers} shows the initial cores in three dimensions.

Set $p=a_1/\mu_j^2,\ Y=a_\perp/(\mu_j\sqrt K)$ and take $v_*=\partial_pb_*$ with $\partial_pv_*(0,0)=1$. According to \eqref{eq:commonlayer}, the core profiles of the initial potential and acoustic variable are
\[
 \Delta_j\Phi(0)=\delta\mu_j^4b_*(p,Y),\qquad
 \Delta_jz(0)=-\delta\mu_j^2v_*(p,Y).
\]
Using $u=-\nabla\Phi$, take two longitudinal derivatives of the first profile and one of the second at the center. This gives $\Delta_j\partial_1u_1=-\delta$ and $\Delta_j\partial_1z=-\delta$, respectively. Although second derivatives can be as large as $\delta/\mu_j^2$, the packet core has volume only $K\mu_j^4$. Layerwise comparison and control of the cross terms in the squared norm justify this scaling calculation for the exact solutions:
\[
 \sup_t\|B_n(t)-B_0(t)\|_{H^2}^2
 \lesssim nK\delta^2=\frac{M^2}{\sqrt n},
 \qquad \sum_{j<n}\delta=M .
\]
The total strength can therefore remain fixed while the $H^2$ cost of the background perturbation is made arbitrarily small. Proposition ~\ref{prop:layers} gives the full estimates.

The initial slope must also persist during propagation. Comparison with the exact single-layer solution places the new center at the fast label $(p_j(t),0,0)$ in the previous chart, with $p_j(t)=O(\delta)$. Thus the axial separation of the two centers is only $O(\delta)$ relative to the layer width $\mu_j^2/k_j$. The new ray therefore samples $\partial_pv=\delta+O(\delta/K+\delta^2)$ inside the region of same-sign compression. Write $A=\partial_1u_1$, $D=\partial_1z$, and $g=\partial_1(u_1+c)=A+\alpha D$, with each indexed axial trace evaluated at its own center. We obtain
\[
 \begin{aligned}
 (\Delta_j A,\Delta_j D)
   &=-\delta k_j^2G_j(1,1)+O(\delta/K+\delta^2),\\
 \Delta_jg&=-\beta\delta k_j^2G_j+O(\delta/K+\delta^2).
 \end{aligned}
\]
At leading order, the two longitudinal gradients decrease by equal amounts. In particular, $\Delta_j\partial_1r_-=0$ and $\Delta_jg=(\beta/2)\Delta_j\partial_1r_+$ at that order. This is the same response of the characteristic speed to its own wave family that appears in the one-dimensional Riccati equation. The forward centers nearly co-propagate throughout the window, while the backward center crosses the gradient region only briefly. Section ~\ref{sec:intro-crossing-cases} classifies the contacts and their leading directions.

\FloatBarrier
\subsection{Amplification of longitudinal frequency by transverse focusing}

The slope change produced by each layer affects all subsequent propagation. On the axis, the covector equation gives $\dot k=-gk$. When $g<0$, the trailing ray catches up with the leading ray and the longitudinal spacing $1/k$ decreases. The weight $k_{j+1}^2G_{j+1}$ of the next layer changes with it. Figure ~\ref{fig:intro-feedback} connects the change of flow, the sampling positions, and the recurrence.

At fixed $(t,x,\xi)$, layer $j$ changes the Hamiltonian by $\Delta_jH_+=\Delta_j u\cdot\xi+\alpha\Delta_j z\,|\xi|$. The old and new axial traces in the figure are evaluated at their respective centers. At fixed time $t$, first sum $\Delta_jg(t)$ over the layers, and then integrate in time:
\[
 g_n(t)-g_0(t)=\sum_{j<n}\Delta_jg(t),\qquad
 \log\frac{k_n(L)}{k_0(L)}=\int_0^L(g_0-g_n)(t)\dd t .
\]
Proposition ~\ref{prop:path} incorporates the nonlinear weight of every layer into one strength path. The subscript $b$ denotes the radial background, and $\sigma$ is the strength introduced so far.
\[
 Q_i(t)=\int_0^t\beta k_{b,i}^2G_{b,i}\dd s,\qquad
 \frac{k_{i,\sigma}(t)}{k_{b,i}(t)}=\frac{1}{1-\sigma Q_i(t)},\qquad
 J_{i,\sigma}(t)=J_{b,i}(t).
\]
Differentiating the middle identity in time gives the Riccati equation for the frequency ratio:
\[
 \partial_t\!\left(\frac{k_{i,\sigma}}{k_{b,i}}\right)
 =\sigma\beta k_{b,i}^2G_{b,i}
      \left(\frac{k_{i,\sigma}}{k_{b,i}}\right)^{\!2}.
\]
Here $G_{b,i}\sim J_{b,i}^{-1}$ by \eqref{eq:Gaxis}, and $k_{b,i}$ is close to one. A smaller transverse variation therefore yields a greater longitudinal frequency gain. In the common dimensionless time $\theta=\epsilon A_ft$, the focusing branch accumulates $\int_0^{1-\eta}(1-\theta)^{-1}\dd\theta=\omega$, whereas the corresponding integral for the control branch is $\int_0^{1-\eta}1\,\dd\theta=1-\eta$. The same strength $M$ produces different frequency denominators on the two branches:
\[
 \frac{Q_g(L)}{Q_f(L)}=O(\omega^{-1}),\qquad
 M=\frac{1-\eta}{Q_f(L)}
 \quad\Longrightarrow\quad
 \begin{cases}
  1-MQ_f(L)=\eta,\\
  1-MQ_g(L)=1+O(\omega^{-1}).
 \end{cases}
\]
Comparison of the finite-layer solutions with the strength path yields the same separation for the exact flows: $k_f(L)\sim\eta^{-1}$ and $k_g(L)\sim1$. Figure ~\ref{fig:intro-model} illustrates this step with an explicitly integrable model. If $\gamma=-1$, then $\beta=0$. The one-dimensional steepening coefficient, the direct enthalpy-curvature term in the transverse equation, and the leading term of $\Delta_jg$ all vanish. The strength path consequently has no such gain.

\begin{figure}[!htbp]
\centering
\begin{adjustbox}{max width=\linewidth}
\begin{tikzpicture}[x=1cm,y=1cm,font=\small,text=acInk,
  soft box/.style={draw=acInk!30,fill=acPale,rounded corners=4pt,
    align=center,inner sep=6pt},
  chain arrow/.style={draw=acInk!74,line width=.84pt,-{Stealth[length=2.1mm]}},
  hot arrow/.style={draw=acFocus,line width=1.15pt,-{Stealth[length=2.2mm]}},
  time guide/.style={draw=acInk!34,dashed,thin},
  timeline/.style={line width=1.28pt,-{Stealth[length=2.15mm]}}]
  \node[anchor=west,font=\small\bfseries] at (.28,8.48) {Forward center rays in the $(t,x_1)$ plane};
  \draw[chain arrow] (1.19,5.66)--(6.95,5.66) node[right] {$x_1$};
  \draw[chain arrow] (1.25,5.60)--(1.25,8.18) node[left,inner sep=2pt] {$t$};
  \draw[time guide] (1.30,6.98)--(6.79,6.98);
  \node[left,inner sep=2pt] at (1.22,6.98) {$t$};
  \path[fill=acGold!24] (1.85,5.66) .. controls (2.31,6.12) and (2.72,6.55) ..
       (3.14,6.98) .. controls (3.59,7.44) and (4.17,7.83) .. (4.54,8.09)
       --(5.17,8.09) .. controls (4.63,7.80) and (4.02,7.40) .. (3.64,6.98)
       .. controls (3.16,6.49) and (2.72,6.03) .. (2.18,5.66)--cycle;
  \draw[timeline,acCtrl] (2.02,5.66).. controls (2.56,6.17) and (2.91,6.51)..(3.37,6.98)
       .. controls (3.80,7.40) and (4.36,7.79)..(4.85,8.08);
  \draw[timeline,acFocus] (2.02,5.66).. controls (2.60,6.16) and (3.02,6.51)..(3.55,6.98)
       .. controls (4.02,7.38) and (4.69,7.82)..(5.17,8.08);
  \fill[acInk] (2.02,5.66) circle[radius=1.9pt] node[below right,inner sep=2pt] {$x_*$};
  \fill[acCtrl] (3.37,6.98) circle[radius=1.65pt];
  \fill[acFocus] (3.55,6.98) circle[radius=1.65pt];
  \node[anchor=east,text=acCtrl] at (4.22,7.87) {$H_{+,j}$};
  \node[anchor=west,text=acFocus] at (5.14,7.84) {$H_{+,j+1}$};

  \node[soft box,minimum width=5.15cm] (update) at (10.62,8.04)
    {Common launch time $t=0$\\[-1pt]
     $B_{j+1}(0)=B_j(0)+(-\nabla\Psi_j,Z_j^{\rm in})$\\[-1pt]
     $H_{+,j+1}=H_{+,j}+\Delta_jH_+$};
  \draw[chain arrow] (update.west)--(6.84,8.04);
  \node[soft box,draw=acGold!50,fill=acGold!7,minimum width=4.83cm] (offset) at (10.62,6.30)
    {Compare centers at equal times\\[-1pt]
     $p_j(t)=\varphi_j(t,x_{+,j+1}(t)e_1)/\mu_j^2=O(\delta)$};
  \draw[hot arrow] (3.72,6.98)--(7.62,6.98)--(offset.west);
  \draw[hot arrow] (offset.south)--(10.62,5.24);

  \node[soft box,minimum width=10.48cm,minimum height=1.13cm] (read) at (7.61,4.64)
    {Sampling the compression in this layer \\[-1pt] $\partial_pv(\varsigma(t),p_j(t),0)=\delta+O(\delta/K+\delta^2)$};
  \draw[hot arrow] (read.south)--(7.61,3.82);
  \node[soft box,minimum width=10.48cm,minimum height=1.13cm] (slope) at (7.61,3.21)
    {Axial slope decreases at each layer\\[-1pt]
     $g_{j+1}(t)-g_j(t)=-\beta\delta k_j(t)^2G_j(t)+O(\delta/K+\delta^2)$};

  \node[soft box,minimum width=4.70cm,minimum height=1.04cm] (next) at (3.12,1.53)
    {Next layer uses $k_{j+1}^2G_{j+1}$\\[-1pt]
     $k_{j+1}(t)=k_j(t)\exp\bigl(-\int_0^t\Delta_j g(s)\dd s\bigr)$};
  \node[soft box,minimum width=6.52cm,minimum height=1.04cm] (all) at (10.14,1.53)
    {Sum the layers at fixed time\\[-1pt] $\displaystyle g_0(t)-g_n(t)=\sum_{j<n}(g_j(t)-g_{j+1}(t))$};
  \draw[chain arrow] (5.32,2.59)--(next.north);
  \draw[hot arrow] (9.87,2.61)--(all.north);
  \draw[chain arrow] (next.west)--(-.03,1.53)--(-.03,5.44)--(1.84,5.44)--(2.02,5.61);
  \node[rotate=90,anchor=south,inner sep=2pt] at (-.03,3.14) {$j\mapsto j+1$};
  \node[soft box,draw=acFocus!57,fill=acFocus!5,minimum width=12.12cm,minimum height=.93cm]
     (output) at (7.27,-.38)
     {$\displaystyle
          \log\frac{k_n(L)}{k_0(L)}=\int_0^L(g_0-g_n)\dd t
         \qquad\Longrightarrow\qquad k_{f,n}(L)\sim\eta^{-1}
       $\\[-1pt] On the focusing branch take $1-MQ_f(L)=\eta$};
  \draw[hot arrow] (all.south)--(output.north -| all.south);
\end{tikzpicture}
\end{adjustbox}
\caption{From the initial-data update to the final wavenumber. The upper panel shows the $(t,x_1)$ plane. Both center curves start at $t=0$, and the gold band marks the core of layer $j$ on the previous flow. The dashed horizontal line compares positions at the same time. The lower panel sums the axial traces over layers and then integrates in time.}
\label{fig:intro-feedback}
\end{figure}
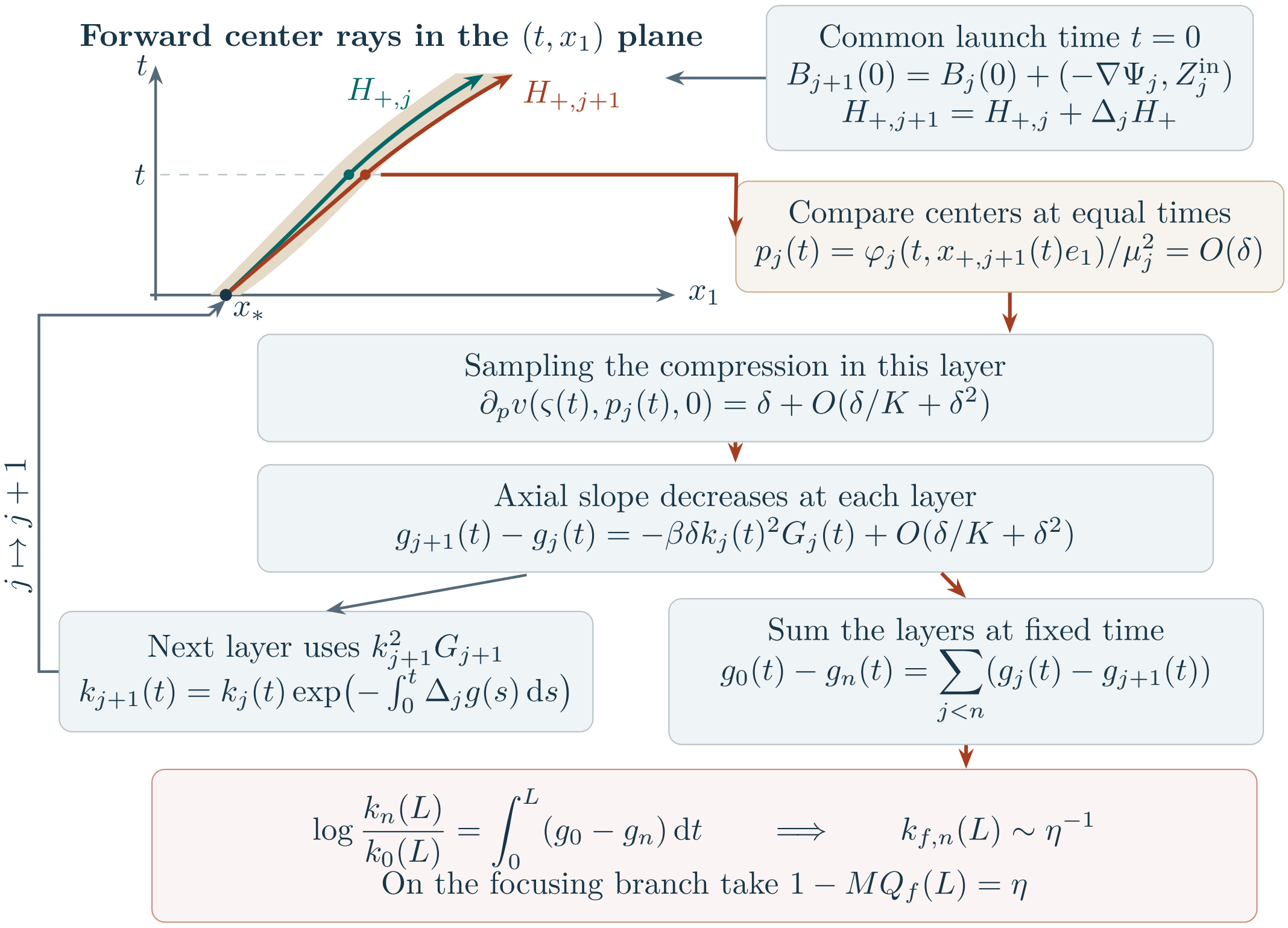

\begin{figure}[!htbp]
\centering
\begin{adjustbox}{max width=\linewidth}
\begin{tikzpicture}[x=5.04cm,y=2.52cm,text=acInk,font=\small,
 axis/.style={acInk!66,thin,-{Stealth[length=1.8mm]}},
 guide/.style={acInk!30,densely dashed,thin},
 fcurve/.style={acFocus,line width=1.3pt},
 gcurve/.style={acCtrl,line width=1.3pt,densely dashed}]
 \foreach \panel/\titletext in {0/{Transverse width $J^{\rm mod}$},1.37/{Longitudinal spacing $m^{\rm mod}=1/k^{\rm mod}$}} {
  \begin{scope}[shift={(\panel,0)}]
   \node[font=\small\bfseries] at (.48,1.22) {\titletext};
   \draw[guide] (.85,0)--(.85,1);
   \draw[guide] (0,.15)--(.85,.15);
   \draw[axis] (-.01,0)--(1.03,0) node[right] {$\theta$};
   \draw[axis] (0,-.01)--(0,1.10);
   \node[below left] at (0,0) {$0$};
   \node[left] at (0,1) {$1$};
   \node[left] at (0,.15) {$\eta$};
   \node[below] at (.85,0) {$1-\eta$};
  \end{scope}
 }
 \draw[gcurve] (0,1)--(.85,1);
 \draw[fcurve] (0,1)--(.85,.15);
 \fill[acFocus] (.85,.15) circle[radius=1.7pt];
 \node[acFocus,above right] at (.72,.30) {$f$};
 \node[acCtrl,above] at (.68,1) {$g$};
 \begin{scope}[shift={(1.37,0)}]
  \draw[gcurve] (0,1)--(.85,{1-.85*.85/ln(1/.15)});
  \draw[fcurve] plot[domain=0:.85,samples=65] (\x,{1-.85*ln(1/(1-\x))/ln(1/.15)});
  \fill[acFocus] (.85,.15) circle[radius=1.7pt];
  \node[acFocus,left] at (.78,.28) {$f$};
  \node[acCtrl,above] at (.74,{1-.85*.74/ln(1/.15)}) {$g$};
 \end{scope}
\end{tikzpicture}
\end{adjustbox}
\caption{Two outcomes for the same total strength. The left panel uses $\eta=0.15$ to show the model transverse width. The right panel shows the longitudinal spacing after the increments $Q_i$ have accumulated. At $L$ the focusing branch retains positive width and the longitudinal wavenumber has reached $1/\eta$.}
\label{fig:intro-model}
\end{figure}
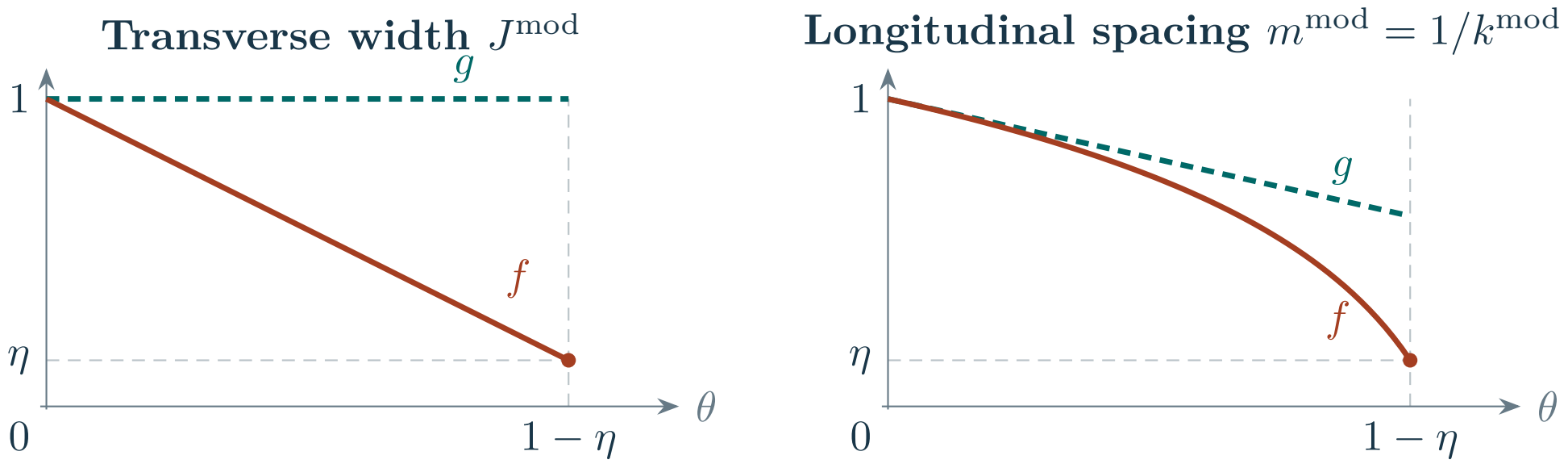

\FloatBarrier
\subsection{From frequency amplification to endpoint discontinuity}

\begin{figure}[!htbp]
\centering
\begin{adjustbox}{max width=\linewidth}
\begin{tikzpicture}[x=1cm,y=1cm,font=\small,text=acInk,
  crest/.style={line width=.70pt},
  packet/.style={line width=1.0pt},
  boxaxis/.style={acInk!28,line width=.45pt,densely dashed},
  panel/.style={draw=acInk!20,fill=acPale!45,rounded corners=3pt}]
  \foreach \xx/\yy/\ww/\hh/\col/\ptitle/\pnote in
    {0/3.1/1/1/acInk/{Common launch packet}/{Half-width $r_0$; crest spacing $2\pi\lambda$},
     6.79/3.1/.73/.69/acFocus/{Focusing branch in transit}/{$J_f(t)<1$; $k_f(t)>1$},
     0/0/.34/.30/acFocus/{Focusing branch at $L$}/{Half-width $\sim\eta r_0$; crest spacing $\sim\eta(2\pi\lambda)$},
     6.79/0/.98/.98/acCtrl/{Control branch at $L$}/{Half-width $\sim r_0$; crest spacing $\sim2\pi\lambda$}}{
    \begin{scope}[shift={(\xx,\yy)}]
      \draw[panel] (0,0) rectangle (6.47,2.84);
      \node[font=\small\bfseries,text=\col] at (3.235,2.57) {\ptitle};
      \draw[boxaxis] (.65,1.47)--(5.82,1.47);
      \begin{scope}[shift={(3.235,1.47)},xscale=\ww,yscale=\hh]
        \fill[\col!10] (0,0) ellipse (1.24 and .82);
        \begin{scope}
          \clip (0,0) ellipse (1.24 and .82);
          \foreach \j in {-3,-2,-1,0,1,2,3}{
            \draw[crest,\col!76] ({.31*\j},-1)--({.31*\j},1);
          }
        \end{scope}
        \draw[packet,\col] (0,0) ellipse (1.24 and .82);
      \end{scope}
      \node[font=\footnotesize,text=\col] at (3.235,.28) {\pnote};
    \end{scope}
  }
  \draw[acInk!73,-{Stealth[length=1.85mm]}] (.43,-.64)--(1.17,-.64)
    node[right] {$x_1-x_c(t)$};
  \draw[acInk!73,-{Stealth[length=1.85mm]}] (.43,-.64)--(.43,-.32)
    node[right] {$x_2$};
  \draw[acInk,packet,fill=acPale] (4.65,-.53) ellipse (.18 and .10);
  \node[right,font=\footnotesize] at (4.91,-.53) {Packet envelope};
  \draw[acFocus,crest] (8.54,-.66)--(8.54,-.40);
  \node[right,font=\footnotesize] at (8.73,-.53) {Phase crests};
\end{tikzpicture}
\end{adjustbox}
\caption{Four snapshots of the local affine deformation, each plotted relative to its own center. The envelope scales by $J_i$ transversely and $1/k_i$ longitudinally. The same phase crests come closer together on the focusing branch. Shading delineates the envelope. The amplitude is computed from conservation of wave action.}
\label{fig:intro-packet-deformation}
\end{figure}
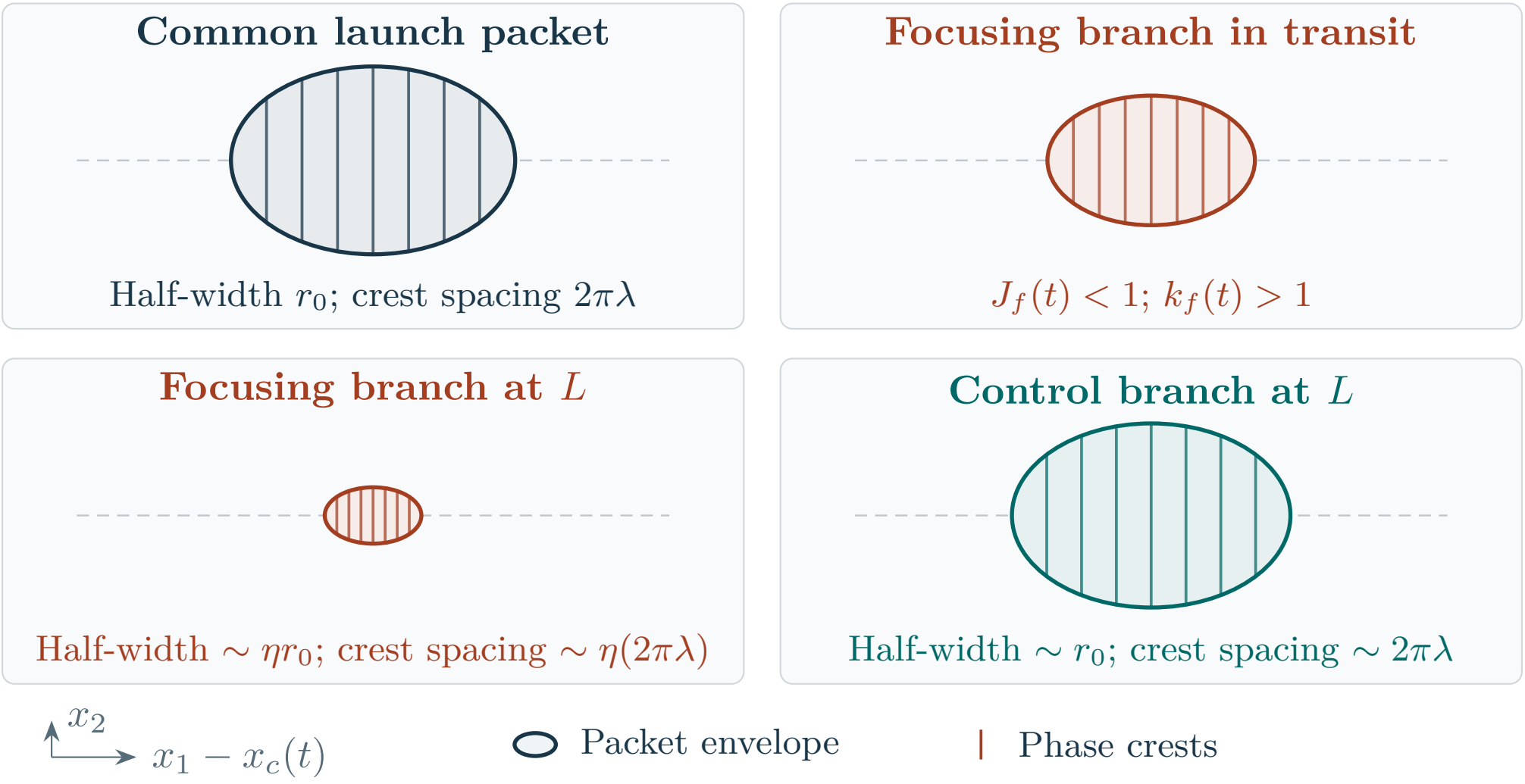

At the observation time $L$, the focusing branch still has $J_f(L)>0$ and $k_f(L)^{-1}>0$. We now convert a frequency that is finite on each solution but grows along the initial-data sequence into a norm lower bound. Take the potential of the final packet to be $\lambda^3\mathcal A\cos(\varphi/\lambda)$. The axial distance between crests is $2\pi\lambda/k$, and the transverse section contracts with $J$, as shown in Figure ~\ref{fig:intro-packet-deformation}. The Hessian of velocity contains three derivatives of the potential, so its squared leading term carries $k^6$. Conservation of wave action gives
\[
 \mathcal A(t,X(t,a))^2\det D_aX(t,a)
 =\frac{(\rho/c)(0,X(0,a))}{(\rho/c)(t,X(t,a))}
      \frac{\mathcal A_0(a)^2}{|P(t,a)|}.
\]
Changing back to the launch labels contributes $k^{-1}$ from the frequency in the denominator. The squared Hessian contribution consequently grows like $k^5$. To compare the branches, choose the same initial envelope in the same launch ball. The radius of that ball is the common aperture; see Figure ~\ref{fig:proof-aperture} for its choice and for the two exact ray images. In Proposition ~\ref{prop:amplify}, choose $d^{-1/2}\|\mathcal A_0\|_2=\eta^{5/2}\Lambda$. At $dL$, the contribution of the final packet is
\[
 \frac{1+o(1)}{2}\Lambda^2\eta^5k_i(L)^5 .
\]
On the focusing branch, $k_f(L)\sim\eta^{-1}$ exactly offsets the small initial squared factor $\eta^5$. Taking $d=\eta^3,\ \Lambda=1$ gives the standard sequence in Section ~\ref{sec:endpoint}:
\[
 \begin{gathered}
  \|U_n-U_0\|_{\mathcal X_2}\to0,\qquad t_n\sim\eta_n/A_f\downarrow0,\\
  \liminf_{n\to\infty}\|A_n(t_n)-A_0(t_n)\|_{\mathcal X_2}
   \ge \lim_{n\to\infty}\|\nabla^2u_{f,n}(t_n)\|_2=\frac1{\sqrt2}.
 \end{gathered}
\]
Every observation time lies strictly inside the lifespan of the corresponding smooth solution. Taking $\Lambda=\eta^{-1}$ gives norm inflation. Taking $d=t_*/L$ instead fixes the observation at any prescribed $t_*>0$. For Sobolev weak trajectories continuous in time, Proposition ~\ref{prop:weakstrong} transfers the same bound on their common classical interval.

\FloatBarrier
\subsection{Organization of the proof}

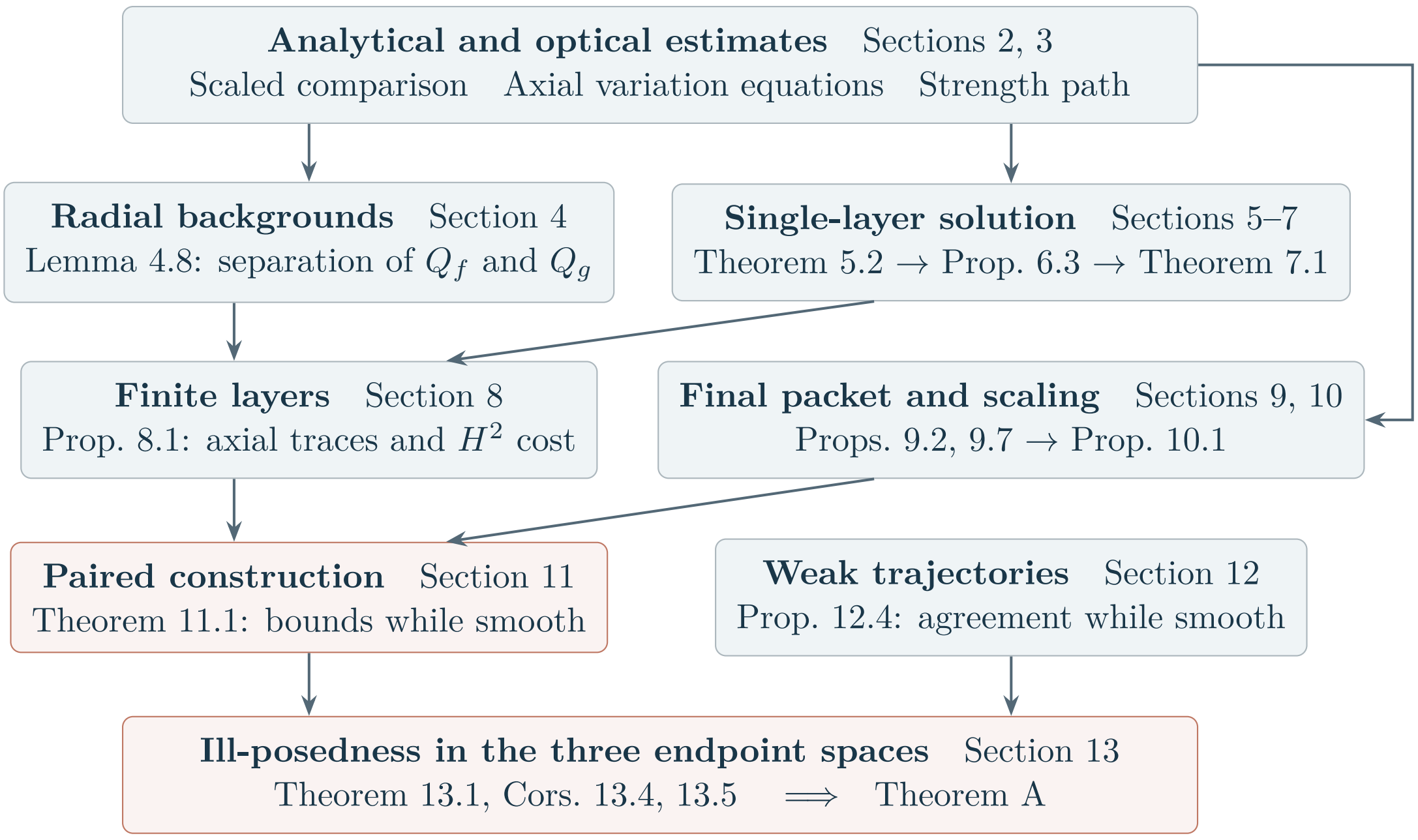
\begin{figure}[!htbp]
\centering
\begin{adjustbox}{max width=\linewidth}
\begin{tikzpicture}[x=1cm,y=1cm,text=acInk,font=\small,
  chapter node/.style={draw=acInk!36,fill=acPale,rounded corners=3pt,
    align=center,inner sep=6pt,minimum width=5.48cm,minimum height=1.06cm},
  focus node/.style={chapter node,draw=acFocus!70,fill=acFocus!6},
  chapter link/.style={draw=acInk!75,line width=.76pt,-{Stealth[length=2.1mm]}}]
  \node[chapter node,minimum width=10.90cm] (tools) at (6.72,0)
    {\textbf{Analytical and optical estimates}\quad Sections~\ref{sec:prelim}, \ref{sec:optics}\\
       Scaled comparison\quad Axial variation equations\quad Strength path};
  \node[chapter node] (radial) at (3.16,-1.80)
    {\textbf{Radial backgrounds}\quad Section~\ref{sec:radial}\\
       Lemma~\ref{lem:radialpair}: separation of \(Q_f\) and \(Q_g\)};
  \node[chapter node] (one) at (10.28,-1.80)
    {\textbf{Single-layer solution}\quad Sections~\ref{sec:paraxial}--\ref{sec:truelayer}\\
       Theorem~\ref{thm:paraxial} $\to$ Prop.~\ref{prop:bernoulli}
          $\to$ Theorem~\ref{thm:layer}};
  \node[chapter node] (iterate) at (3.16,-3.60)
    {\textbf{Finite layers}\quad Section~\ref{sec:layers}\\
       Prop.~\ref{prop:layers}: axial traces and \(H^2\) cost};
  \node[chapter node] (probe) at (10.28,-3.60)
    {\textbf{Final packet and scaling}\quad Sections~\ref{sec:packet}, \ref{sec:amplification}\\
       Props.~\ref{prop:packet}, \ref{prop:packetgeometry} $\to$ Prop.~\ref{prop:amplify}};
  \node[focus node] (quant) at (3.16,-5.40)
    {\textbf{Paired construction}\quad Section~\ref{sec:mainproof}\\
       Theorem~\ref{thm:quantitative}: bounds while smooth};
  \node[chapter node] (weak) at (10.28,-5.40)
    {\textbf{Weak trajectories}\quad Section~\ref{sec:weak}\\
       Prop.~\ref{prop:weakstrong}: agreement while smooth};
  \node[focus node,minimum width=10.90cm] (end) at (6.72,-7.20)
    {\textbf{Ill-posedness in the three endpoint spaces}\quad Section~\ref{sec:endpoint}\\
       Theorem~\ref{thm:sequential}, Cors.~\ref{cor:failure}, \ref{cor:weak-selection}
       \quad $\Longrightarrow$\quad Theorem~\ref{thm:main}};

  \draw[chapter link] (radial.north |- tools.south)--(radial.north);
  \draw[chapter link] (one.north |- tools.south)--(one.north);
  \draw[chapter link] (tools.east)--(14.35,0)--(14.35,-3.60)--(probe.east);
  \draw[chapter link] ([xshift=-.76cm]radial.south)--([xshift=-.76cm]iterate.north);
  \draw[chapter link] ([xshift=-1.39cm]one.south)--([xshift=1.39cm]iterate.north);
  \draw[chapter link] ([xshift=-.76cm]iterate.south)--([xshift=-.76cm]quant.north);
  \draw[chapter link] ([xshift=-1.39cm]probe.south)--([xshift=1.39cm]quant.north);
  \draw[chapter link] (quant.south)--(quant.south |- end.north);
  \draw[chapter link] (weak.south)--(weak.south |- end.north);
\end{tikzpicture}
\end{adjustbox}
\caption{Order of the proof. Analytical and optical estimates give radial separation and the exact single-layer construction. These ingredients, together with the estimates for the final packet, give the quantitative construction. The sequential discontinuity and unboundedness of weak selections then follow from these results.}
\label{fig:dependency}
\end{figure}

Figure~\ref{fig:dependency} shows the proof in dependency order. Theorem~\ref{thm:quantitative} constructs the pair of exact flows. Theorem~\ref{thm:main} then states the consequences for classical and weak trajectories.

\clearpage
\part{Analytic and Acoustical Tools}

\section{Preliminaries and Comparison with Smooth Solutions}\label{sec:prelim}

We set up the three-dimensional Euler problem from Section~\ref{sec:intro} and develop the analytic estimates used in the construction. Lemmas~\ref{base:fourier}--\ref{base:ac} provide the Fourier and ordinary differential equation estimates. The scaled comparison lemma (Lemma~\ref{lem:comparison}) turns an approximate solution with a small integrated residual into an exact solution. Lemma~\ref{lem:propagation} gives finite propagation and preservation of irrotationality. Section~\ref{sec:optics} then constructs the optical coordinates. The comparison estimate is applied at scale $r=\mu^2$ to the thin layers in Section~\ref{sec:truelayer} and at scale $r=\lambda$ to the final packet in Section~\ref{sec:packet}.

We use standard facts from differential calculus, linear algebra, and Lebesgue integration, in particular Fubini's theorem, dominated convergence, and the fundamental theorem for absolutely continuous functions. Readers familiar with these preliminaries may start at Definition~\ref{not:scaled} and Lemma~\ref{lem:comparison}.

\subsection{Equations, norms, and ray bundles}

\begin{defn}[Gas law and velocity potential]\label{setup:gas}
Fix $\rb,\cb>0$ and $\gamma>-1$, and set
\[
 \alpha=\frac{\gamma-1}{2},\qquad
 \beta=1+\alpha=\frac{\gamma+1}{2},\qquad
 c(\rho)=\cb(\rho/\rb)^\alpha .
\]
Take $p_\gamma'(\rho)=c(\rho)^2$ and $p_\gamma(\rb)=0$. Physical time and space are denoted as $(\tau,y)\in[0,\infty)\times\R^3$. The isentropic Euler equations are
\begin{equation}\label{eq:euler}
 \begin{aligned}
 \partial_\tau\rho+\Div(\rho u)&=0,\\
 \partial_\tau(\rho u)+\Div(\rho u\otimes u)+\nabla p_\gamma(\rho)&=0 .
 \end{aligned}
\end{equation}
Write $u$ for velocity (denoted by $v$ in Wang \cite{Wang2022}), $\rho$ for density, $\varrho=\log(\rho/\rb)$ for the normalized logarithmic density, and $c$ for sound speed. Let $D_\tau=\partial_\tau+u\cdot\nabla_y$ be the material derivative. Divide the continuity equation by $\rho$ and subtract $u(\partial_\tau\rho+\Div(\rho u))$ from the conservative momentum equation. Then \eqref{eq:euler} becomes
\[
 D_\tau\varrho=-\Div u,\qquad D_\tau u=-c^2\nabla_y\varrho .
\]
To obtain a symmetric first-order system, introduce the acoustic variable $z$ by $\dd z/\dd\varrho=c(\rho)$. Then $D_\tau z=-c\Div u$ and $D_\tau u=-c\nabla_y z$. Write $\mathfrak h$ for the specific enthalpy relative to the rest state. The relation to $z$ is
\begin{equation}\label{eq:thermo}
 \begin{aligned}
 z(\rho)&=\int_{\rb}^{\rho}\frac{c(r)}r\dd r,
 &c&=\cb+\alpha z,\\
 \fh(\rho)&=\int_{\rb}^{\rho}\frac{c(r)^2}{r}\dd r
 =\sH(z),
 &\sH(z)&=\cb z+\frac{\alpha}{2}z^2 .
 \end{aligned}
\end{equation}
Reserve $\Phi$ for the velocity potential and $\varphi$ for the optical phase. Our sign convention for the potential gives the Bernoulli relation
\begin{equation}\label{eq:potential}
 u=-\nabla_y\Phi,\qquad
 \partial_\tau\Phi=\frac12|u|^2+\fh(\rho).
\end{equation}
The auxiliary estimates may also use $\gamma=-1$. The main theorem assumes $\beta>0$ throughout.
\end{defn}

\begin{defn}[Norms]\label{not:norm}
We use the Euclidean norm on vectors and tensors and the Frobenius norm on matrices. For integer $m\geq0$, let
\[
 \|w\|_{m,\ord}^2
 =\sum_{j=0}^m\|\nabla^j w\|_2^2,\qquad
 \|\nabla^j w\|_{L^2(E)}^2
 =\sum_{i_1,\ldots,i_j=1}^3
 \int_E|\partial_{i_1}\cdots\partial_{i_j}w|^2 .
\]
The zeroth-order term is the function itself. For vector-valued $w$, sum also over its components. With the unitary Fourier transform, for real $s$ set
\[
 \|w\|_{H^s}^2=\int_{\R^3}(1+|\xi|^2)^s|\widehat w(\xi)|^2\dd\xi .
\]
The two integer-order norms are equivalent. We use ordered derivative tensors for homogeneous norms throughout.

Write
\[
 \cU=(u,z,\rho-\rb,\fh(\rho),\partial_\tau\Phi).
\]
The following squared norms each collect five second-order quantities and one third-order quantity:
\begin{align}
 \cE_{\ord}(\tau)
 &=\sum_{w\in\cU}\|w(\tau)\|_{2,\ord}^2
      +\|\Phi(\tau)\|_{3,\ord}^2,\label{eq:ordenergy}\\
 \cB_s(\tau)
 &=\sum_{w\in\cU}\|w(\tau)\|_{H^s}^2
      +\|\Phi(\tau)\|_{H^{s+1}}^2 .\label{eq:besselenergy}
\end{align}
The sum over $\cU$ runs over the five listed quantities.
\end{defn}

\begin{defn}[Classical solutions and ray bundles]\label{defn:classical}
On a closed time interval, a classical solution is a smooth solution with positive density whose state $(u,z)$ belongs to $C_\tau\Hs$, where $\Hs=\bigcap_{m\geq0}H^m(\R^3)$. The range of the density lies in a compact subinterval of $(0,\infty)$. The classical solutions constructed here are irrotational and axisymmetric about $e_1$. Axisymmetric scalars are invariant under rotations fixing $e_1$, and the velocity is equivariant under these rotations.

We use the conformal normalization of the acoustic metric in Wang \cite[Section 1]{Wang2022}.
\[
 \mathbf g=-\dd\tau\otimes\dd\tau+
       c^{-2}\sum_{i=1}^3(\dd y^i-u^i\dd\tau)\otimes(\dd y^i-u^i\dd\tau).
\]
Multiplication by $c^2$ gives the usual $g_{\rm ac}=-c^2\dd\tau^2+|\dd y-u\dd\tau|^2$. The two normalizations have the same characteristic null cone. The preceding formula gives the inverse metric $\mathbf g^{-1}=-D_\tau\otimes D_\tau+
c^2\sum_i\partial_{y^i}\otimes\partial_{y^i}$. For a spacetime covector $\sigma\,\dd\tau+\xi\cdot\dd y$, the following factorization gives the two branches of the characteristic equation:
\[
 -(\sigma+u\cdot\xi)^2+c^2|\xi|^2=-(\sigma+H_+)(\sigma+H_-),
 \qquad H_\pm=u\cdot\xi\pm c|\xi|.
\]
For the forward acoustic Hamiltonian,
\[
 H(\tau,y,\xi)=u(\tau,y)\cdot\xi+c(\rho(\tau,y))|\xi|
\]
write $X,P$ for the position and covector. They satisfy
\[
 \dot X=H_\xi(\tau,X,P),\qquad
 \dot P=-H_y(\tau,X,P).
\]
Launch the rays from $X(0,b)=de_1+b,\ P(0,b)=e_1$. The initial phase is $y_1-d$. On the common closed label ball $K_d=\{b\mid |b|\leq dR\}$, write
\[
 S(\tau)=X(\tau,K_d).
\]
In the unscaled time $t=\tau/d$ define
\[
 k(t)=|P(dt,0)|,\qquad
 J(t)=e_2\cdot\partial_{b_2}X(dt,0).
\]
The wavefront area factor and the spatial volume factor are, respectively,
\[
 |\partial_{b_2}X\times\partial_{b_3}X|,
 \qquad \det D_bX .
\]
The minimal singular value of the matrix is $\sigma_{\min}$.
\end{defn}

\subsection{The Fourier transform and ordinary differential equations}

In the following text, it is necessary to apply frequency truncation to spatial variables, while using the Plancherel formula for time and lateral variables at fixed longitudinal positions. We will first provide the common basis for both approaches.

\begin{basiclem}[Fourier inversion, isometries, and compactly supported approximation]\label{base:fourier}
Apply the transformation on $\R^n$.
\[
 \widehat f(\xi)=(2\pi)^{-n/2}\int_{\R^n}
             e^{-\ii x\cdot\xi}f(x)\dd x,\qquad
 \check g(x)=(2\pi)^{-n/2}\int_{\R^n}
             e^{\ii x\cdot\xi}g(\xi)\dd\xi .
\]
They are inverse operations on Schwartz space $\mathscr S(\R^n)$, and can be extended to invertible operators on $L^2$. For inputs in $L^1\cap L^2$, the above integrals provide a continuous representation of the corresponding transformations. The property of equidistance also holds for transformations involving certain variables; the signs of the kernels for each group of variables can be chosen accordingly.

For non-negative integers $m$ and $H^m$, all weak derivatives that do not exceed the order of $m$ can be expressed as functions belonging to $L^2$. The zeroth order is also included. This structure is complete; $C_c^\infty(\R^n)$ is dense within it.
\[
 \widehat{\partial^a f}=(\ii\xi)^a\widehat f\quad (|a|\leq m),
 \qquad
 \|f\|_{H^m}^2
 =\sum_{j=0}^m\binom mj\|\nabla^j f\|_2^2 .
\]
Here, $\nabla^j$ calculates the sum of all ordered indices according to the definition provided in ~\ref{not:norm}.
\end{basiclem}

\begin{proof}
\noindent \textbf{The starting point from which the approximation begins} Let's first use Lebesgue integration to describe the approximations in $L^r$, $r=1,2$. We truncate the space and function values, then divide the bounded range into smaller intervals whose diameters approach zero. Such intervals can be approximated using simple functions from the bounded support set. For measurable sets with finite measures $E$ and $\delta>0$, we define outer measures. We select several bounded rectangles that cover $E$; the volume of these rectangles is less than $|E|+\delta$. By removing those with volume less than $\delta$, we obtain a finite set whose symmetric difference measure with respect to $E$ is less than $2\delta$. The symmetric difference measure of a rectangle and its translations approaches zero as the translation vector approaches zero. This property holds for finite sets as well. Due to the equidistance properties of approximations and translations, $\|f(\cdot-y)-f\|_r\to0$ holds true when $y\to0$.

Let $\theta\in C_c^\infty(\R^n)$, $\int\theta=1$ be non-negative numbers, and let $\theta_\delta(x)=\delta^{-n}\theta(x/\delta)$ be defined as such. By the triangle inequality or Cauchy-Schwarz inequality,
\[
 \|\theta_\delta*f-f\|_r^r
 \leq\int\theta_\delta(y)\|f(\cdot-y)-f\|_r^r\dd y
 \longrightarrow0 .
\]
By truncating the space before performing this convolution, the resulting function becomes smooth and has a compact support. This proves that the function in $C_c^\infty$ is dense in $L^2$, and that for the function in $L^1\cap L^2$, the error under both norm measures can approach zero simultaneously.

\medskip
\noindent \textbf{Gaussian regularization} For $f\in\mathscr S$, differentiate within the integral sign and apply the method of substitution, resulting in $\widehat{\partial_j f}=\ii\xi_j\widehat f$ and $\partial_{\xi_j}\widehat f=-\ii\widehat{x_j f}$. By applying these two equations repeatedly, $\xi^a\partial_\xi^b\widehat f$ becomes a constant multiplied by $\|\partial^a(x^b f)\|_1$. Thus, both the forward and inverse transformations preserve $\mathscr S$. For $r>0$, set it equal to
\[
 I_r(y)=\int_{\R}e^{-r\xi^2+\ii y\xi}\dd\xi .
\]
The partial integral yields $I_r'(y)=-y I_r(y)/(2r)$. Writing $I_r(0)^2$ in terms of planar integrals and using polar coordinates, we obtain $I_r(0)^2=\pi/r$. Thus, $I_r(y)=(\pi/r)^{1/2}e^{-y^2/(4r)}$. By multiplying the one-dimensional formulas and applying Fubini's theorem, we arrive at
\[
 (2\pi)^{-n/2}\int e^{\ii x\cdot\xi-r|\xi|^2}\widehat f(\xi)\dd\xi
 =\int (4\pi r)^{-n/2}e^{-|x-y|^2/(4r)} f(y)\dd y .
\]
On the right, substitute $y=x+\sqrt r\,z$. The Gaussian has integral one, and dominated convergence gives the limit $f(x)$. On the left, $\widehat f\in L^1$ gives the inverse transform $\check{\widehat f}(x)$. Interchanging the signs of the kernels gives the other inversion identity. Thus Fubini's theorem yields, for $f,g\in\mathscr S$,
\[
 \int \widehat f\,\overline{\widehat g}
 =\int \check{\widehat f}\,\overline g
 =\int f\,\overline g .
\]
Density extends $\mathcal F$ and $\mathcal F^{-1}$ from Schwartz functions to $L^2$. Inversion and preservation of the norm then give
\[
 \mathcal F^{-1}\mathcal F=\mathcal F\mathcal F^{-1}=I_{L^2},
 \qquad \|\mathcal F^{\pm1}f\|_2=\|f\|_2.
\]
If $f\in L^1\cap L^2$ is taken, then $\|f_\ell-f\|_1+\|f_\ell-f\|_2\to0$ should be chosen.
\[
 \|\widehat f_\ell-\widehat f_{\mathrm{int}}\|_\infty
 \le (2\pi)^{-n/2}\|f_\ell-f\|_1\to0,\qquad
 \|\widehat f_\ell-\mathcal F f\|_2\to0 .
\]
Among them, $\widehat f_{\mathrm{int}}$ is defined by integrals. Therefore, $\mathcal Ff=\widehat f_{\mathrm{int}}$ holds almost everywhere. The inverse transformation follows the same principle. If $h\in L^2$ has a compact support set, then for any multiple index $a$,
\[
 \|\xi^a h\|_1\le |\supp h|^{1/2}\|\xi^a h\|_2<\infty,\qquad
 \partial_x^a\mathcal F^{-1}h=\mathcal F^{-1}[(\ii\xi)^a h].
\]

\medskip
\noindent\textbf{Partial transforms and mixed symbols.} On Schwartz functions, apply Plancherel in the variables being transformed and integrate in the remaining variables to obtain an isometry on $L^2$. The extension agrees with the slice-wise transform: choose Schwartz approximants with summable squared $L^2$ errors, apply the isometry to get the same bound for the transformed sequence, and use Fubini to obtain convergence in the sliced $L^2$ spaces for almost every value of the remaining variables. Successive partial transforms agree with the combined transform on Schwartz functions by Fubini and hence on $L^2$ by density. Reversing the sign for one group of variables reflects its Fourier coordinate. For example, if $G\in L^1\cap L^2(\R\times\R^2)$,
\[
 \left\|(2\pi)^{-3/2}\int_{\R\times\R^2}
 e^{-\ii t\tau'+\ii Y\cdot\zeta}G(\tau',\zeta)\dd\tau'\dd\zeta
 \right\|_{L^2_{t,Y}}=\|G\|_2 .
\]
Here $t$ ranges over $\R$. In Section~\ref{sec:paraxial}, let the amplitude $a(\xi,\zeta)\in L^2$ have compact support separated from $\xi=0$ and $\zeta=0$. For each fixed $p$ the integral is absolutely convergent, and we may change variables to $\tau'=|\zeta|^2/\xi$. With $J=|\partial_\xi\tau'|=|\zeta|^2/\xi^2$, the transformed amplitude is
\[
 G(\tau',\zeta)=e^{\ii p\xi}a(\xi,\zeta)/J,\qquad
 \xi=|\zeta|^2/\tau' ,
\]
Extend $G$ by zero outside the image of the support. On the original support $J$ is bounded above and bounded away from zero. Consequently $G\in L^1\cap L^2$ and $\|G\|_2^2=\int |a|^2J^{-1}\dd\xi\dd\zeta$. The displayed Plancherel identity applies for each fixed $p$ without taking a trace of a general $L^2$ function.

\medskip
\noindent \textbf{Weak derivatives and integer-order norms} Set $f,g\in L^2$. The weak-conductive relationship $g=\partial^a f$ is equal to the value of each $\phi\in C_c^\infty$
\[
 \int g\,\overline\phi=(-1)^{|a|}\int f\,\overline{\partial^a\phi}.
\]
Choose $\chi\in C_c^\infty$ equal to one on the unit ball, and set $\chi_R(x)=\chi(x/R)$. Apply the distributional identity to a Schwartz test function multiplied by $\chi_R$, then let $R\to\infty$ by the product rule and rapid decay. Plancherel and the automorphism property of the Fourier transform on $\mathscr S$ give $\widehat g=(\ii\xi)^a\widehat f$. To see the equality almost everywhere, the difference is locally square integrable and pairs to zero with all Schwartz functions. Restricting to compactly supported smooth tests and using density on bounded domains gives equality. Reversing the argument proves the converse.

The multiplier obtained by summing over ordered derivatives of order $j$ is $(\xi_1^2+\cdots+\xi_n^2)^j$. Expanding $(1+|\xi|^2)^m$ gives the norm identity. Since each multi-index of order $j$ occurs between one and $j!$ times in the ordered sum, the two derivative norms are equivalent. The map $f\mapsto(1+|\xi|^2)^{m/2}\widehat f$ maps $H^m$ isometrically onto $L^2$, proving completeness. For density, the terms in $\partial^a(\chi_R f-f)$ with no derivative on the cutoff are $(\chi_R-1)\partial^a f$ and tend to zero in $L^2$. Terms with $k\geq1$ derivatives on the cutoff are bounded by $CR^{-k}\|f\|_{H^m}$. With $R$ fixed, convolve $\chi_R f$ with $\theta_\delta$. Convolution commutes with the weak derivatives through order $m$, so the $L^2$ approximation of each derivative gives a compactly supported smooth approximation in $H^m$.

\medskip
\noindent \textbf{Fourier formula for products} If $a\in L^1,\ b\in L^2$, then
\[
 |(a*b)(x)|^2\leq\|a\|_1\int |a(y)|\,|b(x-y)|^2\dd y .
\]
Integrating in $x$ gives $\|a*b\|_2\leq\|a\|_1\|b\|_2$. Fourier inversion and Fubini give $\widehat{fg}=(2\pi)^{-n/2}\widehat f*\widehat g$ for Schwartz functions. For $\widehat f\in L^1\cap L^2$ and $g\in L^2$, use Schwartz approximations of $\widehat f$ in both norms and of $g$ in $L^2$. Inversion gives uniform approximation of $f$ and hence $L^2$ convergence of the products. The convolution inequality gives $L^2$ convergence on the right, proving the identity.
\end{proof}

\medskip\noindent\textbf{Integrable equations, smooth dependencies, and local coordinates}

After spatial frequency truncation, the unknown quantities can still take values from an infinite-dimensional space. The ray equations, however, become finite-dimensional in nature. It is necessary to differentiate the emission labels over the entire closed time window. The following sections present the conclusions required for each of these scenarios. In the case of closed interval endpoints, only one-sided derivatives are used for time differentiation.

\begin{basiclem}[Contraction iteration and integral estimates]\label{base:ode}
Let $E$ be a Banach space, and $I=[0,T]$ be a subset of it. If $f(t,u)$ is continuous on the relative open sets of $I\times E$, and if it has a Lipschitz constant that remains constant around every point with respect to $u$, then $u'=f(t,u)$ ensures that there exists a unique local solution for every initial value within the domain. If the domain is defined on $I\times E$, and if there exists a Lipschitz constant that remains constant over time on every bounded sphere, then a solution with a bounded norm can be extended to the considered finite endpoints.

If $w$ is non-negative and continuous, and $A\geq0$ and $a,b\in L^1(I)$ are also non-negative, then
\[
 w(t)\leq A+\int_0^t\bigl(a(s)w(s)+b(s)\bigr)\dd s ,
\]
Then $w(t)\leq\exp(\int_0^t a)\bigl(A+\int_0^t b\bigr)$.
\end{basiclem}

\begin{proof}
Finally, let's consider the Gronwall inequality. Denote the right-hand side of the assumption as $W(t)$. It is absolutely continuous, and almost everywhere satisfies $W'\leq aW+b$. Multiplying by $\exp(-\int_0^t a)$, taking the derivative with respect to the product, and integrating the result gives the desired conclusion. This proof applies to any starting point; in the reverse direction, time reflections can be performed first.

In a complete distance space, let the Lipschitz constant of the self-map $P$ be denoted as $q<1$. Starting from any point $v_0$, we have $v_{j+1}=P(v_j)$. Thus, for $m>n$,
\[
 d(v_m,v_n)\leq d(v_1,v_0)\sum_{j=n}^{m-1}q^j
 \leq \frac{q^n}{1-q}d(v_1,v_0).
\]
Therefore, the iterative sequence converges. According to the continuity property in $P$, the limit is a fixed point. The distance between any two fixed points is at most $q$ times their own distance. Thus, there is only one such fixed point.

The intervals $I_0$ and $C(I_0,E)$ are complete under the upper bound norm, since the pointwise limit of a uniformly continuous Cauchy sequence is a uniform limit. The continuous value paths corresponding to $E$ can be expressed using Riemann sums and integrals. In fact, the change caused by subdivision is at most equal to the product of the interval length and the maximum amplitude on each segment of the original partition. Due to the uniform continuity and common subdivisions, convergence can be established. The norm of the integral does not exceed the integral of its norm, and the derivative of the integral limit is given by the limit of the local average values.

Let the closed cylinder be located around the value $(t_0,u_0)$. The base of the space is $\overline B(u_0,r)$, and its top surface is $\|f\|\leq M$. The Lipschitz constant with respect to the curve $u$ is $L$. Select a specific time period $I_0\ni t_0$, with a duration $h$ that satisfies the conditions $hM<r$ and $hL<1$. In the closed sphere centered at the constant path $u_0$ and with a radius of $r$,
\[
 (Pv)(t)=u_0+\int_{t_0}^t f(s,v(s))\dd s
\]
He is still in the ball, with a maximum compression constant of $hL$. In the meantime, we're going to have to make a decision. Any solution through this initial value in a sufficiently short time is located within the ball, and therefore local only. The two solutions are the same as long as they're within a superimposed space, and at equal moments constitute an empty closed subset of that space, so they are the same throughout the superimposed space. If a boundary is solved before the finite endpoint, and the right end satisfies the above-mentioned conditions for all fields, it can be defined by $\sup_I\|f(t,0)\|<\infty$ and the Lipschitz boundary on the ball $u'$. Therefore $u$ there is a limit at this endpoint, which can only be solved with the limit as an initial value. The same argument applies to images that remain in a tightly concentrated situation within the defined domain.
\end{proof}

In particular, if $U(t)$ is a strongly continuous unitary group in a Hilbert space, then
\[
 \|U(t)v-U(s)w\|\leq \|v-w\|+\|(U(t)-U(s))w\|.
\]
Therefore, $(t,v)\mapsto U(t)v$ is jointly continuous. When replacing the vector field with $U(-t)f(t,U(t)v)$, the Lipschitz bounds remain valid on bounded domains. If both the unitary group and the vector field preserve some closed subspace, then the lemma can be applied directly, as described in section ~\ref{sec:paraxial}.

\begin{basiclem}[Parameter dependence on a compact time interval]\label{base:smooth}
Let $I=[0,T]$, $u\in\R^m$, $a\in\R^p$ be given. Consider
\[
 u'=f(t,u,a),\qquad u(0,a)=u_0(a).
\]
When $a=a_*$ has a solution, $u_*(t)$ and $0\leq t\leq T$ also have solutions. If $u_0$ is smooth near $a_*$, and $f$ is smooth within the relatively open neighborhood of $\{(t,u_*(t),a_*):t\in I\}$, then there exists an open neighborhood of $a_*$ such that all solutions with these labels reside within $I$. Moreover, $(t,a)\mapsto u(t,a)$ is jointly smooth.
\end{basiclem}

\begin{proof}
According to tightness conditions in $r>0$, it is ensured that the compact sets defined by $t\in I$, $|v-u_*(t)|\leq 2r$, and $|a-a_*|\leq 2r$ lie within the smooth region. The reduction process in $r$ also ensures that the initial values lie within the smooth domain. Let $L$ represent the common upper bound of $D_uf,D_af$ on the compact set, and $L_0$ denote the Lipschitz constant of the initial values. On the prefix of $|u(t,a)-u_*(t)|\leq r$, integrate along the line segments, and use the previous lemma to obtain
\[
 |u(t,a)-u_*(t)|\leq (L_0+TL)e^{LT}|a-a_*| .
\]
Select a sufficiently small open label sphere, such that its right endpoint is less than $r/2$. This excludes the moment when the label reaches $r$. The extension on the compact set yields a solution on the entire interval $I$. By applying the same estimation to any two labels within the sphere, we can ensure a consistent Lipschitz dependence over time.

Fixed coordinate direction $e_j$. Set it as
\[
 V_h(t,a)=\frac{u(t,a+he_j)-u(t,a)}h,\qquad
 z_\theta=(t,u(t,a)+\theta hV_h(t,a),a+\theta he_j).
\]
Integrating along $\theta\in[0,1]$ gives
\[
 V_h'=A_hV_h+B_h,\qquad
 A_h=\int_0^1D_uf(z_\theta)\dd\theta,\qquad
 B_h=\int_0^1\partial_{a_j}f(z_\theta)\dd\theta .
\]
Fix a closed label ball compactly contained in the preceding ball, and take $|h|$ sufficiently small. The Lipschitz estimate and uniform continuity of the derivatives give uniform convergence of $A_h,B_h$ to $A=D_uf$ and $B=\partial_{a_j}f$ along the solutions. The initial differences converge uniformly to $\partial_{a_j}u_0$. Set $V'=AV+B$, $V(0)=\partial_{a_j}u_0$. Gronwall's inequality and continuation give a uniformly bounded solution $V$ on the whole window. Subtracting the two linear equations yields
\[
 \begin{aligned}
 e^{-LT}\|V_h-V\|_\infty
 &\leq\|V_h(0)-V(0)\|_\infty\\
 &\quad+T\|A_h-A\|_\infty\|V\|_\infty+T\|B_h-B\|_\infty .
 \end{aligned}
\]
The right-hand side approaches zero. Therefore, $V=\partial_{a_j}u$. Moreover, it serves as a continuous limit of the continuous difference quotient.

Combine $u$ and all the first-order derivative terms into a new unknown quantity. The variation equation given above, along with the original equation, forms a smooth system, and its initial conditions are also smooth. On each smaller closed label sphere, solutions and their first-order derivatives have a compact joint image. Therefore, the same argument can be applied to this system. By repeating this process step by step, all label derivatives and their variation equations can be obtained for each compact subset of the original open label sphere. These equations provide the time derivatives at each step; by applying the chain rule to the right-hand side, we can obtain all the mixed derivatives. The integral equations hold within closed intervals, so the derivatives are continuous at the endpoints.
\end{proof}

\begin{basiclem}[Local inversion with a time parameter]\label{base:inverse}
Let $X(t,a)$ be smooth, $a,X\in\R^m$ be given, and $D_aX(t_0,a_0)$ be invertible. Then $(t,a)\mapsto(t,X(t,a))$ has a smooth inverse in the relative open neighborhood of that point.
\end{basiclem}

\begin{proof}
Let $B=D_aX(t_0,a_0)$. Take a sufficiently small neighborhood and closed ball $\overline B(a_0,r)$, so that $\|\Id-B^{-1}D_aX(t,a)\|_{\mathrm{op}}\leq q<1$. When $(t,y)$ approaches $(t_0,X(t_0,a_0))$ sufficiently closely, $|B^{-1}(y-X(t,a_0))|<(1-q)r$. Thus
\[
 a\longmapsto a+B^{-1}(y-X(t,a))
\]
By placing the closed sphere inside the system and performing integration along the line segments, it can be shown that the maximum value of the compression constant is $q$. The unique fixed point $a=A(t,y)$ satisfies the condition $X(t,A(t,y))=y$. By subtracting the equations involving the two sets of parameters, and shifting $q|\Delta A|$ to the left side, we can obtain $|\Delta A|\leq C(|\Delta t|+|\Delta y|)$ based on the local boundedness property of $\partial_tX$.

Record $D=D_aX(t,A(t,y))$. Let $R=\Id-B^{-1}D$, then $D^{-1}=(\sum_{j=0}^{\infty} R^j)B^{-1}$. This series is uniformly controlled by the operator norm, and its partial sums, multiplied by $\Id-R$, result in $\Id-R^{n+1}$. Therefore, the limit is indeed the inverse. By expanding $X(t,A(t,y))=y$ up to the first order, and using the obtained Lipschitz bound, we obtain
\[
 \Delta A=D^{-1}\bigl(\Delta y-\partial_tX(t,A(t,y))\Delta t\bigr)
             +o(|\Delta t|+|\Delta y|).
\]
This gives the first-order derivatives. The inverse of a reversible matrix can be obtained by dividing the adjoint matrix by the determinant. Therefore, by differentiating this formula iteratively, we can determine the smoothness of the function. In the case of endpoints, only allowed time increments need to be considered. If the position mapping at each moment is injective within the given domain, then the local inverses are consistent across all intersections.
\end{proof}

\noindent \textbf{The convergence of both power series} In Banach spaces, the sum of the norms of the terms is finite, which ensures the convergence of the series. This is because the difference between any two terms is controlled by the corresponding scalars. In particular, the $m$th order derivative of the matrix exponent $\sum_{j\geq0}t^j A^j/j!$ is controlled by $\|A\|_{\mathrm{op}}^m
\sum_{j\geq0}(T\|A\|_{\mathrm{op}})^j/j!$ on $|t|\leq T$. Since the terms in this latter sum are at most half of the previous term, the series converges uniformly. It can be verified that the series of integral derivatives satisfies $U'=AU$ and $U(0)=\Id$. The uniqueness property leads to the group law.

Inversion of density, take $d_0=\rb$, command $(j+1)\cb d_{j+1}=(1-\alpha j)d_j$. The coefficients satisfy $|d_{j+1}|\leq (1+|\alpha|)|d_j|/\cb$, and thus $\sum_{j\geq0}d_j z^j$ their phased coordinates are absolutely convergent in a sufficiently small closed space. It is satisfied by the recursive derivative, and function $(\cb+\alpha z)\rho'(z)=\rho(z)$,$\rho(0)=\rb$ which is therefore equivalent to the density inverse function used by uniqueness. If $\|vw\|\leq C\|v\|\|w\|$, the number of degrees after a constant is subtracted from the same order in $C(1+|\alpha|)\|z\|<\cb$ and absolutely coincides with this Banach space, because $\|z^j\|\leq C^{j-1}\|z\|^j$.

\subsection{Symmetric variables and time derivatives}

Unscaled time and space are denoted as $(t,x)$. In this section, as well as in all subsequent arguments where scaling is not applicable, $\nabla$ refers only to $x$. Let $B=(u,z)$ be defined. In the construction of coordinates $(t,x)$, the derivatives of matter are denoted as $N=D_t=\partial_t+u\cdot\nabla_x$. From \eqref{eq:thermo}, it follows that
\begin{equation}\label{eq:symmetric}
 Nu=-c\nabla z,\qquad Nz=-c\Div u,\qquad c=\cb+\alpha z .
\end{equation}
Conversely, as long as $c>0$ is met, it can be used.
\begin{equation}\label{eq:inverse}
 \rho(z)=
 \begin{cases}
 \rb(1+\alpha z/\cb)^{1/\alpha},&\alpha\ne0,\\
 \rb\exp(z/\cb),&\alpha=0
 \end{cases}
\end{equation}
Restoring density. In particular, $\rho_z=\rho/c$, $\sH'(z)=c$. These two equations transform \eqref{eq:symmetric} into \eqref{eq:euler}.

\begin{defn}[Scaled derivatives]\label{not:scaled}
For $0<r\leq1$ and spatial multiple indicators $a$, let
\[
 D_r^a=r^{|a|}\partial_x^a,\qquad
 \|w\|_{H_r^m}^2=\sum_{|a|\leq m}\|D_r^aw\|_2^2 .
\]
In the estimation using multiple indicators, the equivalent constants from $H_1^m$ and $H^m$ depend solely on $m$.
\end{defn}

\begin{basiclem}[Weak time derivatives and the energy identity]\label{base:ac}
Let $H$ be a divisible Hilbert space, and let $I=[a,b]$, $a<b$ be other Hilbert spaces. Let the inner product between $f,g:I\to H$ and each fixed vector be measurable, and let $\|f\|_H+\|g\|_H$ be integrable with respect to time. If for every $h\in H$ and $\chi\in C_c^\infty((a,b),\R)$, then
\[
 \int_a^b\langle f(t),h\rangle\chi'(t)\dd t
 =-\int_a^b\langle g(t),h\rangle\chi(t)\dd t ,
\]
Therefore, $f$ has a unique absolute continuous representation, which is still denoted as $f$. It almost everywhere satisfies $f'=g$ within the norm defined by $H$, and also satisfies $a\leq s\leq t\leq b$.
\[
 \begin{aligned}
 f(t)-f(s)&=\int_s^t g(r)\dd r,\qquad
 \|f(t)-f(s)\|_H\leq\int_s^t\|g(r)\|_H\dd r,\\
 \|f(t)\|_H^2-\|f(s)\|_H^2
 &=2\operatorname{Re}\int_s^t\langle g(r),f(r)\rangle\dd r .
 \end{aligned}
\]
\end{basiclem}

\begin{proof}
Let $H$ be a countable dense set in $\{h_j\}_{j\geq1}$, where $h_1=0$ holds true. For $v=f,g$, the norm $\|v(t)-h_j\|_H$ is measurable, since it equals the supremum of the absolute values of all vectors within the countable dense set in the unit sphere. For $v=f,g$, a measurable simple function is defined as such.
\[
 j_n(t)=\min\operatorname*{argmin}_{1\le j\le n}\|v(t)-h_j\|_H,\qquad
 v_n(t)=h_{j_n(t)} .
\]
Because $h_1=0$ and $\{h_j\}$ are dense,
\[
 \|v-v_n\|_H\le\|v\|_H,\quad v_n\to v\text{Point by point}
 \quad\Longrightarrow\quad \|v-v_n\|_{L^1(I;H)}\to0 .
\]
Integrate the function over its domain on each value range. Then, proceed with the actual integration.
\[
 \sup_{a\le s\le t\le b}\left\|\int_s^t(v_n-v_m)\right\|_H
 \le\|v_n-v_m\|_{L^1(I;H)}\to0
\]
Defining $\int_s^t v$, we obtain $\|\int_s^t v\|_H\le\int_s^t\|v\|_H$ and $\langle\int_s^t v,h\rangle=\int_s^t\langle v,h\rangle$.

It satisfies $G(t)=\int_a^t g(r)\dd r$. Due to the absolute continuity of the boundary and scalar integrals mentioned above, $G$ is also absolutely continuous. Using the Fubini theorem in conjunction with $h$, it becomes possible to derive
\[
 \int_a^b\langle G(t),h\rangle\chi'(t)\dd t
 =\int_a^b\langle g(r),h\rangle
            \left(\int_r^b\chi'(t)\dd t\right)\dd r
 =-\int_a^b\langle g(r),h\rangle\chi(r)\dd r .
\]
Fix $\chi_0\in C_c^\infty((a,b),\R)$, $\int_a^b\chi_0=1$. For any $\chi\in C_c^\infty((a,b),\R)$, it holds that
\[
 \chi-\Bigl(\int_a^b\chi\Bigr)\chi_0
   =\frac{\dd}{\dd t}\int_a^t
       \left[\chi(r)-\Bigl(\int_a^b\chi\Bigr)\chi_0(r)\right]\dd r
   \in \partial_t C_c^\infty((a,b)).
\]
Therefore, $\partial_t\langle f-G,h\rangle=0$ implies $\langle f-G,h\rangle=\langle c,h\rangle$ almost everywhere, where $c=(b-a)^{-1}\int_a^b(f-G)\dd t$ is also true.
\[
 \bigcap_{j\ge1}\{t:\langle f(t)-G(t)-c,h_j\rangle=0\}
 \ \text{Fully tested}
 \quad\Longrightarrow\quad f=c+G\ \text{Almost everywhere}.
\]
$c+G$ Absolute continuity means that continuous values are uniquely determined for almost all cases.

For each $j$, the indefinite integral of the scalar function $\|g-h_j\|_H$ can be computed as the derivative of that function, almost everywhere. In those cases where these conclusions hold for interior points $t$, the norm of the integral satisfies certain bounds.
\[
 \limsup_{\delta\to0}
 \left\|\frac{G(t+\delta)-G(t)}{\delta}-g(t)\right\|_H
 \leq 2\|g(t)-h_j\|_H .
\]
For $j$, by taking the infimum, we obtain a strong derivative. Finally, $\|f(t)\|_H^2$ is absolutely continuous along this bounded path. Its derivative almost everywhere equals $2\operatorname{Re}\langle g(t),f(t)\rangle$. Using the integral form of the scalar calculus' fundamental theorem, we can derive the energy identity.
\end{proof}

Simple functions with rational coefficients on rectangles with rational endpoints are dense in $L^2$, so $L^2$ and its finite direct sums are separable. For integer $m\geq0$ and fixed $r>0$, treat $H^m$ and $H_r^m$ as spaces of finite tuples of derivatives in $L^2$. If the corresponding derivatives of $f,g$ are in $L^1_tL^2_x$ and $\partial_t f=g$ in distributions, test first against products of a time test function and a spatial test function. Density of the spatial tests in $L^2$ gives the scalar pairing identity for each component. The derivative tuples form a closed subspace of the direct sum because distributional differentiation is compatible with limits in $L^2$. The absolutely continuous representative therefore still consists of the derivatives of a single function at every time. Apply this to $(D_r^a E)_{|a|\leq5}$ in \eqref{eq:diffsystem} to differentiate $\|E\|_{H_r^5}^2$. The additional $L^1_tH^6_x$ regularity justifies the highest-order spatial integration by parts for almost every time. The norm itself is absolutely continuous, and at any interior point where it is zero and differentiable its derivative vanishes.

\subsection{Scaled comparison and finite propagation}

\begin{lem}[Smooth comparison for symmetric affine systems]\label{lem:comparison}
Let $T>0$, $n\geq1$ be defined as follows:
\[
 \cF(U)=\partial_tU+\sum_{\ell=1}^3 B_\ell(U)\partial_\ell U,
 \qquad B_\ell(w)=C_\ell+L_\ell(w),
\]
Here, $C_\ell$ represents real-symmetric matrices, while $L_\ell$ represents linear mappings that take values in real-symmetric matrices. Given $K\geq0$, there exist constants $\delta>0$ and $C<\infty$ that depend solely on these matrices $n,T,K$. These constants satisfy the following conditions.

Let
\[
 V\in W^{1,1}([0,T],H^5)\cap L^1([0,T],H^6),
 \qquad
 \int_0^T M_V(t)\dd t\leq K,
\]
where
\[
 M_V(t)=\sum_{|a|\leq5}\|D_r^a\nabla V(t)\|_\infty .
\]
If $U_{\inm}\in\Hs$ and
\begin{equation}\label{eq:smallresidual}
 D_*=\|U_{\inm}-V(0)\|_{H_r^5}
      +\int_0^T\|\cF(V)(t)\|_{H_r^5}\dd t
 \leq\delta r^{5/2},
\end{equation}
The equation $\cF(U)=0$ with an initial value of $U_{\inm}$ has a unique $C([0,T],\Hs)$ smooth solution. Moreover,
\begin{equation}\label{eq:comparison}
 \sup_{0\leq t\leq T}
 \left(\|U-V\|_{H_r^5}
 +\sum_{j=0}^3 r^{3/2+j}\|\nabla^j(U-V)\|_\infty\right)
 \leq CD_* .
\end{equation}
It is not required that the unscaled high-order Sobolev norms defined in $U_{\inm}$ or $V$ have a unified upper bound.

For \eqref{eq:symmetric}, if $c(V)$ has a fixed positive lower bound, and $D_*=o(r^{5/2})$ holds true, then a sufficiently small value of $r$ will result in a exact solution with a positive sound speed.
\end{lem}

\begin{proof}
First, prove the local existence and continuation in the unscaled space. Then, estimate the difference compared to $V$.

\begin{lem}[Step 1. Energy of the symmetric truncated system]\label{lem:step-comparison-1}
The Fourier-truncated solutions with data $U_{\inm}$ satisfy the energy estimate \eqref{eq:sobolev} and scaled embedding \eqref{eq:scaledembedding}.
\end{lem}
\begin{derivation}
Define the orthogonal projection from $\Pi_m$ to $|\xi|\leq m$. Find the solution in its domain $L^2$.
\[
 \partial_tU_m=-\Pi_m\sum_{\ell=1}^3
 B_\ell(U_m)\partial_\ell U_m,\qquad
 U_m(0)=\Pi_m U_{\inm}.
\]
According to the inverse theorem ~\ref{base:fourier} and the properties of equivalence of distances, the functions in this range satisfy conditions $\|w\|_\infty\leq Cm^{3/2}\|w\|_2$ and $\|\nabla w\|_2\leq m\|w\|_2$. Therefore, the right-hand side of the expression is locally Lipschitz continuous on every bounded sphere in $L^2$. On continuous paths that start at the initial value, the integral equation represents a contraction mapping over a sufficiently short period of time. For a fixed $m$, as long as the norm of $L^2$ is bounded, the solution can be continued to be determined.

Based on Fourier inversion and Cauchy-Schwarz inequality,
\begin{equation}\label{eq:sobolev}
 \|\nabla^j w\|_\infty\leq C_j\|w\|_{H^{j+2}} .
\end{equation}
Here, $(1+|\xi|^2)^{-1}\in L^2(\R^3)$ is used. Using $x=r\widetilde x$ as a substitution variable, we obtain
\begin{equation}\label{eq:scaledembedding}
 \|D_r^a w\|_\infty\leq Cr^{-3/2}\|w\|_{H_r^5},
 \qquad |a|\leq3 .
\end{equation}

For the integer $s\geq5$, differentiate the equation in space of at most $s$ orders, and then pair it with the corresponding $U_m$ derivatives. Since $\Pi_m$ is self-adjoint and exchanges with the spatial derivatives, the projection can be omitted during the pairing process. When all derivatives act on the last factor, the symmetry of the matrix and the partial integration provide an upper bound.
\[
 C\|\nabla U_m\|_\infty\|U_m\|_{H^s}^2.
\]
The partial integral can be multiplied by a space that approaches one. The coefficients are bounded, and both of the paired derivatives satisfy the conditions for integrability in terms of their squares. Therefore, the boundary error approaches zero.

The order of derivatives for the two factors in the remaining product $b_1,b_2$ satisfies the requirements.
\[
 1\leq b_1,b_2\leq s,\qquad b_1+b_2\leq s+1.
\]
When $s=5$ is reached, the maximum number of lower-order terms is three. Place it in $L^\infty$, and the other factor in $L^2$. The result is as follows:
\[
 \frac{\dd}{\dd t}\|U_m\|_{H^5}
 \leq C\|U_m\|_{H^5}^2 .
\]
When the parameter is zero, you can first square the positive number plus the square of the parameter and finally take the limit. Thus, the five-phase parameters are uniformly bounded on a common interval of length at least $c_0/(1+\|U_{\inm}\|_{H^5})$.

When $s\geq6$, $\lfloor(s+1)/2\rfloor\leq s-3$. From \eqref{eq:sobolev}
\[
 \frac{\dd}{\dd t}\|U_m\|_{H^s}
 \leq C_s\|U_m\|_{H^{s-1}}\|U_m\|_{H^s}.
\]
Step-by-step integration allows control of all finite-order norms within the same interval.
\end{derivation}

\begin{lem}[Step 2. Smooth limit and continuation]\label{lem:step-comparison-2}
The truncated solutions converge on a common local time interval to a smooth solution of $\cF(U)=0$. The solution continues beyond its lifespan endpoint if $\int_0^t\|\nabla U\|_\infty\dd s$ stays finite there.
\end{lem}
\begin{derivation}
Write the truncated equation as a complete equation. The remaining terms are
\[
 \cF(U_m)=(I-\Pi_m)\sum_\ell B_\ell(U_m)\partial_\ell U_m .
\]
The value before projection is well-defined and consistent with $H^1$. The estimate for high-frequency terms is given in $\|\cF(U_m)\|_{L^\infty_tL^2_x}\leq C/m$. After subtracting the two equations from each other, the results can be obtained using $B_\ell(U_m)-B_\ell(U_k)=L_\ell(U_m-U_k)$ and symmetry principles.
\[
 \frac{\dd}{\dd t}\|U_m-U_k\|_2
 \leq C\|U_m-U_k\|_2+C(m^{-1}+k^{-1}).
\]
The initial value converges in $L^2$. The Gronwall inequality ensures convergence in $C_tL^2$. By applying the Hölder inequality to the weighted square integration on the Fourier side, and utilizing all higher-order uniform bounds, convergence is achieved in each case described in $C_tH^s$.

Taking the limit of the integral equation gives the original equation. The product rule indicates that the right-hand side is continuous and takes values in each $H^s$. By repeatedly applying the equation to find the time derivative, smoothness can be established. Removing the residual terms yields a unique solution through the difference estimate in $L^2$. It is also necessary to transform the gradient integral control into a unified local lifespan. Repeating the energy expansion step with a smooth solution, let the derivative order of the two factors of the non-principal term be $b_1,b_2\ge1$, $b_1+b_2\le6$. Let $q_i=b_i-1$. The three-dimensional Gagliardo-Nirenberg interpolation is used in $\nabla U$ to obtain the desired result.
\[
 \|\nabla^{q_i}(\nabla U)\|_{L^{p_i}}\lesssim
 \|\nabla U\|_\infty^{1-q_i/4}\|U\|_{H^5}^{q_i/4},
 \qquad \frac1{p_i}=\frac{q_i}{8}.
\]
$q_i=0$ and $q_i=4$ are the endpoints of $L^\infty$ and $L^2$, respectively. For a total order of six, $q_1+q_2=4$ holds true; therefore, the product of $p_1^{-1}+p_2^{-1}=1/2$ and $L^2$ satisfies the bound $C\|\nabla U\|_\infty\|U\|_{H^5}$. For orders lower than six, in the same interpolation formula, $4$ is replaced by $q_1+q_2$, and $\|U\|_{H^{1+q_1+q_2}}\le\|U\|_{H^5}$ provides the same bound. If $q_1+q_2=0$ is satisfied, then one gradient can be taken at $L^\infty$, and another at $L^2$. Combining this with the partial integration estimates for the main term yields the desired result.
\[
 \frac{\dd}{\dd t}\|U\|_{H^5}\le C\|\nabla U\|_\infty\|U\|_{H^5},
 \qquad
 \|U(t)\|_{H^5}\le \|U_{\inm}\|_{H^5}
       \exp\!\left(C\int_0^t\|\nabla U\|_\infty\dd s\right).
\]
Therefore, when the gradient integral before the finite endpoint is bounded, it is possible to restart from any moment close enough to the endpoint, using the same local lifetime. The uniqueness property ensures that the solutions at the two endpoints are equal in the overlapping region, thereby extending the original solution.
\end{derivation}

\begin{lem}[Step 3. Uniform comparison for the difference equation]\label{lem:step-comparison-3}
Let $E=U-V$ and $Y(t)=\|E(t)\|_{H_r^5}$. Under \eqref{eq:smallresidual}, $\sup_{[0,T]}Y\le CD_*$, which gives \eqref{eq:comparison}.
\end{lem}
\begin{derivation}
Set $E=U-V$ and $Y=\|E\|_{H_r^5}$ within the interval where the exact solution exists. This applies almost everywhere.
\begin{equation}\label{eq:diffsystem}
 \partial_tE+\sum_\ell B_\ell(U)\partial_\ell E
 =-\cF(V)-\sum_\ell L_\ell(E)\partial_\ell V .
\end{equation}
For each tight time interval considered, $E$ is absolutely continuous at $H^5$ and belongs to $L^1_tH^6$. The reasoning ~\ref{base:ac} gives a five-step quadratic equation of the constant, so energy estimates can be made at almost any time.

For $|a|\le5$, the Leibniz formula with scale is given as follows:
\[
 D_r^a[L_\ell(E)\partial_\ell V]
 =\sum_{b\le a}\binom ab L_\ell(D_r^bE)\,D_r^{a-b}\partial_\ell V.
\]
The maximum number of instances for each item $L^2$ is $C\|D_r^bE\|_2\,M_V$. If the differential equation after subdivision is paired with $D_r^aE$, note $E_a=D_r^a E$:
\[
 \begin{aligned}
 \tfrac12(\|E_a\|_2^2)'&=
  \tfrac12\sum_\ell\int E_a^t(\partial_\ell B_\ell(U))E_a
       -\langle E_a,D_r^a\cF(V)\rangle\\
 &\quad-\sum_\ell\langle E_a,D_r^a[L_\ell(E)\partial_\ell V]\rangle
       -\sum_\ell\langle E_a,[D_r^a,B_\ell(U)]\partial_\ell E\rangle,\\
 [D_r^a,B_\ell(U)]\partial_\ell E
   &=\sum_{0<b\le a}\binom ab
               L_\ell(D_r^bV+D_r^bE)\,D_r^{a-b}\partial_\ell E .
 \end{aligned}
\]
The contribution of the symmetric principal term in the integral after pairing is at most
\[
 C\bigl(\|\nabla V\|_\infty+\|\nabla E\|_\infty\bigr)Y^2 .
\]
If at least one of the derivatives with dimensions lies within the range $V$, then the two factors that result can be estimated separately as
\[
 \|D_r^bV\|_\infty\leq rM_V,\qquad
 \|D_r^{a-b}\partial_\ell E\|_2\leq r^{-1}Y,
 \qquad |b|\geq1 .
\]
For the pure error terms of the exchange operators, $D_r^{a-b}\partial_\ell E=r^{-1}D_r^{a-b+e_\ell}E$. The total number of derivatives of both orders does not exceed six, and both orders have at least one derivative. Therefore, the number of derivatives of lower orders does not exceed three, while that of higher orders does not exceed five. Let the corresponding indices be denoted as $d_1,d_2$. According to \eqref{eq:scaledembedding},
\[
 r^{-1}\|D_r^{d_1}E\,D_r^{d_2}E\|_2
 \le r^{-1}\|D_r^{d_1}E\|_\infty\|D_r^{d_2}E\|_2
 \le Cr^{-1}r^{-3/2}Y^2=Cr^{-5/2}Y^2 .
\]
In conclusion,
\begin{equation}\label{eq:scaledenergy}
 Y'\leq C_0(M_V+r^{-5/2}Y)Y+\|\cF(V)\|_{H_r^5}.
\end{equation}
The norm differential inequalities mentioned here, as well as those in the following text, can be understood in terms of integral forms.

Within the range of $Y\leq r^{5/2}$,
\[
 Y\leq \exp(C_0(K+T))D_* .
\]
Choose $\delta=\frac12\exp(-C_0(K+T))$. Continuity rules out the moment in which $r^{5/2}$ is reached for the first time. For the fixed value of $r$,
\[
 \sup_t\|U(t)\|_{H^5}
 \leq \sup_t\|V(t)\|_{H^5}+C r^{-5}\sup_tY(t)<\infty .
\]
The extension criterion in the second step ensures that the solution exists in the range $T$. Using \eqref{eq:scaledembedding}, we can obtain \eqref{eq:comparison}.

For \eqref{eq:symmetric}, the matrix $B_\ell$ is equal to $u_\ell I$ plus a matrix whose values at positions $(\ell,4),(4,\ell)$ are $c$. These matrices satisfy the aforementioned affine symmetry conditions. Finally
\[
 \|c(U)-c(V)\|_\infty\leq C|\alpha|r^{-3/2}D_* .
\]
This leads to the conclusion that the sound speed is positive.
\end{derivation}

\end{proof}

\begin{lem}[Finite propagation and preservation of irrotationality]\label{lem:propagation}
Let $B=(u,z)$ represent the classical Euler solution as defined in ~\ref{defn:classical}. Time and space are denoted as $(t,x)$. On any sufficiently small interval, this solution has a finite propagation speed. If the initial state $B(0)$ is confined within a closed sphere $\{|x|\leq R_0\}$, and $C_0\geq\sup_{t,x}(|u|+c)$ holds true, then
\[
 \supp B(t)\subset\{|x|\leq R_0+C_0t\}.
\]
The smooth, irrotational initial velocity remains irrotational throughout the entire existence period. If the initial state possesses some kind of rotational symmetry, then the solution will also maintain that symmetry.
\end{lem}

\begin{proof}
Let $E=|B|^2/2$, $F_\ell=B^tB_\ell(B)B/2$. Compute the inner product of \eqref{eq:symmetric} to obtain
\[
 \partial_t E+\sum_\ell\partial_\ell F_\ell
 =\frac12\sum_\ell B^t(\partial_\ell B_\ell(B))B .
\]
The maximum absolute value on the right side is $C\|\nabla B\|_\infty E$. For the unit vector $\nu$, the eigenvalues of the matrix $\sum\nu_\ell B_\ell(B)$ are $u\cdot\nu,u\cdot\nu,u\cdot\nu\pm c$. Therefore, $|F\cdot\nu|\leq C_0 E$.

For example $a(t)=R_0+C_0t$, the outward direction is indicated by $\nu=x/|x|$ on the ball surface. Mark $\mathscr E(t)=\int_{|x|>a(t)}E(t,x)\dd x$. Figure ~\ref{fig:proof-propagation} matches time slips and moving boundaries with volume terms, using the Wang \cite[Figs.~2--4]{Wang2017} method of combining a score area with adjacent estimate labels. The formula for moving boundaries is
\[
 \mathscr E'(t)=\int_{|x|>a(t)}
       (\partial_t E+\Div F)\dd x
     +\int_{|x|=a(t)}(F\cdot\nu-C_0E)\dd S
 \le C\|\nabla B(t)\|_\infty\mathscr E(t).
\]
Cut in infinite distance $\chi(x/R)$, with absolute error of up to $C R^{-1}\int_0^t\|E(s)\|_1\dd s$, taken $R\to\infty$. By $\mathscr E(0)=0$ d $\mathscr E(t)=0$. For the difference between two solutions, an infinite form of \eqref{eq:diffsystem} gives identical energy and a source element is added to it $C\|\nabla V\|_\infty E$. On a constriction ball centered on the same area with initial value, the boundary item is $-F\cdot\nu-C_0E\le0$ and is localized uniquely by zero initial energy.

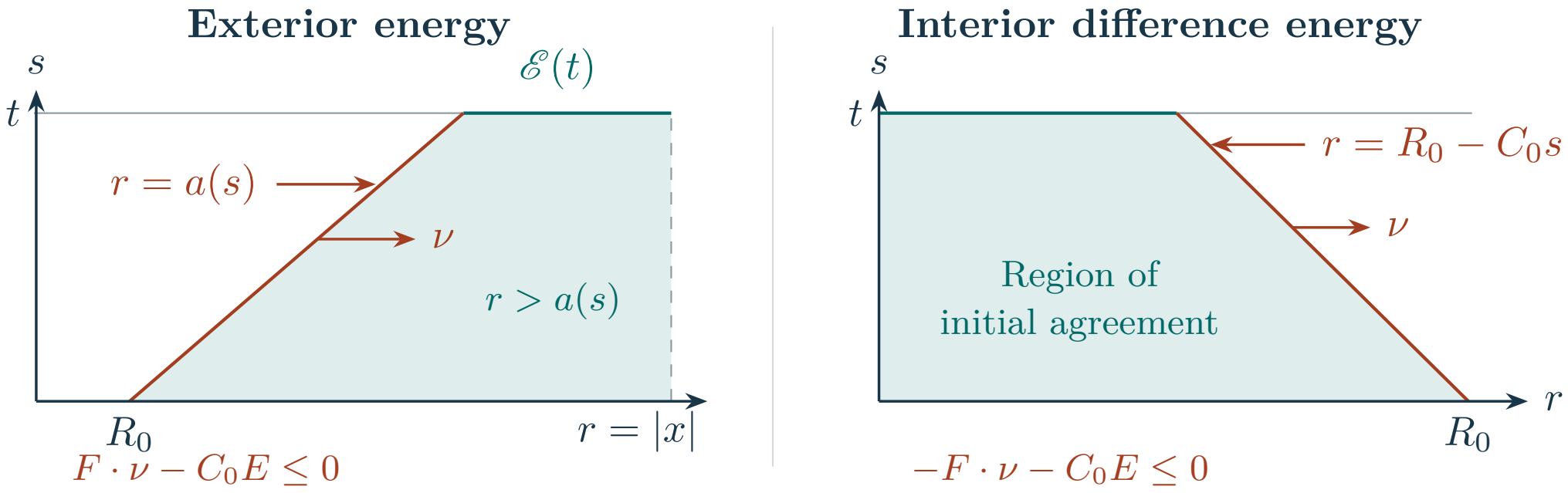
\begin{figure}[!htbp]
\centering
\begin{adjustbox}{max width=\linewidth}
\begin{tikzpicture}[x=1cm,y=1cm,font=\small,text=acInk,
 edge/.style={line width=.8pt},
 arr/.style={-{Stealth[length=1.9mm]},line width=.65pt}]
 \node[font=\small\bfseries] at (3.18,3.67) {Exterior energy};
 \path[fill=acCtrl!12] (1.30,.46)--(5.94,.46)--(5.94,2.93)--(4.16,2.93)--cycle;
 \draw[acInk!50,dashed] (5.94,.46)--(5.94,2.93);
 \draw[acCtrl,edge] (4.16,2.93)--(5.94,2.93);
 \draw[acInk!50] (.48,2.93)--(4.16,2.93);
 \draw[acFocus,edge] (1.30,.46)--(4.16,2.93);
 \draw[acInk,arr] (.50,.46)--(6.25,.46) node[below left,inner sep=2pt] {$r=|x|$};
 \draw[acInk,arr] (.50,.46)--(.50,3.13) node[above] {$s$};
 \node[left] at (.50,2.93) {$t$};
 \node[below] at (1.30,.46) {$R_0$};
 \node[anchor=south west,text=acCtrl] at (4.50,3.00) {$\mathscr E(t)$};
 \node[anchor=east,text=acFocus] at (2.53,2.32) {$r=a(s)$};
 \draw[acFocus,arr] (2.56,2.32)--(3.41,2.32);
 \draw[acFocus,arr] (2.91,1.85)--(3.75,1.85) node[right] {$\nu$};
 \node[text=acCtrl,font=\footnotesize] at (4.93,1.32) {$r>a(s)$};
 \node[anchor=west,text=acFocus,font=\footnotesize] at (.67,-.13)
      {$F\cdot\nu-C_0E\le0$};
 \draw[acInk!18] (6.81,-.10)--(6.81,3.67);
 \node[font=\small\bfseries] at (10.13,3.67) {Interior difference energy};
 \path[fill=acCtrl!12] (7.72,.46)--(12.77,.46)--(10.27,2.93)--(7.72,2.93)--cycle;
 \draw[acCtrl,edge] (7.72,2.93)--(10.27,2.93);
 \draw[acInk!50] (10.27,2.93)--(12.80,2.93);
 \draw[acFocus,edge] (12.77,.46)--(10.27,2.93);
 \draw[acInk,arr] (7.72,.46)--(13.28,.46) node[right] {$r$};
 \draw[acInk,arr] (7.72,.46)--(7.72,3.13) node[above] {$s$};
 \node[left] at (7.72,2.93) {$t$};
 \node[below] at (12.77,.46) {$R_0$};
 \node[anchor=west,text=acFocus] at (11.38,2.66) {$r=R_0-C_0s$};
 \draw[acFocus,arr] (11.37,2.66)--(10.56,2.66);
 \draw[acFocus,arr] (11.26,1.95)--(11.93,1.95) node[right] {$\nu$};
 \node[text=acCtrl,font=\footnotesize,align=center] at (9.44,1.32) {Region of\\initial agreement};
 \node[anchor=west,text=acFocus,font=\footnotesize] at (7.86,-.13)
      {$-F\cdot\nu-C_0E\le0$};
\end{tikzpicture}
\end{adjustbox}
\caption{Radial sections of the integration regions in Lemma ~\ref{lem:propagation}. The blue segment is the energy slice at time $t$, and the red boundary is the moving sphere. The left panel integrates outside the sphere, with $\nu$ pointing into the exterior domain. The right panel integrates inside, with $\nu$ pointing out of the interior domain. In both cases the moving boundary contributes $-C_0E$. The dashed line at the far right denotes the outer cutoff sent to infinity.}
\label{fig:proof-propagation}
\end{figure}

Let $D=\nabla u$ hold, where $D_{ij}=\partial_j u_i$ is also true. The differential momentum equation becomes
\[
 ND=-D^2-\nabla^2\sH(z).
\]
So
\[
 N(D-D^t)=-D(D-D^t)-(D-D^t)D^t .
\]
The smooth and bounded velocities, along with their first-order derivatives, ensure that the fluid's trajectory covers the entire interval. Each trajectory satisfies a homogeneous linear equation. Therefore, the antisymmetric part, which is initially zero, remains zero throughout the process. Finally, by applying the uniqueness theorem from Lemma ~\ref{lem:comparison} to the original equation, we can maintain the symmetry of the system.
\end{proof}

\section{Acoustic Variations and the Strength Path}\label{sec:optics}

We derive the equations for longitudinal compression and transverse focusing along the symmetry axis. The local inversion and continuous-dependence estimates in Lemmas~\ref{base:ode}--\ref{base:inverse} justify the use of optical labels. Proposition~\ref{prop:axis} expresses the evolution of $(k,J,Z)$ in terms of five axial traces of the flow. Proposition~\ref{prop:path} identifies the exact strength path $k_\sigma=k_b/(1-\sigma Q_b)$ and controls its finite-step approximation. Section~\ref{sec:radial} computes the path integrals $Q_f,Q_g$, and Section~\ref{sec:layers} realizes the increments with exact Euler solutions.

\subsection{A closed system on the axis}

\begin{defn}[Rays and axial traces]\label{not:axis}
This section starts with an initial position of $x_*e_1+a$, and the initial covector is $e_1$. The covector representing the unscaled normal ray position is denoted as $X(t,a),P(t,a)$. Let $x_+(t)e_1=X(t,0)$ be the desired covector. The covector along the center ray is denoted as
\[
 \cX=(U,z,A,D,b),\quad
 U=u_1,\quad A=\partial_1u_1,\quad
 D=\partial_1z,\quad b=\partial_2u_2 .
\]
In the formulas of this section, $b$ represents the lateral velocity gradient. The logarithmic derivative of the central longitudinal frequency is given by $-g$, while the logarithmic derivative of the sound speed is $h$. The original equation for lateral variations includes $F_\perp=\partial_1b+\alpha\partial_{22}z$. To ensure that narrow-layer iterations only require control of the first-order axial trace, the combined longitudinal slope $n=A+D$ and lateral slope $b$ need to be considered. A quantity containing $-cF_\perp$ in the derivative is chosen $\ell$, and then $Z=p-\ell J$ is set. Definition:
\begin{equation}\label{eq:axcoeff}
 \begin{aligned}
 g&=A+\alpha D,&n&=A+D,\\
 h&=\alpha(D-A-2b),&
 \ell&=\frac{\beta n}{2}+\alpha b,\\
 B_0&=\frac{\beta gn}{2}+\beta\alpha Db+\alpha b^2 .
 \end{aligned}
\end{equation}
\end{defn}

\begin{prop}[Acoustic variations from first-order axial traces]\label{prop:axis}
Let $\gamma\geq-1$ be a smooth Euler solution that is axisymmetric, irrotational, and has positive density. Let $(u,\rho)$ be a smooth solution that satisfies these conditions. Suppose the center ray originating from $x_*e_1$ remains within the smooth region of the solution over the interval $[0,T]$. On this ray,
\[
 x_+'=U+c,\qquad U'=c(A-D),\qquad z'=c(D-A-2b).
\]
we have
\[
 P(t,0)=ke_1,\qquad D_aX(t,0)=\diag(1/k,J,J).
\]
Set
\[
 p=c\,\partial_{a_2}(P_2/|P|)(t,0),\qquad Z=p-\ell J .
\]
then
\begin{equation}\label{eq:axis}
 \begin{aligned}
 k'&=-gk,\\
 J'&=(b+\ell)J+Z,\\
 Z'&=(h+g-b-\ell)Z\\
 &\quad+\bigl((h+g-2b-\ell)\ell+B_0\bigr)J,\\
 (k,J,Z)(0)&=(1,1,-\ell(0)).
 \end{aligned}
\end{equation}
In particular, $J'=bJ+p$.

The above linear equations define a locally Lipschitz mapping from $C([0,T],\R^5)$ to $C^1([0,T],\R^3)$ for any continuous input $\cX$. Under the condition of a fixed $T,\gamma$, this constant can be chosen uniformly over a bounded set of inputs. For general continuous inputs, $p=Z+\ell J$ is defined, and thus $J'=bJ+p$ remains valid. In this case, it is only required that $p$ be continuous; its time derivative is not used. There always exists $k>0$. The input values required for $c,J>0$ form an open set $\cO$. On this open set,
\begin{equation}\label{eq:Gaxis}
 G(t)=\frac1{J(t)}
 \left(\frac{(\rho/c)(0)}{(\rho/c)(t)}\right)^{1/2}
\end{equation}
It is a local Lipschitz mapping that takes values in $C([0,T])$. Here, $\rho$ is determined by \eqref{eq:inverse}.

For an exact flow with $c,J>0$, there is a fixed launch ball of positive radius on which $(t,a)\mapsto(t,X(t,a))$ is a smooth coordinate map onto its image over the whole closed time window. Both $|P|$ and the smallest singular value of $D_aX$ have positive lower bounds on this set. Define the phase by $\ph(t,X(t,a))=a_1$. Then
\begin{equation}\label{eq:phase}
 \nabla\ph=P,\qquad
 \partial_t\ph+u\cdot\nabla\ph+c|\nabla\ph|=0,
\end{equation}
and
\begin{equation}\label{eq:det}
 \det D_aX=\frac{|\partial_{a_2}X\times\partial_{a_3}X|}{|P|}.
\end{equation}
The area factor and volume factor of the center are respectively $J^2$ and $J^2/k$. The emitting sphere can rely on a complete, smooth flow.
\end{prop}

\begin{proof}
\begin{lem}[Step 1. Unmodified axial variations]\label{lem:step-axis-1}
The center ray and the transverse position and covector variations within a wavefront satisfy \eqref{eq:ham} and \eqref{eq:unsheared}.
\end{lem}
\begin{derivation}
Non-rotational properties are described in $\nabla u=(\nabla u)^t$. Axisymmetry means that the mixing terms along the axis are zero. Transverse symmetry blocks undergo rotational exchanges with all planes; therefore, they can be represented as scalar matrices. Thus, along the axis,
\[
 u=Ue_1,\qquad \nabla z=De_1,\qquad
 \nabla u=\diag(A,b,b).
\]
The derivative at the center ray is $N+c\partial_1$. According to $\Div u=A+2b$,
\[
 \begin{aligned}
 U'&=Nu_1+cA=-cD+cA,\\
 z'&=Nz+cD=-c(A+2b)+cD,\qquad
 \frac{c'}{c}=\alpha(D-A-2b)=h .
 \end{aligned}
\]

Hamilton's equation
\begin{equation}\label{eq:ham}
 X'=u+cP/|P|,\qquad
 P'=-(\nabla u)^tP-|P|\nabla c .
\end{equation}
By substituting the expression on the axis, we obtain the uniqueness of the ordinary differential equation.
\[
 X(t,0)=x_+(t)e_1,\qquad
 P(t,0)=\exp\left(-\int_0^t g(\sigma)\dd\sigma\right)e_1 .
\]
In particular, there exists a positive lower bound for the distance between the central orbit and $P=0$. By applying the lemma ~\ref{base:ode} and the lemma ~\ref{base:smooth} to this compact orbit, we can obtain solutions for sufficiently small values of $a$ throughout the entire time interval, along with the corresponding emission variations.

The linearization of the equations related to the position on the axis, as well as the invariance during rotation around the axis, are described separately.
\[
 \begin{gathered}
 \partial_t\partial_{a_1}X_1(t,0)=g(t)\,\partial_{a_1}X_1(t,0),
 \qquad \partial_{a_1}X_1(t,0)=e^{\int_0^t g}=k^{-1},\\
 \partial_{a_2}X_1(t,0)=\partial_{a_3}X_1(t,0)=0 .
 \end{gathered}
\]
Set
\[
 F_\perp=\partial_{22}U+\alpha\partial_{22}z .
\]
Non-rotational properties are given in $\partial_{22}U=\partial_1 b$. Taking the derivative of \eqref{eq:ham} with respect to $a_2$, we obtain the lateral position variation as $J$, and the lateral covector variation as $w$. The lateral variation of the direction vector is $w/k$. The spatial derivative term of the covector equation is $-k\nabla^2(U+c)$, which acts on the position variation. Therefore
\begin{equation}\label{eq:unsheared}
 J'=bJ+cw/k,\qquad w'=-bw-kF_\perp J,\qquad
 J(0)=1,\quad w(0)=0.
\end{equation}
The other transverse component satisfies a homogeneous equation with zero initial values. There exists a similar scalar system in the direction of $e_3$. This proves that the position variation can be expressed in diagonal form. Let $p=cw/k$ be defined, then
\begin{equation}\label{eq:pprime}
 p'=(h+g-b)p-cF_\perp J .
\end{equation}
\end{derivation}

\begin{lem}[Step 2. Elimination of second-order axial traces]\label{lem:step-axis-2}
Replacing the transverse momentum variation by the sheared variable $Z$ reduces \eqref{eq:pprime} to the system \eqref{eq:axis}, whose coefficients use only first-order axial traces.
\end{lem}
\begin{derivation}
On the axis.
\[
 (\partial_t+(U+c)\partial_1)(U+z)=-2cb .
\]
When taking the derivative with respect to the axial coordinate, it is also necessary to differentiate the propagation velocity. Therefore,
\[
 n'=-gn-2\alpha Db-2c\partial_1 b .
\]
Take the derivative of the second momentum component with respect to $\partial_2$. Using $\partial_2z=0$ and $(\partial_2u)\cdot\nabla u_2=b^2$, we obtain
\[
 b'=c\partial_1b-b^2-c\partial_{22}z .
\]
In $n'$, the coefficient of $\partial_1b$ is $-2c$. In $b'$, the coefficient of $\partial_1b,\partial_{22}z$ is $c,-c$. Therefore, in order to make the second-order term of $c_1 n'+c_2 b'$ equal to $-cF_\perp$, it is necessary to have $-2c_1+c_2=-1$ and $-c_2=-\alpha$, which is equivalent to $c_1=\beta/2,c_2=\alpha$. By substituting these coefficients into the equation,
\begin{equation}\label{eq:ellprime}
 \begin{aligned}
 \ell'&=\tfrac{\beta}{2}(-gn-2\alpha Db-2c\partial_1b)
       +\alpha(c\partial_1b-b^2-c\partial_{22}z)\\
 &=-B_0-(\beta-\alpha)c\partial_1b-\alpha c\partial_{22}z\\
 &=-B_0-cF_\perp .
 \end{aligned}
\end{equation}
Composed of \eqref{eq:pprime}, \eqref{eq:ellprime}, and $J'=bJ+p$.
\[
 \begin{aligned}
 Z'&=(h+g-b)p-cF_\perp J+(B_0+cF_\perp)J-\ell(bJ+p)\\
   &=(h+g-b-\ell)p+(B_0-\ell b)J\\
   &=(h+g-b-\ell)Z+
       \bigl((h+g-2b-\ell)\ell+B_0\bigr)J,\\
 J'&=(b+\ell)J+Z,\qquad Z(0)=p(0)-\ell(0)J(0)=-\ell(0).
 \end{aligned}
\]
Here, each coefficient is represented by a first-order axis trace.
\end{derivation}

\begin{lem}[Step 3. Stability for continuous axial traces]\label{lem:step-axis-3}
On bounded neighborhoods of the axial traces, the map from the traces to $(k,J,Z)$ is locally Lipschitz from $C^0$ to $C^1$.
\end{lem}
\begin{derivation}
The coefficient matrix and initial values are both polynomials of the input components and initial conditions. On any bounded input domain, we can choose $C_0\geq1$ to simultaneously control their norm and Lipschitz constants. The integral equation and Gronwall inequality provide an upper bound for the solutions $C_0e^{C_0T}$. The maximum difference between the two solutions is $C_0\|\cX_1-\cX_2\|_\infty$, and the maximum value of the nonhomogeneous term is $C_0^2e^{C_0T}\|\cX_1-\cX_2\|_\infty$. Using another Gronwall inequality, and then substituting it back into the differential equation, we obtain a difference estimate of $C^1$.

The index formula yields a value of $k>0$ for each consecutive input. The positive lower bound on the compact interval, along with the continuous dependence, determines the openness of $\cO$. In the neighborhoods of the positive values, the scalar functions used in \eqref{eq:inverse} and \eqref{eq:Gaxis} are smooth. Therefore, $G$ possesses the aforementioned local Lipschitz continuity.
\end{derivation}

\begin{lem}[Step 4. Central differential and positive aperture]\label{lem:step-axis-4}
If $J,k>0$ on the closed time window, then $D_aX(t,0)=\diag(k^{-1},J,J)$. A single sufficiently small label ball gives optical coordinates on the entire window.
\end{lem}
\begin{derivation}
Set
\[
 m_*=\min_{0\leq t\leq T}\min\{1/k(t),J(t)\}>0 .
\]
Reduce the size of the emitted ball, ensuring that $\|D_aX(t,a)-D_aX(t,0)\|_{\mathrm{op}}<m_*/2$ and $|P|$ have a positive lower bound. Integrate along the middle line of the ball to obtain the desired result.
\[
 |X(t,a)-X(t,\widetilde a)|
 \geq (m_*/2)|a-\widetilde a|.
\]
The same derivative bound provides a lower bound for the minimum singular value. Lemma ~\ref{base:inverse} establishes the smooth inverse, and the injectivity ensures that these local inverses are compatible with each other. The time-reserved coordinates can be transformed into space-time coordinates. At the time endpoints, both the derivative and the inverse mapping can be understood as unilateral extensions over closed intervals.

For any emission variation $\delta$, first perform a differential operation on $\dot X=H_\xi$. Then, use $\dot P=-H_x$ along with the product rule to obtain the desired result.
\[
 (P\cdot\delta X)'=-H_x\cdot\delta X+P\cdot\delta H_\xi
 =\delta(P\cdot H_\xi)-\delta H
 =\delta(P\cdot H_\xi-H)=0 .
\]
The final equal sign comes from the homogeneity property of $H(t,x,P)$ with respect to $P$. This is derived from the initial results.
\begin{equation}\label{eq:conservation}
 (D_aX)^tP=e_1 .
\end{equation}
This proves that $\nabla\ph=P$. By fixing the emission tag derivative $\ph(t,X(t,a))=a_1$, we obtain $\ph_t=-P\cdot H_\xi=-H$. The last two columns of the variation are orthogonal to $P$, and their inner product with $P$ is one. Since the orientation during emission is positive, and the determinant is always non-zero, the cross-products of the last two columns are in the same direction as $P$. Thus, we obtain \eqref{eq:det} and the two central factors.
\end{derivation}

\end{proof}

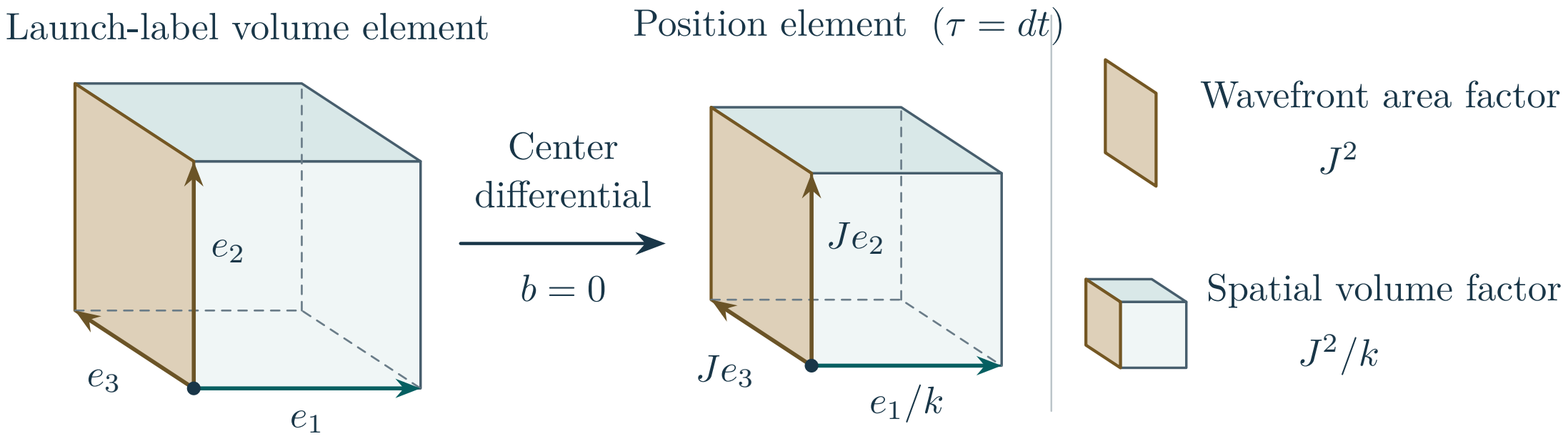
\begin{figure}[!htbp]
\centering
\begin{adjustbox}{max width=\linewidth}
\begin{tikzpicture}[
  x=1cm,y=1cm,color=acInk,text=acInk,
  line cap=round,line join=round,
  every node/.style={font=\small,inner sep=1.5pt},
  cell roof/.style={draw=acInk!80,fill=acCtrl!15,line width=.65pt},
  cell side/.style={draw=acInk!80,fill=acCtrl!6,line width=.65pt},
  cell front/.style={draw=acGold!75!acInk,fill=acGold!30,line width=.8pt},
  cell hidden/.style={draw=acInk!65,dash pattern=on 2.3pt off 2pt,line width=.5pt},
  cell vector/.style={line width=1.05pt,-{Stealth[length=2.3mm,width=1.75mm]}}
]
  \node at (1.90,3.58) {Launch-label volume element};
  \node at (7.47,3.58) {Position element $\;(\tau=dt)$};
  \draw[cell side] (1.40,.23) -- (3.50,.23) -- (3.50,2.33) -- (1.40,2.33) -- cycle;
  \draw[cell roof] (1.40,2.33) -- (3.50,2.33) -- (2.40,3.05) -- (.30,3.05) -- cycle;
  \draw[cell front] (1.40,.23) -- (1.40,2.33) -- (.30,3.05) -- (.30,.95) -- cycle;
  \draw[cell hidden] (.30,.95) -- (2.40,.95) -- (3.50,.23)
    (2.40,.95) -- (2.40,3.05);
  \draw[cell vector,draw=acCtrl!80!acInk] (1.40,.23) -- (3.50,.23);
  \draw[cell vector,draw=acGold!68!acInk] (1.40,.23) -- (1.40,2.33);
  \draw[cell vector,draw=acGold!68!acInk] (1.40,.23) -- (.30,.95);
  \fill[acInk] (1.40,.23) circle[radius=1.8pt];
  \node at (2.45,-.08) {$e_1$};
  \node at (1.72,1.50) {$e_2$};
  \node at (.57,.30) {$e_3$};

  \draw[acInk,line width=.85pt,-{Stealth[length=2.8mm,width=2.1mm]}]
    (3.87,1.57) -- (5.77,1.57);
  \node[align=center] at (4.82,2.25) {Center\\ differential};
  \node at (4.82,1.16) {$b=0$};

  \draw[cell side] (7.12,.44) -- (8.88,.44) -- (8.88,2.22) -- (7.12,2.22) -- cycle;
  \draw[cell roof] (7.12,2.22) -- (8.88,2.22) -- (7.95,2.83) -- (6.19,2.83) -- cycle;
  \draw[cell front] (7.12,.44) -- (7.12,2.22) -- (6.19,2.83) -- (6.19,1.05) -- cycle;
  \draw[cell hidden] (6.19,1.05) -- (7.95,1.05) -- (8.88,.44)
    (7.95,1.05) -- (7.95,2.83);
  \draw[cell vector,draw=acCtrl!80!acInk] (7.12,.44) -- (8.88,.44);
  \draw[cell vector,draw=acGold!68!acInk] (7.12,.44) -- (7.12,2.22);
  \draw[cell vector,draw=acGold!68!acInk] (7.12,.44) -- (6.19,1.05);
  \fill[acInk] (7.12,.44) circle[radius=1.8pt];
  \node at (8.00,.09) {$e_1/k$};
  \node at (7.53,1.62) {$J e_2$};
  \node at (6.32,.39) {$J e_3$};

  \draw[acInk!30,line width=.45pt] (9.34,.02) -- (9.34,3.68);
  \draw[cell front] (10.31,2.10) -- (10.31,2.96)
    -- (9.84,3.27) -- (9.84,2.41) -- cycle;
  \node[anchor=west,inner sep=2pt] at (10.64,2.95) {Wavefront area factor};
  \node at (12.00,2.36) {$J^2$};
  \draw[cell side] (9.98,.42) -- (10.59,.42) -- (10.59,1.03) -- (9.98,1.03) -- cycle;
  \draw[cell roof] (9.98,1.03) -- (10.59,1.03) -- (10.27,1.24) -- (9.66,1.24) -- cycle;
  \draw[cell front] (9.98,.42) -- (9.98,1.03) -- (9.66,1.24) -- (9.66,.63) -- cycle;
  \node[anchor=west,inner sep=2pt] at (10.70,1.13) {Spatial volume factor};
  \node at (12.00,.54) {$J^2/k$};
\end{tikzpicture}
\end{adjustbox}
\caption{Scaling in three orthogonal directions at the center of the axis, shown in oblique projection. The gold plane has $b_1$ fixed, and the longitudinal factor $1/k$ enters the volume only. At the observation time $\tau=dL$, both $J>0$ and $1/k>0$ remain positive.}
\label{fig:axes}
\end{figure}

Figure ~\ref{fig:axes} shows how the central position is differentiated and applied to a label element. Under simultaneous scaling operations $b=da$, $y=dx$, the scale factors cancel out each other. The derivative with respect to the physical position $b$ remains unchanged as $\diag(1/k,J,J)$. By allowing only $b_2,b_3$ to change, we can obtain elements on the same wavefront.

\begin{cor}[Backward rays and transverse acceleration]\label{cor:negative}
For negative Hamiltonian functions $H_-=u\cdot\xi-c|\xi|$, the central rays emitted from the same initial conditions satisfy
\[
 x_-'=U-c,\qquad P(t,0)=k^-e_1,\qquad
 D_aX^-(t,0)=\diag(1/k^-,J^-,J^-).
\]
Its closing system is controlled by \eqref{eq:axis}, which converts inputs into
\[
 (-U,z,A,-D,b)
\]
Evaluate all five traces on the backward ray. If $J^->0$ throughout the time window, there is a backward optical chart on that window with phase satisfying $N\ph_-=c|\nabla\ph_-|$.

The transverse length factor also satisfies the equation
\begin{equation}\label{eq:acceleration}
 J''=(h+g)p-\beta c\,\partial_{22}z\,J
     =(h+g)J'-\bigl((h+g)b+\beta\partial_{22}\sH(z)\bigr)J .
\end{equation}
In particular, $J'(0)=b(0)$, $J''(0)=-\beta\partial_{22}\sH(z)(0)$.
\end{cor}

\begin{proof}
Order $S=\diag(-1,1,1)$. Change the space location to $Sx$, change the speed to $Su(t,Sx)$, change the scale to $z(t,Sx)$ and change the covector to $-SP$. The negative Hamilton equation becomes the positive Hamilton equation with a reflective current, and the initial covector remains at $e_1$. The launch tag was changed to $Sa$. The resulting reflection axis is exactly the same as the five measurements. The thesis ~\ref{prop:axis} gives a closed system and a straight hole. Revert the coordinates and use \eqref{eq:conservation} to get the equation in the negative phase.

Take the derivative of $J'=bJ+p$. Using \eqref{eq:pprime} and $b'=c\partial_1b-b^2-c\partial_{22}z$, we can eliminate $\partial_1b$, resulting in the first equality. On the axis $\partial_2z=0$, thus $\partial_{22}\sH(z)=c\partial_{22}z$. Using $p=J'-bJ$ again, we obtain the second equality. At the initial point $p=0$, this gives us two initial derivatives.
\end{proof}

\subsection{Simultaneous variation of the two longitudinal gradients}

The longitudinal slope changes in the single layer occur in both components of $A,D$. If we subtract $L_\sigma(t)$ from each of these components, then $g$ in \eqref{eq:axis} will be reduced by $\beta L_\sigma$. Thus,
\[
 \partial_t\log(k_\sigma/k_b)=\beta L_\sigma .
\]
After introducing the inverse frequency ratio $m_\sigma=k_b/k_\sigma$, this equation becomes $m_\sigma'=-\beta L_\sigma m_\sigma$. The weight for a single layer is $k^2G$; therefore, $L_\sigma=\sigma k_b^2G_b/m_\sigma$ is chosen, resulting in $m_\sigma'=-\sigma\beta k_b^2G_b$. Below, we also verify that this method indeed ensures that $J,G$ remains at its baseline value, as well as $\partial_\sigma L_\sigma=k_\sigma^2G_\sigma$. The latter equation allows for the gradual implementation of true single-layer increments.

\begin{prop}[Exact strength path and stability under finite increments]\label{prop:path}
Fix $T>0$, $\gamma\geq-1$. Let $\cX_b\in\cO$ be such that its $z$ component belongs to $C^1$ and satisfies $z'=c(D-A-2b)$. The subscript $b$ indicates the reference input. Define
\[
 \bfe=(0,0,1,1,0),\qquad
 q_b=\beta k_b^2G_b,\qquad Q(t)=\int_0^t q_b(\sigma)\dd\sigma .
\]
For any real number $\sigma$ within the range of $m_\sigma=1-\sigma Q>0$, the following definitions apply.
\begin{equation}\label{eq:path}
 \cX_\sigma=\cX_b-\frac{\sigma k_b^2G_b}{m_\sigma}\bfe,\qquad
 s_\sigma=-\frac{\sigma q_b}{m_\sigma}.
\end{equation}
Then $\cX_\sigma\in\cO$, and moreover
\begin{equation}\label{eq:pathoutput}
 \begin{aligned}
 k_\sigma&=k_b/m_\sigma,&
 J_\sigma&=J_b,&
 Z_\sigma&=Z_b-s_\sigma J_b,\\
 p_\sigma&=p_b,& G_\sigma&=G_b,&
 \partial_\sigma\cX_\sigma&=-k_\sigma^2G_\sigma\bfe .
 \end{aligned}
\end{equation}
When $\beta>0$ is reached, the input increment should be equal to $(s_\sigma/\beta)\bfe$. When $\beta=0$ is reached, $m_\sigma=1$, $s_\sigma=0$ will still remain at \eqref{eq:path}--\eqref{eq:pathoutput}.

Then fix $M>0$ to satisfy $1-MQ(T)>0$. Let $\delta=M/n$ be defined, and set
\[
 Y_0=\cX_b,\qquad
 Y_{j+1}=Y_j-\delta k(Y_j)^2G(Y_j)\bfe+R_j,
 \qquad 0\leq j<n .
\]
If $\sum_{j<n}\|R_j\|_\infty\leq e_n\to0$ holds, then for sufficiently large $n$, all $Y_j$ will be within $\cO$. Moreover,
\begin{equation}\label{eq:discretestability}
 \begin{aligned}
 &\|Y_j-\cX_{j\delta}\|_\infty
 +\|(k,J,Z)(Y_j)-(k,J,Z)(\cX_{j\delta})\|_{C^1}\\
 &\hspace{25mm}+\|G(Y_j)-G_b\|_\infty
 \leq C(n^{-1}+e_n),\qquad 0\leq j\leq n .
 \end{aligned}
\end{equation}
It is sufficient to satisfy the error budget for each constructed prefix that remains within a fixed neighborhood of the path during the recursion process. The constants can depend on the reference input, $M,T$, and gas parameters.
\end{prop}

\begin{proof}
For now, let's ignore the subscripts of the reference inputs. They are denoted as $\rho_z/\rho=1/c$ and $c_z/c=\alpha/c$.
\begin{align}
 \frac{(k^2G)'}{k^2G}
 &=-2g-\frac{J'}J-\frac{1-\alpha}{2}(D-A-2b)\notag\\
 &=-g-\ell-\frac{p}{J} .\label{eq:logintensity}
\end{align}
The second equal sign was used.
\[
 g+b+\frac{1-\alpha}{2}(D-A-2b)=\ell,\qquad J'=bJ+p .
\]
Record $m=m_\sigma$, $s=s_\sigma$. Then $m'=sm$. Differentiate $s=-\sigma\beta k^2G/m$; from \eqref{eq:logintensity}, we get
\begin{equation}\label{eq:sintensity}
 s'=-s(g+\ell+p/J+s).
\end{equation}
This formula also holds true in $s=0$.

Under the changes in the input of \eqref{eq:path},
\[
 g\longmapsto g+s,\qquad \ell\longmapsto\ell+s,
 \qquad B_0\longmapsto B_0+s(g+\ell)+s^2 .
\]
In all cases, $b,h,z$ remains unchanged. In the last equation, the change in $g\beta n/2$ is equivalent to $s(g+\beta n/2)+s^2$, and the change in $\beta\alpha Db$ is equivalent to $\alpha bs$. When $\beta=0$ holds true, these equations can be directly derived from \eqref{eq:axcoeff}.

The new $k$ equation is satisfied by $k/m$. Let's denote it as
\[
 L_1=h+g-b-\ell,\qquad
 L_2=(h+g-2b-\ell)\ell+B_0 .
\]
After the changes, $L_1$ remains unchanged, while $L_2$ becomes $L_2+s(h+2g-2b)+s^2$. Let $\widetilde Z=Z-sJ$ be
\[
 J'=(b+\ell+s)J+\widetilde Z .
\]
According to \eqref{eq:sintensity},
\[
 \begin{aligned}
 \widetilde Z'-L_1\widetilde Z-L_2J
 &=-s'J-sJ'+L_1sJ\\
 &=\bigl(s(h+2g-2b)+s^2\bigr)J .
 \end{aligned}
\]
The initial values are $J(0)=1$, $\widetilde Z(0)=-\ell(0)-s(0)$. Due to the uniqueness of proposition ~\ref{prop:axis},
\[
 \begin{aligned}
 (k_\sigma,J_\sigma,Z_\sigma)&=(k/m,J,Z-sJ),\\
 p_\sigma&=(Z-sJ)+(\ell+s)J=p,\qquad
 G_\sigma=G(z,J)=G,\\
 \partial_\sigma(\sigma/m_\sigma)&=m_\sigma^{-2}
 \quad\Longrightarrow\quad
 \partial_\sigma\cX_\sigma=-k_\sigma^2G_\sigma\bfe .
 \end{aligned}
\]

Limited incremental estimation used
\[
 \begin{gathered}
 q_b\ge0,\quad \sigma\in[0,M],\quad t\in[0,T]
   \ \Longrightarrow\ m_\sigma(t)\ge 1-MQ(T)>0,\\
 \sup_{\sigma\in[0,M]}\sum_{\ell=1}^2
       \|\partial_\sigma^\ell\cX_\sigma\|_\infty<\infty .
 \end{gathered}
\]
Mark $\mathcal T(\cX)=(k,J,Z,G)(\cX)$, first three-point $C^1$ paradigm, $G$ range $C^0$. It is the result of path density, limited coverage and propositions ~\ref{prop:axis} that exists $r_0,C_0>0$
\[
 \begin{gathered}
 \sigma\in[0,M],\quad \|Y-\cX_\sigma\|_\infty\le r_0
 \ \Longrightarrow\ Y\in\cO,\\
 \|\mathcal T(Y)-\mathcal T(\cX_\sigma)\|
 +\|k(Y)^2G(Y)-k_\sigma^2G_\sigma\|_\infty
 \le C_0\|Y-\cX_\sigma\|_\infty .
 \end{gathered}
\]

Record $\mathcal V(Y)=-k(Y)^2G(Y)\bfe$, $\sigma_j=j\delta$, $E_j=\|Y_j-\cX_{\sigma_j}\|_\infty$. The ideal path satisfies $\partial_\sigma\cX_\sigma=\mathcal V(\cX_\sigma)$, thus
\[
 \begin{aligned}
 \mathscr R_j&=\cX_{\sigma_j+\delta}-\cX_{\sigma_j}
                    -\delta\mathcal V(\cX_{\sigma_j})\\
       &=\int_0^\delta(\delta-s)
               \partial_\sigma^2\cX_{\sigma_j+s}\dd s,
 &\qquad \|\mathscr R_j\|_\infty&\le C_1\delta^2,\\
 Y_{j+1}-\cX_{\sigma_{j+1}}
   &=Y_j-\cX_{\sigma_j}
      +\delta\bigl(\mathcal V(Y_j)-\mathcal V(\cX_{\sigma_j})\bigr)
      +R_j-\mathscr R_j .
 \end{aligned}
\]
When $E_j\le r_0$ is reached, applying the above Lipschitz bound yields
\[
 E_{j+1}\leq(1+C_0\delta)E_j+C_1\delta^2+\|R_j\|_\infty .
\]
Starting from $E_0=0$, continuing until the possible first departure from the neighborhood occurs. The process is iterated to obtain the result.
\[
 \begin{aligned}
 E_j&\le\sum_{\ell<j}(1+C_0\delta)^{j-1-\ell}
                    (C_1\delta^2+\|R_\ell\|_\infty)\\
    &\le e^{C_0M}\left(C_1 n\delta^2+\sum_{\ell<n}\|R_\ell\|_\infty\right)
     \le e^{C_0M}(C_1M^2/n+e_n).
 \end{aligned}
\]
The value $n$ is sufficiently large, ensuring that the right-hand side is less than $r_0$. This eliminates any possibility of the object leaving the initial position at first. The estimated difference between the outputs is then given as \eqref{eq:discretestability}.
\end{proof}

\begin{rem}\label{rem:pathmeaning}
Proposition ~\ref{prop:path} states that it is an identity for continuous axis-traced input operators. So far, it has not been explained how the path is realized using Euler solutions. In section ~\ref{sec:layers}, the construction will involve approximating this path using a finite increment of the exact solution.
\end{rem}

\clearpage
\part{Radial Backgrounds and Multiscale Construction}

\section{Radial Backgrounds and Their Separation}\label{sec:radial}

We construct two exact radial backgrounds with identical initial density but different accumulated focusing. The free-wave estimates and the scaled comparison in Lemmas~\ref{base:fourier} and \ref{lem:comparison} control their evolution on the long time window. Proposition~\ref{prop:axis} then gives the variation equations on each center ray. Proposition~\ref{prop:radial} constructs the backgrounds, Lemma~\ref{lem:radialpair} gives $Q_f(L)/Q_g(L)\asymp\log(1/\eta)$, and Lemma~\ref{lem:inwardradial} controls the incoming ray chart. These backgrounds and their strength paths enter the quantitative construction in Section~\ref{sec:mainproof} through the iteration in Section~\ref{sec:layers}.

\subsection{Long-time estimates for radial solutions}

\begin{prop}[Comparison with radial free waves]\label{prop:radial}
Fix $\cb,\rb>0$, $K_0>0$, and $B_*>0$. Allow $0\leq\beta\leq B_*$ to change along with $0<\epsilon<1$.
\[
 \alpha=\beta-1,\qquad \gamma=2\beta-1,\qquad
 T_\epsilon=\frac{K_0}{\epsilon(\beta+\epsilon)} .
\]
Let
\[
 B_{\inm}=\epsilon f+\epsilon^2 f_{2,\epsilon},
\]
Among them, $f,f_{2,\epsilon}$ represents the smooth, compact radial states, which have common bounded sets of modes and consistent bounds for all derivatives. The velocity of these radial states remains constant during rotation, and the scalar quantity remains unchanged under such conditions. Let $B_1$ denote the free acoustic solution corresponding to the initial condition $f$.
\[
 \cL_0 B_1=0,\qquad
 \cL_0(u,z)=(\partial_tu+\cb\nabla z,\ \partial_t z+\cb\Div u).
\]
For sufficiently small values of $\epsilon$, there exists a unique $C([0,T_\epsilon],\Hs)$ smooth Euler solution $B$. This solution is radially smooth and invariable in direction. Its sound speed and density satisfy consistent positive bounds on both the upper and lower sides. Additionally,
\begin{equation}\label{eq:radialcompare}
 \begin{aligned}
 \sup_{t\leq T_\epsilon}\|B-\epsilon B_1\|_{H^5}
 &\leq C\epsilon^2(1+\beta\log(2+T_\epsilon)),\\
 \int_0^{T_\epsilon}\|B(t)\|_{W^{1,\infty}}\dd t&=o(1).
 \end{aligned}
\end{equation}
Regarding $0\leq j\leq3$,
\begin{equation}\label{eq:radialspatial}
 \begin{aligned}
 |\nabla^j B(t,x)|&\leq \frac{C\epsilon}{1+|x|},\\
 |\nabla^j(B-\epsilon B_1)(t,x)|
 &\leq
 \frac{C\epsilon^2(1+\beta\log(2+T_\epsilon))}{1+|x|}.
 \end{aligned}
\end{equation}
Here, the sum of the upper bounds of the norm of the spatial derivatives from order $W^{m,\infty}$ to $m$ is zero. This estimate holds for all given parameters. By fixing $\beta>0$, it is possible to achieve any desired multiple of $\epsilon^{-1}$ time units. When $\beta=O(\epsilon)$ occurs, any desired multiple of $\epsilon^{-2}$ time units can be achieved.
\end{prop}

\begin{proof}
Write \eqref{eq:symmetric} in a different way.
\[
 \cL_0 B+\cN_\alpha(B)=0,\qquad
 \cN_\alpha(u,z)=
 (u\cdot\nabla u+\alpha z\nabla z,\
 u\cdot\nabla z+\alpha z\Div u).
\]
For the smaller $|z|$, the formula is
\[
 \rho(z)=\rb\exp\left(\int_0^z\frac{\dd q}{\cb+\alpha q}\right)
\]
A consistent range of positive densities is provided. The subsequent estimates will ensure that this small quantity condition is satisfied.

\begin{lem}[Step 1. Spherical-shell support and decay of the free wave]\label{lem:step-radial-1}
The free radial field $B_1$ is given by \eqref{eq:freewave} and \eqref{eq:freecomponents}. It is supported on a spherical shell and has radial decay.
\end{lem}
\begin{derivation}
The propagation group corresponding to $\cL_0$ is denoted as $S(t)$. Its spatial Fourier symbol can be expressed as $\ii$ multiplied by a real symmetric matrix. The matrix exponent determines the isometric groups within each $H^j$. For active equations, the time convolution is directly differentiated to obtain the Duhamel formula.

The radial velocity of a smooth, compacted branch is the gradient of the radial function $\psi_0$. Outside the origin, the radial velocity is parallel to $x$, and its curl is zero. The smoothness ensures that the curl is also zero at the origin. Due to the symmetry of $\nabla u_0$, the derivative $\int_0^1u_0(sx)\cdot x\dd s$ yields $u_0(x)$. By subtracting the external constant, we obtain the desired compacted branch function.

If the initial scalar value is $z_0$, and let $\psi$ represent the scalar wave with velocity $\cb$, with an initial value of $(\psi_0,-\cb z_0)$. Substituting this into the free equations, we get
\[
 B_1=(\nabla\psi,-\psi_t/\cb).
\]
Perform a strange continuation on $R=|x|$ using $R\psi$. Record the result on the line.
\[
 v_0(R)=R\psi_0(|R|),\qquad
 v_1(R)=-\cb Rz_0(|R|).
\]
The one-dimensional wave equation can be obtained through direct integration.
\begin{equation}\label{eq:freewave}
 \begin{aligned}
 R\psi(t,R)
 &=\tfrac12\bigl(v_0(R-\cb t)+v_0(R+\cb t)\bigr)\\
 &\quad+\frac1{2\cb}\int_{R-\cb t}^{R+\cb t}v_1(q)\dd q .
 \end{aligned}
\end{equation}
The right-hand side of the differential equation can be verified using initial conditions. The singularity of the numerator ensures that the function, after division by $R$, remains smooth at the origin and is even there. Its even-order Taylor expansion provides a description of the three-dimensional radial smoothness of the function.

When $\cb t$ exceeds the initial branch set radius, for $R\geq0$,
\[
 R\psi(t,R)=H(R-\cb t),\qquad
 H(q)=\tfrac12v_0(q)+\frac1{2\cb}\int_q^\infty v_1(s)\dd s .
\]
$v_1$ It is an odd function, so $H$ it is smooth and compactly supported. Free waves are supported on spherical shells of fixed width $R=\cb t+O(1)$. The radial velocity and modulus are as follows:
\begin{equation}\label{eq:freecomponents}
 v=\frac{H'}R-\frac H{R^2},\qquad z=\frac{H'}R .
\end{equation}
By differentiating the equation term by term on the spherical shell, and using free higher-order energy and \eqref{eq:sobolev} within a bounded time interval, the result is obtained as follows:
\[
 \|B_1(t)\|_{W^{j,\infty}}\leq C_j(1+t)^{-1}.
\]
The consistency of the initial branch set and the first-order derivatives also controls the construction of the original function $H$. Therefore, the above constants are consistent with each other.
\end{derivation}

\begin{lem}[Step 2. The quadratic Chaplygin correction]\label{lem:step-radial-2}
Inserting the quadratic source for $\alpha=-1$ from \eqref{eq:nullradial} into Duhamel's formula gives the bound \eqref{eq:B2decay} for the second-order correction.
\end{lem}
\begin{derivation}
At $\alpha=-1$, the two radial components of $\cN_{-1}(B_1)$ are
\[
 vv_R-zz_R,\qquad vz_R-zv_R-2zv/R .
\]
The directional coordinates of the phases are \eqref{eq:freecomponents}, $v-z$ and their arbitrary fixed-scale directions are $O(R^{-2})$. The first was written in $(v-z)v_R+z(v_R-z_R)$: The second article is written in $(v-z)z_R-z(v_R-z_R)-2zv/R$: Thus, both of these dimensions and their fixed-stage directional coordinates are $O(R^{-3})$. The cross-sectional factor $x/R$ is the $j$ index number increased only by $O(R^{-j})$ factors. The volume of the sphere is $O((1+t)^2)$ and therefore
\begin{equation}\label{eq:nullradial}
 \|\cN_{-1}(B_1)(t)\|_{H^j}\leq C_j(1+t)^{-2}
\end{equation}
It holds true for all integers up to $j\geq0$. The bounded time component is controlled by the uniformly smooth bound established in the first step.

Definition
\[
 B_2(t)=S(t)f_{2,\epsilon}
       -\int_0^t S(t-\sigma)\cN_{-1}(B_1)(\sigma)\dd\sigma .
\]
According to \eqref{eq:nullradial} and $B_2$, each $H^j$ norm is uniformly bounded. In addition,
\begin{equation}\label{eq:B2decay}
 \|B_2(t)\|_{W^{6,\infty}}=o(1)\qquad(t\to\infty)
\end{equation}
The properties are consistent across all parameter families. To prove this, let $A_0>0$ be fixed. The part involving $\sigma>A_0$ in the integral has a maximum value of $C/(1+A_0)$ within $H^8$. For $0\leq\sigma\leq A_0$, the source term represents a radial state with bounded support and derivatives of consistent order. The upper bound for $W^{6,\infty}$ after propagation is given by $C(A_0)/(1+t-A_0)$. The free term $S(t)f_{2,\epsilon}$ also undergoes the same decay. By setting $t\to\infty$, and then $A_0\to\infty$, we obtain \eqref{eq:B2decay}. Therefore, $\int_0^T\|B_2\|_{W^{6,\infty}}\dd t=o(T)$ holds true.
\end{derivation}

\begin{lem}[Step 3. Integrated error of the radial approximation]\label{lem:step-radial-3}
The approximate solution $V=\epsilon B_1+\epsilon^2B_2$ has the integrated residual bound \eqref{eq:radialres}.
\end{lem}
\begin{derivation}
Let $T=T_\epsilon$ and $V=\epsilon B_1+\epsilon^2 B_2$ hold true. Then, $V(0)=B_{\inm}$ also holds true.
\[
 \int_0^T\|V\|_{W^{6,\infty}}\dd t
 \leq C\epsilon\log(2+T)+\epsilon^2o(T)=o(1).
\]
Here, $T\leq K_0/\epsilon^2$ holds true, and $T$ also tends to infinity as the parameter values increase.

Result in $E=\cL_0V+\cN_\alpha(V)$. Its second-order terms are
\[
 \epsilon^2(\cN_\alpha-\cN_{-1})(B_1)
 =\epsilon^2\beta(z_1\nabla z_1,z_1\Div u_1).
\]
To extract the cross terms, define the bilinear terms.
\[
 \mathcal B_\alpha((u,z),(v,h))
  =(u\cdot\nabla v+\alpha z\nabla h,\
                    u\cdot\nabla h+\alpha z\Div v).
\]
As described in $\cN_\alpha(B)=\mathcal B_\alpha(B,B)$, $\cL_0 B_1=0$, and $\cL_0B_2=-\cN_{-1}(B_1)$.
\[
 E_3=\epsilon^3[\mathcal B_\alpha(B_1,B_2)+\mathcal B_\alpha(B_2,B_1)],
 \qquad
 E_4=\epsilon^4\mathcal B_\alpha(B_2,B_2).
\]
For $|\nu|\le5$, the derivatives of each component are given by $\partial^\nu(f\,\partial_j g)=
\sum_{\kappa\le\nu}\binom{\nu}{\kappa}\partial^\kappa f\,
\partial^{\nu-\kappa+e_j}g$. In $E_3$, the factors belonging to $B_1$ are placed in $L^\infty$, while those belonging to $B_2$ are placed in $L^2$. This includes the cross terms whose derivatives initially lie at $B_1$. In both cases, there are at most six orders of complexity; each of $E_2,E_4$ selects one of the corresponding factors to serve as a control in $L^\infty$. Thus
\[
 \begin{aligned}
 \|E_2\|_{H^5}&\lesssim
    \epsilon^2\beta\|B_1\|_{W^{6,\infty}}\|B_1\|_{H^6}
     \lesssim \epsilon^2\beta/(1+t),\\
 \|E_3\|_{H^5}&\lesssim
    \epsilon^3\|B_1\|_{W^{6,\infty}}\|B_2\|_{H^6}
     \lesssim \epsilon^3/(1+t),\\
 \|E_4\|_{H^5}&\lesssim
    \epsilon^4\|B_2\|_{W^{6,\infty}}\|B_2\|_{H^6}
     \lesssim \epsilon^4\|B_2\|_{W^{6,\infty}}.
 \end{aligned}
\]
\begin{equation}\label{eq:radialres}
 \begin{aligned}
 D_*&=\int_0^T\|E(t)\|_{H^5}\dd t\\
 &\leq C\epsilon^2(\beta+\epsilon)\log(2+T)+\epsilon^4o(T),\\
 TD_*&=o(1).
 \end{aligned}
\end{equation}
The last move utilizes $T\epsilon^2(\beta+\epsilon)=K_0\epsilon$ and $\epsilon^4T^2\leq K_0^2$.
\end{derivation}

\begin{lem}[Step 4. Scaled comparison on a long time window]\label{lem:step-radial-4}
Rescale the whole time window to $[0,1]$. Lemma~\ref{lem:comparison} then turns the integrated residual into an error estimate for the exact radial solution.
\end{lem}
\begin{derivation}
Set
\[
 \widehat V(s,\widetilde x)=V(Ts,T\widetilde x),\qquad r=1/T .
\]
For sufficiently small values of $\epsilon$, there exists $r\leq1$. Moreover,
\[
 r^{|a|}\partial_{\widetilde x}^a\widehat V
 =(\partial_x^a V)(Ts,T\widetilde x).
\]
The corresponding coefficients and the remaining terms are scaled as follows:
\[
 \begin{aligned}
 \int_0^1\sum_{|a|\le5}\|D_r^a\nabla_{\widetilde x}\widehat V(s)\|_\infty\dd s
   &=\int_0^T\sum_{|a|\le5}\|\partial_x^a\nabla_x V(t)\|_\infty\dd t
     \le1\qquad(\epsilon\ \text{Sufficiently small}),\\
 \widehat E(s,\widetilde x)&=TE(Ts,T\widetilde x),\qquad
 \widehat B_{\rm in}-\widehat V(0)=0.
 \end{aligned}
\]
$V$ The coefficient constant of smoothness and reasoning in a finite time window ~\ref{lem:comparison} is controlled by the parallel upper boundary of the radiation matrix and its linear part within the allowed range $\alpha$. The left-hand end of $\dd\widetilde x=T^{-3}\dd x$, \eqref{eq:smallresidual} is
\[
 T^{-3/2}\int_0^T\|E(t)\|_{H_1^5}\dd t
 \leq C T^{-3/2}D_*=o(T^{-5/2})=o(r^{5/2}).
\]
Lemma ~\ref{lem:comparison} provides a exact solution. After inverse scaling
\[
 \sup_{[0,T]}\|B-V\|_{H^5}\leq CD_* .
\]
Based on the consensus boundary in $B_2$ and the first condition in \eqref{eq:radialres}, we obtain the second condition in \eqref{eq:radialcompare}. Additionally, through Sobolev embeddings and $TD_*=o(1)$, we arrive at the second condition. In particular, $\sup_t\|B\|_{H^5}\leq C\epsilon$ ensures that the domain of valid values for density inversion is well-defined. Radial smoothness is determined by uniqueness properties, and the smooth radial velocity is non-rotational.
\end{derivation}

\begin{lem}[Step 5. Pointwise radial trace estimates]\label{lem:step-radial-5}
Sobolev comparison for the radial states gives the pointwise first- and higher-order estimates with spatial decay in Proposition~\ref{prop:radial}.
\end{lem}
\begin{derivation}
For any smoothly radially symmetric state $w$, the tensor norm $|\nabla^j w|$ remains constant across all spheres. Fix $R\geq1$ and unit vectors $\theta$. One-dimensional estimates are given as $H^1([R,R+1])$.
\[
 \begin{aligned}
 |\nabla^j w(R\theta)|^2
 &\leq C\int_R^{R+1}
  (|\nabla^jw(q\theta)|^2+|\nabla^{j+1}w(q\theta)|^2)\dd q\\
 &\leq CR^{-2}\|w\|_{H^{j+1}}^2 .
 \end{aligned}
\]
The second inequality uses the value $q^2$ from the three-dimensional volume elements. When $R\leq1$ is satisfied, the value $H^5$ is used for embedding into $j\leq3$. By taking $w=B$ and $w=B-\epsilon B_1$ respectively, we obtain \eqref{eq:radialspatial}. The conclusions for both time scales are derived using the formula in $T_\epsilon$.
\end{derivation}

\end{proof}

\subsection{Two radial flows with identical initial density}

\begin{defn}[Fixed radial data and observation time]\label{defn:radial-observation}
Fix a smooth cutoff $\chi_{\rm rad}\colon\R\to[0,1]$, independent of the construction parameters. It equals one for $|s-1|\leq1/4$ and is positive exactly when $|s-1|<1/2$. Define the two radial profiles by
\begin{equation}\label{eq:radialprofiles}
 F(r)=\frac{r^2-1}{2}\chi_{\rm rad}(r^2),\qquad
 V(r)=-\frac{(r^2-1)^2}{8}\chi_{\rm rad}(r^2).
\end{equation}
Use the same notation for the radial functions of $x$, with $r=|x|$. For $\gamma>-1$ and $0<\eta<1$, set
\begin{equation}\label{eq:scales}
 \begin{gathered}
 \epsilon=\eta^2,\qquad \omega=\log(1/\eta),\qquad
 A_f=\frac{\beta}{2},\qquad c_*=\frac1{4A_f},\\
 L=\frac{1-\eta}{\epsilon A_f},\qquad T=L+c_*\omega .
 \end{gathered}
\end{equation}
The following lemma presents the general version from $r_0,a_0$. The main construction is based on $r_0=a_0=1$.
\end{defn}

For now, let's keep the general emission radius at $r_0>0$ and the profile slope at $a_0>0$. The value $a_0$ does not depend on the physical scale $d$. This is indicated in section $A_f=\beta a_0/2$.

\begin{lem}[Separation of the radial backgrounds and integrated strengths]\label{lem:radialpair}
Let $\beta>0$ be fixed. This lemma uses $F,V$ to denote any two fixed, smooth, compact radial functions. These functions have their support located far away from the origin, and they satisfy the conditions required for this lemma to hold.
\[
 F(r_0)=V(r_0)=V'(r_0)=0,\qquad
 F'(r_0)=a_0,\qquad V''(r_0)=-a_0 .
\]
The constants used in the estimation can depend on these two fixed profiles. Initial values are taken accordingly.
\begin{equation}\label{eq:radialdata}
 z_f(0)=z_g(0)=\epsilon F,\qquad
 u_f(0)=0,\qquad u_g(0)=\epsilon\nabla V .
\end{equation}
Both positive density smooth solutions exist up to $T_0=2/(\epsilon A_f)$, and satisfy the conditions required.
\[
 \sup_{[0,T_0]}\|(u_i,z_i)\|_{H^5}\leq C\epsilon,\qquad
 \int_0^{T_0}\|(u_i,z_i)\|_{W^{1,\infty}}\dd t=o(1).
\]
Emitted from $r_0e_1$ with the initial covector $e_1$. Let the axial position of the forward rays be denoted as $R_i$. Utilize the formula $k_i,J_i$ from proposition ~\ref{prop:axis}. Define the corresponding $G_i$ over the interval starting from zero and $J_i>0$. Denote it as
\[
 R_0(t)=r_0+\cb t,\qquad \eta=\sqrt\epsilon,\qquad
 \omega=\log(1/\eta).
\]
The initial lateral variations for both branches are as follows:
\[
 J_i(0)=1,\qquad J_i'(0)=0,\qquad
 J_i''(0)=-\epsilon\beta\cb a_0/r_0.
\]
Consistently on $[0,T_0]$.
\begin{equation}\label{eq:radialJ}
 \begin{aligned}
 J_f&=1-\epsilon A_f t+O(\epsilon\omega),&
 J_g&=1+O(\epsilon),\\
 k_f&=1+O(\epsilon\omega),&
 k_g&=1+O(\epsilon).
 \end{aligned}
\end{equation}

On $T_0/4\leq t\leq T_0$,
\begin{equation}\label{eq:radialslopes}
 \begin{aligned}
 J_f'&=-\epsilon A_f+O(\epsilon^2\omega),&
 J_g'&=O(\epsilon^2),\\
 \int_0^t\frac{\beta c_i(\sigma)\partial_1z_i(\sigma,R_i e_1)}
                        {R_i(\sigma)}\dd\sigma
 &=\epsilon A_f\bfone_{\{i=f\}}+O(\epsilon^2\omega).
 \end{aligned}
\end{equation}
The speed of sound in the integral depends on the corresponding ray. The first zero point in $J_f$ is $1/(\epsilon A_f)+O(\omega)$, and it is a single zero point. Before this zero point, $J_f=\eta$ is unique at that moment, denoted as $L^\natural$.
\[
 L^\natural=\frac{1-\eta}{\epsilon A_f}+O(\omega).
\]

Let $L=(1-\eta)/(\epsilon A_f)$, $c_*=1/(4A_f)$, $T=L+c_*\omega$ be the values of these variables. And let
\[
 Q_i(t)=\int_0^t\beta k_i^2G_i\dd\sigma,\qquad
 M=(1-\eta)/Q_f(L).
\]
Therefore, both $J_i$ are positive values on $[0,T]$. Moreover,
\begin{equation}\label{eq:Qradial}
 \begin{aligned}
 Q_f(L)&=\frac{\beta}{\epsilon A_f}(\omega+o(1)),\\
 Q_g(L)&=\frac{\beta}{\epsilon A_f}(1-\eta+O(\epsilon\omega)),\\
 M&\sim\frac{\epsilon A_f}{\beta\omega}.
 \end{aligned}
\end{equation}
Replace $L$ with $L^\natural$. The accuracy of the first two formulas remains the same. For $[0,T]$, regarding $0\leq\sigma\leq M$,
\begin{equation}\label{eq:margins}
 1-\sigma Q_f(t)\geq\eta/2,\qquad
 1-\sigma Q_g(t)=1+O(1/\omega).
\end{equation}
Proposition ~\ref{prop:path} has a defined path on both branches. In case $\sigma=M$,
\begin{equation}\label{eq:idealradial}
 \begin{aligned}
 k_{g,M}&=1+O(1/\omega),\\
 \eta k_{f,M}(L+s\omega)&=(1-A_fs)^{-1}+o(1),
 \qquad |s|\leq c_* .
 \end{aligned}
\end{equation}
The two have a common positional aperture, which makes the forward ray coordinate smooth over $[0,T]$. In the perforation, covector modules, area factors, volume factors and least odd values are respectively central $k_i,J_i^2,J_i^2/k_i,\min(1/k_i,J_i)$ times $1+o(1)$ values.
\end{lem}

\begin{proof}
\begin{lem}[Step 1. Initial jets and a common lifespan]\label{lem:step-radialpair-1}
The two branches start from the same scalar $z(0)=\epsilon F$ and are both smooth on a common time window.
\end{lem}
\begin{derivation}
When $r_0=a_0=1$ occurs, both functions in \eqref{eq:radialprofiles} remain supported by $1/2\leq r^2\leq 3/2$. In the vicinity of $r=1$, the cutoff value remains constant. Therefore,
\[
 F'(r)=r,\qquad V'(r)=-\frac{r(r^2-1)}{2}.
\]
This gives the required initial values and leads. The following argument applies to the general $r_0,a_0$ and fixed causal pairs in reasoning for any satisfying conditions. In the proposition ~\ref{prop:radial}, taking the initial value of the second step as zero and adding it to $K_0>2(\beta+1)/A_f$ results in two solutions for the existence of $T_0$ and the parameter boundary. The initial density is the same as $z$ and the initial density is equal to \eqref{eq:inverse}.
\end{derivation}

\begin{lem}[Step 2. Exact rays and free-wave traces]\label{lem:step-radialpair-2}
Equation \eqref{eq:radialtrace} compares first-order quantities on the exact radial rays with the free-field traces at $R_0(t)$.
\end{lem}
\begin{derivation}
Let $v_i$ represent the radial velocity. Given $R_i'=v_i+c_i$ and a small quantity related to the state, $\epsilon$ is sufficiently small compared to $\cb/2\leq R_i'\leq2\cb$. Therefore, $R_i$ can be compared with $1+t$. Using \eqref{eq:radialspatial} and $R_i'-\cb=v_i+\alpha z_i$, we have $[0,T_0]$.
\[
 |\cX_i(t)|\leq C\epsilon/(1+t),\qquad
 |R_i(t)-R_0(t)|\leq C\epsilon\log(2+t).
\]
Denote $(v_i^{(1)},z_i^{(1)})$ as the free solution after removing the initial common factors from $\epsilon$. At $R>0$, denote
\[
 \cX_i^{(1)}(t,R)=
 \left(v_i^{(1)},z_i^{(1)},\partial_Rv_i^{(1)},
       \partial_Rz_i^{(1)},v_i^{(1)}/R\right)(t,R).
\]
The last term comes from the lateral derivative of the radial velocity at $Re_1$. According to \eqref{eq:radialspatial}, at $R_i$, the exact solution and its first-order spatial derivatives can be replaced by a free solution multiplied by $\epsilon$. The maximum error is $C\epsilon^2\omega/(1+t)$. Then, the values of the free solution are shifted to $R_0$. The free solution's spatial derivatives of order two are all equal to $O((1+t)^{-1})$. The above shift provides an estimate for this situation.
\begin{equation}\label{eq:radialtrace}
 \left|\cX_i(t)-\epsilon\cX_i^{(1)}(t,R_0(t))\right|
 \leq\frac{C\epsilon^2\omega}{1+t}.
\end{equation}
\end{derivation}

\begin{lem}[Step 3. Free-wave cancellation on the control branch]\label{lem:step-radialpair-3}
The matched initial velocity profile gives the improved first-order bound \eqref{eq:improvedg} on the control branch.
\end{lem}
\begin{derivation}
According to the agreement in \eqref{eq:freewave}, the free potential satisfies $v^{(1)}=\psi_R$ and $z^{(1)}=-\psi_t/\cb$. Let $P_0(r)=rV(r)$ be defined. Take $t_0$ which has nothing to do with $\epsilon$, so that $r_0+2\cb t_0$ strictly exceeds the two branch sets. Thus, when $t\geq t_0$ holds, near $R=R_0(t)$, from \eqref{eq:freewave} we get $R\psi_i(t,R)=H_i(R-\cb t)$. Among them,
\[
 H_f(q)=-\frac12\int_q^\infty rF(r)\dd r,\qquad
 H_g(q)=H_f(q)+\frac12P_0(q).
\]
The initial conditions have been determined.
\[
 H_f'(r_0)=P_0'(r_0)=0,\qquad
 H_f''(r_0)=\frac{r_0a_0}{2},\qquad P_0''(r_0)=-r_0a_0 .
\]
Therefore, $H_g'(r_0)=H_g''(r_0)=0$. The constant values that may be non-zero are retained $H_0=H_g(r_0)$. Based on \eqref{eq:freecomponents} and its radial derivatives, at $R_0=R_0(t)$
\[
 \cX_g^{(1)}(t,R_0)
 =\left(-\frac{H_0}{R_0^2},\,0,\,
         \frac{2H_0}{R_0^3},\,0,\,-\frac{H_0}{R_0^3}\right).
\]
Combining \eqref{eq:radialtrace}, and increasing the fixed constant in $[0,t_0]$, it can be seen that this principle applies to the entire $[0,T_0]$.
\begin{equation}\label{eq:improvedg}
 |\cX_g(t)|\leq C\left(\frac{\epsilon}{(1+t)^2}
              +\frac{\epsilon^2\omega}{1+t}\right).
\end{equation}
Due to $(\log k_i)'=-(A_i+\alpha D_i)$, the general estimate for the second step yields $|\log k_f|\leq C\epsilon\omega$. Comparing with \eqref{eq:improvedg}, we get $|\log k_g|\leq C(\epsilon+\epsilon^2\omega^2)=O(\epsilon)$. Thus, $k_f=1+O(\epsilon\omega)$ and $k_g=1+O(\epsilon)$ emerge as the results.
\end{derivation}

\begin{lem}[Step 4. Long-time control of transverse variations]\label{lem:step-radialpair-4}
On this interval the coefficients of the linear system \eqref{eq:axis} for $(J,Z)$ do not involve $J^{-1}$.
\end{lem}
\begin{derivation}
Use the \eqref{eq:axis} symbol to indicate that there is something available.
\[
 J'=(b+\ell)J+Z,\qquad Z'=L_1Z+L_2J
\]
and
\[
 L_1=h+g-b-\ell,\qquad L_2=(h+g-2b-\ell)\ell+B_0 .
\]
Record $a(t)=\epsilon/(1+t)$. Then
\[
 |b|+|\ell|+|L_1|\leq Ca(t),\qquad |L_2|\leq Ca(t)^2 .
\]
The initial radial velocity is zero at $r_0$. Therefore, $b(0)=0$ holds true. The initial longitudinal slopes of both branches satisfy the conditions specified above.
\[
 \begin{array}{c|cc|c}
 &A(0)&D(0)&\ell(0)\\ \hline
 f&0&\epsilon a_0&\epsilon A_f\\
 g&-\epsilon a_0&\epsilon a_0&0
 \end{array}
\]
Thus, $Z(0)=-\epsilon A_f\bfone_{\{i=f\}}$.

For a system with $(J,Z/\epsilon)$, the maximum norm of the coefficient matrix is $C(a+\epsilon+a^2/\epsilon)$. The integral of this matrix over $[0,T_0]$ is bounded. Specifically, let $Y=(J,Z/\epsilon)^{\mathsf T}$ be defined, then
\[
 Y'=\begin{pmatrix}b+\ell&\epsilon\\ L_2/\epsilon&L_1\end{pmatrix}Y,\qquad
 \int_0^{T_0}(a+\epsilon+a^2/\epsilon)\dd t
 \lesssim\epsilon\log(1+T_0)+\epsilon T_0+\epsilon\lesssim1 .
\]
Initially, $Y(0)$ is bounded. Therefore, Gronwall provides $\|J\|_\infty+\epsilon^{-1}\|Z\|_\infty\lesssim1$. For the branches related to $f$, we can use the integral equation from the second row.
\[
 |Z_f(t)+\epsilon A_f|\le
   \int_0^t (|L_1 Z_f|+|L_2 J_f|)\dd s
 \lesssim \epsilon^2\log(1+t)+\epsilon^2
 =O(\epsilon^2\omega).
\]
For $g$, $Z_g(0)=0$, use the integral factor $L_1$ to obtain
\[
 |Z_g(t)|\leq
 e^{\int_0^t|L_1|}\int_0^t|L_2J_g|\dd\sigma=O(\epsilon^2).
\]
Based on the integral equation in the first row, it holds for all $t\le T_0$.
\[
 \begin{aligned}
 |J_f(t)-(1-\epsilon A_ft)|
 &\le\int_0^t\bigl(|b+\ell||J_f|+|Z_f+\epsilon A_f|\bigr)\dd s\\
 &\lesssim\epsilon\log(1+T_0)+T_0\epsilon^2\omega=O(\epsilon\omega).
 \end{aligned}
\]
For $g$ units, provided by \eqref{eq:improvedg}.
\[
 \int_0^{T_0}(|b|+|\ell|)\dd t
 \leq C\left(\epsilon+\epsilon^2\omega\log(2+T_0)\right)
 =O(\epsilon).
\]
There is also $\int_0^{T_0}|Z_g|\dd t\leq CT_0\epsilon^2=O(\epsilon)$. Combining $J_g=O(1)$ with $J_g'=(b+\ell)J_g+Z_g$, we obtain $J_g=1+O(\epsilon)$. When $T_0/4\leq t\leq T_0$ occurs, $a(t)=O(\epsilon^2)$ becomes the value for the two equations involving $J'$. Thus, we get two slopes in \eqref{eq:radialslopes}.
\end{derivation}

\begin{lem}[Step 5. Common right derivatives and integrated curvature]\label{lem:step-radialpair-5}
The two branches satisfy $J_f(0)=J_g(0)$, $J_f'(0)=J_g'(0)$, and $J_f''(0)=J_g''(0)$. The integrated transverse curvature is computed from the ray traces on each branch.
\end{lem}
\begin{derivation}
Along the radial rays, $\partial_{22}z=D/R$. From the conclusion in ~\ref{cor:negative},
\[
 J''=(h+g)p-\beta c(D/R)J .
\]
Initial values are $p=b=0$, $D=\epsilon a_0$, $c=\cb$. Thus, the initial trajectory is determined as listed above. In the fourth step, values $p=Z+\ell J=O(\epsilon)$, $|J-1|\leq C\epsilon t$ are used. Therefore, replacing $J''$ with $-\beta cD/R$ results in the maximum absolute error of the integral.
\[
 C\int_0^{T_0}\left(\epsilon a(t)
         +\frac{\epsilon^2t}{(1+t)^2}\right)\dd t
 =O(\epsilon^2\omega).
\]
By combining the slopes from later in the process, we obtain the integral formula for \eqref{eq:radialslopes}.

In $[0,T_0/4]$, $J_f>1/3$. It was later estimated by the slope, $J_f$ decreased sharply and negative at $T_0$. So the first zero is single zero, and the only moment is $J_f=\eta$. It is approximated by a coherent mimicry of $J_f$ with two moments being $1/(\epsilon A_f)+O(\omega)$ and $(1-\eta)/(\epsilon A_f)+O(\omega)$ respectively.
\end{derivation}

\begin{lem}[Step 6. Integrated strengths and the late observation window]\label{lem:step-radialpair-6}
The radial variation equations give the integral asymptotics \eqref{eq:lateQ}, allowing the common strength to be chosen for the prescribed late window.
\end{lem}
\begin{derivation}
Result in $j(t)=1-\epsilon A_ft$. On $0\leq t\leq T=L+c_*\omega$,
\[
 j(T)=\eta-\epsilon\omega/4,\qquad
 J_f/j=1+O(\eta\omega),\qquad J_g=1+O(\epsilon).
\]
In particular, both of the $J$ vectors are positive. According to proposition ~\ref{prop:axis}, all rays with positive aperture coordinates exist. For a fixed $\epsilon$, the four geometric quantities at the center have positive lower bounds over compact time intervals. Smooth dependence allows us to reduce the two emitting spheres to a common radius, thereby minimizing the error of the four quantities relative to the center to the maximum value of $\epsilon$. This proves the correctness of the positive aperture conclusion.

Due to the inverse relationship between density and smoothness, the thermodynamic square in $G_i$ corresponds to $1+O(\epsilon)$. Therefore
\[
 Q_f'=\frac{\beta}{j}(1+O(\eta\omega)),\qquad
 Q_g'=\beta(1+O(\epsilon)).
\]
Due to $j(L)=\eta$, the integral results in
\[
 Q_f(L)=\frac{\beta}{\epsilon A_f}
           \bigl(\omega+O(\eta\omega^2)\bigr).
\]
The factors and coefficients used in calculating the two integrals can be expressed as follows:
\[
 \begin{aligned}
 \int_0^L\frac{\dd t}{j(t)}
   &=\frac{\log(1/\eta)}{\epsilon A_f},\\
 \left|Q_f(L)-\frac{\beta}{\epsilon A_f}\omega\right|
   &\lesssim \frac{\beta}{\epsilon A_f}\eta\omega^2,
 &\qquad \eta\omega^2&\longrightarrow0,\\
 Q_g(L)&=\beta L+O(\beta\epsilon L)
       =\frac{\beta}{\epsilon A_f}(1-\eta+O(\epsilon)).
 \end{aligned}
\]
This gives two endpoints for \eqref{eq:Qradial}. If we take $L^\natural$, then using \eqref{eq:radialJ} and $J_f(L^\natural)=\eta$, we get $j(L^\natural)=\eta+O(\epsilon\omega)$. Therefore, at $[0,\max\{T,L^\natural\}]\subset[0,T_0]$, there is still $j\geq\eta/2$. The same comparison yields estimates for the two values $Q_i'$. At this point, $\log(1/j(L^\natural))=\omega+O(\eta\omega)$ holds true. The impact of the time difference $O(\omega)$ on $Q_g$ is $O(\omega)$. This proves that the accuracy remains the same at both moments in time.

On $|s|\leq c_*$, $J_f(L+s\omega)=\eta+O(\epsilon\omega)$. Throughout the entire late window, $k_f=1+O(\epsilon\omega)$, and the heat value is $1+O(\epsilon)$. Substitute $J_f=\eta(1+O(\eta\omega))$ into $Q_f'=\beta k_f^2J_f^{-1}[(\rho_f/c_f)(0)/(\rho_f/c_f)(t)]^{1/2}$, resulting in $Q_f'=\beta\eta^{-1}(1+O(\eta\omega))$. Use $t=L+s\omega$ for substitution (when $s<0$ is considered, the integration direction is reversed).
\begin{equation}\label{eq:lateQ}
 \begin{aligned}
 Q_f(L+s\omega)-Q_f(L)
 &=\omega\int_0^sQ_f'(L+r\omega)\dd r\\
 &=\beta s\omega/\eta+O(\omega^2)
   =\beta s\omega/\eta+o(\omega/\eta).
 \end{aligned}
\end{equation}
It holds true. This is because $M=(1-\eta)/Q_f(L)$.
\[
 \begin{aligned}
 M&=\frac{\epsilon A_f}{\beta\omega}
        [1+O(\eta+\eta\omega)],\\
 1-MQ_f(L+s\omega)
 &=\eta-M[Q_f(L+s\omega)-Q_f(L)]\\
 &=\eta-\frac{\epsilon}{\eta}A_f s+O(\epsilon\omega)
   =\eta[1-A_fs+O(\eta\omega)].
 \end{aligned}
\]
Here, the errors in the form $\epsilon=\eta^2$ and $M$ originate from the relative errors in $Q_f(L)$ and $O(\eta\omega)$, as well as the terms $-\eta$ within the expression. The value on the right-hand side is at least $\eta/2$ across the entire window. The monotonicity of $Q_f$ extends this lower bound to all values in the ranges $t\leq T$ and $\sigma\leq M$. On the other hand, $MQ_g(T)=O(1/\omega)$ holds true. Thus, we obtain \eqref{eq:margins}. The actual axis traces satisfy the consistency conditions of proposition ~\ref{prop:path}. From $k_{i,M}=k_i/(1-MQ_i)$, we can derive \eqref{eq:idealradial}.
\end{derivation}

\end{proof}

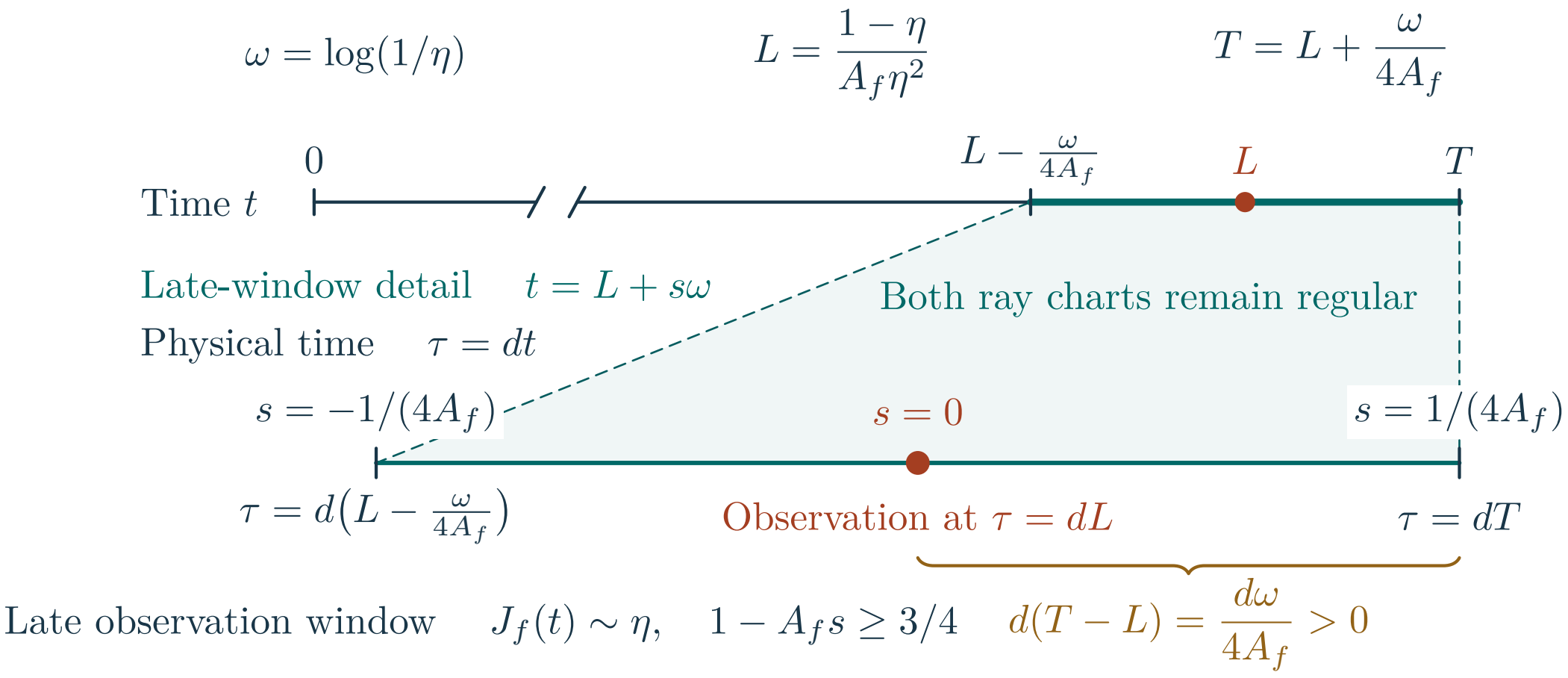
\begin{figure}[!htbp]
\centering
\begin{adjustbox}{max width=\linewidth}
\begin{tikzpicture}[
  x=1cm,y=1cm,
  every node/.style={font=\small,text=acInk,inner sep=1.5pt},
  line cap=round,line join=round,
  acclocktick/.style={draw=acInk,line width=.8pt},
  acclockguide/.style={draw=acCtrl!75!acInk,line width=.5pt,densely dashed}
]
  \node at (2.02,.55) {$\omega=\log(1/\eta)$};
  \node at (6.33,.55) {$\displaystyle L=\frac{1-\eta}{A_f\eta^2}$};
  \node at (10.67,.55) {$\displaystyle T=L+\frac{\omega}{4A_f}$};

  \fill[acCtrl!6] (8.00,-.75) -- (11.80,-.75) --
      (11.80,-3.06) -- (2.20,-3.06) -- cycle;
  \draw[acclockguide] (8.00,-.75) -- (2.20,-3.06);
  \draw[acclockguide] (11.80,-.75) -- (11.80,-3.06);

  \node[anchor=west] at (.05,-.75) {Time $t$};
  \draw[acclocktick] (1.65,-.75) -- (3.62,-.75);
  \draw[acclocktick] (3.98,-.75) -- (11.80,-.75);
  \draw[acclocktick] (3.55,-.88) -- (3.69,-.62)
                      (3.91,-.88) -- (4.05,-.62);
  \draw[acCtrl,line width=1.8pt] (8.00,-.75) -- (11.80,-.75);
  \draw[acclocktick] (1.65,-.86) -- (1.65,-.64)
                      (8.00,-.86) -- (8.00,-.64)
                      (11.80,-.86) -- (11.80,-.64);
  \fill[acFocus] (9.90,-.75) circle[radius=2.55pt];
  \node at (1.65,-.38) {$0$};
  \node at (8.00,-.38) {$L-\frac{\omega}{4A_f}$};
  \node[text=acFocus] at (9.90,-.38) {$L$};
  \node at (11.80,-.38) {$T$};

  \node[anchor=west,text=acCtrl] at (.05,-1.49)
     {Late-window detail \quad $t=L+s\omega$};
  \node[anchor=west] at (.05,-2.02) {Physical time \quad $\tau=dt$};
  \node[text=acCtrl] at (9.05,-1.61) {Both ray charts remain regular};

  \draw[acCtrl,line width=1.1pt] (2.20,-3.06) -- (11.80,-3.06);
  \draw[acclocktick] (2.20,-3.19) -- (2.20,-2.93)
                      (11.80,-3.19) -- (11.80,-2.93);
  \fill[acFocus] (7.00,-3.06) circle[radius=3pt];
  \node[fill=white] at (2.20,-2.61) {$s=-1/(4A_f)$};
  \node[text=acFocus] at (7.00,-2.61) {$s=0$};
  \node[fill=white] at (11.80,-2.61) {$s=1/(4A_f)$};
  \node at (2.20,-3.53) {$\tau=d\bigl(L-\frac{\omega}{4A_f}\bigr)$};
  \node[text=acFocus] at (7.00,-3.53) {Observation at $\tau=dL$};
  \node at (11.80,-3.53) {$\tau=dT$};
  \draw[acGold,line width=.8pt,decorate,
        decoration={brace,mirror,amplitude=4pt}]
        (7.00,-3.90) -- (11.80,-3.90);
  \node at (3.13,-4.49) {Late observation window \quad $J_f(t)\sim\eta,\quad 1-A_f s\geq 3/4$};
  \node[text=acGold] at (9.40,-4.49)
     {$\displaystyle d(T-L)=\frac{d\omega}{4A_f}>0$};
\end{tikzpicture}
\end{adjustbox}
\caption{Common window of smooth existence and the positive time margin after observation. The upper axis uses construction time $t$. The lower axis magnifies the late observation window using $s$ and indicates physical time $\tau$. The break and magnification are schematic. The formulas give the exact times.}
\label{fig:clock}
\end{figure}

Figure ~\ref{fig:clock} illustrates the time margin guaranteed by equation ~\eqref{eq:margins}. The selected value $L$ is determined through linear approximation $1-\epsilon A_ft$. The moment when the true radial variation first drops to $\eta$, i.e., $L^\natural$, is used merely for comparison purposes. Subsequent layers are constructed over the closed interval including $T$.

\begin{lem}[Incoming rays through the origin]\label{lem:inwardradial}
On the $g$ branch of reasoning ~\ref{lem:radialpair} on $[0,T]$ there is a negative-ray coordinate that emanates from the same launch point and initial covector. The central variable is satisfied at $[0,T_0]$
\[
 k_g^-=1+O(\epsilon\omega),\qquad
 J_g^-=1+2\epsilon A_ft+O(\epsilon\omega).
\]
In particular, when the center ray passes through the origin of space, the lateral variation remains positive.
\end{lem}

\begin{proof}
Using the signed axial coordinates $x_-(t)$ to solve the problems $x_-'=u_1(t,x_-e_1)-c(t,x_-e_1)$, $x_-(0)=r_0$. For sufficiently small values of $\epsilon$, as described in \eqref{eq:radialcompare},
\[
 -2\cb\leq x_-'\leq-\cb/2 .
\]
Therefore, there exists a unique origin moment, and at this moment, there is a upper bound that is independent of $\epsilon$. Within a bounded time interval around this moment, all first-order axis traces are controlled by $H^5$. For sufficiently large times thereafter, $|x_-|\geq c_1(1+t)$ holds true, where $c_1>0$ remains constant. According to \eqref{eq:radialspatial}, this property holds throughout the entire interval.
\[
 |(-U,z,A,-D,b)|\leq C\epsilon/(1+t).
\]
Here, at the origin, the smooth Cartesian derivatives are used without the need to divide by the signed radius.

According to the hypothesis ~\ref{cor:negative}, the initial cutting coefficient of negative radiation is
\[
 \ell^-(0)=\beta(A(0)-D(0))/2+\alpha b(0)
          =-\beta\epsilon a_0=-2\epsilon A_f .
\]
So, $Z^-(0)=2\epsilon A_f$. In the reflected equation, $|L_1^-|+|b|+|\ell^-|\leq C\epsilon/(1+t)$ and $|L_2^-|\leq C\epsilon^2/(1+t)^2$ still remain present. By estimating the energy of $(J^-,Z^-/\epsilon)$, we obtain $J^-=O(1)$ and $Z^-=O(\epsilon)$. Integrating from equation $Z^-$, we get
\[
 Z^-(t)=2\epsilon A_f+O(\epsilon^2\omega).
\]
Subsequently, integrating $(J^-)'=(b+\ell^-)J^-+Z^-$ yields the formula presented in $J^-$. From $(\log k^-)'=-(A-\alpha D)$, we can obtain an estimate for $k^-$. Thus, a sufficiently small value of $\epsilon$ corresponds to $J^->0$. The conclusion ~\ref{cor:negative} provides the coordinates of the backward rays over the entire interval.
\end{proof}

\section{A Nonperiodic Paraxial Equation}\label{sec:paraxial}

We solve the paraxial Cauchy problem on the whole space. The longitudinal weight controls the tails introduced by localization. The local-in-longitudinal-space estimate controls the second time derivative on the interval retained by the cutoff. The proof uses partial Plancherel from Lemma~\ref{base:fourier}, time integration as in Lemma~\ref{base:ode}, and the product estimates of Section~\ref{sec:prelim}. Theorem~\ref{thm:paraxial} produces the profile $(\mathfrak b,v)$ with the weighted spatial bounds \eqref{eq:parabounds} and the time-integrated bound \eqref{eq:localtime} used in the next section.

The odd multiplicator at the zero frequency point requires us to distinguish between the global estimates of first-order time derivatives and the local estimates of second-order time derivatives.

\begin{defn}[Paraxial variables]\label{not:paraxial}
The spatial variable in this section is $(p,Y)\in\R\times\R^2$. The corresponding variable is $(\xi,\zeta)$, and the time value is $\varsigma$. The unitary Fourier transform is used. The value $v=\partial_p\fb$ is chosen because the longitudinal state increments that need to be matched depend on the longitudinal derivatives of the potential function. The normalized transverse terms are represented by $\Delta_Y\fb$. On $\xi\ne0$,
\[
 \widehat v=\ii\xi\widehat{\fb},\qquad
 \widehat{\Delta_Y\fb}=-|\zeta|^2\widehat{\fb}
   =\frac{\ii|\zeta|^2}{\xi}\widehat v .
\]
In this way, the linear profile equation can be written as $v_\varsigma+\mathscr L v=0$. It can be solved for each frequency. Define the maximum multiplier at each $H^m$.
\[
 \widehat{\mathscr L w}(\xi,\zeta)
  =\frac{\ii|\zeta|^2}{\xi}\widehat w(\xi,\zeta),\qquad
 \mathscr U(\varsigma)=\exp(-\varsigma\mathscr L).
\]
The values taken by the element at $\xi=0$ do not affect the definition. In particular, $\mathscr L=\partial_p^{-1}\Delta_Y$ remains valid.
\end{defn}

\begin{thm}[Weighted Cauchy theory for the nonperiodic paraxial equation]\label{thm:paraxial}
Let $S>0$, $\lambda_0\in C^1([0,S],\R)$ be given. Define $b_0$ as a real Schwartz function, such that its Fourier transform is zero at some point $|\xi|<\delta_0$. Denote $v_0=\partial_p b_0$ as a certain absolute constant. There exists an absolute constant $c_0>0$, such that when
\[
 \|v_0\|_{H^4}\int_0^S|\lambda_0(\varsigma)|\dd\varsigma\leq c_0
\]
At that time, there were equations involved.
\begin{equation}\label{eq:paraxial}
 \fb_\varsigma+\mathscr L\fb=F,\qquad
 F=\lambda_0v^2/2,\qquad v=\partial_p\fb,\qquad
 \fb(0)=b_0
\end{equation}
There exists a unique exact solution that satisfies the conditions for every integer in the set $m\geq0$.
\[
 \fb\in C^1([0,S],H^m),\qquad
 \mathscr L\fb\in C([0,S],H^m).
\]
The initial horizontal orthogonal symmetry is preserved. In addition,
\begin{equation}\label{eq:parabounds}
 \begin{aligned}
 \sup_{\varsigma\leq S}\|v(\varsigma)\|_{H^m}
 &\leq C_m\|v_0\|_{H^m},\\
 \|v(\varsigma)-v_0\|_{H^m}
 &\leq \varsigma\|\Delta_Y b_0\|_{H^m}\\
 &\quad+C_m\|v_0\|_{H^{m+3}}^2
             \int_0^\varsigma|\lambda_0(r)|\dd r .
 \end{aligned}
\end{equation}
The constant $C_m$ depends solely on $m$. As for $j,k,\ell\in\{1,2\}$,
\begin{equation}\label{eq:paramoments}
 pv,\quad Y_jv,\quad Y_jv_\varsigma,\quad
 Y_j\partial_{Y_k}\partial_{Y_\ell}\fb
 \ \in C([0,S],H^m).
\end{equation}
In the context of time distribution, all spatial derivatives of $\fb_{\varsigma\varsigma}$ are locally integrable in terms of square integrability. For each finite longitudinal interval $I$,
\begin{equation}\label{eq:localtime}
 \sum_{|a|\leq m}
 \|\partial_{p,Y}^a\fb_{\varsigma\varsigma}\|_
 {L^2((0,S)\times I\times\R^2)}
 \leq C_{m,S,\lambda_0,b_0}(1+|I|^{1/2}).
\end{equation}
This conclusion does not require that $\fb_{\varsigma\varsigma}$ be square-integrable over the entire space.
\end{thm}

\begin{proof}
\begin{lem}[Step 1. The projected system and its energy]\label{lem:step-paraxial-1}
The longitudinal profile obeys Duhamel's formula \eqref{eq:paramild} and the uniform energy bound \eqref{eq:paraenergy}.
\end{lem}
\begin{derivation}
The modulus of the multiplier is equal to one, thus $\mathscr U$ constitutes a unitary group. According to the dominated convergence theorem, it is strongly continuous in every $H^m$.

Let $\Pi_n$ be the orthogonal projection onto $|(\xi,\zeta)|\leq n$. Consider
\begin{equation}\label{eq:paramild}
 \begin{aligned}
 v_n(\varsigma)&=\mathscr U(\varsigma)\Pi_n v_0\\
 &\quad+\int_0^\varsigma\mathscr U(\varsigma-r)
       \Pi_n\lambda_0(r)v_n(r)\partial_pv_n(r)\dd r .
 \end{aligned}
\end{equation}
In $w_n=\mathscr U(-\varsigma)v_n$, in $\Pi_nL^2$, $w_n$ satisfies the conditions of continuity in time and Lipschitz continuity on bounded domains. The required product bounds come from $\|f\|_\infty\leq Cn^{3/2}\|f\|_2$ and $\|\partial_pf\|_2\leq n\|f\|_2$. The integral equation becomes a compression mapping on continuous paths within short intervals. When $n$ is fixed, a finite upper bound on $L^2$ is sufficient for the extension to hold. The multiplier in $\mathscr U$ has conjugate symmetry, so real initial values yield exact solutions.

Let the symbols for $A_m$ be $\langle\theta\rangle^m$ and $\theta=(\xi,\zeta)$. As for $m\geq1$,
\begin{equation}\label{eq:paracomm}
 \|[A_m,f]\partial_pf\|_2
 \leq C_m\|f\|_{H^4}\|f\|_{H^m}.
\end{equation}
For this purpose, the two input frequencies are denoted as $a,b$. By integrating the derivative along the frequency axis, we obtain
\[
 |\langle a+b\rangle^m-\langle b\rangle^m|
 \leq C_m|a|(\langle a\rangle^{m-1}+\langle b\rangle^{m-1}).
\]
Multiply it by $|b|$. The first term places $|b||\widehat f(b)|$ within $L^1$, while the other factor involves terms of order $m$ placed within $L^2$. The second term swaps these roles. According to the Cauchy-Schwarz inequality, $\||\theta|\widehat f\|_1\leq C\|f\|_{H^4}$. The convolution inequality $L^1*L^2\subset L^2$ yields \eqref{eq:paracomm}. When $m=0$ holds, the derivative becomes zero.

Derivatives are taken in the interactive representation $w_n$. $\mathscr U$ and $A_m,\Pi_n$ are exchanged, and $\Pi_n v_n=v_n$ holds true. Thus,
\[
 \begin{aligned}
 \tfrac12(\|v_n\|_{H^m}^2)'&=\langle A_m w_n,A_m w_n'\rangle\\
 &=\lambda_0\langle A_m v_n,A_m(v_n\partial_p v_n)\rangle\\
 &=-\tfrac{\lambda_0}2\int(\partial_pv_n)|A_m v_n|^2
    +\lambda_0\langle A_m v_n,[A_m,v_n]\partial_pv_n\rangle .
 \end{aligned}
\]
For the easy-to-use terms, use \eqref{eq:paracomm}; for the integral terms, use $\|\partial_p v_n\|_\infty\lesssim\|v_n\|_{H^4}$. In this case, there is no need to differentiate the generating elements of $\mathscr U$ in the projection domain. We can first apply a spatial cutoff, and then use the boundedness of the derivatives and the property that squares are integrable to approach the cutoff value to one. Therefore
\begin{equation}\label{eq:paraenergy}
 \frac{\dd}{\dd\varsigma}\|v_n\|_{H^m}
 \leq C_m|\lambda_0|\|v_n\|_{H^4}\|v_n\|_{H^m}.
\end{equation}
Let $y_0=\|v_0\|_{H^4}$. If $y_0=0$, then from the uniqueness of the projection equation, we get $v_n=0$. If $y_0>0$, comparing the scalar differential inequality $y'\le C_4|\lambda_0|y^2$, we have
\[
 \|v_n(\varsigma)\|_{H^4}
 \le \frac{y_0}{1-C_4y_0\int_0^\varsigma|\lambda_0(r)|\dd r}\le 2y_0
 \quad\text{when}\quad C_4y_0\|\lambda_0\|_{L^1(0,S)}\le\tfrac12 .
\]
The boundedness allows all truncated solutions to be extended to $S$. Refer to \eqref{eq:paraenergy} for more details.
\[
 \|v_n(\varsigma)\|_{H^m}
 \le\|v_0\|_{H^m}
           \exp\!\left(2C_m y_0\int_0^\varsigma|\lambda_0|\dd r\right),
\]
This constant has nothing to do with $n$. This gives us the first equation for \eqref{eq:parabounds}.
\end{derivation}

\begin{lem}[Step 2. The limit and recovery of the potential]\label{lem:step-paraxial-2}
After removal of the Fourier projection, the longitudinal component and the potential satisfy \eqref{eq:vtime} and \eqref{eq:btimeduhamel}, respectively.
\end{lem}
\begin{derivation}
Based on the product rule and the high-frequency tail estimates from $H^1$,
\[
 \|(I-\Pi_n)\lambda_0v_n\partial_p v_n\|_2
 \leq C|\lambda_0| n^{-1}\sup_r\|v_n(r)\|_{H^4}^2 .
\]
For the equation $v_n-v_k$, the main terms are:
\[
 \lambda_0\bigl(v_n\partial_p(v_n-v_k)
                   +(v_n-v_k)\partial_pv_k\bigr).
\]
Mark $w=v_n-v_k$. In the energy of $\mathscr U(-\varsigma)w$, the use of elasticity and $\int wv_n\partial_p w=-\frac12\int(\partial_pv_n)w^2$ can be
\[
 \frac{\dd}{\dd\varsigma}\|w\|_2
 \lesssim |\lambda_0|\left[
   \bigl(\|\partial_pv_n\|_\infty+\|\partial_pv_k\|_\infty\bigr)\|w\|_2
   +n^{-1}+k^{-1}\right].
\]
Thus
\[
 \begin{aligned}
 \|w\|_{C_\varsigma L^2}
 &\lesssim \|(\Pi_n-\Pi_k)v_0\|_2
      +(n^{-1}+k^{-1})\|\lambda_0\|_{L^1_\varsigma}\longrightarrow0,\\
 \|w\|_{C_\varsigma H^m}
 &\le\|w\|_{C_\varsigma L^2}^{\,1-m/s}
       \|w\|_{C_\varsigma H^s}^{\,m/s}\longrightarrow0\qquad(s>m).
 \end{aligned}
\]
The Leibniz rule is stated in \eqref{eq:sobolev}. This is also mentioned in $v_n\partial_pv_n\to v\partial_pv$ and $C_\varsigma H^m$. Therefore, the projection can be omitted in \eqref{eq:paramild}. For the difference between two limit solutions, there is no projection term. When the initial mismatch is zero, Gronwall provides a formulation for this situation, as described in $w=0$.

The initial longitudinal frequency spacing is given as $\mathscr L v_0=\Delta_Y b_0$. Therefore,
\[
 \|(\mathscr U(\varsigma)-I)v_0\|_{H^m}
 \leq\varsigma\|\Delta_Y b_0\|_{H^m}.
\]
The multiplier in the Duhamel integral is at most $C_m|\lambda_0|\|v\|_{H^{m+3}}^2$ in $H^m$. This proves \eqref{eq:parabounds} the second form.

Definition
\[
 \fb(\varsigma)=\mathscr U(\varsigma)b_0+
       \int_0^\varsigma\mathscr U(\varsigma-r)F(r)\dd r .
\]
It's not $\fb\in C_\varsigma H^m$ and $\partial_p\fb=v$. Therefore $v$ belongs to the defined domain of $\mathscr L$ in each $H^m$, $\mathscr L v=\Delta_Y\fb$. The derivative of the point equation for $\mathscr U(-\varsigma)v$ and the group generating factor for a fixed time $v$ is obtained by
\begin{equation}\label{eq:vtime}
 v_\varsigma=\partial_pF-\Delta_Y\fb\in C_\varsigma H^m .
\end{equation}
Therefore $F\in C^1_\varsigma H^m$. Estimates of second-order time coefficients first require a score formula for $\fb_\varsigma$. After the Duhamel counterpart $r\mapsto\varsigma-r$ is divisible by
\[
 \begin{aligned}
 \fb(\varsigma)
  &=\mathscr U(\varsigma)b_0+\int_0^\varsigma
              \mathscr U(r)F(\varsigma-r)\dd r,\\
 \partial_\varsigma \int_0^\varsigma\mathscr U(r)F(\varsigma-r)\dd r
  &=\mathscr U(\varsigma)F(0)+\int_0^\varsigma
              \mathscr U(r)F_\varsigma(\varsigma-r)\dd r .
 \end{aligned}
\]
The initial longitudinal frequency gaps allow $\partial_\varsigma\mathscr U(\varsigma)b_0
=-\mathscr U(\varsigma)\mathscr Lb_0$ to exist within $H^m$. In terms of integral variables, the situation is similar.
\begin{equation}\label{eq:btimeduhamel}
 \fb_\varsigma=\mathscr U(\varsigma)g_0+
      \int_0^\varsigma\mathscr U(\varsigma-r)F_\varsigma(r)\dd r,
 \qquad g_0=F(0)-\mathscr L b_0 .
\end{equation}
Starting from the initial longitudinal frequency gaps, $g_0$ belongs to each of the $H^m$ entities.

The group difference quotient is given by the integral expression of the potential function.
\[
 \begin{gathered}
 \frac{\mathscr U(h)\fb(\varsigma)-\fb(\varsigma)}h
 \xrightarrow{H^m}\fb_\varsigma(\varsigma)-F(\varsigma),\\
 \frac{e^{-\ii h|\zeta|^2/\xi}-1}{h}\,\widehat{\fb}(\varsigma,\xi,\zeta)
 \longrightarrow -\frac{\ii|\zeta|^2}{\xi}\widehat{\fb}(\varsigma,\xi,\zeta)
 \quad(\xi\ne0).
 \end{gathered}
\]
The endpoint takes a unilateral limit. The first formula requires the selection of a subsequence that converges almost everywhere on the Fourier side. This can be compared with the second formula, as shown in $\mathscr L\fb=F-\fb_\varsigma$. Any strong solution, when multiplied by $\mathscr U(-\varsigma)$, satisfies the above integral equation. For two solutions with the same initial conditions, the longitudinal equations and the integral expressions for the potential can be used to obtain the solutions respectively.
\[
 v^{(1)}=v^{(2)}\ \Longrightarrow\ F^{(1)}=F^{(2)}
       \ \Longrightarrow\ \fb^{(1)}=\fb^{(2)} .
\]
Horizontal orthogonal transformations involve the exchange of equations. Therefore, due to uniqueness $b_0(p,RY)=b_0(p,Y)\ \Rightarrow\ \fb(\varsigma,p,RY)=\fb(\varsigma,p,Y)$, this holds true. In addition, \eqref{eq:vtime} provides further details regarding $v_{\varsigma\varsigma}=\partial_pF_\varsigma-\Delta_Y\fb_\varsigma\in C_\varsigma H^m$.
\end{derivation}

\begin{lem}[Step 3. The first longitudinal moment and transverse weighted derivatives]\label{lem:step-paraxial-3}
The weighted difference estimates in \eqref{eq:weightedW} control the spatial moments of the profile.
\end{lem}
\begin{derivation}
Choose the real smooth compact cutoff function from $\chi$. This function is equal to one near its zeros. Denote these functions as
\[
 \vartheta_R=p\chi(p/R)
 \quad\text{or}\quad
 \vartheta_R=Y_j\chi(Y/R),\qquad R\geq1 .
\]
Every first-order derivative has a bounded value, and the derivative at each point tends towards the derivative of the corresponding coordinate function. Let $W_R=\partial_p(\vartheta_R\fb)$ hold true. Then $\mathscr L W_R=\Delta_Y(\vartheta_R\fb)$ becomes true. Expanding using \eqref{eq:vtime}, we obtain
\begin{equation}\label{eq:weightedW}
 \begin{aligned}
 (\partial_\varsigma+\mathscr L)W_R
 &=\vartheta_R\partial_pF+(\partial_p\vartheta_R)\fb_\varsigma
                           +[\Delta_Y,\vartheta_R]\fb\\
 &=\lambda_0v\partial_pW_R+G_R,\\
 G_R&=-\lambda_0v\bigl(2(\partial_p\vartheta_R)v+
                 (\partial_{pp}\vartheta_R)\fb\bigr)\\
 &\quad+(\partial_p\vartheta_R)\fb_\varsigma
       +2\nabla_Y\vartheta_R\cdot\nabla_Y\fb+(\Delta_Y\vartheta_R)\fb .
 \end{aligned}
\end{equation}
This is $[\Delta_Y,\vartheta_R]\fb
=\Delta_Y(\vartheta_R\fb)-\vartheta_R\Delta_Y\fb$.

Initial $W_R$ by Schwartz decreased in each of the $H^m$ convergences. $G_R$ Reconciled in $C_\varsigma H^m$. In fact, the coefficients of consistent and point-by-point convergence are strongly correlated on each $L^2$ function. The pair is closely aligned $L^2$ by the confined net approach. This conclusion applies to the various coefficient derivatives in Leibniz's work, and uses sequential time paths as close clusters.

Set $Z=W_R-W_{R'}$. Differentiate the difference equation for \eqref{eq:weightedW} up to order $m$ in the spatial variables and pair with the corresponding derivatives of $Z$. The purely imaginary symbol of $\mathscr L$ contributes zero to the real pairing. Integrate by parts in the leading transport term. The other terms involve bounded derivatives of $v$, giving
\[
 \frac{\dd}{\dd\varsigma}\|Z\|_{H_1^m}
 \leq C\|Z\|_{H_1^m}+\|G_R-G_{R'}\|_{H_1^m},
\]
Among these constants, none depends on the radius. This proves that $W_R$ converges in $C_\varsigma H^m$. By subtracting $(\partial_p\vartheta_R)\fb$ and further identifying the distribution limits on the compact set, we can arrive at the conclusion in $pv,Y_jv$.

For $\vartheta_R=Y_j\chi(Y/R)$, let $W_R'=\vartheta_Rv_\varsigma=\partial_p(\vartheta_R\fb_\varsigma)$ hold true. From the second step, $W_R'\in C^1_\varsigma H^m$ is also true. And
\[
 (\partial_\varsigma+\mathscr L)W_R'
  =\partial_p(\vartheta_RF_\varsigma)
                  +[\Delta_Y,\vartheta_R]\fb_\varsigma .
\]
The right-hand side converges at $C_\varsigma H^m$.
\[
 \vartheta_RF_\varsigma
 =\frac{\lambda_0'}2(\vartheta_Rv)v
            +\lambda_0(\vartheta_Rv)v_\varsigma
\]
Moreover, the existing moment estimates can be used up to order $m+1$. The initial value of $v_\varsigma(0)=\lambda_0(0)v_0\partial_pv_0-\Delta_Yb_0$ is a Schwartz function. For the difference equations, an energy estimate without transport terms is employed, resulting in an estimate of order $Y_jv_\varsigma\in C_\varsigma H^m$.

According to \eqref{eq:vtime},
\[
 \vartheta_R\Delta_Y\fb
 =\lambda_0(\vartheta_Rv)\partial_pv-\vartheta_Rv_\varsigma
\]
Convergence. With the exchange operator added, $\Delta_Y(\vartheta_R\fb)$ also converges within $C_\varsigma H^m$. The Fourier inequality $|\zeta_k\zeta_\ell|\leq|\zeta|^2$ indicates that $\partial_{Y_kY_\ell}(\vartheta_R\fb)$ belongs to the Cauchy family. By subtracting two first-order products involving cutoff derivatives and one zero-order product, these terms can be shown to converge using the previous argument based on bounded operators. Thus, the last term of \eqref{eq:paramoments} is obtained.
\end{derivation}

\begin{lem}[Step 4. The local second time derivative]\label{lem:step-paraxial-4}
Changing variables from longitudinal frequency to time frequency gives \eqref{eq:localsmoothing}.
\end{lem}
\begin{derivation}
The Fourier branches of $f$ are compact, and they maintain positive distances with $\xi=0$ and $\zeta=0$. Fixing $p$, as described in the lemma ~\ref{base:fourier}, allows us to apply the Plancherel formula both horizontally and along the entire time axis for $\mathscr L\mathscr U(\varsigma)f$. We can perform substitutions for each $\zeta\ne0$.
\[
 \tau'=\frac{|\zeta|^2}{\xi},\qquad
 \left|\frac{\dd\tau'}{\dd\xi}\right|=\frac{|\zeta|^2}{\xi^2}.
\]
Combining the two half-axes results in a one-to-one correspondence, except for the case where zero is divided by zero. The modulus of the factor $e^{\ii p\xi}$ is one. The product of the square multiplier $|\zeta|^4/\xi^2$ and the Jacobian matrix equals $|\zeta|^2$. Therefore
\begin{equation}\label{eq:localsmoothing}
 \|\mathscr L\mathscr U(\cdot)f(p,\cdot)\|_{L^2(\R_\varsigma\times\R_Y^2)}
 =\|\nabla_Yf\|_2 .
\end{equation}
Integrate over $I$, and multiply the result by $|I|^{1/2}$ on the right side. This same equation holds true for derivatives in any fixed space.

In \eqref{eq:btimeduhamel}, project $g_0,F_\varsigma$ there.
\[
 |(\xi,\zeta)|\leq n,\qquad |\xi|\geq1/n,\qquad|\zeta|\geq1/n .
\]
After the projection, the time guideline is equal to after the projection. $F_\varsigma$ Subtracted $\mathscr L$ It's the first time I've seen this. $\fb_\varsigma$. The Duhamel entries for the time $r$, the time-parallels and limiting the time points to $r\leq\varsigma\leq S$ will not increase \eqref{eq:localsmoothing} the whole line parameters. The inequality of the points triangle gives an upper bound for all entries not exceeding $m$ degrees $\mathscr L$
\[
 C_m|I|^{1/2}
 \left(\|g_0\|_{H^{m+1}}
       +\int_0^S\|F_\varsigma(r)\|_{H^{m+1}}\dd r\right).
\]
This boundary condition is used to account for the difference between the two projections. Based on the theorems of strong convergence and controlled convergence of projections, these terms form a Cauchy family in the local spacetime $L^2$. The projections in $F_\varsigma$ converge in the entire space $L^2_\varsigma H^m$. On the other hand, the projections in $\fb_\varsigma$ converge in $C_\varsigma H^m$. Therefore, the limit of the distribution of their time derivatives is $\fb_{\varsigma\varsigma}$. This proves \eqref{eq:localtime}.
\end{derivation}

\end{proof}

\begin{samepage}
\begin{rem}[Linear propagation and nonlinear coupling of frequency bands]\label{rem:paraxial-bands}
First, perform $\partial_p$ on \eqref{eq:paraxial}. Then, apply the Fourier transform to $(p,Y)$. Since $\partial_p$ and $\mathscr L$ are exchanged, proceed to $\xi\ne0$.
\[
 \partial_\varsigma\widehat v+
  \frac{\ii|\zeta|^2}{\xi}\widehat v
 =\frac{\ii\xi\lambda_0(\varsigma)}{2}\widehat{v^2},
 \qquad
 \widehat{v^2}=(2\pi)^{-3/2}\widehat v*\widehat v .
\]
The multiplier on the left side represents the linear diffraction phases of each frequency component. The convolution on the right side facilitates the coupling between different frequency bands. In physical space, in the fast coordinate of \eqref{eq:layerprofile}, the phase of the Fourier component for a particular section is given by $\xi p+\zeta\cdot Y$. Taking the gradient of this phase in physical space yields the local covector.
\[
 \nabla_x(\xi p+\zeta\cdot Y)
 =\frac{\xi}{\mu^2}\nabla_x\varphi+
   \frac1{\mu\sqrt K}\sum_{i=1}^2\zeta_i\nabla_x a_{i+1}.
\]
This formula describes how the longitudinal and transverse frequency components of a section can be altered using the old Hamilton diagram.
\end{rem}
\end{samepage}

\section{An Exact Bernoulli Approximation for One Layer}\label{sec:bernoulli}

We put the paraxial profile on a fixed forward ray chart and construct an approximate Euler solution. The chart comes from Proposition~\ref{prop:axis}, and the profile estimates come from Theorem~\ref{thm:paraxial}. We choose the acoustic variable through the exact Bernoulli relation so the approximation solves the momentum equation exactly. Proposition~\ref{prop:bernoulli} bounds the initial mismatch and the time integral of the remaining scalar residual by $o(\mu^5)$ in \eqref{eq:layerres}. The next section uses \eqref{eq:layerres} in Lemma~\ref{lem:comparison} at the thin-layer scale.

Fixing the coordinates of the forward ray. The candidate solution $B_{\rm ap}$ serves for equation \eqref{eq:layerres}.
\[
 (B,X,P)+(\fb,v,\mu)
 \longmapsto B_{\rm ap}
 \quad\xrightarrow{\ \|\cF(B_{\rm ap})\|_{L^1_tH_{\mu^2}^5}=o(\mu^5)\ }
 \quad\text{Lemma~\ref{lem:comparison}}.
\]

\begin{defn}[A fixed forward-ray chart]\label{setup:layer}
The axisymmetric, irrotational classical Euler solutions for $T>0$, $\gamma\geq-1$, and $[0,T]\times\R^3$ are given by $B=(u,z)$. Using these solutions as a background, it follows that $B\in C_t\Hs$ -- the density values lie within positive compact intervals, and $\inf c>0$ holds true. Based on $x_*e_1+a,e_1$, it is assumed that the center $k,J$ is positive on $[0,T]$. According to proposition ~\ref{prop:axis}, we choose a sufficiently small emission sphere $\Omega$, and within a slightly larger effective coordinate domain, we take the closure of this sphere. Denote the inverse labels as
\[
 (\ph,\zeta)=(a_1,(a_2,a_3)),\qquad
 \kappa=|\nabla\ph|,\qquad \cD=\det D_aX .
\]
In the following formula, all spatial coefficients take the value of $x=X(t,a)$. The amplitude factor $\cG$ is used to eliminate those terms in the wave operator that involve longitudinal derivatives when acting on the candidate potential functions. Let $m_{\rm ray}=(\rho/c)\kappa$ hold true. The required transport relations are equivalent to $\partial_t[(m_{\rm ray}\circ X)\cD\cG^2]=0$. At the moment of emission, $\cD=\kappa=\cG=1$ applies. Equation \eqref{eq:transportA} will serve as a direct verification of this choice. Definitions
\begin{equation}\label{eq:chartG}
 \cG(t,a)=
 \left(\frac{(\rho/c)(0,x_*e_1+a)}
 {(\rho/c)(t,X(t,a))\,\kappa(t,X(t,a))\,\cD(t,a)}\right)^{1/2}.
\end{equation}
Its central value is $G(t)$. Mark $c_{\rm ax}(t)=c(t,X(t,0))$. In the center, the coefficient of $\Delta_Y\fb$ given by horizontal measurements is $-c_{\rm ax}^2/(KJ^2)$ and the coefficient of mixing time perpendicular coordinates $v_\varsigma$ is $-2c_{\rm ax}k\varsigma'$. Equating the two coefficients equals the linear part of a graph to one $v_\varsigma+\Delta_Y\fb$. The same unification converts the coefficients of the second term into $\beta k^2G/\varsigma'$. These coefficients are calculated by \eqref{eq:Wexpansion}, \eqref{eq:quadraticmain}. Grant $K>0$, order
\begin{equation}\label{eq:diffraction}
 \begin{aligned}
 a_{\rm dif}(t)&=\frac{c_{\rm ax}(t)}{2k(t)J(t)^2K},
 &\varsigma(t)&=\int_0^t a_{\rm dif}(\sigma)\dd\sigma,\\
 q(t)&=\beta k(t)^2G(t),
 &\lambda_0(\varsigma(t))&=q(t)/a_{\rm dif}(t).
 \end{aligned}
\end{equation}
Let's consider the real Schwartz function $b_0(p,Y)$. Its longitudinal frequency spectrum avoids zero points in a neighborhood around them, and it is rotation-invariant with respect to $Y$. Denote this function as $v_0=\partial_pb_0$. Assume that
\[
 \|v_0\|_{H^4}\int_0^T|q(t)|\dd t\leq c_0
\]
Here, $c_0$ represents the constant associated with theorem ~\ref{thm:paraxial}. The solution to this theorem is denoted by $\fb,v$.
\end{defn}

\begin{defn}[Local potential and prescribed initial data]\label{constr:layer}
Take the real functions $\chi\in C_c^\infty(\Omega)$ and $\vartheta\in C_c^\infty(\R)$. Both of these functions are equal to one near their zeros. Let $\chi$ be rotationally invariant along the horizontal axis. The parameter defining the width is denoted as $0<\mu\leq1$. The definition is as follows:
\begin{equation}\label{eq:layerprofile}
 \begin{gathered}
 p=\ph/\mu^2,\qquad Y=\zeta/(\mu\sqrt K),\\
 C_\mu=\chi(\ph,\zeta)\vartheta(\ph/\mu),\qquad
 A_\mu=\cG C_\mu,\qquad
 \psi=\mu^4 A_\mu\fb(\varsigma(t),p,Y).
 \end{gathered}
\end{equation}
Extend the local increment by zero outside the coordinate image. With longitudinal wavelength $\mu^2$, two longitudinal derivatives of $\mu^4\fb$ produce a slope perturbation of size $O(1)$. With transverse width $\mu\sqrt K$, the second transverse derivatives of the potential are of order $\mu^2/K$. They enter the profile equation together with the linear mixed term and the quadratic interaction. The longitudinal cutoff retains about $\mu^{-1}$ units in the fast coordinate, so the estimate for the second time derivative is needed only on that interval. The approximate state $B_{\ap}=(u_{\ap},z_{\ap})$ is defined by
\begin{equation}\label{eq:exactBernoulli}
 u_{\ap}=u-\nabla\psi,\qquad
 \sH(z_{\ap})=\sH(z)+N\psi-\tfrac12|\nabla\psi|^2,\qquad
 c_{\ap}=\cb+\alpha z_{\ap}>0
\end{equation}
The prescribed initial data for the exact solution are
\begin{equation}\label{eq:prescribedlayer}
 \begin{aligned}
 u_{\inm}&=u(0)-\nabla[\mu^4\chi(\ph,\zeta)b_0(p,Y)]_{t=0},\\
 z_{\inm}&=z(0)-\mu^2[\chi(\ph,\zeta)v_0(p,Y)]_{t=0}.
 \end{aligned}
\end{equation}
The initial data have no shrinking longitudinal cutoff.
\end{defn}

\begin{figure}[!htbp]
\centering
\begin{adjustbox}{max width=\linewidth}
\begin{tikzpicture}[
  x=1cm,y=1cm,color=acInk,text=acInk,
  line cap=round,line join=round,
  every node/.style={font=\small,inner sep=1.5pt},
  layer axis/.style={draw=acInk!85,line width=.6pt,
    -{Stealth[length=2mm,width=1.5mm]}},
  layer edge/.style={draw=acCtrl!85!acInk,line width=.75pt,
    dash pattern=on 3pt off 1.9pt},
  layer unit/.style={draw=acGold!75!acInk,fill=acGold!35,line width=1pt},
  layer span/.style={draw=acCtrl!85!acInk,line width=.65pt,
    {Stealth[length=1.8mm,width=1.35mm]}-{Stealth[length=1.8mm,width=1.35mm]}}
]
  \node at (2.46,5.64) {\textbf{Previous optical labels}};
  \node at (6.65,5.64) {Anisotropic rescaling};
  \node at (10.74,5.64) {\textbf{Fast variables}};

  \fill[acPale] (2.46,3.18) ellipse[x radius=2.07cm,y radius=1.59cm];
  \begin{scope}
    \clip (2.46,3.18) ellipse[x radius=2.07cm,y radius=1.59cm];
    \fill[acCtrl!10] (1.90,1.54) rectangle (3.02,4.82);
    \fill[acCtrl!18] (2.03,1.54) rectangle (2.89,4.82);
    \draw[layer edge] (1.90,1.54) -- (1.90,4.82)
      (3.02,1.54) -- (3.02,4.82);
  \end{scope}
  \draw[acInk!60,line width=.7pt]
    (2.46,3.18) ellipse[x radius=2.07cm,y radius=1.59cm];
  \draw[layer unit] (2.30,2.64) rectangle (2.62,3.72);
  \draw[layer axis] (.06,3.18) -- (4.83,3.18);
  \draw[layer axis] (2.46,1.55) -- (2.46,5.10);
  \node at (5.01,3.18) {$\ph$};
  \node at (2.75,5.01) {$\zeta$};
  \node at (1.25,3.74) {$\mathrm{supp}\,\chi$};
  \draw[acCtrl!85!acInk,line width=.6pt]
    (2.78,4.04) -- (3.26,4.45) -- (3.45,4.45);
  \fill[acCtrl!85!acInk] (2.78,4.04) circle[radius=1.35pt];
  \node[text=acCtrl!85!acInk,anchor=west] at (3.48,4.65) {$\vartheta(\ph/\mu)$};
  \draw[acCtrl!65,line width=.5pt] (1.90,1.65) -- (1.90,1.15)
    (3.02,1.65) -- (3.02,1.15);
  \draw[layer span] (1.90,1.26) -- (3.02,1.26);
  \node[text=acCtrl!85!acInk] at (2.46,.87) {$O(\mu)$};

  \draw[acInk,line width=.9pt,-{Stealth[length=2.8mm,width=2.1mm]}]
    (5.50,3.18) -- (7.80,3.18);
  \node at (6.65,3.71) {$\ph=\mu^2p$};
  \node at (6.65,2.65) {$\zeta=\mu\sqrt{K}\,Y$};

  \fill[acCtrl!10] (8.87,1.59) rectangle (12.61,4.77);
  \fill[acCtrl!18] (9.30,1.59) rectangle (12.18,4.77);
  \draw[layer edge] (8.87,1.59) -- (8.87,4.77)
    (12.61,1.59) -- (12.61,4.77);
  \draw[layer unit] (9.90,2.34) rectangle (11.58,4.02);
  \draw[layer axis] (8.26,3.18) -- (13.06,3.18);
  \draw[layer axis] (10.74,1.55) -- (10.74,5.10);
  \node at (13.27,3.18) {$p$};
  \node at (11.04,5.01) {$Y$};
  \node at (9.60,2.91) {$-1$};
  \node at (11.80,2.91) {$1$};
  \node at (10.47,4.26) {$1$};
  \node at (10.41,2.08) {$-1$};
  \draw[acCtrl!65,line width=.5pt] (8.87,1.59) -- (8.87,1.15)
    (12.61,1.59) -- (12.61,1.15);
  \draw[layer span] (8.87,1.26) -- (12.61,1.26);
  \node[text=acCtrl!85!acInk] at (10.74,.87) {$|p|\le C/\mu$};

  \draw[acInk!28,line width=.45pt] (.07,.49) -- (13.36,.49);
  \node at (2.46,.06) {Initial data use only $\chi$};
  \draw[layer unit] (5.72,-.07) rectangle (5.98,.19);
  \node[anchor=west] at (6.14,.06) {Unit box};
  \node[anchor=west] at (8.03,.06) {Estimate $\fb_{\varsigma\varsigma}$ for $|p|\le C/\mu$};
\end{tikzpicture}
\end{adjustbox}
\caption{Scales of the single-layer candidate in one transverse section. The blue band shows the range of the additional cutoff. The profile may retain tails outside the gold unit box.}
\label{fig:layer}
\end{figure}
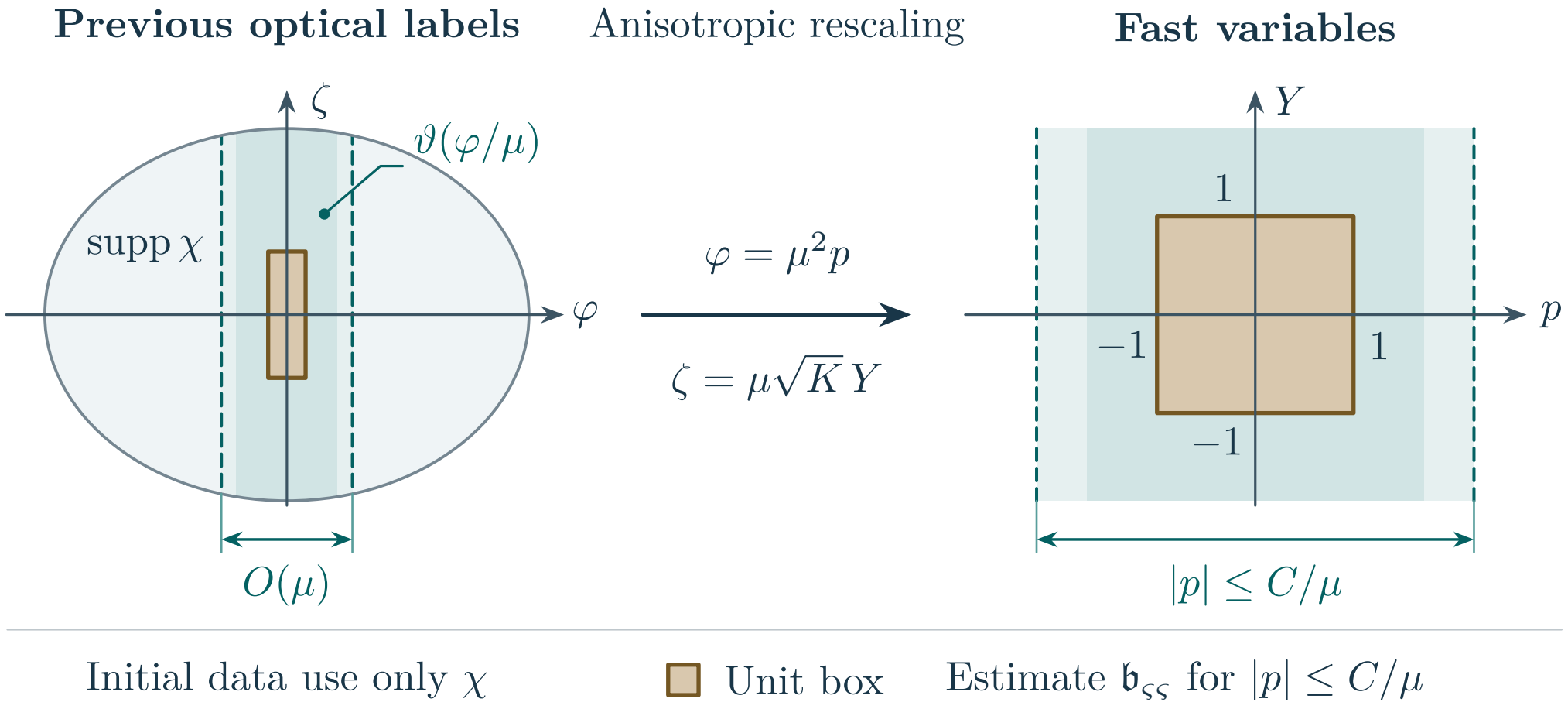

Figure ~\ref{fig:layer} illustrates the two scales in ~\eqref{eq:layerprofile}. The support condition $|\ph|\lesssim\mu$ implies $|p|\lesssim\mu^{-1}$, which will be used to estimate the second time derivative. The fixed cutoff $\chi$ also allows the same prescribed data on both branches.

\begin{prop}[Integrated residual of the single-layer approximation]\label{prop:bernoulli}
Under definitions ~\ref{setup:layer} and ~\ref{constr:layer}, for sufficiently small values of $\mu$, the candidate states have a unified upper bound for the sound speed. Moreover, for every integer $m\geq0$,
\[
 B_{\ap}\in C_tH^m\cap W^{1,1}_tH^m .
\]
It satisfies the exact momentum equation.
\[
 (\partial_t+u_{\ap}\cdot\nabla)u_{\ap}
             +c_{\ap}\nabla z_{\ap}=0 .
\]
Let $R_z=(\partial_t+u_{\ap}\cdot\nabla)z_{\ap}
                         +c_{\ap}\Div u_{\ap}$ hold true. Then
\begin{equation}\label{eq:layerres}
 \|(u_{\inm},z_{\inm})-B_{\ap}(0)\|_{H_{\mu^2}^5}
       +\int_0^T\|R_z(t)\|_{H_{\mu^2}^5}\dd t=o(\mu^5).
\end{equation}
After retracting to $a_\mu=(\mu^2p,\mu\sqrt K Y)$ and extending it to zero,
\begin{equation}\label{eq:layerleading}
 (B_{\ap}-B)(t,X(t,a_\mu))
 =-\mu^2 A_\mu(\nabla\ph,\kappa)v(\varsigma(t),p,Y)+O(\mu^3)
\end{equation}
It has been established in all $C_tH^m_{p,Y}$ cases. In addition,
\begin{equation}\label{eq:layergrad}
 \sup_t\sum_{|a|\leq5}
       \|\mu^{2|a|}\partial_x^a\nabla B_{\ap}(t)\|_\infty=O(1).
\end{equation}
The limits and constants mentioned here apply to fixed backgrounds, coordinates, $K$, cut-off conditions, and initial profiles.
\end{prop}

\begin{proof}
Let's first explain the three types of limits that apply to fast variables. Then, we will calculate the scalar terms one by one. This ensures that the second-order time derivatives only occur within a finite vertical interval where integration is possible.

\begin{lem}[Step 1. Fast variables and freezing at the center]\label{lem:step-bernoulli-1}
Use \eqref{eq:nullcoord} and \eqref{eq:fastcoordinates} in the optical labels. Estimates \eqref{eq:cutofftail} and \eqref{eq:freeze} control cutoff errors and the errors from freezing smooth coefficients, respectively.
\end{lem}
\begin{derivation}
Write
\[
 \nu=\nabla\ph/\kappa,\qquad
 \cR=N+c\nu\cdot\nabla,\qquad
 \cQ(f,g)=Nf\,Ng-c^2\nabla f\cdot\nabla g .
\]
$\cR$ In order to determine the time derivative of the transmitted label, it is necessary to do so.
\[
 \cR\ph=\cR\zeta_i=0,\qquad
 N\ph=-c\kappa,\qquad
 \cQ(\ph,f)=-c\kappa\cR f .
\]
In particular,
\begin{equation}\label{eq:nullcoord}
 \cQ(\ph,\ph)=\cQ(\ph,\zeta_i)=0,\qquad
 \cQ(\ph,\varsigma)=-c\kappa a_{\rm dif}.
\end{equation}
In the center,
\[
 \kappa=k,\qquad\nabla\ph=ke_1,\qquad
 \nabla\zeta_i=e_{i+1}/J .
\]
The rotated Hamilton's equation remains identical to the original equation. The uniqueness of the solutions ensures that the ray coordinates exhibit rotational invariance. In particular, under a lateral half rotation, $\zeta$ changes sign, while $\ph$ remains unchanged. Therefore, $c,\kappa,\cD,\cG,\cQ(\zeta_i,\zeta_j)$ is an even function of $\zeta$. Meanwhile, $N\zeta_i$ and $\nabla\ph\cdot\nabla\zeta_i$ become zero at $\zeta=0$.

$a_{\rm dif}$ It is smooth, has a positive lower bound, and
\[
 \int_0^{\varsigma(T)}|\lambda_0|\dd\varsigma
 =\int_0^T|q(t)|\dd t .
\]
Therefore, Theorem ~\ref{thm:paraxial} applies. In particular,
\begin{equation}\label{eq:parav}
 v_\varsigma+\Delta_Y\fb=\lambda_0v v_p .
\end{equation}

In this proof, unless otherwise indicated, the notation $O,o$ refers to estimates taken within each fixed $C_tH^m_{p,Y}$. All local terms are calculated using fixed coordinates. Product estimates are given by higher-order consistency bounds and $H^2\subset L^\infty$. The substitution of spatial variables is as follows:
\begin{equation}\label{eq:fastcoordinates}
 \begin{aligned}
 \dd x&=\mu^4K\cD\dd p\dd Y,\\
 \mu^2\partial_{x_j}
 &=\partial_{x_j}\ph\,\partial_p+
     \frac{\mu}{\sqrt K}\sum_{i=1}^2\partial_{x_j}\zeta_i\,\partial_{Y_i}.
 \end{aligned}
\end{equation}
For the profile within the fixed coordinate system $f(t,p,Y)$, let the field that extends into space be denoted as $f_{\rm phys}$. According to \eqref{eq:fastcoordinates}, the coefficients and their derivatives have bounded values.
\[
 \begin{aligned}
 \|f_{\rm phys}\|_{L_t^q H^m_{\mu^2}}&\le C_m\mu^2\|f\|_{L_t^q H^m_{p,Y}}
       \qquad(1\le q\le\infty),\\
 \sum_{|a|\le m}\|D_{\mu^2}^a f_{\rm phys}\|_\infty
     &\le C_m\|f\|_{L_t^\infty H^{m+2}_{p,Y}} .
 \end{aligned}
\]

The following three limit rules are used for the remainder terms. First, for $f\in C_t L^2_{p,Y}$ and $t\mapsto f(t)$, since their images are compact, a finite network can be used to obtain the desired result.
\[
 \lim_{R\to\infty}\sup_t\|\mathbf1_{\{|p|+|Y|>R\}}f(t)\|_2=0 .
\]
Using the same estimation method for all existing first-order derivatives and weighted derivatives, and applying Leibniz' rule,
\[
 \begin{gathered}
 \sup_\mu\|m_\mu\|_{L_t^\infty W^{m,\infty}_{p,Y}}<\infty,\qquad
 \partial^{\le m}m_\mu\to0\ \text{locally in the fast variables, uniformly in}t\\
 \Longrightarrow\quad \|m_\mu f\|_{C_tH^m_{p,Y}}=o(1).
 \end{gathered}
\]
Examples include $m_\mu=\vartheta^{(\ell)}(\mu p)$ ( $\ell>0$ ) or $C_\mu-1$.

Secondly, if $pf,Y_jf$ takes values within each $H^m$ continuously, then
\begin{equation}\label{eq:cutofftail}
 (C_\mu-1)f=o(\mu).
\end{equation}
Record $E_\mu=\{|p|+|Y|\ge c_1/\mu\}$. All non-zero Leibniz terms lie in $E_\mu$. Therefore,
\[
 \|(C_\mu-1)f\|_{C_tH^m}
 \lesssim\sum_{|a|\le m}\|\mathbf1_{E_\mu}\partial^a f\|_{C_tL^2}
 \lesssim \mu\sum_{|a|\le m}
   \|\mathbf1_{E_\mu}(|p|+|Y|)\partial^a f\|_{C_tL^2}=o(\mu).
\]

Third, if $D_0(t,\ph,\zeta)$ is a fixed, smooth even coefficient, and $Y_if$ takes continuous values at each $H^m$, then for $j=1,2$,
\begin{equation}\label{eq:freeze}
 C_\mu^j\bigl(D_0(t,\ph,\zeta)-D_0(t,0,0)\bigr)f=o(\mu).
\end{equation}
On relevant compact sets, Taylor expansion and boundedness are established.
\[
 |D_0(t,\ph,\zeta)-D_0(t,0,0)|
 \leq C(|\ph|+|\zeta|^2).
\]
In $|\ph|\leq C\mu$ and $|\zeta|\leq C$, when divided by $\mu$, the maximum value is $C(1+|Y|)$, and the derivatives tend to zero uniformly over the domain of fast variables. A derivative of type $\partial_p$ leads to $\mu^2$, while a derivative of type $\partial_Y$ results in $\mu\sqrt K$. After division by $\mu$, all derivatives of fast variables with positive order have bounded values. Any remaining individual derivatives can be eliminated due to symmetry at the center. Combining this with the first tail rule and expanding the terms involving cutoffs, we obtain \eqref{eq:freeze}. This rule does not require any estimates from $pv_\varsigma$.
\end{derivation}

\begin{lem}[Step 2. The approximate state and its initial mismatch]\label{lem:step-bernoulli-2}
The leading terms in the material derivative are given by \eqref{eq:Dpsi}. The difference between the approximate and prescribed initial states satisfies the initial mismatch estimate in \eqref{eq:layerres}.
\end{lem}
\begin{derivation}
By \eqref{eq:localtime}, on $|p|\leq C/\mu$, the sum of the $L^2_tL^2_{p,Y}$ norms of the required spatial derivatives of $\fb_{\varsigma\varsigma}$ is $O(\mu^{-1/2})$, using $\dd t=\dd\varsigma/a_{\rm dif}$. We apply Lemma ~\ref{base:ac} on this finite interval. Fix $\mu>0$ and choose a bounded open interval $J$ and a cutoff $\chi_0\in C_c^\infty(J)$ so that $\chi_0=1$ on the interval $|p|\leq C/\mu$ required by the cutoff in \eqref{eq:layerprofile}. Let $Q_n$ be the Fourier projection from the end of Section ~\ref{sec:paraxial}, onto $|(\xi,\zeta)|\leq n$ with $|\xi|,|\zeta|\geq1/n$. First apply the projection in \eqref{eq:btimeduhamel}. Since $\mathscr L$ is bounded in this frequency band,
\[
 \partial_\varsigma(\chi_0 Q_n\fb_\varsigma)
 =\chi_0\bigl(Q_n F_\varsigma-\mathscr L Q_n\fb_\varsigma\bigr).
\]
The function in parentheses on the left converges in $C_\varsigma H^m$ to $\chi_0\fb_\varsigma$. The difference estimate for two projections in the proof of \eqref{eq:localtime} gives convergence of the right-hand side in spacetime $L^2$ on $J\times\R^2$ for all spatial derivatives of order at most $m$. Any derivative that falls on $\chi_0$ remains supported in $J$. Thus the right-hand side converges in $L^1_\varsigma H^m$ over the whole space, with distributional limit $\chi_0\fb_{\varsigma\varsigma}$. Pass to the limit in the scalar pairings and apply the lemma to obtain absolute continuity of $\chi_0\fb_\varsigma$ in each $H^m$. Its continuous representative is already fixed by \eqref{eq:btimeduhamel}. Changing time variable in the integral via \eqref{eq:diffraction} changes the derivative to $a_{\rm dif}(t)(\chi_0\fb_{\varsigma\varsigma})(\varsigma(t))$. Only the second time derivative on a finite longitudinal interval is needed. The two time differentiations of $\psi$ therefore obey the product and chain rules in distributions, with result locally in $L^1_tH^m$. To see this, pull the physical test function back to the labels and integrate by parts separately in time and the labels. Differentiation at fixed $x$ adds a smooth first-order label differential operator. Since $\chi$ is supported compactly in the coordinate chart, extension by zero introduces no boundary term.

The following horizontal repeated indicators are summed from 1 to 2. Where $D_1$ represents $\nabla$ or $N$, the product rule applies.
\begin{equation}\label{eq:Dpsi}
 D_1\psi=\mu^2 A_\mu D_1\ph\,v
      +\frac{\mu^3}{\sqrt K}A_\mu D_1\zeta_i\,\fb_i+o(\mu^3),
\end{equation}
Of which $\fb_i=\partial_{Y_i}\fb$. The conductor of the falling $\varsigma$ is given by $O(\mu^4)$. The lead number that falls on $A_\mu$ is only $\mu^{-1}\vartheta'(\ph/\mu)$, except for the boundary. Its multiplication of the contours tends to zero by the first tail rule, so its contribution to \eqref{eq:Dpsi} is $o(\mu^3)$.

In particular, $\nabla\psi,N\psi$ equals $O(\mu^2)$ in terms of upper bounds. Since $\sH'(z)=c$ has a positive lower bound, \eqref{eq:exactBernoulli} corresponds to a unique branch with a positive sound speed. Its Taylor expansion is given by
\[
 z_{\ap}-z=N\psi/c+O(\mu^4).
\]
Here, $N\psi-|\nabla\psi|^2/2$ equals $O(\mu^2)$ for every fast variable norm. The smooth coefficients of the Taylor second-order remainder, along with the bounded derivatives of the fast variables, are each equal to $O(\mu^2)$. Therefore, this expansion holds for all the required fast variable norms. From \eqref{eq:Dpsi} and $N\ph=-c\kappa$, we obtain \eqref{eq:layerleading}.

The aforementioned local time regularity, smooth inversion, and background equations are provided in $B_{\ap}\in C_tH^m\cap W^{1,1}_tH^m$. For the state increments in $O(\mu^2)$, use \eqref{eq:fastcoordinates} up to the sixth order, then divide by $\mu^2$ to obtain the unscaled gradients, resulting in \eqref{eq:layergrad}.

At the initial moment: $\kappa=\cG=1$, $\nabla\ph=e_1$, $N\zeta_i=0$. Therefore
\[
 z_{\ap}(0)-z(0)=-\mu^2 C_\mu v_0+o(\mu^3).
\]
When comparing with the specified scalar initial value, the result is \eqref{eq:prescribedlayer}.
\[
 C_\mu-\chi=\chi\bigl(\vartheta(\mu p)-1\bigr).
\]
The derivatives of all levels of these differences are uniformly bounded, and they can only be non-zero when $|p|\geq c_2/\mu$ is satisfied. Due to the Schwartz decay described in $b_0,v_0$, this property holds for any fixed values of $m$ and $l>0$.
\[
 \|(C_\mu-\chi)b_0\|_{H^m_{p,Y}}
 +\|(C_\mu-\chi)v_0\|_{H^m_{p,Y}}=O_{m,l}(\mu^l).
\]
Therefore, the initial mismatch of the scalar variable in the fast variable $H^5$ is $o(\mu^3)$. The initial velocity difference $u_{\inm}-u_{\ap}(0)$ is equal to the spatial gradient at the initial time point $\mu^4(C_\mu-\chi)b_0$. According to \eqref{eq:fastcoordinates}, a physical gradient can lose at most $\mu^{-2}$. This can be calculated using the formula $m=6$. Multiplying this by the square root of the volume $\mu^2$, both initial differences become $o(\mu^5)$ at time point $H_{\mu^2}^5$.
\end{derivation}

\begin{lem}[Step 3. The residual identity after Bernoulli elimination]\label{lem:step-bernoulli-3}
The residual of the approximate velocity and acoustic scalar reduces to the scalar expression \eqref{eq:exactres}.
\end{lem}
\begin{derivation}
The wave operator is obtained by linearizing the remaining scalar equation about the exact Bernoulli approximation. To compute this variation, introduce $\psi=\varepsilon f$, and denote the resulting sound speed and scalar residual by $c_\varepsilon,R_{z,\varepsilon}$. By \eqref{eq:exactBernoulli},
\[
 \begin{aligned}
 N_\varepsilon&=N-\varepsilon\nabla f\cdot\nabla,\qquad
 \Div u_\varepsilon=\Div u-\varepsilon\Delta f,\\
 \left.\partial_\varepsilon\sH(z_\varepsilon)\right|_0&=Nf,\qquad
 \left.\partial_\varepsilon c_\varepsilon^2\right|_0=2\alpha Nf,\\
 c_\varepsilon R_{z,\varepsilon}
 &=N_\varepsilon\sH(z_\varepsilon)+c_\varepsilon^2\Div u_\varepsilon .
 \end{aligned}
\]
The four linear terms are the variation of the enthalpy, transport of the background enthalpy by the velocity perturbation, variation of the squared sound speed, and variation of the velocity divergence, respectively. Write $\cW f=\left.\partial_\varepsilon(c_\varepsilon R_{z,\varepsilon})\right|_0$ and set $w=\rho/c^2$. Then
\begin{equation}\label{eq:waveop}
 \begin{aligned}
 \cW f
 &=N^2 f-c^2\Delta f+2\alpha(\Div u)Nf
                         -\nabla\sH(z)\cdot\nabla f\\
 &=w^{-1}\{\partial_t(wNf)+\Div(wuNf-\rho\nabla f)\}.
 \end{aligned}
\end{equation}
Expanding the divergence and using the background equations gives
\[
 \begin{aligned}
 w^{-1}\big[\partial_t(wNf)+\Div(wuNf-\rho\nabla f)\big]
 &=N^2 f+(N\log w+\Div u)Nf-\frac{\rho}{w}\Delta f
                           -\frac{\nabla\rho}{w}\cdot\nabla f,\\
 N\log w+\Div u
 &=-\Div u-2(-\alpha\Div u)+\Div u=2\alpha\Div u,\\
 \rho/w&=c^2,\qquad
 (\nabla\rho)/w=c\nabla z=\nabla\sH(z).
 \end{aligned}
\]
The divergence form pairs the phase flux directly with the ray Jacobian and determines the amplitude transport. For $f=\ph$, the temporal and spatial fluxes together form $-wc\kappa(1,u+c\nu)$. The ray equations give the Jacobian identity
\[
 \cR\log\cD=\Div(u+c\nu),\qquad
 \cW\ph=-c\kappa\cR\log(wc\kappa\cD).
\]
The numerator of \eqref{eq:chartG} and both cutoffs are constant along rays. Hence
\begin{equation}\label{eq:transportA}
 A_\mu\cW\ph+2\cQ(\ph,A_\mu)=0 .
\end{equation}
The identity holds at zeros of a cutoff as well, since its derivation only differentiates products.

Write $w_\psi=\nabla\psi$. Using $Nu=-\nabla\sH(z)$, $Nw_\psi=\nabla N\psi-(\nabla u)^tw_\psi$, and the symmetry of $\nabla u,\nabla w_\psi$ gives
\[
 (N-w_\psi\cdot\nabla)(u-w_\psi)
 =-\nabla[\sH(z)+N\psi-|w_\psi|^2/2].
\]
Thus the approximate fields satisfy the momentum equation exactly.

Set $S=N\psi-|w_\psi|^2/2$. The Bernoulli relation is $\sH(z_{\ap})=\sH(z)+S$, and $c_{\ap}^2-c^2=2\alpha S$. After multiplying the scalar residual by $c_{\ap}$, write its terms as
\[
 \begin{aligned}
 &(N-w_\psi\cdot\nabla)(\sH(z)+S)
                  +(c^2+2\alpha S)(\Div u-\Delta\psi)\\
 &=N^2\psi-c^2\Delta\psi
   +2\alpha N\psi\,\Div u-w_\psi\cdot\nabla\sH(z)\\
 &\quad-\tfrac12N|w_\psi|^2-w_\psi\cdot\nabla N\psi
    +w_\psi\cdot\nabla(|w_\psi|^2/2)
    -\alpha|w_\psi|^2\Div u-2\alpha S\Delta\psi .
 \end{aligned}
\]
Here $N\sH(z)+c^2\Div u=0$ and $\tfrac12N|w_\psi|^2=w_\psi\cdot\nabla N\psi-w_\psi\cdot(\nabla u)^tw_\psi$. Substitution yields
\begin{equation}\label{eq:exactres}
 \begin{aligned}
 c_{\ap}R_z
 &=(N-w_\psi\cdot\nabla)\sH(z_{\ap})
                        +c_{\ap}^2(\Div u-\Delta\psi)\\
 &=\cW\psi-2w_\psi\cdot\nabla N\psi-2\alpha N\psi\,\Delta\psi\\
 &\quad+w_\psi\cdot(\nabla u)^tw_\psi
                     -\alpha|w_\psi|^2\Div u\\
 &\quad+w_\psi\cdot\nabla(|w_\psi|^2/2)
                     +\alpha|w_\psi|^2\Delta\psi .
 \end{aligned}
\end{equation}
We now bound the terms in the last two lines individually. Set $\|\,\cdot\,\|_m=\|\,\cdot\,\|_{C_tH^m_{p,Y}}$. On the support of the approximation, \eqref{eq:Dpsi} and \eqref{eq:fastcoordinates} give
\[
 \|w_\psi\|_{m+3}\lesssim_m \mu^2,\qquad
 \|\nabla_x w_\psi\|_{m+2}+\|\Delta_x\psi\|_{m+2}
 \lesssim_m \mu^{-2}\|w_\psi\|_{m+3}\lesssim_m1 .
\]
For each $|a|\le m$, expand the Leibniz rule, putting the derivative of one factor in $L^2$ and the others in $L^\infty$. By $H^2_{p,Y}\hookrightarrow L^\infty$,
\begin{equation}\label{eq:bernquartic}
 \begin{aligned}
 \|w_\psi\cdot(\nabla u)^tw_\psi\|_m
     +\|\alpha|w_\psi|^2\Div u\|_m
 &\le C_m \|w_\psi\|_{m+2}^2\le C_m\mu^4,\\
 \|w_\psi\cdot\nabla_x(|w_\psi|^2/2)\|_m
     +\|\alpha |w_\psi|^2\Delta_x\psi\|_m
 &\le C_m\|w_\psi\|_{m+2}^2
       (\|\nabla_x w_\psi\|_{m+2}+\|\Delta_x\psi\|_{m+2})
 \le C_m\mu^4 .
 \end{aligned}
\end{equation}
In the first line the background multipliers have uniformly bounded fast derivatives. The second line uses $\partial_{x_j}|w_\psi|^2/2=w_\psi\cdot\partial_{x_j}w_\psi$.
\end{derivation}

\begin{lem}[Step 4. Expansion of the linear wave operator]\label{lem:step-bernoulli-4}
Equation \eqref{eq:Wexpansion} gives the leading linear terms, the transport term, and the cutoff terms.
\end{lem}
\begin{derivation}
Write $y=(\varsigma,\ph/\mu^2,\zeta_1/(\mu\sqrt K),\zeta_2/(\mu\sqrt K))$, with $\fb_i,\fb_{ij}$ denoting the chain-rule contributions from differentiation in the corresponding arguments. We continue to use $i,j$ for the transverse variable below. The second-order chain rule gives
\[
 \cW(A_\mu \fb(y))
 =(\cW A_\mu)\fb
 +\sum_i\bigl[A_\mu \cW y_i+2\cQ(A_\mu,y_i)\bigr]\partial_{y_i}\fb
 +A_\mu\sum_{i,j}\cQ(y_i,y_j)\partial_{y_i y_j}\fb .
\]
The $pp$ and $pY_i$ terms contain $\cQ(\ph,\ph)$ and $\cQ(\ph,\zeta_i)$, respectively, and vanish by \eqref{eq:nullcoord}. The first-order $p$ term is proportional to $A_\mu\cW\ph+2\cQ(A_\mu,\ph)=0$. The mixed $p\varsigma$ term has weight $\mu^4\mu^{-2}2\cQ(\ph,\varsigma)=-2\mu^2 c\kappa a_{\rm dif}$, and the second-order transverse term has weight $\mu^4(\mu\sqrt K)^{-2}=\mu^2/K$. The remaining identity is
\begin{equation}\label{eq:Wexpansion}
 \begin{aligned}
 \cW\psi
 &=\mu^2A_\mu\left[-2c\kappa a_{\rm dif}v_\varsigma
                +K^{-1}\cQ(\zeta_i,\zeta_j)\fb_{ij}\right]\\
 &\quad+\frac{\mu^3}{\sqrt K}
       \left[(A_\mu\cW\zeta_i+2\cQ(A_\mu,\zeta_i))\fb_i\right.\\
 &\hspace{43mm}\left.
               +2A_\mu\cQ(\varsigma,\zeta_i)\partial_{Y_i}\fb_\varsigma
       \right]\\
 &\quad+\mu^4\left[(\cW A_\mu)\fb+
        (A_\mu\cW\varsigma+2\cQ(A_\mu,\varsigma))\fb_\varsigma\right.\\
 &\hspace{43mm}\left.+A_\mu a_{\rm dif}^2
                                \fb_{\varsigma\varsigma}\right].
 \end{aligned}
\end{equation}
Let $A=\cG\chi$ and $\theta_\mu=\vartheta(\mu p)$. Then $A_\mu=A\theta_\mu$. Since $\cQ(\ph,\zeta_i)=0$,
\[
 \begin{aligned}
 \cQ(A_\mu,\zeta_i)&=\theta_\mu\cQ(A,\zeta_i),\\
 A_\mu\cW\zeta_i+2\cQ(A_\mu,\zeta_i)
   &=\theta_\mu(A\cW\zeta_i+2\cQ(A,\zeta_i)),\\
 A_\mu\cQ(\varsigma,\zeta_i)&=\theta_\mu A a_{\rm dif}N\zeta_i .
 \end{aligned}
\]
The fixed coefficients in parentheses and $A a_{\rm dif}N\zeta_i$ are odd under a half-turn and vanish on $\zeta=0$. Write $D$ for any one of these coefficients. At order zero in the fast variables, $|D(t,\mu^2 p,\mu\sqrt K Y)|\le C\mu |Y|$. Each positive-order fast derivative $\partial_p^j\partial_Y^a$ contributes the chain-rule factor $\mu^{2j}(\mu\sqrt K)^{|a|}$. Thus the compactly supported multiplier $D_\mu=\theta_\mu D$ and its fast derivatives through order $m$ converge to zero uniformly on compact sets and are uniformly bounded globally. Apply the Leibniz rule term by term to $f=\fb_i$ and $\partial_{Y_i}\fb_\varsigma$ to obtain
\begin{equation}\label{eq:bernthirdbound}
 \|D_\mu f\|_{C_tH^m}
 \le C_m\!\!\sum_{|a|+|b|\le m}
   \left(\|\partial^a D_\mu\|_{L^\infty_{t,\,|p|+|Y|\le R}}
         \|\partial^b f\|_{C_tL^2}
        +C_m\|\mathbf1_{\{|p|+|Y|>R\}}\partial^b f\|_{C_tL^2}\right).
\end{equation}
First take $\mu\downarrow0$, then take $R\to\infty$. Compactness of the image of the continuous time path makes the right-hand side tend to zero. Multiplication by $\mu^3/\sqrt K$ yields the bound $o(\mu^3)$ for the third-order bracket.

For the fourth-order bracket, both cutoff derivatives can be computed directly:
\begin{equation}\label{eq:berncutterms}
 \begin{aligned}
 \cW(A\theta_\mu)
 &=\theta_\mu\cW A
  +\frac{\vartheta'(\ph/\mu)}{\mu}
         [A\cW\ph+2\cQ(A,\ph)]
  +\frac{\vartheta''(\ph/\mu)}{\mu^2}A\cQ(\ph,\ph)
 =\theta_\mu\cW A,\\
 \cQ(A_\mu,\varsigma)
 &=\theta_\mu\cQ(A,\varsigma)
   +\frac{\vartheta'(\mu p)}{\mu}A\cQ(\ph,\varsigma).
 \end{aligned}
\end{equation}
Amplitude transport and the eikonal equation cancel the two potentially singular terms in the first line. In the second line, $\vartheta'$ is supported in $|p|\ge c_1/\mu$, and $\partial_p^j\vartheta'(\mu p)=\mu^j\vartheta^{(j+1)}(\mu p)$. Hence the term containing $\vartheta'$ has $L_t^1H^m$ norm bounded by
\[
 C_m T\mu^3\sum_{|a|\le m}
  \|\mathbf1_{\{|p|\ge c_1/\mu\}}\partial^a\fb_\varsigma\|_{C_tL^2}
 =o(\mu^3).
\]
The coefficients of the remaining terms with zero or one time derivative are uniformly bounded through order $m$, giving a contribution of $O(T\mu^4)$.

Finally choose $I_\mu=[-C/\mu,C/\mu]$ to contain the supports of $\theta_\mu$ and its derivatives. Let $a_*=\min_{[0,T]}a_{\rm dif}>0$ and $S=\varsigma(T)$. Every fast derivative term $\partial^a(A_\mu a_{\rm dif}^2\fb_{\varsigma\varsigma})$ is a product of a uniformly bounded multiplier supported in $I_\mu$ and a profile derivative of order at most $|a|$. By $\dd t=\dd\varsigma/a_{\rm dif}$, Cauchy--Schwarz in time, and \eqref{eq:localtime},
\begin{equation}\label{eq:berntimebound}
 \begin{aligned}
 \|\mu^4 A_\mu a_{\rm dif}^2\fb_{\varsigma\varsigma}\|_{L^1_tH^m}
 &\le C_m\mu^4 T^{1/2}a_*^{-1/2}
       \sum_{|a|\le m}\|\partial^a\fb_{\varsigma\varsigma}\|_
                  {L^2((0,S)\times I_\mu\times\R^2)}\\
 &\le C_m'\mu^4(1+|I_\mu|^{1/2})\le C_m''\mu^{7/2}.
 \end{aligned}
\end{equation}
Thus the sum of all terms of \eqref{eq:Wexpansion} after its first line is $o(\mu^3)$ in $L^1_tH^m_{p,Y}$. Figure ~\ref{fig:proof-residual} indicates the longitudinal intervals used by the two estimates. The second time derivative enters only through an integrated estimate.

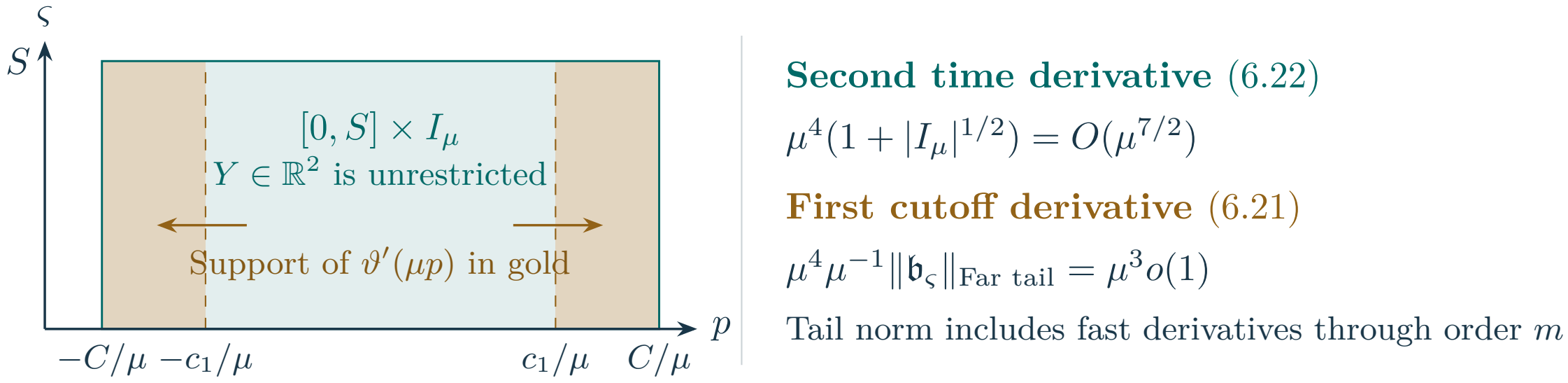
\begin{figure}[!htbp]
\centering
\begin{adjustbox}{max width=\linewidth}
\begin{tikzpicture}[x=1cm,y=1cm,font=\small,text=acInk,
 arr/.style={-{Stealth[length=1.9mm]},line width=.65pt}]
 \path[fill=acCtrl!11] (.97,.55) rectangle (6.24,3.08);
 \path[fill=acGold!27] (.97,.55) rectangle (1.95,3.08);
 \path[fill=acGold!27] (5.26,.55) rectangle (6.24,3.08);
 \draw[draw=acCtrl,line width=.55pt] (.97,.55) rectangle (6.24,3.08);
 \draw[acGold,dashed] (1.95,.55)--(1.95,3.08) (5.26,.55)--(5.26,3.08);
 \draw[acInk,arr] (.43,.55)--(6.60,.55) node[right] {$p$};
 \draw[acInk,arr] (.43,.55)--(.43,3.27) node[above] {$\varsigma$};
 \node[left] at (.43,3.08) {$S$};
 \node[below,font=\footnotesize] at (.97,.55) {$-C/\mu$};
 \node[below,font=\footnotesize] at (1.95,.55) {$-c_1/\mu$};
 \node[below,font=\footnotesize] at (5.26,.55) {$c_1/\mu$};
 \node[below,font=\footnotesize] at (6.24,.55) {$C/\mu$};
 \node[align=center,text=acCtrl] at (3.6,2.25)
      {$[0,S]\times I_\mu$\\[-.1ex]{\footnotesize $Y\in\mathbb R^2$ is unrestricted}};
 \node[text=acGold!90!black,align=center,font=\footnotesize] at (3.60,1.16)
      {Support of $\vartheta'(\mu p)$ in gold};
 \draw[acGold,arr] (2.34,1.53)--(1.49,1.53);
 \draw[acGold,arr] (4.86,1.53)--(5.71,1.53);
 \draw[acInk!22] (7.02,.21)--(7.02,3.32);
 \node[anchor=west,text=acCtrl,font=\small\bfseries] at (7.30,2.92)
      {Second time derivative \eqref{eq:berntimebound}};
 \node[anchor=west] at (7.30,2.36)
      {$\mu^4(1+|I_\mu|^{1/2})=O(\mu^{7/2})$};
 \node[anchor=west,text=acGold,font=\small\bfseries] at (7.30,1.68)
      {First cutoff derivative \eqref{eq:berncutterms}};
 \node[anchor=west] at (7.30,1.11)
      {$\mu^4\mu^{-1}\|\fb_\varsigma\|_{\text{Far tail}}=\mu^3o(1)$};
 \node[anchor=west,font=\footnotesize] at (7.30,.53)
      {Tail norm includes fast derivatives through order $m$};
\end{tikzpicture}
\end{adjustbox}
\caption{Two estimates for the same longitudinal cutoff. The second time derivative is estimated by a local spacetime $L^2$ norm over $I_\mu$. Terms with derivatives on the cutoff use only the profile tail in the gold region. After estimating each term in its time norm, we use \eqref{eq:fastcoordinates} to convert to the physical norm by multiplying by $\mu^2$.}
\label{fig:proof-residual}
\end{figure}
\end{derivation}

\begin{lem}[Step 5. The leading quadratic interaction]\label{lem:step-bernoulli-5}
Equation \eqref{eq:quadraticmain} gives the joint leading term of the two quadratic contributions to the residual.
\end{lem}
\begin{derivation}
Differentiate \eqref{eq:Dpsi} in space and use \eqref{eq:fastcoordinates} to obtain
\begin{equation}\label{eq:quadraticpre}
 \begin{aligned}
 \Delta\psi
 &=A_\mu\kappa^2v_p
 +\frac{2\mu}{\sqrt K}A_\mu
            \nabla\ph\cdot\nabla\zeta_i\,\partial_{Y_i}v+o(\mu),\\
 \nabla N\psi
 &=A_\mu N\ph\,\nabla\ph\,v_p\\
 &\quad+\frac{\mu}{\sqrt K}A_\mu
       (N\ph\,\nabla\zeta_i+N\zeta_i\,\nabla\ph)\partial_{Y_i}v
       +o(\mu).
 \end{aligned}
\end{equation}
When a longitudinal derivative acts on the second term of \eqref{eq:Dpsi}, $\partial_p\fb_i=\partial_{Y_i}v$ gives the mixed term displayed in \eqref{eq:quadraticpre}. The costs of the remaining derivatives are as follows. As before, $\|\cdot\|_m$ denotes $C_tH^m_{p,Y}$.
\[
 \begin{aligned}
 &\mu^2 O_m(1)+\mu^3 O_m(1)=O_m(\mu^2)
     &&\text{fixed coefficient},\\
 &(\mu^2+\mu^3)\mu^{-1}
  \sum_{|a|\le m}\|\mathbf1_{\{|p|\ge c_1/\mu\}}\partial^a(v,\nabla_Y\fb)\|_{C_tL^2}
     =o(\mu)
     &&\text{on }\theta_\mu,\\
 &\mu^3\mu^{-1}O_m(1)=O_m(\mu^2)
     &&\text{one fast transverse derivative},\\
 &\|\nabla_x r\|_m\le C_m\mu^{-2}\|r\|_{m+1}=o(\mu)
     &&\text{remainder in \eqref{eq:Dpsi}, }r=o(\mu^3).
 \end{aligned}
\]
Set $P=\nabla\ph$, $Z_i=\nabla\zeta_i$, $l=N\ph$, and $h_i=N\zeta_i$. In the two quadratic products, the product bound for the remainders is $o(\mu^3)O(1)+O(\mu^2)o(\mu)+O(\mu^3)O(\mu)=o(\mu^3)$. Use profile norms of two higher orders to bound the undifferentiated factors in $L^\infty$. Keeping terms through third order gives
\[
 \begin{aligned}
 w_\psi\cdot\nabla N\psi
 &=\mu^2 A_\mu^2 l |P|^2 vv_p\\
 &\quad+\frac{\mu^3 A_\mu^2}{\sqrt K}
   [(l P\cdot Z_i+h_i|P|^2)v\partial_{Y_i}v
                   +l(P\cdot Z_i)\fb_i v_p]+o(\mu^3),\\
 N\psi\,\Delta\psi
 &=\mu^2 A_\mu^2 l |P|^2 vv_p\\
 &\quad+\frac{\mu^3 A_\mu^2}{\sqrt K}
   [2l(P\cdot Z_i)v\partial_{Y_i}v+h_i |P|^2 \fb_i v_p]+o(\mu^3).
 \end{aligned}
\]
Since $P\cdot Z_i=h_i=0$ on $\zeta=0$, we use \eqref{eq:bernthirdbound} for the cubic products. After multiplication by $A_\mu^2$, the bracket is $o(1)$ in every $\|\cdot\|_m$. By $N\ph=-c\kappa$,
\begin{equation}\label{eq:quadraticmain}
 -2w_\psi\cdot\nabla N\psi-2\alpha N\psi\,\Delta\psi
 =2\beta\mu^2c\kappa^3 A_\mu^2 v v_p+o(\mu^3).
\end{equation}
\end{derivation}

\begin{lem}[Step 6. Central cancellation and the integrated residual]\label{lem:step-bernoulli-6}
Substitute the leading terms of \eqref{eq:Wexpansion} and \eqref{eq:quadraticmain}, with their coefficients frozen at the center, into the profile equation to obtain the integrated estimate \eqref{eq:layerres}.
\end{lem}
\begin{derivation}
Freeze only the fixed coefficients in the first line of \eqref{eq:Wexpansion} and in \eqref{eq:quadraticmain}. The multipliers, profiles, and cutoff powers are, respectively,
\[
 (D,f,j)=
 (-2\cG c\kappa a_{\rm dif},v_\varsigma,1),\qquad
 (K^{-1}\cG\cQ(\zeta_i,\zeta_j),\fb_{ij},1),\qquad
 (2\beta c\kappa^3\cG^2,vv_p,2).
\]
All these $D$ are even in the transverse variables. Theorem ~\ref{thm:paraxial} gives $Y_\ell v_\varsigma,Y_\ell\fb_{ij}\in C_tH^m$. For the quadratic terms, $Y_\ell vv_p=(Y_\ell v)v_p$ gives the same transverse moment bound. Put $D_*=D(t,0,0)$ and $M_\mu=\mu^{-1}C_\mu^j(D-D_*)$. On the support of the cutoff, the zeroth-order multiplier satisfies
\[
 \mu^{-1}|D-D_*|\le C(\mu|p|+\mu|Y|^2)\le C'(1+|Y|).
\]
The last step uses $\mu|p|\le C$ and $\mu|Y|\le C$. When at least one derivative lands on $D-D_*$, the chain-rule factors are still bounded after division by $\mu$. Only a single $Y_\ell$ derivative can lack a positive power; in that case $\partial_{\zeta_\ell}D(t,0,0)=0$. For derivatives on $C_\mu^j$, the factors $\partial_p$ and $\partial_Y$ and the same support allow the zeroth-order $C(1+|Y|)$ bound. Thus derivatives of $M_\mu$ through order $m$ tend to zero on compact sets and are controlled by $C_m(1+|Y|)$ globally in the fast variables. Replace the \eqref{eq:bernthirdbound} tail by $\|\mathbf1_{\{|p|+|Y|>R\}}(1+|Y|)\partial^b f\|_{C_tL^2}$ and use the transverse moment to obtain $\|M_\mu f\|_m=o(1)$, hence
\begin{equation}\label{eq:bernfreezebound}
 \|\mu^2 C_\mu^j(D-D_*)f\|_{L^1_tH^m}
 \le T\mu^3\|M_\mu f\|_m=o(\mu^3).
\end{equation}
After freezing, change the cutoff only on the quadratic profile $f=vv_p$, using the first moments $pf=(pv)v_p$ and $Y_\ell f=(Y_\ell v)v_p$ in the two directions. Let $E_\mu=\{|p|+|Y|\ge c_1/\mu\}$. By $C_\mu^2-C_\mu=C_\mu(C_\mu-1)$ and \eqref{eq:cutofftail},
\begin{equation}\label{eq:bernsquarecut}
 \|\mu^2D_*(C_\mu^2-C_\mu) f\|_{L^1_tH^m}
 \le C_mT\mu^3\sum_{|a|\le m}
    \|\mathbf1_{E_\mu}(|p|+|Y|)\partial^a f\|_{C_tL^2}
 =o(\mu^3).
\end{equation}

At the axial center, $N\zeta_i=0$ and $\nabla\zeta_i=e_{i+1}/J$, hence
\[
 \cQ(\zeta_i,\zeta_j)=-c_{\rm ax}^2\delta_{ij}/J^2,\qquad
 2c_{\rm ax} k a_{\rm dif}=\frac{c_{\rm ax}^2}{KJ^2},\qquad
 a_{\rm dif}\lambda_0=\beta k^2G .
\]
The order of integration of each term in the fast variable norm is
\[
 \begin{array}{c|c|c}
 \text{Source} & \text{Equations} & L^1_tH^5_{p,Y}\text{ bound}\\\hline
 \text{Linear third-order coefficients and cutoff derivatives}
       &\eqref{eq:bernthirdbound},\ \eqref{eq:berncutterms}&o(\mu^3)\\
 \text{Second time derivative} &\eqref{eq:berntimebound}&O(\mu^{7/2})\\
 \text{Higher-order products} &\eqref{eq:bernquartic}&O(\mu^4)\\
 \text{Freezing at the center and squaring the cutoff} &\eqref{eq:bernfreezebound},\
                         \eqref{eq:bernsquarecut}&o(\mu^3)
 \end{array}
\]
The remaining leading term of \eqref{eq:exactres} is therefore
\[
 \begin{aligned}
 &\mu^2 C_\mu G\left[
   -2c_{\rm ax}ka_{\rm dif}v_\varsigma
   -\frac{c_{\rm ax}^2}{KJ^2}\Delta_Y\fb
   +2\beta c_{\rm ax}k^3Gvv_p\right]\\
 &\qquad=-2\mu^2 C_\mu Gc_{\rm ax}ka_{\rm dif}
       [v_\varsigma+\Delta_Y\fb-\lambda_0vv_p]=0 .
 \end{aligned}
\]
The final step uses \eqref{eq:diffraction} and \eqref{eq:parav}. Hence $c_{\ap}R_z=o(\mu^3)$ in $L^1_tH^m_{p,Y}$. The inverse sound speed $1/c_{\ap}$ has uniformly bounded fast derivatives. By \eqref{eq:fastcoordinates}, the product rule for bounded coefficients, and the positive lower bound for $c_{\ap}$,
\[
 \int_0^T\|R_z(t)\|_{H_{\mu^2}^5}\dd t
 \le C\mu^2\|c_{\ap}^{-1}(c_{\ap}R_z)\|_{L^1_tH^5_{p,Y}}
 \le C'\mu^2 o(\mu^3)=o(\mu^5).
\]
The initial mismatch estimate from the second step now gives \eqref{eq:layerres}.
\end{derivation}

\end{proof}

\section{An Exact Single-Layer Solution and Oppositely Directed Rays}\label{sec:truelayer}

We pass from the approximate layer to an exact Euler solution. The residual estimate of Proposition~\ref{prop:bernoulli} is $o(\mu^5)$, so Lemma~\ref{lem:comparison} applies with $r=\mu^2$. Theorem~\ref{thm:layer} identifies the leading perturbations on the forward center ray, including \eqref{eq:layeraxis}, and bounds the $H^2$ cost of one layer. A backward ray spends only a short time in the gradient strip, and the backward shear has a leading-order cancellation. Lemma~\ref{lem:crossing} quantifies these facts and supplies the incoming estimates needed for iteration.

\begin{thm}[An exact single-layer solution on a fixed background]\label{thm:layer}
The definitions ~\ref{setup:layer} and ~\ref{constr:layer} are used. For a sufficiently small $\mu$, the initial value \eqref{eq:prescribedlayer} ensures that there exists a unique smooth Euler solution $B_\mu=(u_\mu,z_\mu)\in C_t\Hs$ over the entire domain $[0,T]$. This solution is axisymmetric, irrotational, and its density lies within a fixed, compact region. Let
\[
 \Delta_\mu=B_\mu-B,\qquad E_\mu=B_\mu-B_{\ap}.
\]
then
\begin{equation}\label{eq:trueerror}
 \sup_t\left(\|E_\mu\|_{H_{\mu^2}^5}
    +\sum_{j=0}^3\mu^{3+2j}\|\nabla^j E_\mu\|_\infty\right)
 =o(\mu^5).
\end{equation}
For $0\leq j\leq3$, it is consistent across the entire space.
\begin{equation}\label{eq:trueasymptotic}
 \mu^{2j-2}\nabla^j\Delta_\mu
 =-A_\mu(\nabla\ph,\kappa)\otimes(\nabla\ph)^{\otimes j}
                 \partial_p^jv(\varsigma(t),p,Y)+o(1),
\end{equation}
The main terms outside the coordinate image are zero. In particular,
\begin{equation}\label{eq:layergradnorm}
 \|\nabla\Delta_\mu(t)\|_\infty
 =\sqrt2\,k^2G\|v_p(\varsigma(t))\|_\infty+o(1)
\end{equation}
It holds true for $t$ cases.

Set
\[
 \cW_0(t)=\frac{(\rho/c)(0,X(0,0))}{(\rho/c)(t,X(t,0))}
\]
And define it accordingly.
\[
 \cT_\mu f(t,p,Y)
 =\mu^2\sqrt{K\cD(t,a_\mu)}\,f(t,X(t,a_\mu)),
 \qquad a_\mu=(\mu^2p,\mu\sqrt K Y).
\]
Set it to zero at $a_\mu\notin\Omega$. For $j=0,1,2$, there is strong convergence as described in $C([0,T],L^2_{p,Y})$.
\begin{equation}\label{eq:layerL2}
 \begin{aligned}
 \cT_\mu(\mu^{2j-4}\nabla^j\Delta_\mu)
 \longrightarrow
 -\sqrt{K\cW_0}\, k^{j+1/2}
 (e_1,1)\otimes e_1^{\otimes j}\partial_p^jv .
 \end{aligned}
\end{equation}
The corresponding scaling derivatives outside the contour image tend to zero consistently in $L^2$. Therefore, for $w=u,z$, we have
\begin{equation}\label{eq:layerhessian}
 \int_{\R^3}|\nabla^2(w_\mu-w)|^2\dd x
 =K\cW_0 k^5\|\partial_p^2v(\varsigma(t))\|_2^2+o(1).
\end{equation}
$\nabla^2\Delta_\mu$ The family of test functions for any compact space $L^2$ uniformly weakly converges to zero.

The axial position of the new projection line is denoted as $x_{+,\mu}$. It remains within the coordinates of the old projection line, with its lateral label being zero. Denote it as
\[
 p_\mu(t)=\ph(t,x_{+,\mu}(t)e_1)/\mu^2 .
\]
Then $p_\mu\to p_*$ occurs at $C^1[0,T]$, where
\begin{equation}\label{eq:pstar}
 p_*'=-q(t)v(\varsigma(t),p_*,0),\qquad p_*(0)=0 .
\end{equation}
If $\cX_\mu,\cX$ take values along their respective central rays, then
\begin{equation}\label{eq:layeraxis}
 \cX_\mu-\cX
 =-k^2Gv_p(\varsigma(t),p_*(t),0)\bfe+o(1)
\end{equation}
It holds true for all values of $[0,T]$.
\end{thm}

\begin{proof}
\begin{lem}[Step 1. Error between approximate and exact solutions]\label{lem:step-single-layer-1}
On the fixed background, the residual bound \eqref{eq:layerres} and Lemma~\ref{lem:comparison} give an exact solution and an error estimate on the whole time window.
\end{lem}
\begin{derivation}
\[
\begin{gathered}
 r=\mu^2,\qquad B_{\inm}\in\Hs,\qquad
 B_{\ap}\in W^{1,1}_tH^5\cap L^1_tH^6,\quad
 \cF(B_{\ap})=(0,R_z),\\
 \inf_{t,x}c(B_{\ap})>0,\qquad
 \int_0^T M_{B_{\ap}}(t)\dd t\le C
       \quad\text{By \eqref{eq:layergrad}},\\
 D_*=\|B_{\inm}-B_{\ap}(0)\|_{H^5_r}
          +\|R_z\|_{L_t^1H^5_r}=o(r^{5/2})
       \quad\text{By \eqref{eq:layerres}},\\
 \xRightarrow{\text{Lemma~\ref{lem:comparison}}}\
 \left\{\begin{gathered}
 \exists!\,B_\mu\in C([0,T];\Hs),\qquad \cF(B_\mu)=0,\quad B_\mu(0)=B_{\inm},\\
 \|B_\mu-B_{\ap}\|_{C_tL^\infty}=o(1),\qquad
 \eqref{eq:trueerror}
 \end{gathered}\right. .
\end{gathered}
\]
The range of tight positive densities that yield exact solutions is determined by comparing the candidate tight positive domains with their supremums.
\[
 \begin{gathered}
 u_{\inm}-u(0)=-\nabla\Psi,\qquad
 \curl u_{\inm}=0,\qquad
 B_{\inm}\ \text{axisymmetric}
 \\[.25ex] \xRightarrow{\text{Lemma~\ref{lem:propagation}}}\quad
 B_\mu\ \text{irrotational and axisymmetric}.
\end{gathered}
\]
\end{derivation}

\begin{lem}[Step 2. Pointwise leading term of the exact state]\label{lem:step-single-layer-2}
In the previous optical chart, the increment of the exact solution has the pointwise expansion \eqref{eq:trueasymptotic}.
\end{lem}
\begin{derivation}
Remember $L_j=\mu^2\partial_{x_j}$, $F_\mu=A_\mu(\nabla\ph,\kappa)$. By \eqref{eq:fastcoordinates},
\[
 \begin{aligned}
 L_j(F_\mu v)
 &=F_\mu(\partial_{x_j}\ph)\partial_p v
   +\tfrac{\mu}{\sqrt K}F_\mu
                        \sum_i(\partial_{x_j}\zeta_i)\partial_{Y_i}v
   +(L_j F_\mu)v,\\
 L_j F_\mu
 &=\mu^2\theta_\mu\,\partial_{x_j}\bigl[\cG\chi(\nabla\ph,\kappa)\bigr]
       +\mu\vartheta'(\mu p)\cG\chi(\nabla\ph,\kappa)\partial_{x_j}\ph .
 \end{aligned}
\]
Differentiating the coefficients to any fixed order in the fast variables preserves the displayed power of $\mu$. Applying $L_j$ again, the derivative falling on an existing $\partial_{x_i}\ph$ produces $\mu^2\partial_{x_j}\partial_{x_i}\ph$. By induction, a term has weight one only if the derivative selects the leading profile derivative $\partial_p$ at every step. Every other term has at least one factor $\mu$, and uses profile norms of order at most $j+m$. The error $O(\mu^3)$ in \eqref{eq:layerleading} remains $O(\mu)$ after $\mu^{-2}L^{j}$, because $L$ is a first-order fast differential operator with bounded coefficients. Therefore

\[
 \begin{aligned}
 \mu^{2j-2}\nabla^j(B_{\ap}-B)
 &=-A_\mu(\nabla\ph,\kappa)\otimes(\nabla\ph)^{\otimes j}
                       \partial_p^jv+O(\mu)
 \end{aligned}
\]
In each rapid variable $C_tH^m$. Here $j=0$ the time-space volume is scaled to 1. The fast variable Sobolev is embedded to give an accurate estimate of the boundary across space. It was founded by \eqref{eq:trueerror}, $\mu^{2j-2}\|\nabla^j E_\mu\|_\infty=o(1)$ and $j\leq3$. For that reason \eqref{eq:trueasymptotic}.
\end{derivation}

\begin{lem}[Step 3. Strong second-derivative asymptotics and the global weak limit]\label{lem:step-single-layer-3}
The Hessian increment converges strongly in the rescaled optical labels as in \eqref{eq:layerL2}, giving the squared integral \eqref{eq:layerhessian}. In physical coordinates the exact Hessian increment converges weakly to zero.
\end{lem}
\begin{derivation}
According to \eqref{eq:fastcoordinates} and $\cT_\mu$, the constraints on the coordinate image are related to an isometric transformation. According to \eqref{eq:trueerror},
\[
 \|\mu^{2j-4}\nabla^j E_\mu\|_2=o(\mu),
 \qquad j=0,1,2.
\]
Outside of the coordinate image: $\Delta_\mu=E_\mu$. For candidate increments, the value on the left side of \eqref{eq:layerL2} is equal to the expansion obtained in the second step multiplied by $\sqrt{K\cD}$. On any fixed set of variables, a sufficiently small $\mu$ ensures that both limits are equal, and the fixed coefficients tend towards the central value. These coefficients are bounded over the entire set. The time-domain image of $\partial_p^jv$ is confined within $L^2$, so its tail values are uniformly small. Therefore, the product converges uniformly in $L^2$.

At the center: $\nabla\ph=ke_1$, $\cD=J^2/k$, $G=\sqrt{\cW_0}/J$. The coefficients at the center, as well as the magnitudes of the lower-order quantities, are as follows:
\[
 \begin{aligned}
 G\sqrt{K\cD}\,k^{j+1}
   &=\frac{\sqrt{\cW_0}}{J}\sqrt{\frac{KJ^2}{k}}\,k^{j+1}
     =\sqrt{K\cW_0}\,k^{j+1/2},\\
 \|\nabla^j\Delta_\mu\|_{C_tL^2}
   &\le \mu^{4-2j}\bigl(\|\cT_\mu(\mu^{2j-4}\nabla^j\Delta_\mu)\|_{C_tL^2}
                   +o(1)\bigr)=O(\mu^{4-2j}),\quad 0\le j\le 2 .
 \end{aligned}
\]
The first formula gives a coefficient of \eqref{eq:layerL2} and the second formula contains errors other than coordinate images. For fixed $\mu$, drag-back mapping sends the continuous $L^2$ time path to the continuous $L^2$ time path. To see this, use time division and space density to approximate the original path consistent with multiplication of a finite-space smoothness function by continuous time coefficients. These functions are given continuity by the coordinate smoothness and control over a boundary-weighted region. In this way, the boundary of the distance limits will transmit continuity to the limit. So the strong contraction did happen in $C_tL^2$. The square of the distance from $j=2$ to the velocity and measurement portion respectively is obtained \eqref{eq:layerhessian}.

Let $S_\mu(t)=\supp(B_{\rm ap}-B)(t)$ be defined. It is determined by the vertical cut-off conditions, the horizontal tag sets, and the consistency boundary defined by $\cD$.
\[
 S_\mu(t)\subset\{|\ph|\le C\mu\},\qquad \sup_t|S_\mu(t)|\lesssim\mu.
\]
For the given compact test family $\mathcal K\subset L^2$, the absolute continuity of integrals over finite networks can be utilized. Additionally, using the network diameter control term in $L^2$, we obtain $\sup_{h\in\mathcal K,t}\|h\mathbf1_{S_\mu(t)}\|_2=o(1)$. Due to $\sup_t\|\nabla^2(B_{\rm ap}-B)\|_2=O(1)$,
\[
 \sup_{h\in\mathcal K,t}|\langle h,\nabla^2\Delta_\mu\rangle|
 \le O(1)\sup_{h\in\mathcal K,t}\|h\mathbf1_{S_\mu(t)}\|_2
        +o(\mu)\sup_{h\in\mathcal K}\|h\|_2=o(1).
\]
\end{derivation}

\begin{lem}[Step 4. The leading gradient supremum]\label{lem:step-single-layer-4}
The spatial gradient supremum is determined by the leading tensor in \eqref{eq:trueasymptotic} on a fixed box in the fast variables. The tail outside the box tends to zero uniformly as the box expands.
\end{lem}
\begin{derivation}
Due to the inverse Fourier transform, the density of $C_c^\infty$, and the continuity of continuous-time images,
\[
 H^2\hookrightarrow C_0(\R^3),\qquad
 \lim_{R\to\infty}\sup_{t,\,|p|+|Y|>R}|\partial_pv(\varsigma(t),p,Y)|=0 .
\]
Bring the main term of $j=1$ in \eqref{eq:trueasymptotic} back into the fast variable, and denote its coefficient as $M_\mu$. Due to the boundedness and uniform convergence on compact sets,
\[
 M_\mu\,\partial_pv
  \xrightarrow{C_tL^\infty_{p,Y}}
  -k^2G(e_1,1)\otimes e_1\,\partial_pv .
\]
By taking the upper bound and using $|(e_1,1)\otimes e_1|_{\rm F}=\sqrt2$, we obtain \eqref{eq:layergradnorm}.
\end{derivation}

\begin{lem}[Step 5. The axial increment on the new flow]\label{lem:step-single-layer-5}
The longitudinal label of the new center ray in the previous chart converges to the solution of \eqref{eq:pstar}. The increments of the exact axial traces satisfy \eqref{eq:layeraxis}.
\end{lem}
\begin{derivation}
Axisymmetry and the proposition ~\ref{prop:axis} are given in $x_{+,\mu}'=u_{\mu,1}+c_\mu$. When $\mu$ is fixed, the axial velocity is bounded and finite, as indicated in $k_\mu(t)=\exp(-\int_0^t g_\mu)>0$. Therefore, a central trajectory exists in $[0,T]$. Based on the zero-order formula from \eqref{eq:trueasymptotic} and the Lipschitz bounds of the previous flow, it can be concluded that
\[
 \begin{aligned}
 \|(u_{\mu,1}+c_\mu)-(u_1+c)\|_\infty&\lesssim\mu^2,\\
 |(x_{+,\mu}-x_+)'|&\le C\mu^2+C|x_{+,\mu}-x_+|
 \quad\xRightarrow{\ x_{+,\mu}(0)=x_+(0)\ }\quad
 \sup_t|x_{+,\mu}-x_+|\lesssim\mu^2 .
 \end{aligned}
\]
The old coordinates involve a fixed spatio-temporal neighborhood around the central curve. The invariance of rotation, along with the uniqueness of the inverse mapping, are essential for determining this neighborhood.
\[
 X^{-1}(t,x_{+,\mu}e_1)=(\mu^2p_\mu,0,0),\qquad
 |\mu^2p_\mu|\lesssim|x_{+,\mu}-x_+| .
\]

On the axis, $\nabla\ph=\kappa e_1$. Equation~\eqref{eq:phase} gives the eikonal equation for the previous phase, and \eqref{eq:ham} gives the new center speed $x_{+,\mu}'=u_{\mu,1}+c_\mu$. Apply the chain rule to $p_\mu(t)=\mu^{-2}\ph(t,x_{+,\mu}e_1)$ and substitute these two equations.
\[
 \begin{aligned}
 p_\mu'
 &=\mu^{-2}\bigl(\ph_t+\partial_1\ph\,x_{+,\mu}'\bigr)\\
 &=\mu^{-2}\kappa[(u_{\mu,1}+c_\mu)-(u_1+c)]\\
 &=\mu^{-2}\kappa[(u_{\mu,1}-u_1)+\alpha(z_\mu-z)]\\
 &=-\beta\kappa^2 A_\mu v(\varsigma(t),p_\mu,0)+o(1).
 \end{aligned}
\]
Evaluate all physical quantities at the new center. By the $j=0$ estimate in \eqref{eq:trueasymptotic}, the two state increments have the same leading term $-\mu^2 A_\mu\kappa v$, which gives the combined coefficient $1+\alpha=\beta$. Since $p_\mu$ stays bounded, $\kappa^2 A_\mu$ tends uniformly to $k^2G$. The limiting right-hand side $-qv(\varsigma(t),p,0)$ is uniformly Lipschitz in $p$. Set $F(t,p)=-q(t)v(\varsigma(t),p,0)$, $L=\sup_{t,p}|\partial_p F(t,p)|$, and $r_\mu(t)=p_\mu'(t)-F(t,p_\mu(t))$. Thus $\|r_\mu\|_\infty=o(1)$. Both initial labels are zero, giving
\[
 \begin{aligned}
 |p_\mu(t)-p_*(t)|
  &\le t\|r_\mu\|_\infty+L\int_0^t|p_\mu(s)-p_*(s)|\dd s,\\
 \|p_\mu-p_*\|_\infty&\le Te^{LT}\|r_\mu\|_\infty,\\
 \|p_\mu'-p_*'\|_\infty
  &\le (1+LTe^{LT})\|r_\mu\|_\infty=o(1).
 \end{aligned}
\]

Finally, the differences between the values of the background at the new and old centers of gravity, and their first-order derivatives, are all equal to $O(\mu^2)$. The zero-order increments of the new solution tend to zero. According to the first-order formula in \eqref{eq:trueasymptotic}, there are only two longitudinal gradients at the new centers of gravity that have non-zero coefficients, and both of them equal $-k^2Gv_p(\varsigma(t),p_*,0)$. This leads to the result \eqref{eq:layeraxis}.
\end{derivation}

\end{proof}

\begin{lem}[A backward ray crossing a thin layer]\label{lem:crossing}
Under the conditions of Theorem ~\ref{thm:layer}, negative signs are used to indicate the central rays that originate from the same position and vector. When $\mu\to0$ is satisfied
\[
 \begin{aligned}
 \|x_{+,\mu}-x_+\|_{C^1}
 +\|x_{-,\mu}-x_-\|_{C^1}
 +\|k^-_\mu-k^-\|_{C^0}
 +\|J^-_\mu-J^-\|_{C^1}\longrightarrow0 .
 \end{aligned}
\]
It is not required that the value of $J^-$ for the old backward rays be positive. If $J^-$ is positive throughout the entire interval, then a sufficiently small value of $\mu$ can ensure that the new backward rays also maintain smooth coordinates throughout the entire interval.
\end{lem}

\begin{proof}
Based on the zero-order expansion and the Lipschitz bounds of the old velocity field, this holds for both axial trajectories with positive and negative signs.
\[
 \|x_{\pm,\mu}-x_\pm\|_{C^1}=O(\mu^2).
\]
To control the gradients in the opposite direction, it is necessary to first determine the separation between the two old central positions. Let $D_0(t)=x_+(t)-x_-(t)$ represent this separation. By integrating the velocity field along the axis, we obtain a bounded continuous function $b_0(t)$, which satisfies
\[
 D_0'=b_0(t)D_0+c(t,x_+e_1)+c(t,x_-e_1),\qquad D_0(0)=0 .
\]
Result in $c_*^{\rm old}=\inf_{t,x}c(t,x)>0$. The integral factor is provided above.
\[
 \begin{aligned}
 D_0(t)
 &=\int_0^t e^{\int_s^t b_0(\theta)\dd\theta}
         [c(s,x_+(s)e_1)+c(s,x_-(s)e_1)]\dd s\\
 &\ge 2c_*^{\rm old} e^{-T\|b_0\|_\infty}t=:c_2t .
 \end{aligned}
\]

An axial point in the forward chart has zero transverse label and covector $\kappa e_1$, since the forward flow preserves positive axial covectors on the axis. Applying \eqref{eq:trueasymptotic} at such a point gives the gradient increment
\begin{equation}\label{eq:crossgradient}
 \nabla\Delta_\mu
 =-A_\mu\kappa^2v_p(\varsigma(t),\ph/\mu^2,0)
        (e_1,1)\otimes e_1+o(1).
\end{equation}
The leading term is uniformly bounded and vanishes outside the optical chart. Within the chart it can be nonzero only where $|\ph|\leq C\mu$. Smoothness of the position map places that part of the axis within $C\mu$ of $x_+(t)e_1$. If the new backward center ray enters this strip, the separation $D_0(t)\geq c_2t$ of the previous centers and the $O(\mu^2)$ error in the backward ray imply $t\leq C'\mu$. See Figure~\ref{fig:proof-crossing}.

\begin{figure}[!htbp]
\centering
\begin{adjustbox}{max width=\linewidth}
\begin{tikzpicture}[x=1cm,y=1cm,font=\small,text=acInk,
 arr/.style={-{Stealth[length=1.9mm]},line width=.7pt}]
 \path[fill=acFocus!11] (3.95,.44) rectangle (5.36,3.67);
 \path[fill=acGold!16] (.64,.44) rectangle (3.95,1.32);
 \draw[acFocus!70,dashed] (3.95,.44)--(3.95,3.67) (5.36,.44)--(5.36,3.67);
 \draw[acInk!55,dashed] (4.66,.44)--(4.66,3.67);
 \draw[acInk,arr] (.63,.44)--(6.80,.44) node[below left,inner sep=2pt] {$x_1-x_+(t)$};
 \draw[acInk,arr] (.63,.44)--(.63,3.78) node[above] {$t$};
 \node[below] at (4.66,.44) {$0$};
 \draw[acGold,densely dashed] (.63,1.32)--(5.66,1.32);
 \node[left,text=acGold,font=\footnotesize] at (.63,1.32) {$C'\mu$};
 \draw[draw=acCtrl,line width=1.15pt]
       (4.66,.44) .. controls (4.18,.92) and (2.64,2.13) .. (1.85,3.62);
 \draw[draw=acCtrl,dashed,line width=.56pt]
       (4.66,.44) .. controls (4.25,.95) and (2.78,2.13) .. (2.02,3.62);
 \node[text=acCtrl,anchor=west] at (.79,2.92) {$x_{-,\mu}-x_+$};
 \draw[acCtrl,arr] (1.94,2.65)--(2.48,2.56);
 \node[text=acFocus,align=center,font=\footnotesize] at (4.66,3.88)
      {Support strip};
 \node[text=acCtrl,font=\footnotesize] at (2.20,.82)
      {$0\le t\le C'\mu$};
 \draw[acInk!16] (7.03,.16)--(7.03,3.76);
 \node[anchor=west,text=acCtrl,font=\small\bfseries] at (7.34,3.48) {Amplitude times residence time};
 \node[anchor=west] at (7.34,2.88)
      {$c_2t\le |x_{-,\mu}-x_+|+O(\mu^2)$};
 \node[anchor=west] at (7.34,2.34)
      {$|x_{-,\mu}-x_+|\lesssim\mu\ \Rightarrow\ t\le C'\mu$};
 \draw[acInk!20] (7.34,1.93)--(13.53,1.93);
 \node[anchor=west,text=acCtrl,font=\small\bfseries] at (7.34,1.57) {Backward shear cancellation};
 \node[anchor=west] at (7.34,1.03)
      {$\Delta A-\Delta D=o(1)$};
 \node[anchor=west] at (7.34,.51)
      {$\ell^-=\beta(A-D)/2+\alpha b$};
\end{tikzpicture}
\end{adjustbox}
\caption{A spacetime section for Lemma ~\ref{lem:crossing}. The horizontal coordinate is measured relative to the previous forward center. The red strip contains the support of the leading gradient term in \eqref{eq:crossgradient}. Solid and dashed green lines denote the new and previous backward rays, with the separation $O(\mu^2)$ exaggerated. The crossing time gives a small $L_t^1$ norm for the full axial trace. Cancellation in $A-D$ gives uniform convergence of $\ell^-$. The horizontal dashed line marks the upper bound on the residence time.}
\label{fig:proof-crossing}
\end{figure}
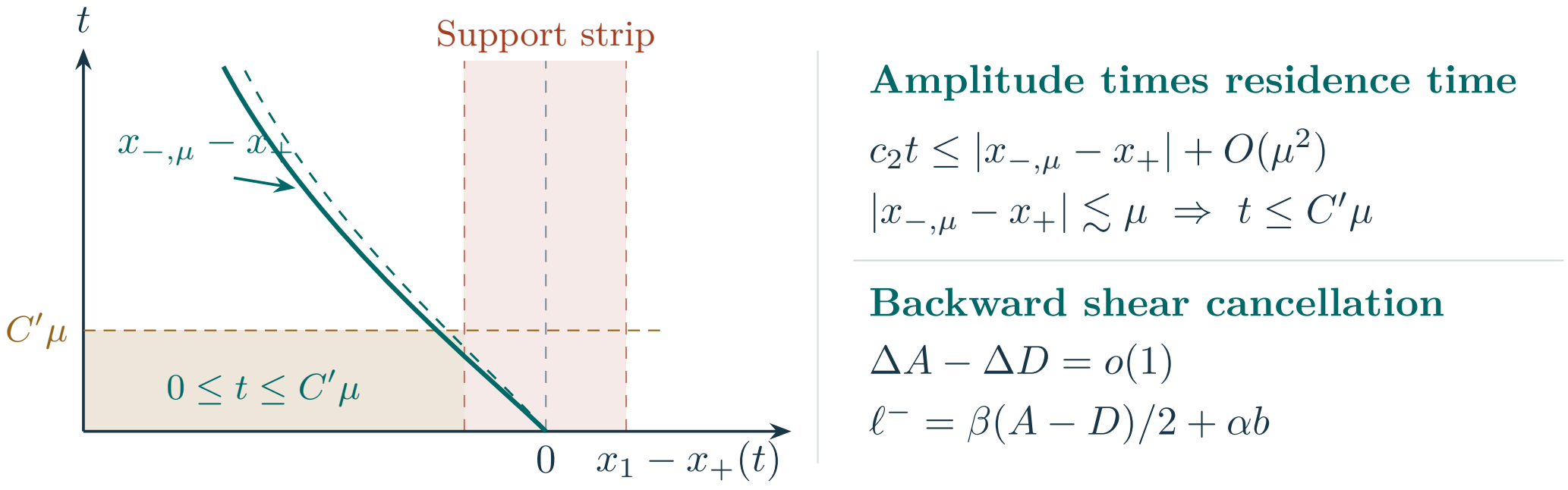

The old and new backward ray traces are denoted as $\cX_\mu^-$ and $\cX^-$, respectively. The error caused by moving the old trace back to its original position is recorded in $r_\mu$.
\[
 \begin{gathered}
 |\cX_\mu^-(t)-\cX^-(t)|
 \le C\mathbf1_{\{0\le t\le C'\mu\}}+r_\mu,\qquad r_\mu\to0,\\
 \|\cX_\mu^--\cX^-\|_{L^1_t}\le CC'\mu+Tr_\mu\longrightarrow0 .
 \end{gathered}
\]
Among them, the zero-order quantities and the lateral gradients converge uniformly as $b$. More importantly, the two longitudinal gradient terms in \eqref{eq:crossgradient} are identical. Therefore, the difference in $A-D$ converges to zero. For the reflected system, $\ell^-=\beta(A-D)/2+\alpha b$. Thus, $\ell^-_\mu-\ell^-$ approaches zero within the upper bound, and the initial mismatch between $Z^-$ also approaches zero.

The remaining coefficients of the reflection system \eqref{eq:axis} are polynomials with bounded inputs. Their differences tend to zero in $L^1_t$. Based on the integral equations of linear systems and Gronwall's inequalities, a uniformly convergent solution can be obtained in $(k^-_\mu,J^-_\mu,Z^-_\mu)$. Furthermore,
\[
 (J^-_\mu)'=(b_\mu+\ell^-_\mu)J^-_\mu+Z^-_\mu
\]
The value $C^1$ is obtained through the convergence of $J^-_\mu$. If $J^-$ has a positive lower bound, then the new value $J^-_\mu$ also has a positive lower bound. Finally, using the theorem ~\ref{cor:negative}, we can determine the coordinates of the backward rays.
\end{proof}

\section{Finitely Many Common Thin Layers}\label{sec:layers}

We add the same initial increment on both backgrounds at every step. Theorem~\ref{thm:layer} and Lemma~\ref{lem:crossing} give the forward and backward estimates for one insertion. Proposition~\ref{prop:path} controls the error in following the ideal strength path over finitely many steps. Proposition~\ref{prop:layers} gives the accumulated axial traces \eqref{eq:layersaxis} and the squared $H^2$ budget \eqref{eq:layersnorms}. Lemma~\ref{lem:beta-increment} extracts the sign of the leading compression increment. Section~\ref{sec:mainproof} fixes the two resulting backgrounds before using the final-packet estimates from Section~\ref{sec:amplification}.

\subsection{Choice of scales}

Use $i=f,g$ to mark two layers. Layer number $j$ indicates a new initial configuration for each layer. All layers evolve from $t=0$.
\begin{equation}\label{eq:three-scale-order}
 (\eta,L,T,M)
 \ \longrightarrow\ \left(n,K=\sqrt n,\delta=M/n\right)
 \ \longrightarrow\
 \bigl((B_{i,j},\chi_j)\longmapsto\mu_j\longmapsto B_{i,j+1}\bigr)_{j<n}
 \ \longrightarrow\ (\cA_0,\lambda).
\end{equation}
In the fast coordinates $(p,Y)=(a_1/\mu_j^2,a_\perp/(\mu_j\sqrt K))$, use unit longitudinal and transverse radii.
The core of layer $j$ is
\begin{equation}\label{eq:layercore}
 C_j=\{|a_1|\le\mu_j^2,\ |a_\perp|\le\mu_j\sqrt K\},\qquad
 b=da\ \Longrightarrow\ b\in dC_j\quad(a\in C_j).
\end{equation}
The total intensity at step $j$ is $\sigma_j=j\delta$; details regarding the truncation of the tight branches in the actual section can be found in \eqref{eq:commonlayer}.

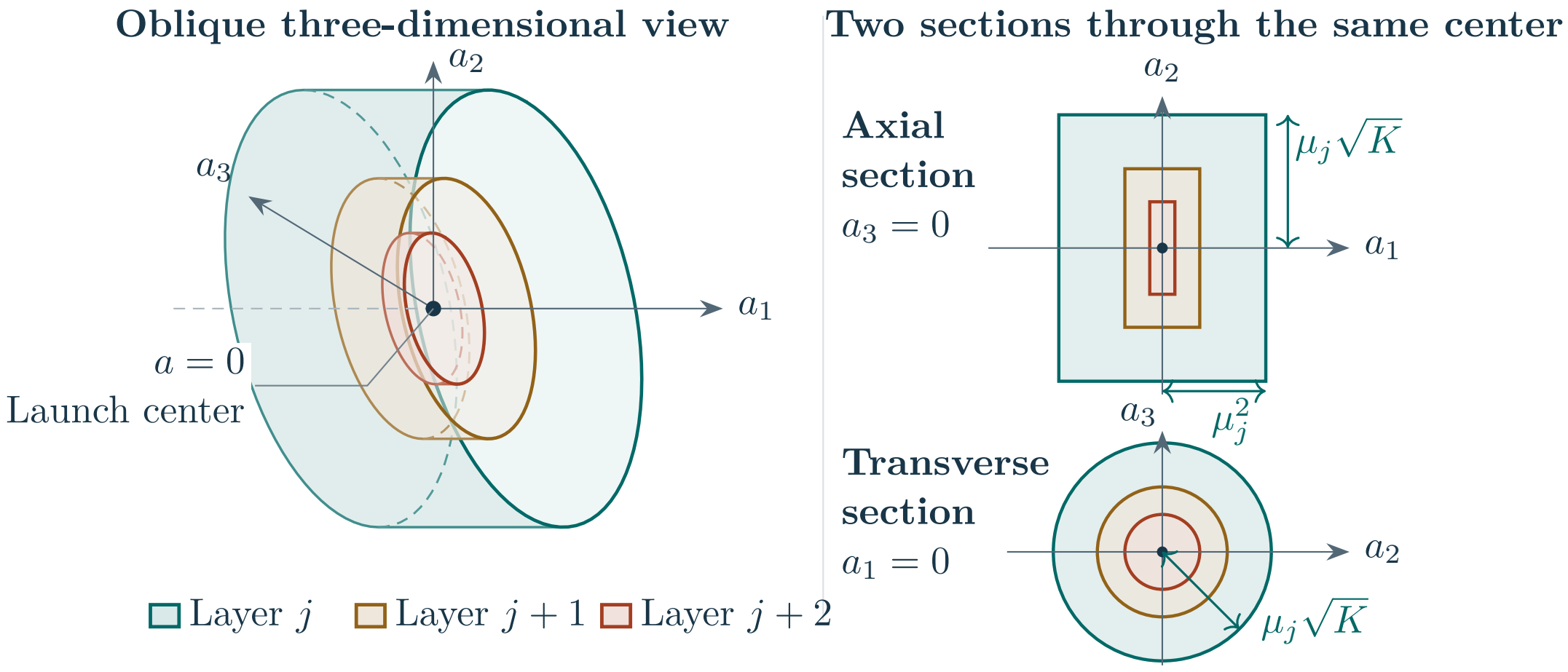
\begin{figure}[!htbp]
\centering
\begin{adjustbox}{max width=\linewidth}
\begin{tikzpicture}[x=1cm,y=1cm,text=acInk,font=\small,
  spatial axis/.style={draw=acInk!75,thin,-{Stealth[length=2.1mm]}},
  spatial center/.style={draw=acInk!37,thin,densely dashed},
  spatial measure/.style={<->,line width=.6pt}]
  \node[font=\small\bfseries] at (3.10,6.04) {Oblique three-dimensional view};
  \node[font=\small\bfseries] at (10.11,6.04) {Two sections through the same center};
  \draw[acInk!15,thin] (6.74,.65)--(6.74,6.14);
  \begin{scope}[shift={(3.2,3.48)}]
    \foreach \h/\r/\clr in {.84/1.88/acCtrl,.30/1.12/acGold,.10/.65/acFocus}{
      \path[draw=\clr!75,fill=\clr!16,fill opacity=.73,line width=.65pt]
        plot[domain=18.78:198.78,samples=45]
          ({-\h-.56*\r*sin(\x)},{\r*(cos(\x)+.34*sin(\x))})
        -- plot[domain=198.78:18.78,samples=45]
          ({\h-.56*\r*sin(\x)},{\r*(cos(\x)+.34*sin(\x))}) -- cycle;
      \draw[\clr!68,densely dashed,line width=.55pt]
        plot[domain=-161.22:18.78,samples=45]
          ({-\h-.56*\r*sin(\x)},{\r*(cos(\x)+.34*sin(\x))});
      \path[draw=\clr,fill=\clr!12,fill opacity=.50,line width=.86pt]
        plot[domain=0:360,samples=85]
          ({\h-.56*\r*sin(\x)},{\r*(cos(\x)+.34*sin(\x))}) -- cycle;
    }
    \draw[spatial center] (-2.36,0)--(0,0);
    \draw[spatial axis] (0,0)--(2.63,0) node[right] {$a_1$};
    \draw[spatial axis] (0,0)--(0,2.25) node[right] {$a_2$};
    \draw[spatial axis] (0,0)--(-1.68,1.02) node[above left] {$a_3$};
    \fill[acInk] (0,0) circle[radius=2pt];
    \draw[acInk!61,thin] (0,0)--(-.60,-.70)--(-1.62,-.70);
    \node[anchor=east,align=right,fill=white,inner sep=1.5pt] at (-1.65,-.70)
        {$a=0$ \\ Launch center};
  \end{scope}
  \begin{scope}[shift={(9.82,4.03)}]
    \node[anchor=west,align=left,font=\small\bfseries] at (-3.05,.65) {Axial\\ section\\ $a_3=0$};
    \foreach \h/\r/\clr in {.94/1.21/acCtrl,.34/.72/acGold,.114/.42/acFocus}{
      \path[draw=\clr,fill=\clr!15,fill opacity=.73,line width=.83pt]
         (-\h,-\r) rectangle (\h,\r);
    }
    \draw[spatial axis] (-1.58,0)--(1.70,0) node[right] {$a_1$};
    \draw[spatial axis] (0,-1.33)--(0,1.38) node[above] {$a_2$};
    \fill[acInk] (0,0) circle[radius=1.4pt];
    \draw[spatial measure,acCtrl] (0,-1.30)--(.94,-1.30)
         node[below,pos=.67,inner sep=1.5pt] {$\mu_j^2$};
    \draw[spatial measure,acCtrl] (1.14,0)--(1.14,1.21)
         node[above right,pos=.58,inner sep=1.5pt] {$\mu_j\sqrt K$};
  \end{scope}
  \begin{scope}[shift={(9.82,1.27)}]
    \node[anchor=west,align=left,text width=2.25cm,font=\small\bfseries] at (-3.05,.35) {Transverse\\section\\$a_1=0$};
    \foreach \r/\clr in {.99/acCtrl,.59/acGold,.34/acFocus}{
      \path[draw=\clr,fill=\clr!15,fill opacity=.73,line width=.83pt]
          (0,0) circle[radius=\r];
    }
    \draw[spatial axis] (-1.41,0)--(1.70,0) node[right] {$a_2$};
    \draw[spatial axis] (0,-1.03)--(0,1.10) node[above left,inner sep=1pt] {$a_3$};
    \fill[acInk] (0,0) circle[radius=1.4pt];
    \draw[spatial measure,acCtrl] (0,0)--(.70,-.70);
    \node[acCtrl,right] at (.76,-.62) {$\mu_j\sqrt K$};
  \end{scope}
  \foreach \xx/\clr/\nm in {.94/acCtrl/j,2.81/acGold/j+1,5.04/acFocus/j+2}{
    \draw[\clr,line width=.9pt,fill=\clr!15] (\xx-.31,.59) rectangle (\xx-.05,.79);
    \node[right,inner sep=1pt] at (\xx,.69) {Layer $\nm$};
  }
\end{tikzpicture}
\end{adjustbox}
\caption{Cores of the multiscale packets at the common launch time. The three thin cylinders are coaxial and concentric. The two orthogonal sections show the axial thickness and the transverse radius. The axial thicknesses are exaggerated to distinguish the layers.}
\label{fig:intro-3d-layers}
\label{fig:multiscale-initial}
\end{figure}

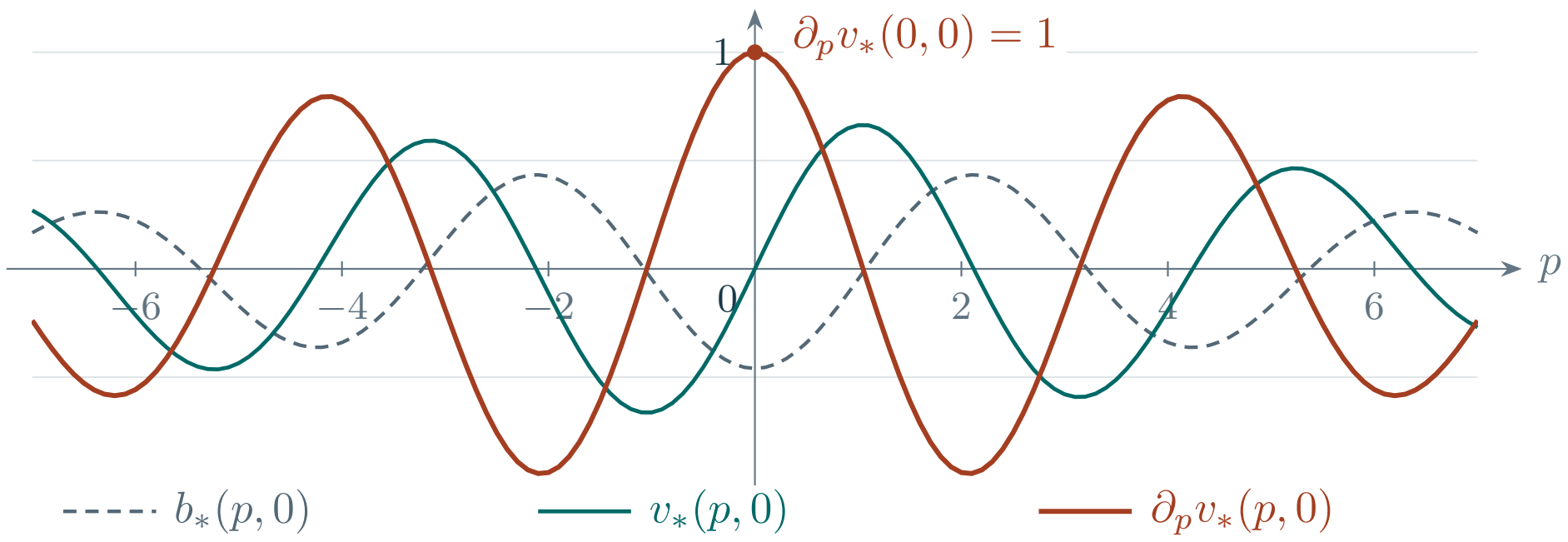
\begin{figure}[!htbp]
\centering
\begin{adjustbox}{max width=\linewidth}
\begin{tikzpicture}[x=.82cm,y=1.72cm,font=\small,text=acInk]
 \draw[acInk!13] (-7,-.5) -- (7,-.5) (-7,.5) -- (7,.5)
     (-7,1) -- (7,1);
 \draw[-{Stealth},acInk!68] (-7.25,0) -- (7.43,0) node[right] {$p$};
 \draw[-{Stealth},acInk!68] (0,-1) -- (0,1.2);
 \foreach \x in {-6,-4,-2,2,4,6}
   \draw[acInk!70] (\x,.035) -- (\x,-.035) node[below,font=\footnotesize] {$\x$};
 \node[below left,font=\footnotesize] at (0,0) {$0$};
 \node[left,font=\footnotesize] at (-.05,1) {$1$};
 \begin{scope}
   \clip (-7,-1.05) rectangle (7,1.21);
  \draw[acInk!75,densely dashed,line width=.8pt] plot coordinates {
    (-7.00,0.16665) (-6.90,0.19235) (-6.80,0.21497) (-6.70,0.23385) (-6.60,0.24840) (-6.50,0.25810) (-6.40,0.26253)
    (-6.30,0.26138) (-6.20,0.25445) (-6.10,0.24167) (-6.00,0.22312) (-5.90,0.19900) (-5.80,0.16967) (-5.70,0.13560)
    (-5.60,0.09741) (-5.50,0.05583) (-5.40,0.01169) (-5.30,-0.03409) (-5.20,-0.08053) (-5.10,-0.12659) (-5.00,-0.17121)
    (-4.90,-0.21336) (-4.80,-0.25200) (-4.70,-0.28615) (-4.60,-0.31495) (-4.50,-0.33758) (-4.40,-0.35338) (-4.30,-0.36182)
    (-4.20,-0.36255) (-4.10,-0.35535) (-4.00,-0.34021) (-3.90,-0.31730) (-3.80,-0.28695) (-3.70,-0.24970) (-3.60,-0.20625)
    (-3.50,-0.15744) (-3.40,-0.10427) (-3.30,-0.04786) (-3.20,0.01060) (-3.10,0.06982) (-3.00,0.12848) (-2.90,0.18527)
    (-2.80,0.23889) (-2.70,0.28807) (-2.60,0.33167) (-2.50,0.36862) (-2.40,0.39801) (-2.30,0.41908) (-2.20,0.43126)
    (-2.10,0.43418) (-2.00,0.42766) (-1.90,0.41176) (-1.80,0.38672) (-1.70,0.35302) (-1.60,0.31134) (-1.50,0.26254)
    (-1.40,0.20764) (-1.30,0.14783) (-1.20,0.08441) (-1.10,0.01875) (-1.00,-0.04768) (-0.90,-0.11341) (-0.80,-0.17698)
    (-0.70,-0.23696) (-0.60,-0.29200) (-0.50,-0.34087) (-0.40,-0.38245) (-0.30,-0.41582) (-0.20,-0.44021) (-0.10,-0.45507)
    (0.00,-0.46006) (0.10,-0.45507) (0.20,-0.44021) (0.30,-0.41582) (0.40,-0.38245) (0.50,-0.34087) (0.60,-0.29200)
    (0.70,-0.23696) (0.80,-0.17698) (0.90,-0.11341) (1.00,-0.04768) (1.10,0.01875) (1.20,0.08441) (1.30,0.14783)
    (1.40,0.20764) (1.50,0.26254) (1.60,0.31134) (1.70,0.35302) (1.80,0.38672) (1.90,0.41176) (2.00,0.42766)
    (2.10,0.43418) (2.20,0.43126) (2.30,0.41908) (2.40,0.39801) (2.50,0.36862) (2.60,0.33167) (2.70,0.28807)
    (2.80,0.23889) (2.90,0.18527) (3.00,0.12848) (3.10,0.06982) (3.20,0.01060) (3.30,-0.04786) (3.40,-0.10427)
    (3.50,-0.15744) (3.60,-0.20625) (3.70,-0.24970) (3.80,-0.28695) (3.90,-0.31730) (4.00,-0.34021) (4.10,-0.35535)
    (4.20,-0.36255) (4.30,-0.36182) (4.40,-0.35338) (4.50,-0.33758) (4.60,-0.31495) (4.70,-0.28615) (4.80,-0.25200)
    (4.90,-0.21336) (5.00,-0.17121) (5.10,-0.12659) (5.20,-0.08053) (5.30,-0.03409) (5.40,0.01169) (5.50,0.05583)
    (5.60,0.09741) (5.70,0.13560) (5.80,0.16967) (5.90,0.19900) (6.00,0.22312) (6.10,0.24167) (6.20,0.25445)
    (6.30,0.26138) (6.40,0.26253) (6.50,0.25810) (6.60,0.24840) (6.70,0.23385) (6.80,0.21497) (6.90,0.19235)
    (7.00,0.16665)};
  \draw[acCtrl,line width=.9pt] plot coordinates {
    (-7.00,0.27008) (-6.90,0.24271) (-6.80,0.20854) (-6.70,0.16809) (-6.60,0.12205) (-6.50,0.07129) (-6.40,0.01683)
    (-6.30,-0.04020) (-6.20,-0.09855) (-6.10,-0.15688) (-6.00,-0.21381) (-5.90,-0.26795) (-5.80,-0.31792) (-5.70,-0.36240)
    (-5.60,-0.40016) (-5.50,-0.43008) (-5.40,-0.45122) (-5.30,-0.46279) (-5.20,-0.46423) (-5.10,-0.45519) (-5.00,-0.43559)
    (-4.90,-0.40557) (-4.80,-0.36554) (-4.70,-0.31616) (-4.60,-0.25832) (-4.50,-0.19316) (-4.40,-0.12200) (-4.30,-0.04633)
    (-4.20,0.03218) (-4.10,0.11180) (-4.00,0.19070) (-3.90,0.26703) (-3.80,0.33899) (-3.70,0.40482) (-3.60,0.46287)
    (-3.50,0.51165) (-3.40,0.54986) (-3.30,0.57643) (-3.20,0.59053) (-3.10,0.59163) (-3.00,0.57948) (-2.90,0.55415)
    (-2.80,0.51602) (-2.70,0.46577) (-2.60,0.40437) (-2.50,0.33309) (-2.40,0.25342) (-2.30,0.16708) (-2.20,0.07597)
    (-2.10,-0.01789) (-2.00,-0.11237) (-1.90,-0.20533) (-1.80,-0.29462) (-1.70,-0.37816) (-1.60,-0.45401) (-1.50,-0.52035)
    (-1.40,-0.57561) (-1.30,-0.61844) (-1.20,-0.64777) (-1.10,-0.66286) (-1.00,-0.66327) (-0.90,-0.64892) (-0.80,-0.62006)
    (-0.70,-0.57728) (-0.60,-0.52152) (-0.50,-0.45399) (-0.40,-0.37619) (-0.30,-0.28987) (-0.20,-0.19698) (-0.10,-0.09962)
    (0.00,0.00000) (0.10,0.09962) (0.20,0.19698) (0.30,0.28987) (0.40,0.37619) (0.50,0.45399) (0.60,0.52152)
    (0.70,0.57728) (0.80,0.62006) (0.90,0.64892) (1.00,0.66327) (1.10,0.66286) (1.20,0.64777) (1.30,0.61844)
    (1.40,0.57561) (1.50,0.52035) (1.60,0.45401) (1.70,0.37816) (1.80,0.29462) (1.90,0.20533) (2.00,0.11237)
    (2.10,0.01789) (2.20,-0.07597) (2.30,-0.16708) (2.40,-0.25342) (2.50,-0.33309) (2.60,-0.40437) (2.70,-0.46577)
    (2.80,-0.51602) (2.90,-0.55415) (3.00,-0.57948) (3.10,-0.59163) (3.20,-0.59053) (3.30,-0.57643) (3.40,-0.54986)
    (3.50,-0.51165) (3.60,-0.46287) (3.70,-0.40482) (3.80,-0.33899) (3.90,-0.26703) (4.00,-0.19070) (4.10,-0.11180)
    (4.20,-0.03218) (4.30,0.04633) (4.40,0.12200) (4.50,0.19316) (4.60,0.25832) (4.70,0.31616) (4.80,0.36554)
    (4.90,0.40557) (5.00,0.43559) (5.10,0.45519) (5.20,0.46423) (5.30,0.46279) (5.40,0.45122) (5.50,0.43008)
    (5.60,0.40016) (5.70,0.36240) (5.80,0.31792) (5.90,0.26795) (6.00,0.21381) (6.10,0.15688) (6.20,0.09855)
    (6.30,0.04020) (6.40,-0.01683) (6.50,-0.07129) (6.60,-0.12205) (6.70,-0.16809) (6.80,-0.20854) (6.90,-0.24271)
    (7.00,-0.27008)};
  \draw[acFocus,line width=1.12pt] plot coordinates {
    (-7.00,-0.23847) (-6.90,-0.30843) (-6.80,-0.37413) (-6.70,-0.43374) (-6.60,-0.48554) (-6.50,-0.52793) (-6.40,-0.55950)
    (-6.30,-0.57905) (-6.20,-0.58563) (-6.10,-0.57861) (-6.00,-0.55766) (-5.90,-0.52281) (-5.80,-0.47440) (-5.70,-0.41316)
    (-5.60,-0.34015) (-5.50,-0.25675) (-5.40,-0.16466) (-5.30,-0.06581) (-5.20,0.03760) (-5.10,0.14322) (-5.00,0.24858)
    (-4.90,0.35114) (-4.80,0.44836) (-4.70,0.53778) (-4.60,0.61705) (-4.50,0.68402) (-4.40,0.73678) (-4.30,0.77374)
    (-4.20,0.79364) (-4.10,0.79562) (-4.00,0.77923) (-3.90,0.74447) (-3.80,0.69176) (-3.70,0.62200) (-3.60,0.53649)
    (-3.50,0.43696) (-3.40,0.32549) (-3.30,0.20450) (-3.20,0.07667) (-3.10,-0.05509) (-3.00,-0.18774) (-2.90,-0.31819)
    (-2.80,-0.44331) (-2.70,-0.56011) (-2.60,-0.66571) (-2.50,-0.75747) (-2.40,-0.83308) (-2.30,-0.89055) (-2.20,-0.92832)
    (-2.10,-0.94527) (-2.00,-0.94079) (-1.90,-0.91475) (-1.80,-0.86755) (-1.70,-0.80010) (-1.60,-0.71379) (-1.50,-0.61047)
    (-1.40,-0.49244) (-1.30,-0.36233) (-1.20,-0.22309) (-1.10,-0.07792) (-1.00,0.06985) (-0.90,0.21677) (-0.80,0.35943)
    (-0.70,0.49449) (-0.60,0.61878) (-0.50,0.72938) (-0.40,0.82367) (-0.30,0.89942) (-0.20,0.95485) (-0.10,0.98865)
    (0.00,1.00000) (0.10,0.98865) (0.20,0.95485) (0.30,0.89942) (0.40,0.82367) (0.50,0.72938) (0.60,0.61878)
    (0.70,0.49449) (0.80,0.35943) (0.90,0.21677) (1.00,0.06985) (1.10,-0.07792) (1.20,-0.22309) (1.30,-0.36233)
    (1.40,-0.49244) (1.50,-0.61047) (1.60,-0.71379) (1.70,-0.80010) (1.80,-0.86755) (1.90,-0.91475) (2.00,-0.94079)
    (2.10,-0.94527) (2.20,-0.92832) (2.30,-0.89055) (2.40,-0.83308) (2.50,-0.75747) (2.60,-0.66571) (2.70,-0.56011)
    (2.80,-0.44331) (2.90,-0.31819) (3.00,-0.18774) (3.10,-0.05509) (3.20,0.07667) (3.30,0.20450) (3.40,0.32549)
    (3.50,0.43696) (3.60,0.53649) (3.70,0.62200) (3.80,0.69176) (3.90,0.74447) (4.00,0.77923) (4.10,0.79562)
    (4.20,0.79364) (4.30,0.77374) (4.40,0.73678) (4.50,0.68402) (4.60,0.61705) (4.70,0.53778) (4.80,0.44836)
    (4.90,0.35114) (5.00,0.24858) (5.10,0.14322) (5.20,0.03760) (5.30,-0.06581) (5.40,-0.16466) (5.50,-0.25675)
    (5.60,-0.34015) (5.70,-0.41316) (5.80,-0.47440) (5.90,-0.52281) (6.00,-0.55766) (6.10,-0.57861) (6.20,-0.58563)
    (6.30,-0.57905) (6.40,-0.55950) (6.50,-0.52793) (6.60,-0.48554) (6.70,-0.43374) (6.80,-0.37413) (6.90,-0.30843)
    (7.00,-0.23847)};
 \end{scope}
 \fill[acFocus] (0,1) circle[radius=1.8pt];
 \node[text=acFocus,anchor=west,fill=white,rounded corners=2pt,inner sep=2pt]
      at (.27,1.07) {$\partial_pv_*(0,0)=1$};
 \draw[acInk!75,densely dashed,line width=.8pt] (-6.7,-1.12)--(-5.8,-1.12)
      node[right] {$b_*(p,0)$};
 \draw[acCtrl,line width=.9pt] (-2.1,-1.12)--(-1.2,-1.12)
      node[right] {$v_*(p,0)$};
 \draw[acFocus,line width=1.12pt] (2.75,-1.12)--(3.65,-1.12)
      node[right] {$\partial_pv_*(p,0)$};
\end{tikzpicture}
\end{adjustbox}
\caption{Three axial profiles $Y=0$ for a seed in \eqref{eq:seed}. Set $l(\theta)=C\exp\bigl(-[1-((\theta-1.5)/0.4)^2]^{-1}\bigr)$ on $|\theta-1.5|<0.4$ and extend it by zero, with $C$ chosen to normalize the integral to one. The curves are evaluated by numerical quadrature of the integral formula. The red dot marks the exact identity $\partial_pv_*(0,0)=1$.}
\label{fig:seed-curves}
\end{figure}

\subsection{The single-layer seed and its insertion}

\begin{figure}[!htbp]
\centering
\begin{adjustbox}{max width=\linewidth}
\begin{tikzpicture}[x=1cm,y=1cm,font=\small,text=acInk,
  card/.style={draw=acInk!42,rounded corners=4pt,fill=acPale,align=left,
               text width=5.86cm,inner sep=8pt,minimum height=1.58cm},
  arrow/.style={-{Stealth[length=2.4mm]},draw=acCtrl,line width=.9pt}]
  \node[card] (seed) at (3.43,4.56)
    {\textbf{1. \  Profile seed}\par
    $b_0=\delta b_*,\quad v_0=\partial_p b_0$\par
    $\partial_p v_0(0,0)=\delta$};
  \node[card] (init) at (10.23,4.56)
    {\textbf{2. \  Add the same increment}\par
    $\Psi_j=\mu_j^4\chi_j b_0,\quad Z_j^{\inm}=-\mu_j^2\chi_j v_0$\par
    $B_{i,j+1}(0)=B_{i,j}(0)+(-\nabla\Psi_j,Z_j^{\inm})$};
  \node[card] (app) at (10.23,2.02)
    {\textbf{3. \  Approximate in each chart}\par
    $(p,Y)=(\ph/\mu_j^2,\zeta/(\mu_j\sqrt K))$\par
    $\psi=\mu_j^4 A_{\mu_j}\fb(\varsigma,p,Y)$, Bernoulli $\to z_{\ap}$};
  \node[card] (exact) at (3.43,2.02)
    {\textbf{4. \  Obtain exact solutions by comparison}\par
    $B_{i,j+1}$ Use the initial data from box 2 \par
    $\|\cX_{j+1}-\cX_j+\delta k_j^2G_j\bfe\|_{C^0}
     \le C(\delta/K+\delta^2)$};
  \draw[arrow] (seed.east) -- (init.west);
  \draw[arrow] (init.south) -- (app.north);
  \draw[arrow] (app.west) -- (exact.east);
  \draw[arrow] (exact.south) -- ++(0,-.42)
      node[below,align=center] {$B_{i,j+1}$ Previous solution for the next step};
\end{tikzpicture}
\end{adjustbox}
\caption{Insertion of a single packet into an exact solution. The second box writes the data in rescaled labels. The third constructs an approximation on the previous flow. The fourth bounds the error of the exact solution.}
\label{fig:layer-insertion}
\end{figure}
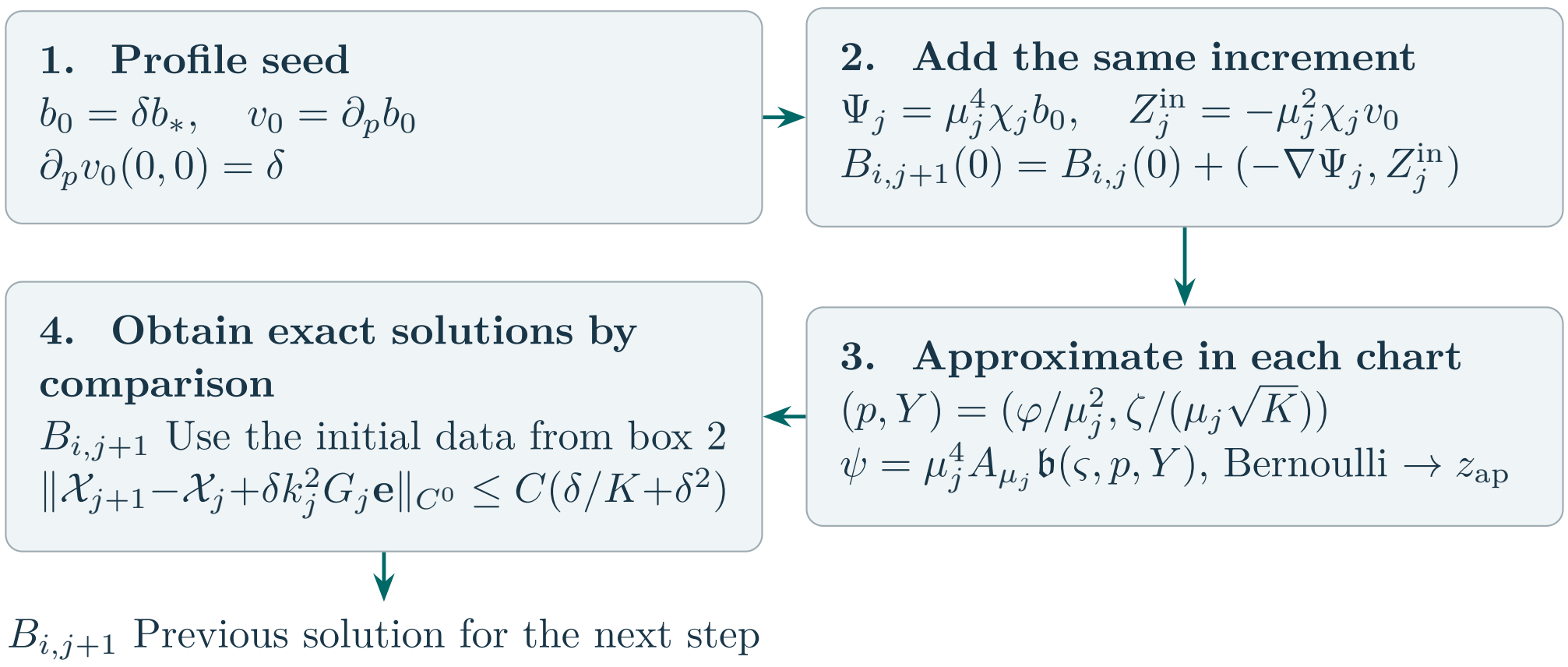

Figure ~\ref{fig:layer-insertion} shows that the profile, specified initial values, candidate solutions, and exact solutions are all located on the same chain. The Bernoulli correction defined in ~\ref{constr:layer} is only used for the candidate solutions. The actual initial values that are incorporated into the two branches are those defined in \eqref{eq:commonlayer}.

\subsection{Finite implementation and the norm estimates}

\begin{prop}[Simultaneous implementation of two paths by finitely many exact increments]\label{prop:layers}
Fix $T>0$, $x_*\in\R$, and $\gamma\geq-1$. At $[0,T]\times\R^3$, two axisymmetric, inviscid classical Euler solutions $B_b=(u_b,z_b)$ are given as the reference background. Both rays are emitted from $x_*e_1+a,e_1$. The subscript $b$ indicates the reference solution for the current branch. Assume that both forward rays $J_b$ have positive values at $[0,T]$. Define along the central rays of each ray.
\[
 q_b=\beta k_b^2G_b,\qquad Q_b(t)=\int_0^t q_b(\sigma)\dd\sigma .
\]
Fix $M>0$. Assume that both teams have $1-MQ_b(T)>0$. Let
\[
 m_\sigma=1-\sigma Q_b,\qquad
 L_\sigma=\frac{\sigma k_b^2G_b}{m_\sigma}.
\]
Now, fix the radius of the initial branch set to $R_1>0$.

For sufficiently large integers $n$, let
\[
 \delta=M/n,\qquad K=\sqrt n,\qquad \sigma_j=j\delta .
\]
There are two sets of smooth solutions $B_j=(u_j,z_j)$, $0\leq j\leq n$ and satisfactory ones $B_0=B_b$. They have all of the above regularity, symmetry, inertia and positive density, with a positive center differential.$J_j>0$ In each process from $j$ to $j+1$ the two initial data additions $(-\nabla\Psi_j,Z_j^{\inm})$ are identical by point. $\Psi_j,Z_j^{\inm}$ For real smoothness functions, the set is located at $|x-x_*e_1|<R_1$. If the initial density of two benchmarks is the same, then the initial density after each layer remains the same.

There exist finite constants $C$ related to fixed background conditions, $M,T$, gas parameters, and $R_1$. These constants are independent of $n,j$, ensuring that both scenarios are satisfied.
\begin{equation}\label{eq:layersaxis}
 \begin{aligned}
 \|\cX_{j+1}-\cX_j+\delta k_j^2G_j\bfe\|_{C^0}
 &\leq C(\delta/K+\delta^2),\\
 \|\cX_j-(\cX_b-L_{\sigma_j}\bfe)\|_{C^0}
 &+\|k_j-k_b/m_{\sigma_j}\|_{C^1}\\
 {}+\|J_j-J_b\|_{C^1}+\|G_j-G_b\|_{C^0}
 &\leq Cn^{-1/2}.
 \end{aligned}
\end{equation}
In addition,
\begin{equation}\label{eq:layersnorms}
 \begin{aligned}
 \|B_j-B_b\|_{C_tH^2}
      +\left\|\sum_{\ell<j}\Psi_\ell\right\|_{H^3}
 &\leq Cn^{-1/4},\\
 \sup_{0\leq t\leq T}
 \left|\|\nabla(B_j-B_b)(t)\|_\infty-\sqrt2 L_{\sigma_j}(t)\right|
 &\leq Cn^{-1/2}.
 \end{aligned}
\end{equation}
If $\beta>0$, then the maximum value of the last gradient norm is at most
\[
 \frac{\sqrt2}{\beta}\frac{Mq_b(t)}{1-MQ_b(t)}+Cn^{-1/2}.
\]

For any given tolerance values $\tau_0>0$, including those that vary with $n$, it is also possible to require that for each $j$,
\begin{equation}\label{eq:layerstolerance}
 \begin{aligned}
 &\|B_j-B_b\|_{L^\infty_{t,x}}
 +\left\|\sum_{\ell<j}\Psi_\ell\right\|_2
 +\|x_{+,j}-x_{+,b}\|_{C^1}\\
 &\quad+\|x_{-,j}-x_{-,b}\|_{C^1}
 +\|k^-_j-k^-_b\|_{C^0}
 +\|J^-_j-J^-_b\|_{C^1}\leq\tau_0 .
 \end{aligned}
\end{equation}
If the reference backward ray satisfies condition $J^-_b>0$, then the coordinates of the backward ray can be maintained at every step. For this finite construction, all positive coordinates and the required negative coordinates can share the same positive emission radius. It is not required that this radius has a positive lower bound, as described in condition $n$.
\end{prop}

\begin{proof}
\begin{lem}[Step 1. Fixed profile and constants uniform along the sequence]\label{lem:step-layers-1}
The common seed satisfies \eqref{eq:seednorm}. Equations \eqref{eq:uniformdiffraction} and \eqref{eq:profileslope} control the accumulated diffraction time and the longitudinal slope, respectively.
\end{lem}
\begin{derivation}
The reference axis trajectory satisfies $z'=c(D-A-2b)$. Therefore, proposition ~\ref{prop:path} yields the ideal path $\cX_b-L_\sigma\bfe$, whose output is $k_b/m_\sigma,J_b,G_b$. Around the compact paths in the two continuous function spaces, we define sufficiently small fixed neighborhoods. Due to the continuous dependence and compactness described in proposition ~\ref{prop:axis}, both the inputs and $k,J,G,c$ have a consistent upper bound. The latter four quantities also have a consistent positive lower bound. In particular, the thermodynamic ratios $G^2J^2$ are uniformly bounded. In this step, as well as in the overall error estimation, we only use the bounds of these two neighborhoods. We do not utilize the unified upper bounds for the higher-order derivatives of the old solutions at each level.

Take the non-negative function $l\in C_c^\infty((1,2))$, such that $\int_1^2 l=1$. Also, take the lateral radial function $g_0\in C_c^\infty(\R^2)$, which satisfies $0\leq g_0\leq1$ and equals one near its zeros. Define
\begin{equation}\label{eq:seed}
 b_*(p,Y)=-g_0(Y)\int_1^2 l(\theta)
               \frac{\cos(\theta p)}{\theta^2}\dd\theta,
 \qquad v_*=\partial_p b_* .
\end{equation}
\[
 \begin{gathered}
 l\in C^\infty_c((1,2)),\quad g_0\in C_c^\infty(\R^2),\\
 \text{on}\theta\text{Central integral calculus}\ \Longrightarrow\
 |\partial_p^m\partial_Y^\nu b_*(p,Y)|
       \le C_{m,\nu,N}(1+|p|)^{-N}\quad(\forall m,\nu,N),\\
 b_*\in\mathscr S(\R^3;\R),\qquad
 \supp\mathcal F_p b_*\subset\{1\le|\xi|\le2\},\\
 \partial_pv_*=g_0(Y)\int_1^2l(\theta)\cos(\theta p)\dd\theta .
 \end{gathered}
\]
In particular,
\begin{equation}\label{eq:seednorm}
 \partial_pv_*(0,0)=1,\qquad \|\partial_pv_*\|_\infty=1 .
\end{equation}

Assume that a valid solution has been constructed, and that its current trajectory $\cX_j$ remains within the corresponding path domain. Take values $b_0=\delta b_*$, $v_0=\delta v_*$, $K=\sqrt n$ on both of the old solutions. Define \eqref{eq:diffraction} using the current value $k_j,J_j,G_j$. Due to the consistent boundaries across all columns,
\begin{equation}\label{eq:uniformdiffraction}
 \varsigma(T)\leq C/K,\qquad
 \int_0^{\varsigma(T)}|\lambda_0|\dd\varsigma
 =\int_0^T|\beta k_j^2G_j|\dd t\leq C .
\end{equation}
Therefore, it is advisable to choose a sufficiently large value for $n$. This way, the small-condition requirements of theorem ~\ref{thm:paraxial} will hold for all the aforementioned inputs in both neighborhoods.

According to \eqref{eq:parabounds},
\[
 \sup_\varsigma\|v\|_{H^4}\leq C\delta,\qquad
 \sup_\varsigma\|v-\delta v_*\|_{H^4}
 \leq C(\delta/K+\delta^2).
\]
\[
 \begin{aligned}
 \|v-\delta v_*\|_{C_\varsigma H^4}
 &\le C\Bigl(\varsigma(T)\delta\|\Delta_Y b_*\|_{H^4}
       +\delta^2\|v_*\|_{H^7}^2\|\lambda_0\|_{L^1_\varsigma}\Bigr)
 \le C(\delta/K+\delta^2),\\
 \|p_*\|_{C^0_t}
 &\overset{\eqref{eq:pstar}}{\le}
     \|q\|_{L^1_t}\|v\|_{C_\varsigma L^\infty}\le C\delta .
 \end{aligned}
\]
Thus
\begin{equation}\label{eq:profileslope}
 \begin{aligned}
 &|v_p(\varsigma(t),p_*,0)-\delta|
       +\bigl|\|v_p(\varsigma(t))\|_\infty-\delta\bigr|\\
 &\hspace{26mm}\leq C(\delta/K+\delta^2).
 \end{aligned}
\end{equation}
\[
 \begin{aligned}
 |v_p(\varsigma,p_*,0)-\delta|
 &\le \|v_p-\delta\partial_pv_*\|_\infty+
            \delta\|\partial_p^2v_*\|_\infty|p_*|,\\
 |\|v_p\|_\infty-\delta|
 &\le\|v_p-\delta\partial_pv_*\|_\infty .
 \end{aligned}
\]
\end{derivation}

\begin{lem}[Step 2. Common width and the single-layer squared norm]\label{lem:step-layers-2}
On the two fixed flows, one common sufficiently small thickness ensures \eqref{eq:commonlayer}, \eqref{eq:oneincrement}, \eqref{eq:layercost}, and \eqref{eq:layercross} simultaneously.
\end{lem}
\begin{derivation}
According to proposition ~\ref{prop:axis}, both of the current forward rays have coordinates on the labels of certain positive radii. We choose a common smaller sphere, whose radius is less than $R_1$. We also select the real smooth compact transverse radial cutoff function $\chi_j$; this function equals one near the zero points. The candidate states use a fixed short cutoff function $\vartheta$; this function also equals one near the zero points.

Let $x=x_*e_1+a$ be such that $a_\perp=(a_2,a_3)$ holds. Take
\begin{equation}\label{eq:commonlayer}
 \begin{aligned}
 \Psi_j(x)&=\mu^4\chi_j(a)\delta
       b_*(a_1/\mu^2,a_\perp/(\mu\sqrt K)),\\
 Z_j^{\inm}(x)&=-\mu^2\chi_j(a)\delta
       v_*(a_1/\mu^2,a_\perp/(\mu\sqrt K)).
 \end{aligned}
\end{equation}
\[
 \begin{aligned}
 B_{i,j+1}(0)&=B_{i,j}(0)+(-\nabla\Psi_j,Z_j^{\inm}),\qquad i=f,g,\\
 \rho_{f,j}(0)=\rho_{g,j}(0)
 &\iff z_{f,j}(0)=z_{g,j}(0)
 \ \Longrightarrow\ z_{f,j+1}(0)=z_{g,j+1}(0)
 \iff \rho_{f,j+1}(0)=\rho_{g,j+1}(0).
 \end{aligned}
\]
The two locations are equivalent, and they utilize the positive sound speed branch from \eqref{eq:inverse}.

\[
 (n,j,B_{f,j},B_{g,j},\chi_j)\ \text{Fixation}
 \ \xRightarrow[\text{Two pairs}]{\text{Theorems~\ref{thm:layer}, }\ \mu\downarrow0}\
 \max_{i=f,g}\{\text{\eqref{eq:layeraxis}, \eqref{eq:layergradnorm} the error}\}
 \le \delta^2 .
\]
Substituting \eqref{eq:profileslope} gives
\begin{equation}\label{eq:oneincrement}
 \begin{aligned}
 \|\cX_{j+1}-\cX_j+\delta k_j^2G_j\bfe\|_{C^0}
 &\leq C(\delta/K+\delta^2),\\
 \|\nabla(B_{j+1}-B_j)(t)\|_\infty
 &\leq\sqrt2\delta k_j^2G_j+C(\delta/K+\delta^2).
 \end{aligned}
\end{equation}
The right-hand constant values here originate solely from the unified boundary established in the first step.

Record $D_j=B_{j+1}-B_j$. Through the union of \eqref{eq:layerL2}, \eqref{eq:layerhessian}, and $G_j^2J_j^2,k_j$, further requirements can be established.
\begin{equation}\label{eq:layercost}
 \sup_t\|D_j(t)\|_{2,\ord}^2\leq CK\delta^2 .
\end{equation}
\[
 \begin{aligned}
 \limsup_{\mu\downarrow0}\sup_t\|\nabla^2D_j(t)\|_2^2
 &\le 2K \sup_t(\cW_{0,j}k_j^5)
              \sup_{\varsigma}\|\partial_p^2v(\varsigma)\|_2^2
 \le CK\delta^2,\\
 \sup_t\sum_{m=0}^{1}\|\nabla^mD_j(t)\|_2^2
 &=O(\mu^8+\mu^4)\longrightarrow0 .
 \end{aligned}
\]

For the cross terms between the old differences $B_j-B_b$ and the new quantities, there are also requirements to be met.
\begin{equation}\label{eq:layercross}
 \sup_t|\langle B_j-B_b,D_j\rangle_{2,\ord}|\leq K\delta^2.
\end{equation}
For fixed old solutions, perform successive partial integrations within the ordered tensor inner products.
\[
 \langle B_j-B_b,D_j\rangle_{2,\ord}
   =\langle (I-\Delta+\Delta^2)(B_j-B_b),D_j\rangle_{L^2}.
\]
\[
 \sup_t|\langle B_j-B_b,D_j\rangle_{2,\ord}|
 \le
 \underbrace{\|(I-\Delta+\Delta^2)(B_j-B_b)\|_{C_tL^2}}_{\text{fixed}}
 \underbrace{\|D_j\|_{C_tL^2}}_{\to0}
 \le K\delta^2
 \quad (\mu\text{ small}).
\]
\end{derivation}

\begin{lem}[Step 3. Forward and backward rays and summable tolerances]\label{lem:step-layers-3}
At each step, the thickness can be chosen so the state, initial potential, and ray errors meet their tolerances. The incoming optical chart retains a positive margin.
\end{lem}
\begin{derivation}
\[
 \begin{aligned}
 \mathcal E_j(\mu)={}&
      \|D_j\|_{L^\infty_{t,x}}+\|\Psi_j\|_2
      +\|x_{+,j+1}-x_{+,j}\|_{C^1}
      +\|x_{-,j+1}-x_{-,j}\|_{C^1}\\
 &\qquad +\|k^-_{j+1}-k^-_j\|_{C^0}
      +\|J^-_{j+1}-J^-_j\|_{C^1}
   \ \xrightarrow[\mu\downarrow0]{\eqref{eq:trueasymptotic},\
     \eqref{eq:commonlayer},\ \text{Lemma~\ref{lem:crossing}}}\ 0 .
 \end{aligned}
\]
Let $\mathcal I_-$ represent the set of branches of the incoming graph that need to be preserved. The infimum over the empty set is denoted as $+\infty$.
\[
 0<\tau_1\le \min\left\{\tau_0,\ n^{-1},\
       \tfrac12\inf_{i\in\mathcal I_-,\,t\in[0,T]}J^-_{b,i}(t)\right\},
 \qquad \max_{i=f,g}\mathcal E_{j,i}(\mu_j)\le\tau_1/n .
\]
By taking the minimum value of all the width thresholds in the second step, we obtain the same value of $\mu_j$.
\end{derivation}

\begin{lem}[Step 4. Finite induction and the total squared norm]\label{lem:step-layers-4}
The successive outputs stay close to the ideal strength path. The initial potential and the state on the entire window obey the total cost bound in Proposition~\ref{prop:layers}.
\end{lem}
\begin{derivation}
For each prefix that may be leaving the path neighborhood for the first time, including the step that represents the potential first departure, the sum of the axial error values is at most \eqref{eq:oneincrement}.
\[
 Cn(\delta/K+\delta^2)
 =C(M/\sqrt n+M^2/n).
\]
Preliminary estimates for proposition ~\ref{prop:path} have been provided.
\[
 \|\cX_j-\cX_{\sigma_j}\|_\infty
 \leq C(n^{-1}+M/\sqrt n+M^2/n).
\]
\[
 \begin{aligned}
 C(n^{-1}+M/\sqrt n+M^2/n)
 <\text{Path neighborhood radius}
   &\ \Longrightarrow\ j=0,\ldots,n,\quad J_{i,j}>0,\\
 \sum_{\ell<j}\mathcal E_{\ell,i}(\mu_\ell)\le\tau_1
   &\ \Longrightarrow\ \eqref{eq:layerstolerance},\\
 i\in\mathcal I_-
   &\ \Longrightarrow\
   \inf_tJ_{i,j}^-(t)\ge\tfrac12\inf_tJ_{i,b}^-(t)>0 .
 \end{aligned}
\]
Use a common smaller radius for the limited number of positive and negative figures.

Substitute \eqref{eq:layercost} and \eqref{eq:layercross} into the expansion of the squared norm at each level.
\[
 \begin{aligned}
 \|B_{j+1}-B_b\|_{2,\ord}^2
 &=\|B_j-B_b\|_{2,\ord}^2+\|D_j\|_{2,\ord}^2\\
 &\quad+2\langle B_j-B_b,D_j\rangle_{2,\ord}.
 \end{aligned}
\]
Thus
\[
 \sup_t\|B_j-B_b\|_{2,\ord}^2
 \leq(C+2)nK\delta^2\leq Cn^{-1/2}.
\]
\[
 \begin{gathered}
 \Sigma_j=\sum_{\ell<j}\Psi_\ell,\qquad
 -\nabla\Sigma_j=u_j(0)-u_b(0),\qquad
 \|\Sigma_j\|_2\le\tau_1\le n^{-1},\\
 \|\Sigma_j\|_{H^3}\lesssim
       \|\Sigma_j\|_2+\|\nabla\Sigma_j\|_{H^2}
       \lesssim n^{-1}+n^{-1/4}
       \lesssim n^{-1/4}.
 \end{gathered}
\]
\end{derivation}

\begin{lem}[Step 5. Two-sided estimates for the accumulated gradient]\label{lem:step-layers-5}
The sum of the layerwise upper bounds controls the spatial gradient supremum. The two longitudinal components evaluated on the exact axis give a lower bound with the same leading term.
\end{lem}
\begin{derivation}
Based on the consistent boundaries between \eqref{eq:layersaxis} and the surrounding path regions.
\[
 \left|k_\ell^2G_\ell-\frac{k_b^2G_b}{m_{\sigma_\ell}^2}\right|
 \leq Cn^{-1/2}.
\]
From \eqref{eq:oneincrement} to $j\delta\le M$,
\[
 \|\nabla(B_j-B_b)\|_\infty
 \le\sqrt2\sum_{\ell<j}\frac{\delta k_b^2G_b}{m_{\sigma_\ell}^2}
      +Cj(\delta/K+\delta^2+\delta n^{-1/2})
 \le\sqrt2\sum_{\ell<j}\frac{\delta k_b^2G_b}{m_{\sigma_\ell}^2}+Cn^{-1/2}.
\]
Fixed $t$, $Q_b(t)\ge0$ intricacies $\partial_\sigma m_\sigma^{-2}=2Q_bm_\sigma^{-3}\ge0$. So the left end of Riemann and satisfied
\[
 \begin{aligned}
 \sum_{\ell<j}\frac{\delta k_b^2G_b}{m_{\sigma_\ell}^2}
 &\leq k_b^2G_b\int_0^{\sigma_j}
                  (1-\sigma Q_b)^{-2}\dd\sigma\\
 &=\frac{\sigma_j k_b^2G_b}{m_{\sigma_j}}=L_{\sigma_j}.
 \end{aligned}
\]
$Q_b=0$ The time equation also holds true. This provides an upper bound for the gradient norm.

Record $F_j=(\partial_1u_{j,1},\partial_1z_j)$. Based on \eqref{eq:layerstolerance} and the smoothness of the reference solution,
\[
 |F_b(t,x_{+,j}e_1)-F_b(t,x_{+,b}e_1)|\lesssim |x_{+,j}-x_{+,b}|\lesssim n^{-1}.
\]
Take the two longitudinal components from \eqref{eq:layersaxis}.
\[
 (F_j-F_b)(t,x_{+,j}e_1)=-L_{\sigma_j}(1,1)+O(n^{-1/2})
 \quad\Longrightarrow\quad
 \|\nabla(B_j-B_b)(t)\|_\infty\ge\sqrt2L_{\sigma_j}-Cn^{-1/2}.
\]
Combining the upper bound, we obtain the second formula for \eqref{eq:layersnorms}. When $\beta>0$ occurs, $L_\sigma$ increases along with $\sigma$, and $\beta k_b^2G_b=q_b$ remains constant. Thus, we obtain the last upper bound for the gradient of the proposition.
\end{derivation}

\end{proof}

\begin{rem}[Constants and order of choices]\label{rem:constants}
The integers of the constants of a proposition ~\ref{prop:layers} are allowed to depend on fixed benchmark solutions$M,T$ and the distance between two ideal paths to the positive field boundary. They determine the number of layers. Once the number of layers is selected, the narrowness threshold for each step can also depend on all smoothing parameters in old solutions already constructed and current coordinate balls. This dependence only affects narrow selection. The frequency threshold for the end-of-text packages will also depend on the final two roughly fixed, common perforations and packet lines. The sequence of use of the three constants ensures that there is no circular assumption about higher-order guides in construction.
\end{rem}

\subsection{Sign of compression from the layerwise estimates}

\begin{lem}[Sign of the compression increment]\label{lem:beta-increment}
According to $\Delta_jF=F_{j+1}-F_j$, both sides take values along their respective central axes. From \eqref{eq:axcoeff} and \eqref{eq:oneincrement},
\begin{equation}\label{eq:signed-insertion}
 \begin{pmatrix}\Delta_j A\\ \Delta_j D\\ \Delta_j b\end{pmatrix}
 =-\delta k_j^2G_j\begin{pmatrix}1\\1\\0\end{pmatrix}
    +O(\delta/K+\delta^2),\qquad
 \Delta_j g=-\beta\delta k_j^2G_j+O(\delta/K+\delta^2).
\end{equation}
In the fixed columns, $k_j^2G_j$ has a uniform lower limit. Therefore, after setting $\beta>0$, any sufficiently large value of $n$ will ensure that $\Delta_jg<0$ is satisfied.
\end{lem}
\begin{proof}
\[
 \begin{aligned}
 \Delta_jg&=(1,\alpha,0)
      \begin{pmatrix}\Delta_j A\\\Delta_j D\\\Delta_j b\end{pmatrix},&
 (1,\alpha,0)(1,1,0)^{\mathsf T}&=\frac{\gamma+1}{2},\\
 \frac{\delta/K+\delta^2}{\delta}&=n^{-1/2}+M/n\longrightarrow0.
 \end{aligned}
\]
\end{proof}

The comparison of axial traces between adjacent layers is carried out at two different central points. Below, we describe how the new central points are written back into the old ray diagrams, thereby explaining why this comparison yields results that correspond to the same layer.

\begin{lem}[The new ray still crosses the central compression region of the layer]\label{lem:intro-near-axis}
Write the positive central rays from the new solution $B_{i,j+1}$ back into the ray labels of the old solution. Its horizontal labels are zero, and the vertical labels are
\[
 p_{i,j}(t)=\frac{\varphi_{i,j}(t,x_{+,i,j+1}(t)e_1)}{\mu_j^2},
 \qquad
 X_{i,j}\bigl(t,(\mu_j^2p_{i,j}(t),0,0)\bigr)=x_{+,i,j+1}(t)e_1 .
\]
The theorem ~\ref{thm:layer} and \eqref{eq:pstar},\eqref{eq:profileslope} are given by $p_{i,j}\to p_*$ (which is taken from $\mu_j\downarrow0$) and $\|p_*\|_{C^0_t}\lesssim\delta$. After this step is small enough $\mu_j$ to be subtracted from the center position,
\[
 \begin{aligned}
 x_{+,i,j+1}(t)-x_{+,i,j}(t)
 &=\frac{\mu_j^2}{k_{i,j}(t)}\,p_{i,j}(t)
       +O_{i,j}\bigl(\mu_j^4|p_{i,j}(t)|^2\bigr),\\
 \frac{|x_{+,i,j+1}(t)-x_{+,i,j}(t)|}{\mu_j^2/k_{i,j}(t)}
 &\lesssim\delta .
 \end{aligned}
\]
Constants can be dependent on fixed backgrounds and time windows. The second equation compares the offsets with \textbf{Layer $j$'s own width}. The central curves of each prefix can also be positioned arbitrarily close to the background central curve (\eqref{eq:layerstolerance}). Accumulated estimates rely solely on this kind of positioning between two adjacent central rays.
\end{lem}

\clearpage
\part{Final-Packet Asymptotics and the Quantitative Construction}

\section{Wave Action of the Final Packet and Exact Ray Geometry}\label{sec:packet}

We insert a high-frequency packet into a fixed coarse flow. Proposition~\ref{prop:axis} gives the optical coordinates, and Lemma~\ref{lem:comparison} applies at wavelength scale $r=\lambda$. Proposition~\ref{prop:packet} identifies the leading Hessian contribution from wave action and shows that the same contribution is measured on the exact ray image and on the whole space. Proposition~\ref{prop:packetgeometry} gives the ray-chart and center-frequency estimates required to use this formula on the exact solution.

\subsection{Linearization and second spatial derivatives}

\begin{defn}[The final packet on a fixed background]\label{setup:packet}
Let $\gamma\geq-1$ be defined. Fix $T>0$. Let $(u,\rho)$ be a unrotating classical solution on $[0,T]\times\R^3$, satisfying \eqref{eq:euler}. Denote this by $B=(u,z)\in C_t\Hs$. Select $x_0\in\R^3$ and $R>0$. Assume that, on the same open set containing $K_0=\{a\mid |a|\leq R\}$, the forward rays emitted by $X(0,a)=x_0+a$ and $P(0,a)=e_1$ exist throughout $[0,T]$. Moreover, for every $t$, $X(t,\cdot)$ represents a smooth differential isomorphism with its image. Write it as follows:
\[
 \ph(t,X(t,a))=a_1,\qquad
 P=\nabla\ph,\quad \kappa=|P|,\quad
 \cD=\det D_aX,\quad m=(\rho/c)\kappa.
\]
By homogeneity of degree one in the covector, Hamilton's equations give $(P\cdot\partial_{a_j}X)'=\partial_{a_j}(P\cdot H_\xi-H)=0$. Thus $(D_aX)^tP=e_1$, so the phase defined by $\ph(t,X(t,a))=a_1$ has gradient $P$ and satisfies $N\ph=-c\kappa$. In particular, $\kappa>0$, and $\cD$ stays positive since it is initially positive and never vanishes. Define the amplitude by
\begin{equation}\label{eq:amplitude}
 \cA(t,X(t,a))=\cA_0(a)
 \left(\frac{m(0,x_0+a)}{m(t,X(t,a))\cD(t,a)}\right)^{1/2},
 \qquad \cA_0\in C_c^\infty(\operatorname{int}K_0,\R).
\end{equation}
For $0<\lambda\leq1$, define
\[
 \psi=\lambda^3\cA\cos(\ph/\lambda),\qquad
 W=(-\nabla\psi,N\psi/c),\qquad V=B+W .
\]
All local oscillation terms are extended to zero outside the coordinate system. Specify the initial increment for the exact solution.
\begin{equation}\label{eq:packetdata}
 \begin{aligned}
 u_\lambda(0)-u(0)&=-\nabla\psi(0),\\
 (z_\lambda-z)(0,x_0+a)&=
       \lambda^2\cA_0(a)\sin(a_1/\lambda)+q_\lambda(x_0+a),
 \end{aligned}
\end{equation}
Among them, $q_\lambda\in\Hs$ is a real function, and $\|q_\lambda\|_{H_\lambda^5}=O(\lambda^3)$ is also a real function. $q_\lambda=0$ is allowed.
\end{defn}

\begin{prop}[Final-packet asymptotics on the exact ray image]\label{prop:packet}
Under the definition ~\ref{setup:packet}, for sufficiently small ones $\lambda$, there is a single positive density irrotational solution on the whole $[0,T]$ $B_\lambda=(u_\lambda,z_\lambda)$. The initial mismatch and symmetrical system residues of the candidate $V$ are respectively $O(\lambda^3)$ and consistent $O(\lambda^3)$ in $H_\lambda^5$. If $E_\lambda=B_\lambda-V$
\begin{equation}\label{eq:packeterror}
 \begin{aligned}
 \|E_\lambda\|_{C_tH_\lambda^5}&=O(\lambda^3),&
 \|E_\lambda\|_{C_tH^2}&=O(\lambda),\\
 \|B_\lambda-B\|_{C_tC_x^1}&=O(\lambda^{1/2}).
 \end{aligned}
\end{equation}
The difference between the forward ray emitted from the same initial label $X_\lambda,P_\lambda$ and the original ray at $[0,T]\times K_0$ is $O(\lambda^{1/2})$. Let $\Omega_\lambda(t)=X_\lambda(t,K_0)$ be denoted as such. For each $0<R'<R$, there exists a sufficiently small $\lambda$ such that
\begin{equation}\label{eq:coverage}
 X(t,\{|a|\leq R'\})\subset\Omega_\lambda(t)
\end{equation}
This conclusion holds true for $t$. It is not necessary to assume that $X_\lambda$ represents a bijection beforehand.

Set
\begin{equation}\label{eq:Ipacket}
 \cI(t)=\frac12\int_{K_0}\cA_0(a)^2\kappa(t,X(t,a))^5
       \frac{(\rho/c)(0,x_0+a)}{(\rho/c)(t,X(t,a))}\dd a .
\end{equation}
Regarding $w=u,z$, as well as $E=\Omega_\lambda(t)$ or $E=\R^3$,
\begin{equation}\label{eq:packetread}
 \begin{aligned}
 \int_E|\nabla^2(w_\lambda-w)|^2\dd x&=\cI(t)+O(\lambda),\\
 \int_E|\nabla^2w_\lambda|^2\dd x
 &=\int_E|\nabla^2w|^2\dd x+\cI(t)+O(\lambda).
 \end{aligned}
\end{equation}
All errors are consistent for $0\leq t\leq T$. The constants can depend on fixed background conditions, coordinates, envelopes, $T$, and initial mismatch bounds.
\end{prop}

\begin{proof}
\begin{lem}[Step 1. Acoustic linearization and wave action]\label{lem:step-packet-1}
The linearized operator has the divergence form \eqref{eq:acousticoperator}. The amplitude satisfies the wave-action conservation law \eqref{eq:actiontransport}.
\end{lem}
\begin{derivation}
Result in $v_{\rm ray}=u+cP/\kappa$. From $X'=v_{\rm ray}(t,X)$,
\[
 \partial_t\cD(t,a)=(\Div v_{\rm ray})(t,X(t,a))\cD(t,a).
\]
The square root factor of the derivative \eqref{eq:amplitude} yields
\begin{equation}\label{eq:actiontransport}
 2m(\partial_t+v_{\rm ray}\cdot\nabla)\cA+
            \cA(\partial_tm+\Div(mv_{\rm ray}))=0 .
\end{equation}
Result in $D_{\rm ray}=\partial_t+v_{\rm ray}\cdot\nabla$. Multiply directly with $\cA$ (allowed with $\cA=0$) to get
\[
 2m\cA D_{\rm ray}\cA+\cA^2(\partial_t m+\Div(mv_{\rm ray}))
   =\partial_t(m\cA^2)+\Div(mv_{\rm ray}\cA^2)=0 .
\]
The transport branch set $\{(t,X(t,a)):0\le t\le T,\ a\in\supp\cA_0\}$ is confined within the effective spatial coordinates, thus it can be smoothly extended to zero.

Definition
\begin{equation}\label{eq:acousticoperator}
 \cL f=
 \partial_t\bigl((\rho/c^2)Nf\bigr)
 +\Div\bigl((\rho/c^2)uNf-\rho\nabla f\bigr).
\end{equation}
For the integral test function $f,g$, partial integration is required.
\[
 \int g\cL f
 =\int\left(-\frac{\rho}{c^2}Ng\,Nf
                     +\rho\nabla g\cdot\nabla f\right).
\]
Therefore, $\cL$ exists in a form that is inherent to space and time.

Let the left end of the symmetric system be denoted as $\cF(B)$. For $W=(-\nabla\psi,N\psi/c)$, its linearization is given by
\begin{equation}\label{eq:linearization}
 \cF'(B)W=(0,(c/\rho)\cL\psi).
\end{equation}
In fact, the change in velocity among the momentum components is as follows:
\[
 N(-\nabla\psi)-(\nabla\psi\cdot\nabla)u=-\nabla N\psi,
\]
Here, the symmetry of $\nabla u$ is utilized. The pressure changes are represented by $c\nabla(N\psi/c)+\alpha(N\psi/c)\nabla z=\nabla N\psi$. These changes cancel each other out. The scalar components are as follows:
\[
 N(N\psi/c)-\nabla\psi\cdot\nabla z-c\Delta\psi
             +\alpha(N\psi/c)\Div u .
\]
By substituting $Nc=-\alpha c\Div u$ and $N\rho=-\rho\Div u$, and expanding \eqref{eq:acousticoperator}, we obtain \eqref{eq:linearization}.
\end{derivation}

\begin{lem}[Step 2. The high-frequency leading term and the exact-solution error]\label{lem:step-packet-2}
The transport cancellation yields the error estimate \eqref{eq:packeterror}. The leading Hessians of the exact velocity and acoustic scalar come from three spatial derivatives falling on the longitudinal phase.
\end{lem}
\begin{derivation}
In $\cL\psi$, the coefficients of $\lambda\cos(\ph/\lambda)$ are
\[
 (\rho/c^2)(N\ph)^2-\rho|\nabla\ph|^2=0
\]
And it disappeared. The coefficient for $\lambda^2\sin(\ph/\lambda)$ is
\[
 \begin{aligned}
 &-\cA\cL\ph-2(\rho/c^2)(N\ph)N\cA
                                  +2\rho\nabla\ph\cdot\nabla\cA\\
 &\qquad=\cA(\partial_tm+\Div(mv_{\rm ray}))
                +2m(\partial_t+v_{\rm ray}\cdot\nabla)\cA=0 .
 \end{aligned}
\]
Among them, $(\rho/c^2)N\ph=-m$ and $\rho\nabla\ph=m(v_{\rm ray}-u)$ were used, and finally \eqref{eq:actiontransport} was utilized. The remaining expressions are precisely defined as follows:
\[
 \cL\psi=\lambda^3(\cL\cA)\cos(\ph/\lambda).
\]

On jointly bounded subcollections, Leibniz's expansion is given (with $a$ as the fixed multiple index).
\[
 (\lambda\partial_x)^aW=O(\lambda^2),\qquad
 (\lambda\partial_x)^a\nabla W=O(\lambda).
\]
Specifically,
\[
 \begin{aligned}
 W&=\lambda^2\cA(P,\kappa)\sin(\ph/\lambda)
       +\lambda^3(-\nabla\cA,N\cA/c)\cos(\ph/\lambda),\\
 \lambda\partial_j(F e^{\ii l\ph/\lambda})
   &=[\lambda\partial_j F+\ii l F\partial_j\ph]e^{\ii l\ph/\lambda}.
 \end{aligned}
\]
For the fixed $l$ iteration formula, the scale derivative maintains the original power order specified in $\lambda$. The unscaled first-order derivative will suffer a loss of at most $\lambda^{-1}$. According to $\cF(B)=0$ and $\cF(V)-\cF'(B)W$, the terms involving constant coefficients are denoted by $W_i\partial_jW_\ell$.
\[
 \|\cF(V)\|_{C_tH_\lambda^5}
 \lesssim \|\cL\psi\|_{C_tH_\lambda^5}
           +\sum_{i,j,\ell}\|W_i\partial_jW_\ell\|_{C_tH_\lambda^5}
 \lesssim \lambda^3+\lambda^2\lambda .
\]
At the initial moment,
\[
 (N\psi/c)(0,x_0+a)
 =\lambda^2\cA_0(a)\sin(a_1/\lambda)
   +\lambda^3(N\cA/c)(0,x_0+a)\cos(a_1/\lambda).
\]
This provides an initial estimate of the difference.

When $\lambda$ is fixed, $V$ becomes smooth. This is achieved through $\nabla V=\nabla B+\nabla W$.
\[
 \begin{gathered}
 \int_0^T\sum_{|a|\le5}\|D_\lambda^a\nabla V\|_\infty\dd t=O(1),\\
 \|E_\lambda(0)\|_{H_\lambda^5}+\|\cF(V)\|_{L_t^1H_\lambda^5}
     =O(\lambda^3)=o(\lambda^{5/2})
 \quad\xRightarrow{\ \ref{lem:comparison}\ }\quad
 \|E_\lambda\|_{C_tH_\lambda^5}=O(\lambda^3),\quad \inf c_\lambda>0 .
 \end{gathered}
\]
The same comparison lemma and scale conversion are provided accordingly.
\[
 \|\nabla^j E_\lambda\|_{C_tL^\infty}=O(\lambda^{3/2-j})\ (j\le3),
 \qquad
 \|E_\lambda\|_{C_tH^2}\lesssim\lambda^{-2}\|E_\lambda\|_{C_tH_\lambda^5}=O(\lambda).
\]
The density range is maintained at \eqref{eq:inverse}. The concepts related to invariance are described in $\curl(u_\lambda-u)(0)=\curl(-\nabla\psi(0))=0$ and the lemma ~\ref{lem:propagation}.
\end{derivation}

\begin{lem}[Step 3. Coverage of a smaller previous chart by the new ray image]\label{lem:step-packet-3}
Uniform closeness of the exact rays to the previous rays implies the image inclusion \eqref{eq:coverage}.
\end{lem}
\begin{derivation}
The two sets of Hamilton vector fields correspond to the background forms and exact solution forms described by \eqref{eq:ham}. Within a finite neighborhood that avoids the old compact orbits described by $P=0$, their difference is equal to $O(\lambda^{1/2})$. The old vector fields have a first-order boundary condition in the smaller compact regions of this neighborhood. Until leaving this neighborhood, the difference between the old and new vector fields can be estimated using lines connecting points in the respective phase spaces. With the same initial conditions and Gronwall inequalities,
\[
 \sup_{t,a}(|X_\lambda-X|+|P_\lambda-P|)\leq C\lambda^{1/2}.
\]
The sufficiently small value of $\lambda$ ensures that the first departure from the original state is avoided, and it also guarantees that the new rays can continue to extend until $T$.

The coordinates in the old spacetime are smooth inverses within the vicinity of $[0,T]\times K_0$. Therefore,
\[
 F_t(a)=X(t,\cdot)^{-1}(X_\lambda(t,a))
\]
The map is defined for $a\in K_0$ and satisfies $\sup_{K_0}|F_t(a)-a|=O(\lambda^{1/2})$ uniformly in $t$. Fix $0<R'<R$ and set $h=(R-R')/4$. Choose $\lambda$ small enough that $\sup_{K_0}|F_t(a)-a|<h$ holds for all $t$. For each fixed $t$, smooth dependence for the ray equations and smooth invertibility of the previous coordinates imply that $F_t$ is smooth on a neighborhood of $K_0$. If a point with $|a'|\leq R'$ lies outside the compact set $F_t(K_0)$, take an open ball centered at $a'$, of radius less than $h$, disjoint from the image. Choose a nonnegative smooth function $\theta$ supported compactly in that ball with integral one over $\R^3$.

Execute on $0\leq s\leq1$
\[
 W(a)=F_t(a)-a,\qquad Y(s,a)=a+sW(a),\qquad D=\det D_aY .
\]
When $R-h\leq |a|\leq R$ occurs, $|Y(s,a)|\geq R-2h$ takes place, and $\supp\theta\subset\{|y|<R-3h\}$ follows. Therefore, $\theta(Y)$ disappears within the same boundary region of $K_0$ throughout the entire homotopy process. See Figure ~\ref{fig:proof-coverage} for more details.

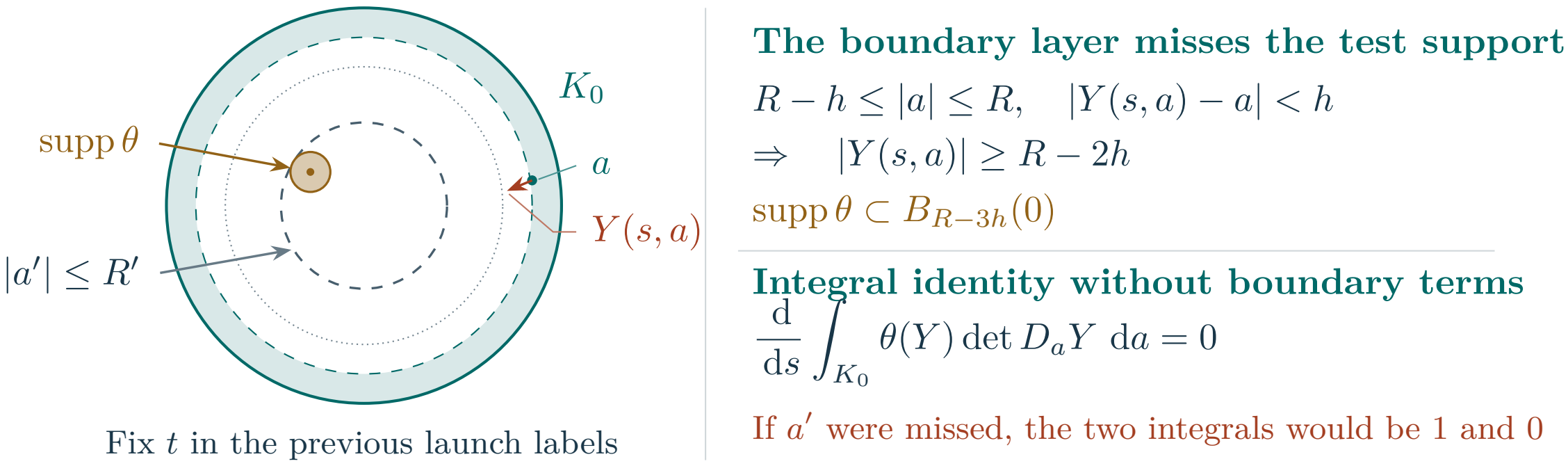
\begin{figure}[!htbp]
\centering
\begin{adjustbox}{max width=\linewidth}
\begin{tikzpicture}[x=1cm,y=1cm,font=\small,text=acInk,
 arr/.style={-{Stealth[length=1.9mm]},line width=.65pt}]
 \coordinate (C) at (3.12,2.04);
 \fill[acCtrl!15,even odd rule] (C) circle[radius=1.88] (C) circle[radius=1.60];
 \draw[acCtrl,line width=.78pt] (C) circle[radius=1.88];
 \draw[acCtrl,dashed] (C) circle[radius=1.60];
 \draw[acInk!60,densely dotted] (C) circle[radius=1.32];
 \draw[acInk!80,dashed,line width=.62pt] (C) circle[radius=.79];
 \fill[acGold!34] (2.61,2.36) circle[radius=.19];
 \draw[acGold,line width=.6pt] (2.61,2.36) circle[radius=.19];
 \fill[acGold] (2.61,2.36) circle[radius=1.05pt];
 \fill[acCtrl] (4.72,2.28) circle[radius=1.35pt];
 \draw[acFocus,arr] (4.72,2.28)--(4.48,2.18);
 \draw[acCtrl!70,thin] (4.78,2.29)--(5.14,2.42);
 \draw[acFocus!70,thin] (4.50,2.15)--(4.92,1.79)--(5.14,1.79);
 \node[anchor=west,text=acCtrl] at (5.15,2.42) {$a$};
 \node[anchor=west,text=acFocus] at (5.15,1.79) {$Y(s,a)$};
 \node[anchor=east,text=acGold] at (1.12,2.64) {$\supp\theta$};
 \draw[acGold,arr] (1.17,2.63)--(2.42,2.40);
 \node[anchor=west,text=acCtrl] at (4.83,3.16) {$K_0$};
 \node[anchor=east] at (1.13,1.38) {$|a'|\le R'$};
 \draw[acInk!66,arr] (1.18,1.4)--(2.43,1.62);
 \node[font=\footnotesize] at (3.10,-.24) {Fix $t$ in the previous launch labels};
 \draw[acInk!20] (6.37,-.38)--(6.37,3.92);
 \node[anchor=west,text=acCtrl,font=\small\bfseries] at (6.68,3.58) {The boundary layer misses the test support};
 \node[anchor=west] at (6.68,3.03)
      {$R-h\le |a|\le R,\quad |Y(s,a)-a|<h$};
 \node[anchor=west] at (6.68,2.51)
      {$\Rightarrow\quad |Y(s,a)|\ge R-2h$};
 \node[anchor=west,text=acGold] at (6.68,1.98)
      {$\supp\theta\subset B_{R-3h}(0)$};
 \draw[acInk!20] (6.68,1.61)--(13.88,1.61);
 \node[anchor=west,text=acCtrl,font=\small\bfseries] at (6.68,1.29) {Integral identity without boundary terms};
 \node[anchor=west] at (6.68,.74)
      {$\displaystyle\frac{\dd}{\dd s}\int_{K_0}\theta(Y)\det D_aY\,\dd a=0$};
 \node[anchor=west,text=acFocus,font=\footnotesize] at (6.68,-.08)
      {If $a'$ were missed, the two integrals would be $1$ and $0$};
\end{tikzpicture}
\end{adjustbox}
\caption{A section in the previous labels for the coverage estimate of the final packet. The four circles have radii $R$, $R-h$, $R-2h$, and $R'=R-4h$, from outside to inside. The homotopy moves points in the blue annulus by at most $h$, so they cannot reach the support of the test function in gold. The diagram depicts the displacement bound on the boundary layer. It yields \eqref{eq:coverage} before injectivity of the exact position map is established.}
\label{fig:proof-coverage}
\end{figure}

Note $\partial_j=\partial_{a_j}$, an algebraic subset of the column $i$ line $j$ in a matrix $(\partial_jY_i)_{i,j=1}^3$ represented by $C_{ij}$. Expand the lines along rows and replace row $i$ with row $\ell$, each with
\[
 \partial_sD=\sum_{i,j}C_{ij}\partial_jW_i,\qquad
 \sum_j C_{ij}\partial_jY_\ell=\delta_{i\ell}D .
\]
There is also the Piola identity for row-by-row operations $\sum_j\partial_j C_{ij}=0$. In fact, if $(i,k,l)$ is a cyclic permutation of $(1,2,3)$, then the $i$th row becomes $\nabla_aY_k\times\nabla_aY_l$. Writing the divergence in terms of
\[
 \sum_{(j,m,n)}
 \partial_j\bigl(\partial_mY_k\,\partial_nY_l
                 -\partial_nY_k\,\partial_mY_l\bigr),
\]
The summation involves three loops arranged around $(1,2,3)$. Upon expansion, the terms containing the second-order derivatives of $Y_k$ cancel out with each other. The same applies to the terms containing the second-order derivatives of $Y_l$. Therefore, by applying the product rule and the chain rule
\[
 \begin{aligned}
 \sum_j\partial_j\Bigl(\theta(Y)\sum_i C_{ij}W_i\Bigr)
 &=D\sum_i(\partial_{y_i}\theta)(Y)W_i
       +\theta(Y)\sum_{i,j}C_{ij}\partial_jW_i\\
 &=\partial_s\bigl(\theta(Y)D\bigr).
 \end{aligned}
\]
Every function evaluated at the left end can be smoothly extended to zero. The set of branches is compact and lies within $K_0$. For the $j$th term, integrate along $a_j$ over the entire real line. Both endpoints result in zero. Integrating over the remaining two coordinates also yields zero. Finally, integrate $s$ from zero to one. This leads to the result using Fubini's theorem and the fundamental theorem of calculus.
\[
 \int_{K_0}\theta(F_t(a))\det D_aF_t(a)\dd a
   =\int_{K_0}\theta(a)\dd a .
\]
On the left side, since $F_t(K_0)$ and the branch set do not intersect, the value is zero. On the right side, the value is one, which contradicts the condition. The above calculations still hold when the determinant is zero or changes sign. However, no inverse substitutions were performed for $F_t$. Therefore, each $|a'|\leq R'$ can be written as $F_t(a)$, $a\in K_0$. Thus, $X(t,a')=X_\lambda(t,a)$ follows. This proves \eqref{eq:coverage} for all $t$.
\end{derivation}

\begin{lem}[Step 4. Hessian mass on the exact ray image and in the whole space]\label{lem:step-packet-4}
For $w=u,z$, both squared integrals in \eqref{eq:packetread} have the leading term \eqref{eq:Ipacket}.
\end{lem}
\begin{derivation}
Due to the main term from step two and the $H^2$ error, there is a discrepancy in the entire space.
\begin{equation}\label{eq:packethessian}
 \begin{aligned}
 \nabla^2(u_\lambda-u)
 &=-\cA\sin(\ph/\lambda)P^{\otimes3}+O_{L^2}(\lambda),\\
 \nabla^2(z_\lambda-z)
 &=-\cA\kappa\sin(\ph/\lambda)P^{\otimes2}+O_{L^2}(\lambda).
 \end{aligned}
\end{equation}
Let $F=\cA(P,\kappa)$, $\theta=\ph/\lambda$ hold. Take the first derivative of $W$ twice directly.
\[
 \begin{aligned}
 \partial_{ij}(\lambda^2 F\sin\theta)
 &=-F P_iP_j\sin\theta\\
 &\quad+\lambda\bigl((\partial_i F)P_j+(\partial_j F)P_i
                              +F\partial_{ij}\ph\bigr)\cos\theta
       +\lambda^2(\partial_{ij}F)\sin\theta .
 \end{aligned}
\]
The last two terms are $O(\lambda)$ in $L^2$ by smoothness of the fixed coefficients. Terms of size $\lambda^3$ in $W$ lose at most $\lambda^{-2}$ under two spatial derivatives. Add the bound $\|\nabla^2 E_\lambda\|_2=O(\lambda)$ from \eqref{eq:packeterror} to obtain \eqref{eq:packethessian}. Both leading squared tensor magnitudes have the coefficient $\cA^2\kappa^6$, since $|P^{\otimes3}|^2=\kappa^6$ and $\kappa^2|P^{\otimes2}|^2=\kappa^6$.

Take $R'<R$ to obtain $\supp\cA_0\subset\{|a|\leq R'\}$. According to the third step, both sets of quantities involved are contained within the true image $\Omega_\lambda(t)$. Therefore, regardless of whether the integration region covers the true image or the entire space, the principal term can be transformed using the old coordinates $x=X(t,a)$. Substitute \eqref{eq:amplitude} into the integral expression to obtain the final result.
\[
 \begin{aligned}
 \cA(t,X)^2\kappa(t,X)^6\cD(t,a)
 &=\cA_0(a)^2\kappa(t,X)^6\frac{m(0,x_0+a)}{m(t,X)}\\
 &=\cA_0(a)^2\kappa(t,X)^5\frac{(\rho/c)(0,x_0+a)}{(\rho/c)(t,X)}.
 \end{aligned}
\]
The resulting score is
\[
 \int_{K_0}\cA_0^2\kappa^5
 \frac{(\rho/c)(0,x_0+a)}{(\rho/c)(t,X(t,a))}
              \sin^2(a_1/\lambda)\dd a .
\]
In the above expression, the function that precedes $\sin^2$ is denoted as $F_t(a)$. The integral has no boundary terms, since $\cA_0$ lies within the compact subset of the label domain. Therefore,
\[
 \left|\int F_t\sin^2(a_1/\lambda)\dd a-\frac12\int F_t\dd a\right|
 =\left|\frac{\lambda}{4}\int \partial_{a_1}F_t
                     \sin(2a_1/\lambda)\dd a\right|
 \le \frac{\lambda}{4}\|\partial_{a_1}F_t\|_1 .
\]
This results in a consistent value of \eqref{eq:Ipacket}. Write \eqref{eq:packethessian} as $\nabla^2w_\lambda=\nabla^2w+T_\lambda+R_\lambda$. In the old notation, $\langle\nabla^2w,T_\lambda\rangle$ is written as $\int H_t(a)\sin(a_1/\lambda)\dd a$, where $H_t$ represents a smoothly compacted branch. According to the same integral formula,
\[
 \begin{aligned}
 |\langle\nabla^2w,T_\lambda\rangle|
 &\le \lambda\|\partial_{a_1}H_t\|_1,\\
 \left|\|\nabla^2w_\lambda\|_2^2-\|\nabla^2w\|_2^2-\|T_\lambda\|_2^2\right|
 &\le 2\lambda\|\partial_{a_1}H_t\|_1+
        2(\|\nabla^2w\|_2+\|T_\lambda\|_2)\|R_\lambda\|_2
        +\|R_\lambda\|_2^2=O(\lambda).
 \end{aligned}
\]
All parties agree on the fixed time windows, hence the result is \eqref{eq:packetread}.
\end{derivation}

\end{proof}

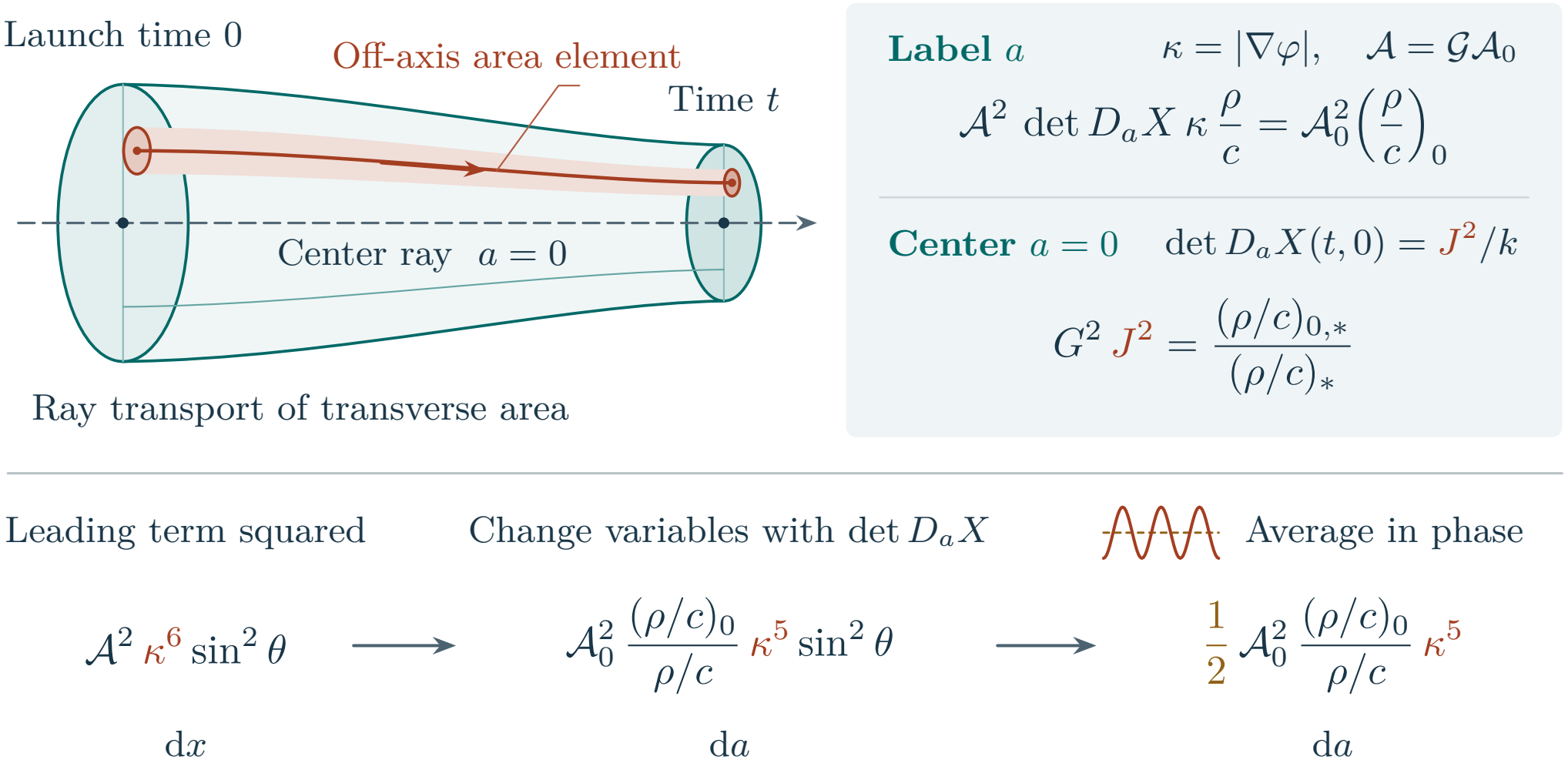
\begin{figure}[!htbp]
  \centering
  \begin{adjustbox}{max width=\linewidth}
\begin{tikzpicture}[
    x=1cm,y=1cm,font=\footnotesize ,text=acInk,
    line cap=round,line join=round,
    actedge/.style={draw=acCtrl,line width=.7pt},
    actflow/.style={draw=acFocus,line width=1.05pt,
      -{Stealth[length=1.9mm,width=1.4mm]}},
    actarrow/.style={draw=acInk!78,line width=.75pt,
      -{Stealth[length=2.0mm,width=1.5mm]}}]
    \path[fill=acCtrl!6]
      (1.04,5.95) .. controls (2.85,5.93) and (4.85,5.45) .. (6.20,5.43)
      -- (6.20,4.09) .. controls (4.85,4.07) and (2.85,3.59) .. (1.04,3.57)
      -- cycle;
    \draw[actedge]
      (1.04,5.95) .. controls (2.85,5.93) and (4.85,5.45) .. (6.20,5.43);
    \draw[actedge]
      (1.04,3.57) .. controls (2.85,3.59) and (4.85,4.07) .. (6.20,4.09);
    \draw[actedge,fill=acCtrl!11] (1.04,4.76)
      ellipse [x radius=.56cm,y radius=1.19cm];
    \draw[actedge,fill=acCtrl!18] (6.20,4.76)
      ellipse [x radius=.32cm,y radius=.67cm];
    \draw[acCtrl!45,thin] (1.04,3.57) -- (1.04,5.95);
    \draw[acCtrl!45,thin] (6.20,4.09) -- (6.20,5.43);
    \draw[acCtrl!60,thin]
      (1.04,4.04) .. controls (2.68,4.05) and (4.69,4.34) .. (6.20,4.36);
    \draw[acInk!75,dash pattern=on 4pt off 2pt,line width=.6pt,
      -{Stealth[length=1.8mm,width=1.35mm]}] (.14,4.76) -- (7.00,4.76);
    \fill[acInk] (1.04,4.76) circle [radius=1.35pt];
    \fill[acInk] (6.20,4.76) circle [radius=1.35pt];
    \node[inner sep=1pt] at (3.61,4.48) {Center ray \(\ a=0\)};
    \path[fill=acFocus!17]
      (1.16,5.58) .. controls (2.95,5.58) and (4.91,5.22) .. (6.27,5.22)
      -- (6.27,4.99) .. controls (4.91,4.99) and (2.95,5.18) .. (1.16,5.18)
      -- cycle;
    \draw[acFocus,fill=acFocus!27,line width=.7pt]
      (1.16,5.38) ellipse [x radius=.115cm,y radius=.20cm];
    \draw[acFocus,fill=acFocus!42,line width=.7pt]
      (6.27,5.105) ellipse [x radius=.066cm,y radius=.115cm];
    \draw[acFocus,line width=.85pt]
      (1.16,5.38) .. controls (2.95,5.38) and (4.91,5.105) .. (6.27,5.105);
    \draw[actflow] (3.26,5.281) -- (4.16,5.210);
    \fill[acFocus] (1.16,5.38) circle [radius=1.02pt];
    \fill[acFocus] (6.27,5.105) circle [radius=1.02pt];
    \draw[acFocus!85,thin] (4.25,5.21) -- (4.78,5.94) -- (4.96,5.94);
    \node[text=acFocus,anchor=south] at (4.34,5.96) {Off-axis area element};
    \node at (1.04,6.39) {Launch time \(0\)};
    \node at (6.20,5.83) {Time \(t\)};
    \node[anchor=west] at (.12,3.15)
      {Ray transport of transverse area};
    \path[fill=acPale,rounded corners=2.5pt] (7.25,2.92) rectangle (13.40,6.65);
    \node[anchor=west,text=acCtrl] at (7.47,6.26)
      {\textbf{Label} \(a\)};
    \node[anchor=east] at (13.16,6.26) {\(\kappa=|\nabla\ph|,\quad \cA=\cG\cA_0\)};
    \node[font=\small] at (10.325,5.59)
      {\(\displaystyle \cA^2\,\det D_aX\,\kappa\,\frac{\rho}{c}
                  =\cA_0^2\Bigl(\frac{\rho}{c}\Bigr)_0\)};
    \draw[acInk!20,line width=.5pt] (7.54,4.98) -- (13.11,4.98);
    \node[anchor=west,text=acCtrl] at (7.47,4.59) {\textbf{Center} \(a=0\)};
    \node[anchor=east] at (13.16,4.59)
      {\(\det D_aX(t,0)=\textcolor{acFocus}{J^2}/k\)};
    \node[font=\small] at (10.325,3.70)
      {\(\displaystyle G^2\,\textcolor{acFocus}{J^2}
        =\frac{(\rho/c)_{0,*}}{(\rho/c)_*}\)};
    \draw[acInk!32,line width=.55pt] (.05,2.61) -- (13.40,2.61);
    \node at (1.58,2.10) {Leading term squared};
    \node at (6.25,2.10) {Change variables with \(\det D_aX\)};
    \draw[acGold,line width=.55pt,dash pattern=on 1.4pt off 1.4pt]
      (9.46,2.10) -- (10.45,2.10);
    \draw[acFocus,line width=.75pt]
      plot[domain=0:1,samples=73,variable=\acAngle]
        ({9.46+.99*\acAngle},{1.88+.44*(sin(540*\acAngle))^2});
    \node[anchor=west] at (10.54,2.10) {Average in phase};
    \node[font=\small] at (1.58,1.13)
      {\(\displaystyle \cA^2\,\textcolor{acFocus}{\kappa^6}\sin^2\theta\)};
    \draw[actarrow] (3.02,1.13) -- (3.90,1.13);
    \node[font=\small] at (6.25,1.13)
      {\(\displaystyle \cA_0^2\,\frac{(\rho/c)_0}{\rho/c}\,
                   \textcolor{acFocus}{\kappa^5}\sin^2\theta\)};
    \draw[actarrow] (8.55,1.13) -- (9.40,1.13);
    \node[font=\small] at (11.43,1.13)
      {\(\displaystyle \textcolor{acGold}{\frac12}\, \cA_0^2
                  \,\frac{(\rho/c)_0}{\rho/c}\,\textcolor{acFocus}{\kappa^5}\)};
    \node at (1.58,.29) {\(\mathrm{d}x\)};
    \node at (6.25,.29) {\(\mathrm{d}a\)};
    \node at (11.43,.29) {\(\mathrm{d}a\)};
  \end{tikzpicture}
\end{adjustbox}
  \caption{Wave action and second-order mass of the final packet in the previous ray chart. In the upper panel, the section is taken at unscaled time \(0,t\). The star marks the thermodynamic quantity at the axial center, and $\cG$ is the square-root factor in ~\eqref{eq:amplitude}, with $G=\cG(t,0)$. The lower panel averages over fast oscillations in \(\theta=a_1/\lambda\) along the label \(a_1\). The transverse area factor cancels as in the formula.}
  \label{fig:action}
\end{figure}

Figure ~\ref{fig:action} illustrates the roles of substitution and oscillation in deriving formula ~\eqref{eq:packetread} from formula ~\eqref{eq:packethessian}. On the axis $\kappa=k$ and $\cD=J^2/k$, the geometric weights are $G^2J^2k^5$. This identity holds true for amplitude multipliers, even when the envelope is zero on the axis.

\subsection{Fourth-order corrections and variation of ray directions}

\begin{prop}[Embedding of the exact ray image and frequency variation]\label{prop:packetgeometry}
Under the definition of ~\ref{setup:packet}, let
\[
 q_\lambda(0+x_0+a)=\lambda^3 b_{\rm in}(a)\cos(a_1/\lambda),
 \qquad b_{\rm in}\in C_c^\infty(\operatorname{int}K_0,\R).
\]
Assume that one of the following conditions is met.
\begin{enumerate}
\item
$b_{\rm in}(a)=(N\cA/c)(0,x_0+a)$.
\item
The negative Hamilton radius emitted from the same $x_0+a,e_1$ has a smooth coordinate over the entire $[0,T]$ in an open neighbourhood containing $K_0$. Its phase $\ph_-$ retains the label $a_1$ and its gradient is negative-ray co-direction, $\kappa_-=|\nabla\ph_-|>0$ and $N\ph_-=c\kappa_-$.
\end{enumerate}
Proposition ~\ref{prop:packet} has the following properties for its exact solutions. Let $\nu_\lambda=P_\lambda/|P_\lambda|$ and $\nu=P/|P|$ be given. On $[0,T]\times K_0$,
\begin{equation}\label{eq:stronggeometry}
 \|X_\lambda-X\|_{C_tC_a^1}
 +\|\nu_\lambda-\nu\|_{C_tC_a^1}
 =O(\sqrt\lambda).
\end{equation}
A sufficiently small $\lambda$ correspondence $X_\lambda(t,\cdot)$ is a positively oriented embedding, with minimal odd values and
\[
 \frac{|X_\lambda(t,a)-X_\lambda(t,\widetilde a)|}
      {|a-\widetilde a|},\qquad a\ne\widetilde a,
\]
Both have a consistent lower bound. The volume determinant and the area factor for the same surface area tend to the same old value. In addition,
\begin{equation}\label{eq:sharpfrequency}
 \begin{aligned}
 \sup_{t,a}\big||P_\lambda|-|P|\big|&=O(\lambda),\\
 \nabla_a\log\frac{|P_\lambda|}{|P|}(t,a)
 &=e_1\sin(a_1/\lambda)
     \int_0^t\beta(\cA\kappa^2)(\sigma,X(\sigma,a))\dd\sigma
       +O(\sqrt\lambda).
 \end{aligned}
\end{equation}
If both $\beta>0$ and $\cA_0$ are non-zero at some point, then for every fixed $t>0$, $D_aP_\lambda(t,\cdot)$ will not converge to $D_aP(t,\cdot)$ uniformly.

The first context can be used in the same context as the one chosen for condition one $b_{\rm in}$ and the second that satisfies condition two. If the two initial positions, label balls and $\cA_0$ are identical, then both initial velocities and additional points of $z$ are identical and each has the above forward ray geometry.
\end{prop}

\begin{proof}
\begin{lem}[Step 1. A compatible fourth-order approximation]\label{lem:step-packet-geometry-1}
The harmonic correctors in \eqref{eq:correctors} give the approximation \eqref{eq:fourthcandidate} with the prescribed initial data.
\end{lem}
\begin{derivation}
Memory $\theta=\ph/\lambda$, $v_+=u+cP/\kappa$. If only the first element is retained, there will still be three remaining elements after transfer eliminates the second element. The next step is to calculate its three components: linear scalar residuals containing $\cos\theta$, secondary scalar residuals containing $\sin(2\theta)$ and dynamic residuals along $P$. Thus, two corrections are given to the signal plus $\sin\theta,\cos(2\theta)$ resulting from a fast-conducting number respectively $\cos\theta,\sin(2\theta)$; Give $z$ plus a correction of $\sin^2\theta$ by removing the dynamic element from $\partial_\theta\sin^2\theta=2\sin\theta\cos\theta$. A reverse correction is required if the initial measurement of the specified three phases is different: under the same initial phase, the symbols with negative propagation $N\ph_\pm$ are opposite, so that when two forces add up to zero on the initial side, their initial measurement changes can still be superimposed. Definition of the scale amplitude on a positive coordinate $F_0$
\[
 \cT F_0
 =2m(\partial_t+v_+\cdot\nabla)F_0+
                 (\partial_tm+\Div(mv_+))F_0 .
\]
Under condition two, let $\theta_-=\ph_-/\lambda$, $v_-=u-c\nabla\ph_-/\kappa_-$, and $m_-=(\rho/c)\kappa_-$ be defined. Define $\cT_-$ using $m_-,v_-$. Let $b_*^{\rm in}(a)=(N\cA/c)(0,x_0+a)$ be assigned a value. Determine the real amplitude $B_1,B_2$ in the positive coordinate system.
\begin{equation}\label{eq:correctors}
 \begin{aligned}
 \cT B_1&=\cL\cA,&
 B_1(0,x_0+a)&=(b_*^{\rm in}(a)-b_{\rm in}(a))/2,\\
 \cT B_2&=-\frac{\rho}{2c}\beta\kappa^3\cA^2,&
 B_2(0)&=0 .
 \end{aligned}
\end{equation}
Under condition two, another solution is required.
\[
 \cT_-B_-=0,\qquad B_-(0,x_0+a)=-B_1(0,x_0+a).
\]
In the conditions, the entire negative term can be omitted.

In their respective ray coordinates, these are all scalar linear differential equations with positive leading coefficients. The initial values and source terms are compatible with the corresponding transport patterns described in $\supp\cA_0\cup\supp b_{\rm in}$. For $\cL\cA$, this is because on the open sets outside the transport support, both $\cA$ and its derivatives are zero. According to the integral factor formula, all corrective amplitudes are smooth and possess the properties of the aforementioned support. In particular, after multiplying by the corresponding oscillating functions, these amplitudes can be smoothly extended to zero.

Definition
\begin{equation}\label{eq:fourthcandidate}
 \begin{aligned}
 \Psi&=\lambda^3\cA\cos\theta+
       \lambda^4(B_1\sin\theta+B_2\cos(2\theta)+B_-\sin\theta_-),\\
 Q_0&=-\frac{\beta\kappa^2\cA^2}{2c}\sin^2\theta,\\
 V_*&=B+(-\nabla\Psi,N\Psi/c)+(0,\lambda^4Q_0).
 \end{aligned}
\end{equation}
In condition one, $B_-=0$ is taken, and $\theta_-$ is omitted. At the initial moment, the additional fourth-order potential is zero, resulting in zero initial velocities. Due to $N\ph(0)=-c(0)$ and $N\ph_-(0)=c(0)$, the coefficient of $\lambda^3\cos(a_1/\lambda)$ in the initial value $z$ becomes
\[
 b_*^{\rm in}-B_1(0)+B_-(0)=b_{\rm in}.
\]
Under the conditions specified in $B_1(0)=B_-(0)=0$, this formula still holds true. The remaining initial differences are equal to $O(\lambda^4)$ in $H_\lambda^5$.
\end{derivation}

\begin{lem}[Step 2. The fourth-order residual and rank-one Hessian]\label{lem:step-packet-geometry-2}
The residual obeys \eqref{eq:fourthres}. The difference of the two Hessians has the rank-one leading term \eqref{eq:rankone}.
\end{lem}
\begin{derivation}
In this proof, $O_*(\lambda^j)$ indicates that on a bounded set of branches, the supremum of the derivatives up to the fifth order of $(\lambda\partial_x)^a$ is equal to $O(\lambda^j)$. The following product expansion holds for any higher-order derivatives, if necessary.

According to \eqref{eq:linearization}, the linear momentum terms associated with potential changes are zero, while the scalar terms are given by $(c/\rho)\cL\Psi$. For any smooth amplitude $F_0$, as well as sine or cosine functions $f$,
\[
 \cL(F_0f(\ph/\lambda))
 =(\cL F_0)f(\ph/\lambda)
       -\lambda^{-1}(\cT F_0)f'(\ph/\lambda).
\]
Terms that involve two derivatives are eliminated from the phase equations. The transport terms corresponding to negative coordinates are taken to have a positive sign, as described in $(\rho/c^2)N\ph_-=m_-$. Combining this with $\cT\cA=0$, the third-order linear scalar terms derived from $\Psi$ are divided by $\lambda^3$.
\[
 \frac c\rho
 [(\cL\cA-\cT B_1)\cos\theta+2(\cT B_2)\sin(2\theta)].
\]
The negative term does not have a third-order contribution, as described in $\cT_-B_-=0$.

The linear change for $(0,\lambda^4Q_0)$ is
\[
 \lambda^3 c(P,-\kappa)\partial_\theta Q_0+O_*(\lambda^4).
\]
Record $(w_1,w_2)=V_*-B$. By \eqref{eq:fourthcandidate},
\[
 \begin{aligned}
 (w_1,w_2)&=\lambda^2\cA(P,\kappa)\sin\theta+O_*(\lambda^3),\\
 \partial_j(w_1,w_2)
 &=\lambda\cA(P,\kappa)P_j\cos\theta+O_*(\lambda^2).
 \end{aligned}
\]
Therefore, the complete secondary transformation is
\[
 \begin{aligned}
 &((w_1\cdot\nabla)w_1+\alpha w_2\nabla w_2,\
                 (w_1\cdot\nabla)w_2+\alpha w_2\Div w_1)\\
 &\qquad=\lambda^3\beta\cA^2\kappa^2(P,\kappa)
                      \sin\theta\cos\theta+O_*(\lambda^4).
 \end{aligned}
\]
The third-order terms in momentum cancel out due to the following equation:
\[
 c\partial_\theta Q_0=-\beta\kappa^2\cA^2\sin\theta\cos\theta .
\]
The quadratic main term of the scalar quantity is doubled, leaving $\lambda^3\beta\cA^2\kappa^3\sin(2\theta)$. This is precisely eliminated by the equation in \eqref{eq:correctors}, where $B_2$ plays a role. The equation in $B_1$ eliminates the remaining cosine terms. Expand the quadratic expression into a form that represents the order of the coefficients. Let $W_+$ represent the state increment caused by $\lambda^3\cA\cos\theta$, and $W_{\rm corr}$ represent the remaining state increments (including those with negative signs). Using \eqref{eq:fourthcandidate} and the formula for scale derivatives,
\[
 \begin{aligned}
 & W_+=O_*(\lambda^2),\quad \nabla W_+=O_*(\lambda),\quad
 W_{\rm corr}=O_*(\lambda^3),\quad
 \nabla W_{\rm corr}=O_*(\lambda^2),\\
 & W_+\nabla W_{\rm corr}=O_*(\lambda^4),\qquad
 W_{\rm corr}\nabla W_+=O_*(\lambda^4),\qquad
 W_{\rm corr}\nabla W_{\rm corr}=O_*(\lambda^5).
 \end{aligned}
\]
The Leibniz rule gives these estimates even where the two phase supports overlap. In the linear terms for the fourth-order potentials, $\cT,\cT_-$ account for one fast and one slow derivative, and the eikonal equations cancel the terms with two fast derivatives. The remaining $\lambda^4\cL B_j$ terms are fourth order. The equations for $Q_0$ and the transport equations in \eqref{eq:correctors} have already canceled the first fast derivative of $\lambda^4Q_0$ and the third-order transport terms. All remaining terms are supported in a bounded set $S_t$, and $\|D_\lambda^a\cF(V_*)\|_2\le |S_t|^{1/2}\|D_\lambda^a\cF(V_*)\|_\infty$ for $|a|\le5$, with $\sup_t|S_t|<\infty$. Hence
\begin{equation}\label{eq:fourthres}
 \|\cF(V_*)\|_{C_tH_\lambda^5}=O(\lambda^4).
\end{equation}

The fixed background and the product rule give a uniform bound on the integrated scaled supremum norms of the approximate gradient. Applying Lemma~\ref{lem:comparison} with the fourth-order initial mismatch gives
\[
 \|\nabla^j(B_\lambda-V_*)\|_{C_tL^\infty}
            =O(\lambda^{5/2-j}),\qquad j=0,1,2 .
\]
Smooth uniqueness identifies this solution with the one in Proposition~\ref{prop:packet}. In particular, the state perturbation is $O(\lambda^2)$, its gradient is $O(\lambda)$, and
\begin{equation}\label{eq:rankone}
 \partial_{ij}(u_\lambda-u,z_\lambda-z)
 =-\cA(P,\kappa)P_iP_j\sin\theta+O(\sqrt\lambda)
\end{equation}
It holds true throughout the entire space.
\end{derivation}

\begin{lem}[Step 3. Variations of exact ray positions and directions]\label{lem:step-packet-geometry-3}
Projecting perpendicular to the covector controls its direction by \eqref{eq:direction}, with the rank-one term accounted for. The ensuing position and direction errors satisfy \eqref{eq:improvedrays}.
\end{lem}
\begin{derivation}
Proposition~\ref{prop:packet} keeps the exact rays in a fixed compact subset of the previous chart. With the improved $C_x^1$ bound $O(\lambda)$ on the state error, integrating the difference of the Hamilton equations yields
\begin{equation}\label{eq:improvedrays}
 \sup_{t,a}(|X_\lambda-X|+|P_\lambda-P|)=O(\lambda).
\end{equation}
Due to the existence of a positive lower bound in the old $|P|$,
\[
 \nu_\lambda-\nu=O(\lambda),\qquad
 \nu_\lambda-P(t,X_\lambda)/\kappa(t,X_\lambda)=O(\lambda).
\]

For the spatial point $x$ and unit vector $e$, let
\[
 \Pi_e=I-e\otimes e,\qquad R_e=(\nabla u)^te+\nabla c .
\]
The subscript $\lambda$ indicates the corresponding new coefficients. As indicated in \eqref{eq:ham} and $P'=-|P|R_\nu$, the derivatives of $|P|$ and $P/|P|$ are given respectively.
\[
 \frac{\dd}{\dd t}|P|=\nu\cdot P'=-|P|\nu\cdot R_\nu,\qquad
 \nu'=\frac{P'-\nu(\nu\cdot P')}{|P|}
     =-(I-\nu\otimes\nu)R_\nu .
\]
By combining the position equations, we obtain
\begin{equation}\label{eq:direction}
 (X',\nu')=(u+ce,-\Pi_e R_e),\qquad
 (\log|P|)'=-e\cdot R_e
\end{equation}
Evaluate the right-hand sides at $(x,e)=(X,\nu)$. The exact perturbed rays satisfy the corresponding system with the new coefficients. To differentiate in $e$, use the same polynomial expressions in a neighborhood of the unit sphere.

The only fluid second derivatives in the linearized position and direction equations come from $\partial_{x_j}R_e$. For fixed $e$, the $\ell$th component of $R_e$ is $\sum_m(\partial_\ell u_m)e_m+\alpha\partial_\ell z$. Differentiate in $x_j$ and use \eqref{eq:rankone} to obtain
\[
 \begin{aligned}
 \partial_j(R_{e,\lambda}-R_e)_\ell
 &=\sum_m e_m\partial_{j\ell}(u_{\lambda,m}-u_m)
                      +\alpha\partial_{j\ell}(z_\lambda-z)\\
 &=-\cA\bigl(\textstyle\sum_m e_m P_m+\alpha\kappa\bigr)
         P_\ell P_j\sin\theta+O(\sqrt\lambda).
 \end{aligned}
\]
Thus
\begin{equation}\label{eq:rankoneR}
 \partial_{x_j}(R_{e,\lambda}-R_e)
 =-\cA(P\cdot e+\alpha\kappa)P P_j\sin\theta+O(\sqrt\lambda).
\end{equation}
At position $(X_\lambda,\nu_\lambda)$,
\[
 \Pi_{\nu_\lambda}P
 =\kappa\Pi_{\nu_\lambda}(P/\kappa-\nu_\lambda),
 \qquad
 |\Pi_{\nu_\lambda}P|\le\kappa|P/\kappa-\nu_\lambda|=O(\lambda).
\]
After projection the difference of the spatial derivatives is $O(\sqrt\lambda)$. The derivatives in the unit direction use only first fluid derivatives, so their difference at the same point is $O(\lambda)$. Evaluating the old coefficients along the previous ray instead of the new ray costs another $O(\lambda)$ by smoothness and \eqref{eq:improvedrays}.

Therefore, the linear variation equations for $(D_aX_\lambda,D_a\nu_\lambda)$ and $(D_aX,D_a\nu)$ have the same initial conditions. Let the variation be denoted as $Y_\lambda,Y$, and the coefficient matrix as $M_\lambda,M$. Then
\[
 \begin{gathered}
 (Y_\lambda-Y)'=M_\lambda(Y_\lambda-Y)+(M_\lambda-M)Y,\qquad
 (Y_\lambda-Y)(0)=0,\\
 \|Y_\lambda-Y\|_{C^0_{t,a}}
 \le T e^{T\|M_\lambda\|_\infty}\|M_\lambda-M\|_\infty
                     \|Y\|_\infty \lesssim\sqrt\lambda .
 \end{gathered}
\]
This gives the value \eqref{eq:stronggeometry}.

The minimal singular value of the old position mapping has a positive lower bound on the interval $[0,T]\times K_0$. For tags that are close to each other, by integrating along the line connecting them, subtracting the derivative at the first endpoint, and utilizing the uniform continuity of the derivative, the remainder can be minimized to half of the minimal singular value lower bound, multiplied by the distance between the tags. For tags with a fixed positive lower bound on the distance between them, the compactness and the injectivity of the old position mapping provide a positive lower bound on the ratio of distances. Combining these two aspects, the old position mapping maintains a uniform lower bound on the ratio of distances over the entire closed ball. Integrating along the line in $D_aX_\lambda-D_aX$, it can be shown from \eqref{eq:stronggeometry} that this lower bound remains positive for sufficiently small values of $\lambda$. The minimal singular value lower bound is also maintained by the same formula. Therefore, the new position mapping is an embedding. The determinant and the cross-product norm of the two columns are continuously dependent on the matrix; thus, the area and volume factors converge and have a positive orientation.
\end{derivation}

\begin{lem}[Step 4. The unprojected frequency and the phase estimate]\label{lem:step-packet-geometry-4}
The remaining variation in the covector is estimated through the logarithm of its magnitude. This gives the phase estimate \eqref{eq:phaseaccuracy}.
\end{lem}
\begin{derivation}
To evaluate the leading Hessian term on the exact ray image, we need the value of the previous phase at $X_\lambda(t,a)$ in terms of the label $a$. The eikonal equation \eqref{eq:phase} holds in the previous medium, and the Hamilton equation \eqref{eq:ham} for $X_\lambda$ holds in the perturbed medium. Thus
\[
 \partial_t\ph=-u\cdot\nabla\ph-c|\nabla\ph|,\qquad
 X_\lambda'(t,a)=(u_\lambda+c_\lambda\nu_\lambda)(t,X_\lambda(t,a)).
\]
At $X_\lambda(t,a)$ set $P=\nabla\ph(t,X_\lambda(t,a))$ and $\kappa=|P|$, and put $\nu_\lambda=P_\lambda(t,a)/|P_\lambda(t,a)|$. Apply the chain rule to the previous phase along the exact ray. Evaluate both sets of fluid coefficients at $X_\lambda(t,a)$.
\begin{equation}\label{eq:truephasechain}
 \begin{aligned}
 \frac{\dd}{\dd t}\ph(t,X_\lambda(t,a))
 &=\partial_t\ph(t,X_\lambda)+P\cdot X_\lambda'\\
 &=-u\cdot P-c\kappa+P\cdot u_\lambda+c_\lambda P\cdot\nu_\lambda\\
 &=P\cdot[(u_\lambda-u)+(c_\lambda-c)\nu_\lambda]\\
 &\quad+c\kappa[(P/\kappa)\cdot\nu_\lambda-1].
 \end{aligned}
\end{equation}
The state estimate bounds the first term by $|P|(\|u_\lambda-u\|_\infty+\|c_\lambda-c\|_\infty)\lesssim\lambda^2$. For the second term, the unit vectors $\nu_{\rm old}=P/\kappa$ and $\nu_\lambda$ satisfy
\[
 \nu_{\rm old}\cdot\nu_\lambda-1
 =-\tfrac12|\nu_{\rm old}-\nu_\lambda|^2 .
\]
According to \eqref{eq:improvedrays}, in the actual position $|\nu_{\rm old}-\nu_\lambda|\lesssim\lambda$; here, we first compare the old and new covariance vectors with the same labels. Then, using the spatial smoothness of the old phases, we can shift the old value points to $X_\lambda$. Using the initial labels $\ph(0,X_\lambda(0,a))=a_1$, we obtain
\[
 |\ph(t,X_\lambda(t,a))-a_1|\le C T\lambda^2,\qquad
 |\sin(\ph(t,X_\lambda)/\lambda)-\sin(a_1/\lambda)|
 \le \lambda^{-1}|\ph(t,X_\lambda)-a_1|.
\]
So
\begin{equation}\label{eq:phaseaccuracy}
 \sin(\ph(t,X_\lambda)/\lambda)
 =\sin(a_1/\lambda)+O(\lambda).
\end{equation}

Take the spatial derivative of the last right-hand corner at \eqref{eq:direction} at the fixed point $e$. According to \eqref{eq:rankoneR}, the perturbation of the $j$th component is
\[
 \cA(P\cdot e+\alpha\kappa)(P\cdot e)P_j\sin\theta+O(\sqrt\lambda).
\]
On $(X_\lambda,\nu_\lambda)$, the coefficient after removing the $P_j$ and sine factor is equal to $O(\lambda)$ compared to $\beta\cA\kappa^2$ on the old trajectory. Specifically, let $S(t,x,e)=-e\cdot R_e$, $S_\lambda(t,x,e)=-e\cdot R_{e,\lambda}$, and $Z=(X,\nu)$, $Z_\lambda=(X_\lambda,\nu_\lambda)$. Differentiate the frequency expression of \eqref{eq:direction} with respect to the label $a$, and subtract the old coefficients from the same true trajectory.
\[
 \begin{aligned}
 \partial_t\nabla_a\log\frac{|P_\lambda|}{|P|}
 &=(D_aX_\lambda)^t\nabla_x(S_\lambda-S)(Z_\lambda)
  +(D_a\nu_\lambda)^t\nabla_e(S_\lambda-S)(Z_\lambda)\\
 &\quad +(D_aZ_\lambda-D_a Z)^t\nabla_{x,e}S(Z)
  +(D_aZ_\lambda)^t[\nabla_{x,e}S(Z_\lambda)-\nabla_{x,e}S(Z)] .
 \end{aligned}
\]
The last three terms are $O(\lambda)$, $O(\sqrt\lambda)$, and $O(\lambda)$. The bounds follow in order from the state error in $C^1$, the estimate \eqref{eq:stronggeometry}, and smoothness of the previous speed together with \eqref{eq:improvedrays}. In the first term, the leading vector contracts to
\[
 (D_aX_\lambda)^t\nabla\ph(t,X_\lambda)
 =(D_aX)^t\nabla\ph(t,X)+O(\sqrt\lambda)=e_1+O(\sqrt\lambda).
\]
According to \eqref{eq:phaseaccuracy}, the first term is equal to $e_1\sin(a_1/\lambda)\,\beta(\cA\kappa^2)(t,X(t,a))+O(\sqrt\lambda)$. Integrating from the same initial covector yields the second equation in \eqref{eq:sharpfrequency}. The first equation is given by \eqref{eq:improvedrays}.

If $\cA_0$ is nonzero somewhere and $\beta>0$, then for any fixed $t>0$ the absolute value of $\int_0^t\beta\cA\kappa^2$ has a positive lower bound on a small ball of labels. Indeed, the transport factor in \eqref{eq:amplitude} is strictly positive and preserves the sign of $\cA_0$ along a ray. For every sufficiently small $\lambda$, some label in this ball satisfies $\sin(a_1/\lambda)=1$. The label gradient of the logarithmic frequency ratio therefore fails to converge uniformly to zero. Uniform convergence of $D_aP_\lambda$ to $D_aP$ would imply just such convergence by the chain rule and the positive lower bound on the covector magnitudes. This is a contradiction.

Finally, the initial velocity increment depends solely on $\cA_0$, the launch plane, and $\lambda$. The initial $z$ increment also depends on the jointly selected $b_{\rm in}$. Therefore, the coefficients selected under condition one can be directly applied to the other branch that meets condition two. The actual initial values added to both branches are exactly the same.
\end{derivation}

\end{proof}

\begin{rem}\label{rem:direction}
In proposition ~\ref{prop:packetgeometry}, the variations in position and unit direction are sufficient to control the geometry of the beam. The derivative of the logarithmic frequency label retains an oscillation term that does not tend to zero. Subsequent readings and calculations do not rely on the convergence of the full covector's label derivatives.
\end{rem}

\section{The Final Packet in Physical Variables on Two Backgrounds}\label{sec:amplification}

We choose one launch envelope and one wavelength for the two coarse backgrounds. The single-background estimates of Propositions~\ref{prop:packet} and \ref{prop:packetgeometry} apply to each branch. Proposition~\ref{prop:amplify} then converts the squared Hessian contribution to physical coordinates, where its leading term is $\tfrac12(1+o(1))\Lambda^2\eta^5k_i^5$. The next section combines this formula with the distinct sizes of $k_f(L)$ and $k_g(L)$ produced by the iteration.

\begin{prop}[Endpoint amplification on two background flows]\label{prop:amplify}
Fix $\gamma>-1$ and $\rb,\cb>0$. Consider a list of parameters; omit the column indicators, as required.
\[
 \eta\to0,\qquad 0<d\leq1,\qquad 0<L<T<\infty,\qquad
 dT=O(1),\qquad \Lambda\geq1,\qquad \eta^{5/2}\Lambda\to0 .
\]
Suppose $B_i=(u_i,z_i)\in C_t\Hs$, $i=f,g$, are smooth axisymmetric, irrotational coarse solutions with positive density on $[0,T]\times\R^3$, satisfying
\begin{equation}\label{eq:coarsehyp}
 \begin{gathered}
 \rho_f(0)=\rho_g(0),\qquad
 \sup_t\|B_i(t)\|_{H^2}=o(\sqrt d),\\
 u_i(0)=-\nabla\Phi_{i,0},\qquad
 d^{5/2}\|\Phi_{i,0}\|_2=o(1).
 \end{gathered}
\end{equation}
Forward rays are emitted from the common point $x_*e_1+a,e_1$ at both ends. Assume that the position of the center changes to $\diag(1/k_i,J_i,J_i)$. $k_i,J_i$ remains positive throughout the entire time window.
\[
 \eta k_f(L)\longrightarrow1,\qquad
 \sup_{0\leq t\leq T}k_g(t)=O(1).
\]

There are two smooth axisymmetric, irrotational exact solutions $(\widetilde u_i,\widetilde\rho_i)$ on $[0,dT]\times\R^3$, with potentials $\widetilde\Phi_i$ satisfying \eqref{eq:potential}. Write $\widetilde z_i=z(\widetilde\rho_i)$. Relative to the rescaled coarse solutions, both branches use identical initial increments in velocity and in $z$, and hence retain identical initial density. Before scaling, the added initial potential is $\lambda^3\cA_0(a)\cos(a_1/\lambda)$, with $\lambda\to0$. The envelope $\cA_0$ is real, smooth, axisymmetric, compactly supported in the interior of the closed ball $K_0$ centered at the origin, and satisfies
\begin{equation}\label{eq:finalnormalization}
 \|\cA_0\|_2=\sqrt d\,\eta^{5/2}\Lambda .
\end{equation}
These additional initial values can be set to zero in the neighborhood of the central emission point. The radius of each sphere is positive, and it is allowed to vary from column to column.

The quantity in \eqref{eq:ordenergy} tends to zero initially on both branches and uniformly throughout the physical time window on the control branch. For each fixed $0\leq s<2$, the quantity in \eqref{eq:besselenergy} tends to zero uniformly on the full window on both branches. The density converges uniformly to $\rb$.

Let $S_i(\tau)$ represent the true ray patterns emitted from $y=dx_*e_1+b$ and $|b|\leq dR$. Let $R$ represent the radius of $K_0$. At $[0,T]$, for $w_i=u_i,z_i$ and the corresponding true physical field $\widetilde w_i$, it holds that
\begin{equation}\label{eq:amplifyformula}
 \begin{aligned}
 \int_E|\nabla_y^2\widetilde w_i(dt)|^2\dd y
 &=\int_E|\nabla_y^2[w_i(t,\cdot/d)]|^2\dd y\\
 &\quad+(1+o(1))\frac{\Lambda^2\eta^5 k_i(t)^5}{2},
 \end{aligned}
\end{equation}
Among them, $E=S_i(dt)$ or $\R^3$. At the moment $dL$, $f$ satisfies the conditions for both sets.
\begin{equation}\label{eq:amplifysix}
 \begin{gathered}
 \|\nabla_y^2\widetilde u_f\|_{L^2(E)},\qquad
 \|\nabla_y^3\widetilde\Phi_f\|_{L^2(E)},\qquad
 \|\nabla_y^2\widetilde z_f\|_{L^2(E)},\\
 \frac{\cb}{\rb}\|\nabla_y^2\widetilde\rho_f\|_{L^2(E)},\qquad
 \frac1{\cb}\|\nabla_y^2\fh(\widetilde\rho_f)\|_{L^2(E)},\qquad
 \frac1{\cb}\|\nabla_y^2\partial_\tau\widetilde\Phi_f\|_{L^2(E)}
 \quad\sim\frac{\Lambda}{\sqrt2}.
 \end{gathered}
\end{equation}
That is, every listed quantity is asymptotically equivalent to $\Lambda/\sqrt2$.

The covector patterns on the two real beams of radiation are consistent.$(1+o(1))k_i(t)$ $f$ The true position of the branches is mapped to a positively oriented embedded, with their smallest odd-values, area factors and volume factors corresponding respectively to
\[
 (1+o(1))\min(1/k_f,J_f),\qquad
 (1+o(1))J_f^2,\qquad
 (1+o(1))J_f^2/k_f .
\]
If the negative Hamilton rays of $g$ are emitted from the same initial conditions, and the variation in the central position remains non-singular throughout the entire time interval, then the rays of $g$ also satisfy these three geometric properties. Let $\widetilde k_i(dt),\widetilde J_i(dt)$ represent the central frequency and lateral position variations of the exact solutions. Given any positive tolerance sequence $\delta_n$, these conditions can be satisfied simultaneously.
\begin{equation}\label{eq:amplifytol}
 \begin{aligned}
 &\|\widetilde k_i(d\,\cdot)-k_i\|_{C^1[0,T]}
 +\|1/\widetilde k_i(d\,\cdot)-1/k_i\|_{C^1[0,T]}\\
 &\qquad+\|\widetilde J_i(d\,\cdot)-J_i\|_{C^1[0,T]}
 \leq\delta_n .
 \end{aligned}
\end{equation}
If $J_f(L)\sim\eta$ holds true, then at the time of observation, the three geometric quantities related to $f$ will asymptotically approach $\eta,\eta^2,\eta^3$.

When $L\sim1/(A_*\eta^2)$, $T=L+C_*\log(1/\eta)$ are satisfied, and $A_*,C_*>0$ remains constant, as long as \eqref{eq:coarsehyp} holds true for the corresponding scales, this proposition applies to both $d=\eta^3$ and $d=t_*/L$.
\end{prop}

\begin{proof}
\begin{lem}[Step 1. The common aperture, envelope, and initial data]\label{lem:step-amplify-1}
The two thermodynamic weights satisfy \eqref{eq:thermalnear}. The common data for the final packet are given by \eqref{eq:finalcommon}.
\end{lem}
\begin{derivation}
By \eqref{eq:coarsehyp} and $H^2\subset L^\infty$, the coarse solutions have $z_i$ uniformly $o(1)$ on the entire window. The inversion formula \eqref{eq:inverse} gives a common compact range of positive densities. The ratio of thermodynamic quantities at any two evaluation points satisfies
\begin{equation}\label{eq:thermalnear}
 \frac{(\rho_i/c_i)(0,x)}{(\rho_i/c_i)(t,x')}=1+o(1)
\end{equation}
with error independent of $x,x',t$.

Proposition ~\ref{prop:axis} gives smooth forward ray coordinates on both branches. On the required $g$ backward branch, nonsingularity of the central position variation and positive orientation at launch give $J_g^->0$. The estimate
\[
 |(\log|P^-|)'|\leq\|\nabla u_g\|_\infty+\|\nabla c_g\|_\infty
\]
shows directly that the central covector stays finite and nonzero on the fixed interval. The smooth Hamiltonian equations give smooth dependence on nearby labels. Shrink the label ball until the position differential differs from its central value by at most half the uniform lower bound on the smallest central singular value. Integration along line segments gives injectivity and the inverse Lipschitz bound. Homogeneity of degree one gives $(P^-\cdot\partial_{a_j}X^-)'=0$. The phase defined by keeping the first label therefore has gradient $P^-$ and satisfies the backward eikonal equation. This verifies the backward-coordinate condition in Proposition ~\ref{prop:packetgeometry}.

Fix the sequence index $n$. Let $\mathcal G_i(t,a)$ collect $|P_i|,\sigma_{\min}(D_aX_i),|\partial_{a_2}X_i\times\partial_{a_3}X_i|,\det D_aX_i$. All central components have positive lower bounds throughout the time window. Uniform continuity therefore gives a common closed ball $K_0$ such that
\[
 \begin{gathered}
 K_0\subset\text{common forward and required backward label domains},\\
 \sup_{i,t,a\in K_0}\max_\ell
     \left|\frac{\mathcal G_i^\ell(t,a)}{\mathcal G_i^\ell(t,0)}-1\right|\le n^{-1}.
 \end{gathered}
\]
We call the radius $R$ of the common label ball $K_0=\{|a|\le R\}$ the common aperture. First choose a launch ball valid in each required optical chart. Shrink it so that throughout the time window the geometric quantities at its labels stay close to the corresponding values on the center ray of each branch. Figure ~\ref{fig:proof-aperture} shows the envelope placed in the common launch ball and the two integration regions obtained by transporting its labels.

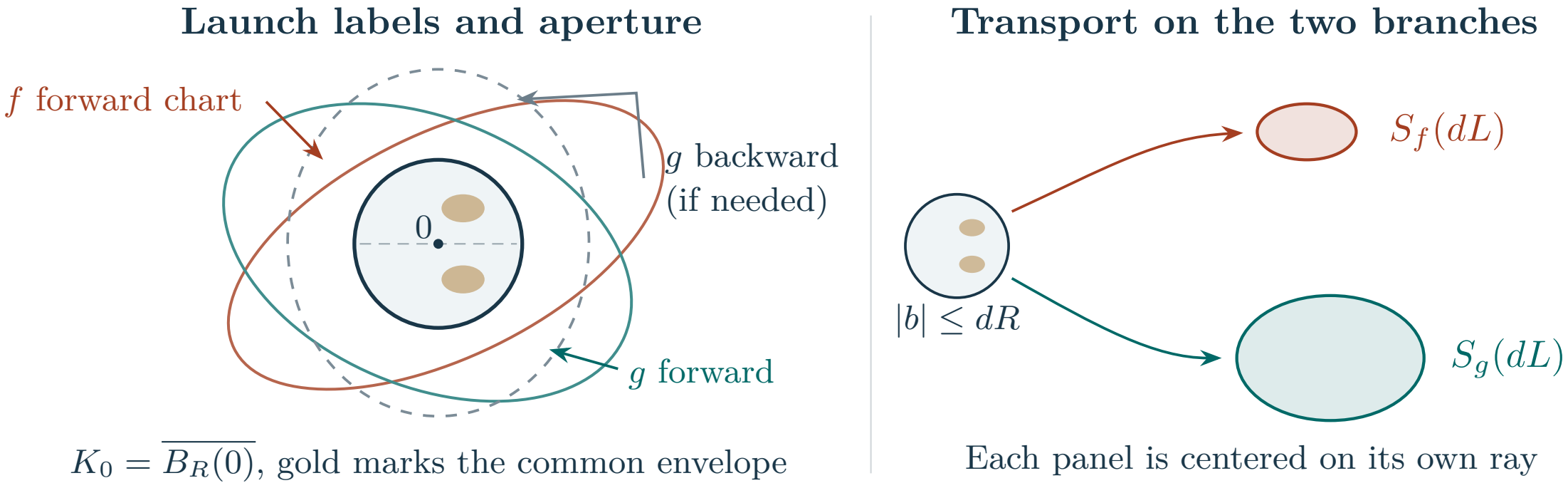
\begin{figure}[!htbp]
\centering
\begin{adjustbox}{max width=\linewidth}
\begin{tikzpicture}[x=1cm,y=1cm,font=\small,text=acInk,
 arr/.style={-{Stealth[length=2mm]},line width=.7pt}]
 \node[font=\small\bfseries] at (3.13,4.28) {Launch labels and aperture};
 \coordinate (C) at (3.10,2.24);
 \draw[acFocus!80,line width=.75pt,rotate around={26:(3.17,2.23)}]
     (3.17,2.23) ellipse[x radius=2.19,y radius=1.04];
 \draw[acCtrl!75,line width=.75pt,rotate around={-23:(3.00,2.16)}]
     (3.00,2.16) ellipse[x radius=1.99,y radius=1.24];
 \draw[acInk!57,dashed,line width=.7pt]
     (3.10,2.25) ellipse[x radius=1.40,y radius=1.61];
 \fill[acPale] (C) circle[radius=.78];
 \draw[acInk,line width=1.0pt] (C) circle[radius=.78];
 \draw[acInk!43,densely dashed] (2.37,2.24)--(3.83,2.24);
 \fill[acGold!46] (3.33,1.91) ellipse[x radius=.20,y radius=.13];
 \fill[acGold!46] (3.33,2.57) ellipse[x radius=.20,y radius=.13];
 \fill[acInk] (C) circle[radius=1.3pt];
 \node[font=\footnotesize,anchor=south east,inner sep=1.3pt] at (C) {$0$};
 \node[anchor=east,text=acFocus,font=\footnotesize] at (1.42,3.56) {$f$ forward chart};
 \draw[acFocus,arr] (1.50,3.56)--(2.03,3.02);
 \node[anchor=west,text=acCtrl,font=\footnotesize] at (4.73,1.03) {$g$ forward};
 \draw[acCtrl,arr] (4.77,1.08)--(4.13,1.26);
 \node[anchor=west,font=\footnotesize,align=left] at (5.07,2.82) {$g$ backward\\ (if needed)};
 \draw[acInk!64,arr] (5.01,2.85)--(4.94,3.64)--(3.83,3.58);
 \node[font=\footnotesize] at (3.01,.23) {$K_0=\overline{B_R(0)}$, gold marks the common envelope};
 \draw[acInk!20] (7.12,.11)--(7.12,4.36);
 \node[font=\small\bfseries] at (10.59,4.28) {Transport on the two branches};
 \coordinate (B) at (7.92,2.22);
 \draw[acInk,fill=acPale,line width=.7pt] (B) circle[radius=.48];
 \fill[acGold!44] (8.06,2.39) ellipse[x radius=.12,y radius=.08];
 \fill[acGold!44] (8.06,2.05) ellipse[x radius=.12,y radius=.08];
 \node[font=\footnotesize] at (7.92,1.53) {$|b|\le dR$};
 \draw[acFocus,arr] (8.43,2.54) .. controls (9.28,2.93) and (9.78,3.23) .. (10.58,3.27);
 \draw[acCtrl,arr] (8.43,1.92) .. controls (9.24,1.46) and (9.76,1.18) .. (10.38,1.18);
 \draw[acFocus,fill=acFocus!15,line width=.8pt] (11.17,3.28)
      ellipse[x radius=.46,y radius=.26];
 \draw[acCtrl,fill=acCtrl!13,line width=.8pt] (11.39,1.18)
      ellipse[x radius=.87,y radius=.58];
 \node[anchor=west,text=acFocus] at (11.80,3.28) {$S_f(dL)$};
 \node[anchor=west,text=acCtrl] at (12.37,1.18) {$S_g(dL)$};
 \node[font=\footnotesize] at (10.66,.23) {Each panel is centered on its own ray};
\end{tikzpicture}
\end{adjustbox}
\caption{The common aperture is chosen in launch-label space. On the left, an axial section shows three schematic boundaries of the label sets admitted by the optical charts throughout the window. Choose the closed center ball $K_0$ in their intersection and place the common envelope inside it away from the center. On the right, rescale the same ball by $b=da$ and transport it by each exact flow to obtain the observation sets $S_i(dL)$. The deformations illustrate the focusing and control branches.}
\label{fig:proof-aperture}
\end{figure}

Choose a nonzero, real, axisymmetric $\chi_0\in C_c^\infty(\operatorname{int}K_0\setminus\{0\})$, and set
\[
 \cA_0=\frac{\sqrt d\,\eta^{5/2}\Lambda}{\|\chi_0\|_2}\,\chi_0 .
\]
The target norm fixes this coefficient. The unscaled leading squared Hessian norm is $\|\cA_0\|_2^2 k_i^5/2$, and the physical scaling contributes the additional factor $d^{-1}$. To obtain $\Lambda^2/2$ at $k_f(L)\sim\eta^{-1}$, choose $\|\cA_0\|_2^2=d\eta^5\Lambda^2$. The same envelope on the control branch, where $k_g=O(1)$, contributes squared mass of size $O(\Lambda^2\eta^5)$. On the $f$ branch, define $\cA_f$ using \eqref{eq:amplitude}, and take
\[
 b_{\rm in}(a)=(N_f\cA_f/c_f)(0,x_*e_1+a).
\]
Since the amplitude is $\cA_f(t,X_f(t,a))=\cA_0(a)$ times a smooth transport factor, $b_{\rm in}\in C_c^\infty$ and $\supp b_{\rm in}\subset\supp\cA_0$. Both branches use the following increments:
\begin{equation}\label{eq:finalcommon}
 \begin{aligned}
 -\nabla[\lambda^3\cA_0(a)\cos(a_1/\lambda)],\qquad
 \lambda^2\cA_0(a)\sin(a_1/\lambda)
     +\lambda^3 b_{\rm in}(a)\cos(a_1/\lambda)
 \end{aligned}
\end{equation}
These are the initial increments in velocity and $z$. They vanish near the central launch point. Each spatial derivative weighted by $\lambda$ consumes just one oscillatory scale, so the last term is $O_n(\lambda^3)$ in $H_\lambda^5$.
\end{derivation}

\begin{lem}[Step 2. Exact final-packet solutions and physical rays]\label{lem:step-amplify-2}
After insertion of the common final packet, the exact rays and covectors transform according to \eqref{eq:rayscaling}.
\end{lem}
\begin{derivation}
Proposition ~\ref{prop:packet} applies to both branches. Proposition ~\ref{prop:packetgeometry} uses its first condition on $f$ and its second condition on $g$, where backward coordinates are available. Smooth uniqueness identifies the exact solutions obtained by the two propositions. Since the initial $z$ coincide and the added $z$ also coincide, the initial densities agree exactly. Uniqueness of the rotated ray equations ensures axisymmetry of the transported amplitude and the chosen $b_{\rm in}$. Uniqueness for the smooth equations and Lemma ~\ref{lem:propagation} give axisymmetry and irrotationality of the exact solution.

Write $B_{i,\lambda}$ for the unscaled solution after insertion of the final packet. Define
\[
 \widetilde B_i(\tau,y)=B_{i,\lambda}(\tau/d,y/d).
\]
\[
 \cF(\widetilde B_i)(\tau,y)=d^{-1}\cF(B_{i,\lambda})(\tau/d,y/d)=0 .
\]
By density inversion, \eqref{eq:symmetric} and \eqref{eq:euler} are preserved simultaneously. The physical rays are
\begin{equation}\label{eq:rayscaling}
 \widetilde X_i(\tau,b)=dX_{i,\lambda}(\tau/d,b/d),\qquad
 \widetilde P_i(\tau,b)=P_{i,\lambda}(\tau/d,b/d).
\end{equation}
Write $\widetilde u=u_{i,\lambda}(\tau/d,y/d)$ and $\widetilde c=c_{i,\lambda}(\tau/d,y/d)$. Since $\nabla_y=d^{-1}\nabla_x$, each formula in \eqref{eq:ham} gives
\[
 \begin{aligned}
 \partial_\tau\widetilde X_i
  &=\partial_t X_{i,\lambda}
  =\widetilde u+\widetilde c\,\widetilde P_i/|\widetilde P_i|,\\
 \partial_\tau\widetilde P_i
  &=d^{-1}\partial_t P_{i,\lambda}
  =-(\nabla_y\widetilde u)^t\widetilde P_i
                    -|\widetilde P_i|\nabla_y\widetilde c ,\\
 (\widetilde X_i,\widetilde P_i)(0,b)&=(dx_*e_1+b,e_1),\qquad
 D_b\widetilde X_i=dD_aX_{i,\lambda}\,d^{-1}=D_aX_{i,\lambda}.
 \end{aligned}
\]
In the first two identities the fluid coefficients are evaluated at $(\tau,\widetilde X_i)$.

For the fixed sequence index, Proposition ~\ref{prop:packet} gives compact-uniform convergence, so the relative error of the exact covector magnitude can be taken below $1/n$. For the branch with stronger geometric estimates, Proposition ~\ref{prop:packetgeometry} gives the embedding and uniform convergence of the three geometric quantities. The old quantities have positive lower bounds, so their relative errors can also be made less than $1/n$. Together with the aperture choice in step one and \eqref{eq:rayscaling}, this gives the claimed ray-bundle geometry.

For the fixed sequence index, we may also impose any absolute accuracy on the central quantities $k,J$. By \eqref{eq:packeterror}, the state converges to the previous state in $C_tC_x^1$, and the centers converge uniformly. The previous state is smooth, so the five axial traces evaluated along their respective center rays converge uniformly. Proposition ~\ref{prop:axis} gives convergence of $k,J$ in $C^1[0,T]$. For the fixed index, $k$ has a positive lower bound, so the inverse frequency also converges in $C^1$. Thus we may impose \eqref{eq:amplifytol}. Only time derivatives are involved here.
\end{derivation}

\begin{lem}[Step 3. The squared integral in physical variables]\label{lem:step-amplify-3}
The scaling identity $\|\nabla_y^2 f(\,\cdot/d)\|_{L^2_y}^2=d^{-1}\|\nabla_x^2 f\|_{L^2_x}^2$ gives the physical estimates for the final packet in \eqref{eq:amplifyformula}.
\end{lem}
\begin{derivation}
Under the common scaling, the $L^2$ norm of a spatial derivative of order $j$ gains the factor $d^{3/2-j}$. The squared Hessian formula in Proposition ~\ref{prop:packet} therefore gives
\[
 \begin{aligned}
 &\int_E|\nabla_y^2\widetilde w_i(dt)|^2\dd y
 -\int_E|\nabla_y^2[w_i(t,\cdot/d)]|^2\dd y\\
 &\quad=\frac1{2d}\int_{K_0}\cA_0(a)^2
       \kappa_i(t,X_i(t,a))^5
       \frac{(\rho_i/c_i)(0,x_*e_1+a)}
            {(\rho_i/c_i)(t,X_i(t,a))}\dd a
       +O_n(\lambda/d).
 \end{aligned}
\]
This equality holds both on the exact physical ray image and on the whole space. Write $\kappa_i=k_i(t)(1+e_i(t,a))$ and let $1+h_i(t,a)$ denote the thermodynamic weight. The aperture condition controls $|e_i|\le 1/n$, and \eqref{eq:thermalnear} gives $\|h_i\|_\infty=o(1)$. By $|(1+e)^5-1|\le C|e|$, $|e|\le1/2$, and \eqref{eq:finalnormalization},
\[
 \begin{aligned}
 &\left|\frac1{2d}\int_{K_0}\cA_0^2\kappa_i^5(1+h_i)\dd a
                -\frac{\Lambda^2\eta^5 k_i(t)^5}{2}\right|\\
 &\quad\le \frac{k_i(t)^5\|\cA_0\|_2^2}{2d}
               C(\|e_i\|_\infty+\|h_i\|_\infty)
       =o(1)\frac{\Lambda^2\eta^5 k_i(t)^5}{2}.
 \end{aligned}
\]
For the fixed index, the comparison term on the right has a strictly positive minimum on the compact time interval. Thus we may choose $\lambda$ small enough that the error in $O_n(\lambda/d)$ is bounded by $1/n$ times this comparison term on both branches, for both fields and both regions. This proves \eqref{eq:amplifyformula}.
\end{derivation}

\begin{lem}[Step 4. Simultaneous estimates of the lower-order norms]\label{lem:step-amplify-4}
Once the coarse solutions, common aperture, and envelope are fixed, one sufficiently short wavelength meets the required lower-order error tolerances on both branches.
\end{lem}
\begin{derivation}
According to \eqref{eq:coarsehyp}, the normalized values of the scaled coarse solutions are given by $O(d^{-1/2})o(\sqrt d)=o(1)$ in $C_\tau H^2$. For fixed columns, the increments in velocity caused by physical end packets, along with $z$, are denoted as $\Delta B$. Based on the expressions in \eqref{eq:packeterror} and $W$,
\[
 \|\Delta B\|_{C_\tau L^2}=O_n(\lambda^2),\qquad
 \|\Delta B\|_{C_\tau H^2}=O_n(1).
\]
For each $n\geq3$ The Fourier addition of the weighted Hölder inequalities requires that these two values be added together. $C_\tau H^{2-1/n}$ The most common example is $1/n$. Requiring $\lambda\leq1/n$ and adding a physical $L^2$ threshold for initial position at most $1/n$. The latter parameter has an upper bound $d^{5/2}\lambda^3\|\cA_0\|_2$. All of these conditions are established for all sufficiently small ones after the first step is to establish a fixed background, perforation and envelope $\lambda$. The intersection of the frequency ends given by each condition.

This gives two speeds and $z$ entire window sizes in each fixed $H^s$,$s<2$. Initial $k_i(0)=1$ and $g$ branches $k_g$ are bordered on the whole window. From \eqref{eq:amplifyformula} and $\Lambda\eta^{5/2}\to0$, Hessian with the initial and $g$ entire window of time will be zero. Adding the lower-order quantity is equivalent $H^2$ to that quantity. At the time of $L$, $\eta k_f(L)\to1$, the approximate Hessian expansion is $o(1)$. The Hessian standard by \eqref{eq:amplifyformula}, at speed and $z$, is set at $(1+o(1))\Lambda/\sqrt2$ for both pools.
\end{derivation}

\begin{lem}[Step 5. Recovery of the thermodynamic variables and velocity potential]\label{lem:step-amplify-5}
The product estimate \eqref{eq:algebra} and the formula \eqref{eq:timepotential} give the initial and whole-window potential bounds \eqref{eq:potentialnorm}.
\end{lem}
\begin{derivation}
For $s>3/2$, according to the Cauchy-Schwarz inequality,
\[
 \|\widehat f\|_1\leq
 \|(1+|\xi|^2)^{-s/2}\|_2\|f\|_{H^s}.
\]
Also, due to $\langle\xi\rangle^s\leq C_s(\langle\xi-\zeta\rangle^s+\langle\zeta\rangle^s)$, the inequalities related to convolution $L^2$--$L^1$ are established.
\begin{equation}\label{eq:algebra}
 \|fg\|_{H^s}\leq C_s\|f\|_{H^s}\|g\|_{H^s}.
\end{equation}
On any compact subinterval $[s_0,2]\subset(3/2,2]$ within $s$, the constant can be chosen uniformly. The density inversion function \eqref{eq:inverse} minus $\rb$ results in a convergent power series near the zeros. According to \eqref{eq:algebra} and $j$, the norm of the power series is at most $C_s^{j-1}\|z\|_{H^s}^j$. Therefore, when $\|z\|_{H^s}$ is small enough, $\|\rho(z)-\rb\|_{H^s}\leq C\|z\|_{H^s}$ becomes significant. The enthalpy and velocity squared can be expressed as polynomials, and the same algebraic estimates apply. For lower values of $s$, spatial containment relationships are utilized. This leads to consistent convergence of the density, enthalpy, and Bernoulli time derivatives, as well as entire window consistency of the density.

The initial physical potential is set to zero.
\[
 \widetilde\Phi_i(0,y)=d\Phi_{i,0}(y/d)
  +d\lambda^3\cA_0(y/d-x_*e_1)
        \cos((y_1/d-x_*)/\lambda).
\]
Redefinition
\begin{equation}\label{eq:timepotential}
 \widetilde\Phi_i(\tau,y)=\widetilde\Phi_i(0,y)+
 \int_0^\tau\left(\frac{|\widetilde u_i|^2}{2}
                  +\fh(\widetilde\rho_i)\right)(s,y)\dd s .
\end{equation}
Unswipe give $(\widetilde u_i\cdot\nabla)\widetilde u_i
 =\nabla(|\widetilde u_i|^2/2)$. By Euler's equation of motion, the gradient of a point function is equal to $-\partial_\tau\widetilde u_i$. The initial gradient corresponds to the velocity, so $\widetilde u_i=-\nabla\widetilde\Phi_i$. By selecting \eqref{eq:coarsehyp} and the fourth step, the initial dynamics of $L^2$ tend to be zero. There is also $dT=O(1)$ where the score function tends to be zero in line with $L^2$. Thus, the frequency of the entire window $L^2$ also tends to be zero. The Fourier decomposition is given
\begin{equation}\label{eq:potentialnorm}
 \|\widetilde\Phi_i\|_{H^{s+1}}
 \leq C_s(\|\widetilde\Phi_i\|_2+\|\widetilde u_i\|_{H^s}).
\end{equation}
Here, at time $0\leq s\leq 2$, $C_s$ can be taken as a constant value. In fact, for $r\geq0$, using $r\leq1$ and $r>1$ allows us to express it as $(1+r)^{s+1}\leq 8+2r(1+r)^s$. In the Fourier integral, $r=|\xi|^2$ can be used instead. This applies to moments when the velocity is small, i.e., at time $H^2$. According to the definition of ordered tensors, $\|\nabla^3\widetilde\Phi_i\|_{L^2(E)}
=\|\nabla^2\widetilde u_i\|_{L^2(E)}$ holds true.
\end{derivation}

\begin{lem}[Step 6. Three additional estimates at the observation time]\label{lem:step-amplify-6}
Use \eqref{eq:L4} to control the quadratic terms in the chain rule. The leading Hessian estimates then transfer to density, enthalpy, and the time derivative of the potential.
\end{lem}
\begin{derivation}
For a smoothly compact function $w$, the definite integral is given by
\[
 \begin{aligned}
 \int|\nabla w|^4
 &=-\int w\,\Div(|\nabla w|^2\nabla w)\\
 &\leq C\|w\|_\infty\|\nabla w\|_4^2\|\nabla^2w\|_2 .
 \end{aligned}
\]
Obtained through approximation
\begin{equation}\label{eq:L4}
 \|\nabla w\|_4^2\leq C\|w\|_\infty\|\nabla^2w\|_2
\end{equation}
It holds true for the $H^2$ function. This formula can be used for each component of a vector individually.

At time $dL$, the velocity and the full-space Hessian matrix of $z$ are equal to $O(\Lambda)$. The supremum value is $o(1)$. Let $B=(u,z)$ represent this value. Denote $F$ as the composite function corresponding to the density, enthalpy, or Bernoulli time derivative. By applying the second-order chain rule and performing zero-point linearization, the desired result can be obtained.
\[
 \begin{aligned}
 \partial_{ij}F(B)-DF(0)\partial_{ij}B
 &=[DF(B)-DF(0)]\partial_{ij}B
                  +D^2F(B)[\partial_i B,\partial_j B],\\
 \|\nabla^2F(B)-DF(0)\nabla^2B\|_2
 &\le C\|B\|_\infty\|\nabla^2B\|_2+C\|\nabla B\|_4^2\\
 &\overset{\eqref{eq:L4}}{\le}
 C'\|B\|_\infty\|\nabla^2B\|_2=o(\Lambda).
 \end{aligned}
\]
These total spatial errors also help to control the errors on the true ray images. The linearization of density, entropy, and Bernoulli time derivatives at $(u,z)=(0,0)$ is as follows:
\[
 (\rb/\cb)z,\qquad \cb z,\qquad \cb z .
\]
Thus, the remaining readings of \eqref{eq:amplifysix} are obtained.

If $J_f(L)\sim\eta$ holds true, then the central inverse frequency will also approach $\eta$ asymptotically. The geometric relative errors in the second step lead to three possible asymptotic scenarios. Finally, when $L\sim1/(A_*\eta^2)$ and $T=L+C_*\log(1/\eta)$ are satisfied, taking $d=\eta^3$ gives $dT\to0$, and taking $d=t_*/L$ gives $dT\to t_*$. Both choices result in $0<dL<dT$.
\end{derivation}

\end{proof}

\section{The Quantitative Paired Construction}\label{sec:mainproof}

We assemble the radial backgrounds of Lemma~\ref{lem:radialpair}, the finite layers of Proposition~\ref{prop:layers}, and the final packet of Proposition~\ref{prop:amplify}. Theorem~\ref{thm:quantitative} places all the estimates on one pair of exact solutions, with a common aperture, positive ray Jacobians, and observation times strictly inside the smooth window. In Section~\ref{sec:endpoint} the two choices of $d$ give short-time and fixed-time observations. The two choices of $\Lambda$ give the finite lower bound and norm inflation.

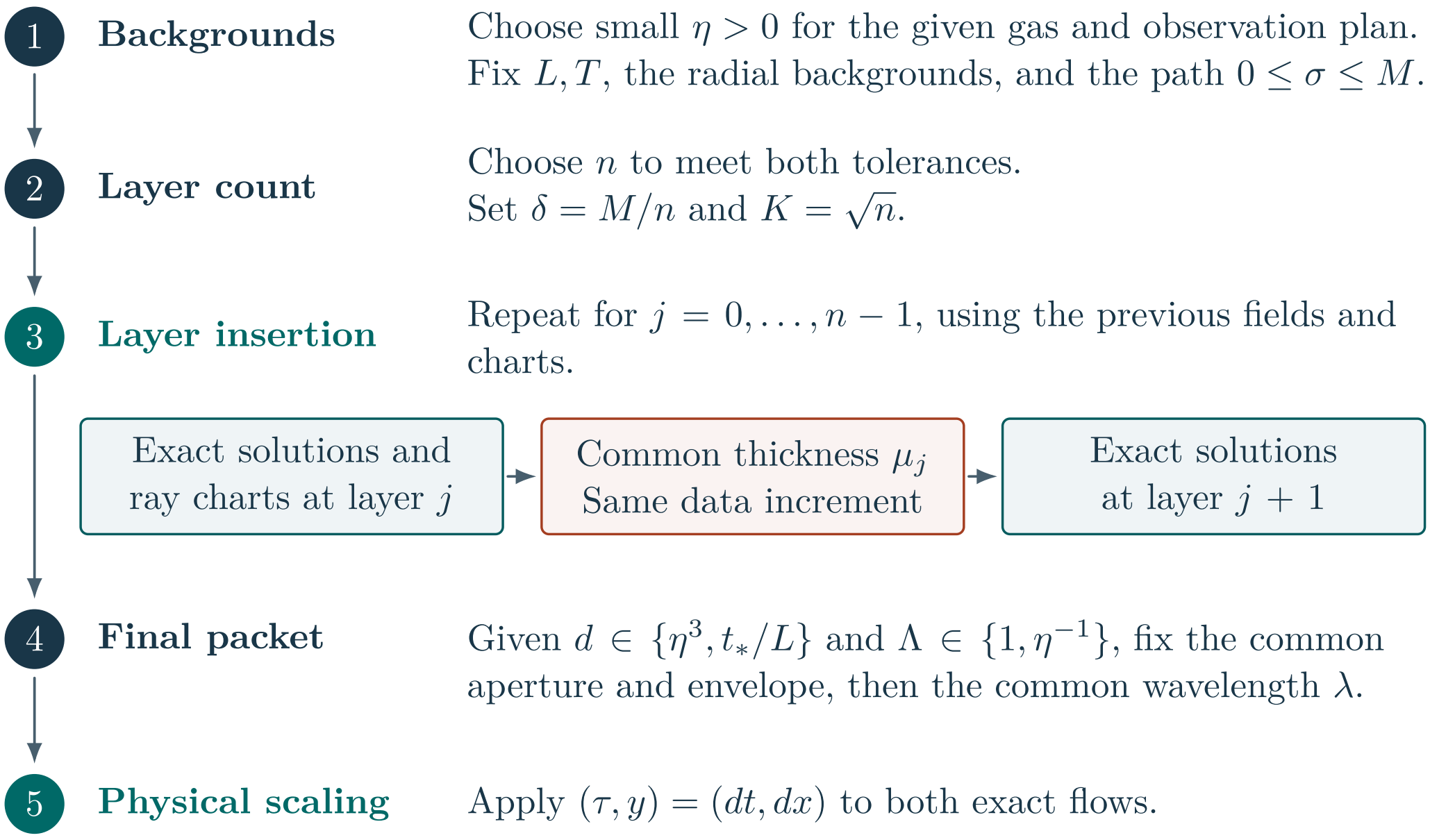
\begin{figure}[!htbp]
\centering
\begin{adjustbox}{max width=\linewidth}
\begin{tikzpicture}[
  x=1cm,y=1cm,
  every node/.style={font=\small,text=acInk,inner sep=1.5pt},
  line cap=round,line join=round,
  acstep/.style={circle,minimum size=5.7mm,inner sep=0pt,
                 fill=acInk,text=white,font=\small},
  acstage/.style={anchor=west,align=left,text width=3.12cm,
                  text=acInk,font=\small\bfseries},
  acdetail/.style={anchor=west,align=left,text width=9.14cm},
  acnext/.style={draw=acInk!80,line width=.7pt,
                 -{Latex[length=2mm,width=1.5mm]}},
  aclayer/.style={align=center,text width=3.74cm,inner xsep=4pt,
                  minimum height=1.10cm,
                  fill=acPale,draw=acCtrl!75!acInk,line width=.65pt,
                  rounded corners=2pt}
]
  \draw[acnext] (.35,-.36) -- (.35,-1.07);
  \draw[acnext] (.35,-1.82) -- (.35,-2.48);
  \draw[acnext] (.35,-3.23) -- (.35,-5.36);
  \draw[acnext] (.35,-6.11) -- (.35,-6.93);

  \node[acstep] at (.35,0) {1};
  \node[acstage] at (.89,0) {Backgrounds};
  \node[acdetail] at (4.41,-.15)
     {Choose small $\eta>0$ for the given gas and observation plan.\\
      Fix $L,T$, the radial backgrounds, and the path $0\le\sigma\le M$.};

  \node[acstep] at (.35,-1.45) {2};
  \node[acstage] at (.89,-1.45) {Layer count};
  \node[acdetail] at (4.41,-1.45)
     {Choose $n$ to meet both tolerances.\\ Set $\delta=M/n$ and $K=\sqrt n$.};

  \node[acstep,fill=acCtrl] at (.35,-2.86) {3};
  \node[acstage,text=acCtrl] at (.89,-2.86) {Layer insertion};
  \node[acdetail] at (4.41,-2.86)
     {Repeat for $j=0,\ldots,n-1$, using the previous fields and charts.};
  \node[aclayer] (acold) at (2.80,-4.19)
     {Exact solutions and\\ ray charts at layer $j$};
  \node[aclayer,draw=acFocus,fill=acFocus!6] (acwidth) at (7.19,-4.19)
     {Common thickness $\mu_j$\\ Same data increment};
  \node[aclayer] (acnew) at (11.58,-4.19)
     {Exact solutions\\ at layer $j+1$};
  \draw[acnext] ([xshift=1pt]acold.east) -- ([xshift=-1pt]acwidth.west);
  \draw[acnext] ([xshift=1pt]acwidth.east) -- ([xshift=-1pt]acnew.west);

  \node[acstep] at (.35,-5.74) {4};
  \node[acstage] at (.89,-5.74) {Final packet};
  \node[acdetail] at (4.41,-5.96)
     {Given $d\in\{\eta^3,t_*/L\}$ and $\Lambda\in\{1,\eta^{-1}\}$, fix the
      common aperture and envelope, then the common wavelength $\lambda$.};

  \node[acstep,fill=acCtrl] at (.35,-7.31) {5};
  \node[acstage,text=acCtrl] at (.89,-7.31) {Physical scaling};
  \node[acdetail] at (4.41,-7.31)
     {Apply $(\tau,y)=(dt,dx)$ to both exact flows.};
\end{tikzpicture}
\end{adjustbox}
\caption{Order of parameter selection. The three boxes in step 3 are repeated at every layer. For the transition from layer $j$ to layer $j+1$, choose the thickness $\mu_j$ once the previous chart has been fixed. Higher derivative bounds can depend on the layer.}
\label{fig:choices}
\end{figure}

Figure ~\ref{fig:choices} shows the order of the construction. In the figure, $\mu_j$ denotes the $\mu$ used at step $j$ of ~\eqref{eq:commonlayer}. The two branches share the thickness at a given layer. The next thickness can be chosen afresh.

\begin{thm}[Quantitative construction of a pair of exact solutions]\label{thm:quantitative}
Use Definition ~\ref{setup:gas} and the time and scaling parameters \eqref{eq:scales}. For every $t_*>0$, there exist constants $C$, $\eta_0>0$, and common error functions tending to zero, such that the following conclusions hold for every $0<\eta<\eta_0$ and each choice
\begin{equation}\label{eq:choices}
 d\in\{\eta^3,t_*/L\},\qquad
 \Lambda\in\{1,\eta^{-1}\}
\end{equation}
with these same constants and error functions.

For each choice, there is a pair of classical solutions $(u_i,\rho_i,\Phi_i)$, $i=f,g$, defined on $[0,dT]\times\R^3$, together with a common $M>0$ and a common positive aperture $R>0$. Set $z_i=z(\rho_i)$ and take the rays of these exact solutions as in Definition ~\ref{defn:classical}. Then the following assertions hold.
\begin{enumerate}
\item \textbf{Common initial density and velocity difference}
All initial perturbations are smooth and compactly supported. The profiles $F,V$ in \eqref{eq:radialprofiles} are smooth and compactly supported away from the origin and satisfy
\[
 F(1)=V(1)=V'(1)=0,\qquad F'(1)=1,\qquad V''(1)=-1 .
\]
Before adding the common initial velocity increment and $z$ increment, the unscaled initial states are
\[
 (0,\epsilon F),\qquad(\epsilon\nabla V,\epsilon F).
\]
In particular,
\begin{equation}\label{eq:initialdifference}
 \begin{aligned}
 \rho_f(0,y)&=\rho_g(0,y),\\
 u_g(0,y)-u_f(0,y)&=\epsilon(\nabla V)(y/d),\\
 \Phi_g(0,y)-\Phi_f(0,y)&=-d\epsilon V(y/d).
 \end{aligned}
\end{equation}

\item \textbf{Initial smallness, control-branch smallness, and subendpoint bounds}
For the sums of squares in Definition ~\ref{not:norm},
\begin{equation}\label{eq:smallmain}
 \begin{aligned}
 \cE_{\ord,f}(0)+\sup_{0\leq\tau\leq dT}\cE_{\ord,g}(\tau)
 &\leq C\eta,\\
 \sup_{\substack{i=f,g\\0\leq\tau\leq dT\\s\leq2-\eta}}
 \cB_{s,i}(\tau)&\leq C\eta .
 \end{aligned}
\end{equation}
Both solutions also satisfy the following bounds on the entire time window:
\[
 \sup_{\tau,y}
 \bigl(|u_i|+|z_i|+|\rho_i-\rb|\bigr)\leq C\sqrt\eta .
\]
Thus for each fixed $0\leq s<2$, these lower-order norms for both solutions tend uniformly to zero on the entire window.

\item \textbf{Transverse length and longitudinal wavenumber}
On $[0,T]$ we have $k_i,J_i>0$ and
\begin{equation}\label{eq:mainaxial}
 \begin{aligned}
 J_f(t)&=1-\epsilon A_f t+O(\epsilon\omega),
 &J_g(t)&=1+O(\epsilon),\\
 k_g(t)&=1+O(1/\omega),
 &M&\sim\frac{\epsilon A_f}{\beta\omega}.
 \end{aligned}
\end{equation}
With time variable $t$, both $J$ have the same initial value and first two right derivatives. They can be chosen to satisfy
\[
 J_i(0)=1,\qquad J_i'(0)=0,\qquad
 J_i''(0)=-\epsilon\beta\cb .
\]
The two centers have identical initial propagation speeds, $k_f(0)=k_g(0)=1$, and $k_f'(0)-k_g'(0)=-\epsilon$. The exact frequencies on both branches satisfy
\begin{equation}\label{eq:reciprocalmain}
 \int_0^T\left|
        (1/k_i)'(t)+\frac{\beta M}{J_i(t)}
        \right|\dd t=o(\eta).
\end{equation}
In physical coordinates the gradients satisfy
\begin{equation}\label{eq:gradientmain}
 \begin{aligned}
 \int_0^{dL}\|\nabla_y(u_f,z_f)(\tau)\|_\infty\dd\tau
 &=\frac{\sqrt2}{\beta}\omega+o(1),\\
 \int_0^{dL}\|\nabla_y(u_g,z_g)(\tau)\|_\infty\dd\tau
 &=o(1).
 \end{aligned}
\end{equation}

\item \textbf{Exact ray geometry and positive Jacobians}
Both position maps $b\mapsto X_i(dt,b)$ are positively oriented smooth embeddings on $K_d$. Uniformly throughout the closed time window and label ball,
\begin{equation}\label{eq:maingeometry}
 \begin{aligned}
 |P_i(dt,b)|&=(1+o(1))k_i(t),\\
 |\partial_{b_2}X_i\times\partial_{b_3}X_i|
 &=(1+o(1))J_i(t)^2,\\
 \det D_bX_i&=(1+o(1))J_i(t)^2/k_i(t),\\
 \sigma_{\min}(D_bX_i)
 &=(1+o(1))\min\{J_i(t),1/k_i(t)\}.
 \end{aligned}
\end{equation}
The central differential is exactly $D_bX_i(dt,0)=\diag(1/k_i,J_i,J_i)$. The spacetime map $(\tau,b)\mapsto(\tau,X_i(\tau,b))$ is also an embedding, and uniformly on the window,
\[
 |S_i(dt)|=(1+o(1))\,\frac{4\pi}{3}(dR)^3\,\frac{J_i(t)^2}{k_i(t)} .
\]
For every fixed choice of parameters, the smallest singular value has a positive lower bound on the entire closed time window and label ball. The aperture may shrink with the parameters.

\item \textbf{Endpoint amplification in the late observation window}
Set $t_s=L+s\omega$ and $\tau_s=dt_s$. Uniformly for $|s|\leq c_*$,
\begin{equation}\label{eq:lateaxial}
 J_f(t_s)\sim\eta,\qquad
 \eta k_f(t_s)=\frac1{1-A_fs}+o(1).
\end{equation}
For each measurable set $E$ containing $S_f(\tau_s)$, including the ray image itself and $\R^3$, each of the following three quantities divided by $\Lambda$ converges uniformly to $(1-A_fs)^{-5/2}/\sqrt2$:
\begin{equation}\label{eq:latereadings}
 \|\nabla_y^2 u_f(\tau_s)\|_{L^2(E)},\qquad
 \|\nabla_y^2 z_f(\tau_s)\|_{L^2(E)},\qquad
 \|\nabla_y^3\Phi_f(\tau_s)\|_{L^2(E)} .
\end{equation}
At $s=0$, the following three quantities also converge uniformly to $1/\sqrt2$:
\begin{equation}\label{eq:otherreadings}
 \begin{aligned}
 &\frac{\cb}{\rb\Lambda}
        \|\nabla_y^2\rho_f(dL)\|_{L^2(E)},\\
 &\frac1{\cb\Lambda}
        \|\nabla_y^2\fh(\rho_f(dL))\|_{L^2(E)},\\
 &\frac1{\cb\Lambda}
        \|\nabla_y^2\partial_\tau\Phi_f(dL)\|_{L^2(E)} .
 \end{aligned}
\end{equation}
In particular, at time $dL$, the smallest singular value, area factor, and volume factor of the focusing position map are asymptotic to $\eta,\eta^2,\eta^3$, respectively.

\item \textbf{Smooth time window and observation time}
The observation times satisfy
\[
 0<dL<dT\leq2t_*,\qquad dT-dL=dc_*\omega>0 .
\]
The choice $d=t_*/L$ gives $dL=t_*$. The choice $d=\eta^3$ gives $dL\sim\eta/A_f$.
\end{enumerate}
All constants in $O$ and errors tending to zero can be chosen uniformly after the gas parameters and $t_*$ are fixed.
\end{thm}

\begin{proof}
We first choose the radial backgrounds, insert the finite layers, and then add the final packet before rescaling. Write $b,i$ for the unscaled radial background and $c,i$ for the unscaled coarse solution after the finite insertions. The unscaled solution with the final packet is $B_{i,\lambda}$. Write $u_i,\rho_i,z_i,\Phi_i$ for the final physical fields after rescaling. The quantities $k_i,J_i$ in the theorem refer to the center rays of these final solutions, parametrized by $t=\tau/d$.

\begin{lem}[Step 1. Radial background solutions and a positive strength margin]\label{lem:step-main-1}
Choose the common strength $M$ by \eqref{eq:mainMQ}. Then $m_f(L)=\eta$, $\inf_{[0,T]}m_f\ge\eta/2$, and the late-window asymptotics are \eqref{eq:mainideal}.
\end{lem}
\begin{derivation}
In the lemma ~\ref{lem:radialpair}, take $r_0=a_0=1$. For the profile, use the fixed value \eqref{eq:radialprofiles} specified before the main theorem. The corresponding initial values for the reference system are
\[
 B_{b,f}(0)=(0,\epsilon F),\qquad
 B_{b,g}(0)=(\epsilon\nabla V,\epsilon F).
\]
It is the time taken \eqref{eq:scales} of $L,T$. For fixed $\beta>0$, a sufficiently small $\eta$ guarantee $T<T_0=2/(\epsilon A_f)$. Subject matter ~\ref{prop:radial} and reasoning ~\ref{lem:radialpair} given
\begin{equation}\label{eq:basenorm}
 \sup_t\|B_{b,i}\|_{H^2}\leq C\epsilon,\qquad
 \int_0^T\|\nabla B_{b,i}\|_\infty\dd t=o(1).
\end{equation}
The density lies within a common, tightly bounded interval.

Defined along the central rays of both branches
\begin{equation}\label{eq:mainMQ}
 G_{b,i}=\frac1{J_{b,i}}
       \left(\frac{(\rho_{b,i}/c_{b,i})(0)}
                   {(\rho_{b,i}/c_{b,i})(t)}\right)^{1/2},
 \quad Q_i(t)=\int_0^t\beta k_{b,i}^2G_{b,i}\dd\sigma ,
 \quad M=\frac{1-\eta}{Q_f(L)} .
\end{equation}
Recorded as $m_i=1-MQ_i$. By \eqref{eq:Qradial} -- \eqref{eq:idealradial},
\begin{equation}\label{eq:mainmargin}
 \begin{gathered}
 M\sim\frac{\epsilon A_f}{\beta\omega},\qquad
 m_f(L)=\eta,\qquad m_f\geq\eta/2,\qquad
 m_g=1+O(1/\omega),\\
 k_{b,i}=1+O(\epsilon\omega),\qquad
 J_{b,f}=1-\epsilon A_f t+O(\epsilon\omega),\qquad
 J_{b,g}=1+O(\epsilon).
 \end{gathered}
\end{equation}
Since $\epsilon\omega=o(\eta)$, both $J_{b,i}$ are bounded below by $\eta/2$ on the entire time window. On the late observation window,
\begin{equation}\label{eq:mainideal}
 \eta\frac{k_{b,f}(L+s\omega)}{m_f(L+s\omega)}
 =(1-A_fs)^{-1}+o(1),\qquad |s|\leq c_* .
\end{equation}
According to Lemma ~\ref{lem:inwardradial}, the backward rays of the reference curve $g$ still maintain a positive lateral variation after passing through the origin. Therefore, all the necessary initial positive corrections for the coordinates of the positive and backward rays have been determined.
\end{derivation}

\begin{lem}[Step 2. Selection of common intermediate layers]\label{lem:step-main-2}
Apply the construction \eqref{eq:coarsechoice} to both radial backgrounds with identical scalar increments. Their coarse solutions retain identical initial densities.
\end{lem}
\begin{derivation}
Apply proposition ~\ref{prop:layers} to each fixed value of $\eta$, using $x_*=1$, $R_1=1$, and $M,T$ in this section. According to proposition ~\ref{prop:path}, the ideal outputs with intensity $M$ are $k_{b,i}/m_i$ and $J_{b,i}$. First, select a sufficiently large number of layers. Then, according to proposition ~\ref{prop:layers}, choose a narrow range of layers at each level, so that the final solutions of both sides are of sufficient quality.
\begin{equation}\label{eq:coarsechoice}
 \begin{aligned}
 \|B_{c,i}-B_{b,i}\|_{C_tH^2}
 +\left\|\sum_j\Psi_j\right\|_{H^3}
 &\leq\epsilon^2,\\
 \|k_{c,i}-k_{b,i}/m_i\|_{C^1}
 +\|1/k_{c,i}-m_i/k_{b,i}\|_{C^1}
 +\|J_{c,i}-J_{b,i}\|_{C^1}
 &\leq\eta^5,\\
 \sup_t\left|\|\nabla(B_{c,i}-B_{b,i})(t)\|_\infty
         -\frac{\sqrt2 M k_{b,i}^2G_{b,i}}{m_i}\right|
 &\leq\eta^5 .
 \end{aligned}
\end{equation}
The estimation of the inverse frequency is determined by the positive lower bound obtained when $\eta$ is fixed, as well as the convergence conditions outlined in $C^1$. Additionally, it is necessary to retain the negative coordinates of the branches described in $g$ at each step. These conditions simply require that sufficient layers be considered on the already fixed base solutions for the two branches. The entire sequence of constants can vary according to the conditions specified in $\eta$.

The increment at each layer is equal to $z$. Therefore, the initial densities of both groups of coarse solutions are the same. The initial velocity potentials of the coarse solutions are as follows:
\begin{equation}\label{eq:coarsepotentials}
 \Phi_{c,f,0}=\sum_j\Psi_j,\qquad
 \Phi_{c,g,0}=-\epsilon V+\sum_j\Psi_j.
\end{equation}
All initial increments are smooth and have compact support. As stated in \eqref{eq:basenorm} and \eqref{eq:coarsechoice},
\[
 \sup_t\|B_{c,i}\|_{H^2}\leq C\epsilon,\qquad
 \|\Phi_{c,i,0}\|_2\leq C\epsilon.
\]
\end{derivation}

\begin{lem}[Step 3. Physical scaling and choice of final-packet parameters]\label{lem:step-main-3}
Both choices of $d$ satisfy \eqref{eq:physicaltimes}. Fix the aperture and the envelope first, then choose one $\lambda$ so that \eqref{eq:finaltolerance} and \eqref{eq:subcriticalchoice} hold on both branches.
\end{lem}
\begin{derivation}
According to \eqref{eq:scales},
\begin{equation}\label{eq:physicaltimes}
 \begin{array}{c|c|c}
 d&dL&dT-dL\\ \hline
 \eta^3&\eta(1-\eta)/A_f&\eta^3c_*\omega\\
 t_*/L&t_*&(t_*/L)c_*\omega
 \end{array}
\end{equation}
Both options are feasible when $\eta$ is sufficiently small.
\[
 d\leq1,\quad dT\leq2t_*,\quad
 \epsilon=o(\sqrt d),\quad
 \epsilon/\sqrt d\leq C\sqrt\eta.
\]
\[
 \frac{\epsilon}{\sqrt d}=
 \begin{cases}
 \sqrt\eta,&d=\eta^3,\\
 \eta\sqrt{(1-\eta)/(A_ft_*)},&d=t_*/L .
 \end{cases}
\]

By \eqref{eq:mainmargin}, \eqref{eq:mainideal}, \eqref{eq:coarsechoice}.
\[
 \eta k_{c,f}(L)\to1,\qquad
 J_{c,f}(L)\sim\eta,\qquad \sup_t k_{c,g}=O(1).
\]
The central position variation is described in proposition ~\ref{prop:axis}. Therefore, all assumptions of proposition ~\ref{prop:amplify} hold true for both cases $d$ and $\Lambda$. In particular, proposition $\eta^{5/2}\Lambda\leq\eta^{3/2}$ also holds true.

After fixing $(\eta,d,\Lambda)$ and the two thick parts, select them in the following order:
\[
 \begin{gathered}
 K_0\Subset\text{Tag fields for two positive coordinates and $g$ negative coordinates},\\
 \supp\cA_0\Subset\operatorname{int}K_0\setminus\{0\},\qquad
 \|\cA_0\|_2=\sqrt d\,\eta^{5/2}\Lambda,\\
 \cA_0\ \xrightarrow{\ f\text{Transportation costs}\ }\ b_{\rm in}
 \ \text{By \eqref{eq:finalcommon} Given}
 \quad\longrightarrow\quad \lambda\downarrow0 .
 \end{gathered}
\]
For any of the four optical quantities mentioned above, let the coarse beam be labeled as $q_c$, and the true beam be labeled as $q$. The aperture conditions and the two subsequent propositions are given as follows:
\[
 \left|\frac{q_c(t,a)}{q_c(t,0)}-1\right|\le\eta/4,\qquad
 \left|\frac{q(t,a)}{q_c(t,a)}-1\right|\le\eta/4
 \quad\Longrightarrow\quad
 \left|\frac{q(t,a)}{q_c(t,0)}-1\right|\le\eta/2+\eta^2/16<\eta .
\]
Both two units and four quantities share the same $\lambda$. It is also required that
\begin{equation}\label{eq:finaltolerance}
 \begin{aligned}
 \|k_i-k_{c,i}\|_{C^1}
 +\|1/k_i-1/k_{c,i}\|_{C^1}
 +\|J_i-J_{c,i}\|_{C^1}&\leq\eta^5,\\
 \sup_t\|\nabla_x(B_{i,\lambda}-B_{c,i})(t)\|_\infty&\leq\eta^5 .
 \end{aligned}
\end{equation}
The first line uses \eqref{eq:amplifytol} and the second uses the $C_tC_x^1$ convergence in Proposition~\ref{prop:packet}. For the same fixed index the comparison term also has the lower bound
\[
 \min_{i,t}\frac{\Lambda^2\eta^5 k_{c,i}(t)^5}{2}>0
 \quad\Longrightarrow\quad
 |O_\eta(\lambda/d)|\le\eta\,\frac{\Lambda^2\eta^5 k_{c,i}(t)^5}{2}
 \quad\text{uniformly in $i,t$}.
\]

Finally, there are requirements regarding the incremental change in physical state.
\begin{equation}\label{eq:subcriticalchoice}
 \begin{aligned}
 \sup_{0\leq t\leq T}
 \|(B_{i,\lambda}-B_{c,i})(t,\cdot/d)\|_{H^{2-\eta}}
       &\leq\eta,\\
 d^{5/2}\lambda^3\|\cA_0\|_2&\leq\eta,\qquad \lambda\leq\eta .
 \end{aligned}
\end{equation}
Fixate $(\eta,d,\Lambda)$, remember $w_{i,\lambda}=(B_{i,\lambda}-B_{c,i})(t,\cdot/d)$.
\[
 \begin{gathered}
 \|w_{i,\lambda}\|_{C_tL^2}=o_{\lambda\downarrow0}(1),\qquad
 \|w_{i,\lambda}\|_{C_tH^2}\le C_{\eta,d,\Lambda},\\
 \|w_{i,\lambda}\|_{C_tH^{2-\eta}}
 \le \|w_{i,\lambda}\|_{C_tL^2}^{\eta/2}
       \|w_{i,\lambda}\|_{C_tH^2}^{1-\eta/2}
 \longrightarrow0,\qquad
 0<\lambda<\min_{i,\ell}\lambda_{i,\ell}.
 \end{gathered}
\]
$\lambda_{i,\ell}$ represents the positive threshold corresponding to the $\ell$th error tolerance of branch $i$.
\end{derivation}

\begin{lem}[Step 4. Uniform smallness of the initial data and along the window]\label{lem:step-main-4}
Combining \eqref{eq:physicalcoarse} with the small final-packet errors gives the physical endpoint and subendpoint bounds \eqref{eq:smallmain}.
\end{lem}
\begin{derivation}
Synchronous scaling is also available in \eqref{eq:coarsepotentials} and \eqref{eq:timepotential}.
\[
 \begin{aligned}
 (\Phi_g-\Phi_f)(0,y)&=-d\epsilon V(y/d)
 &\Longrightarrow\quad
 (u_g-u_f)(0,y)&=\epsilon\nabla V(y/d),\\
 (z_g-z_f)(0,y)&=0
 &\Longrightarrow\quad
 (\rho_g-\rho_f)(0,y)&=0 .
 \end{aligned}
\]
In the second line, two layers with a common initial increment of $z$ are used, resulting in \eqref{eq:initialdifference}. The initial $(u_i,z_i,\Phi_i)$ is a smooth and compact structure. Due to the relationship between density inversion and Bernoulli numbers, $(\rho_i-\rb,\fh(\rho_i),\partial_\tau\Phi_i)(0)$ also constitutes a smooth and compact structure.

The scaled coarse solution is satisfied.
\begin{equation}\label{eq:physicalcoarse}
 \sup_t\|B_{c,i}(t,\cdot/d)\|_{H^2}
 \leq C\epsilon/\sqrt d\leq C\sqrt\eta .
\end{equation}
Based on the monotonicity of \eqref{eq:subcriticalchoice} and Fourier coefficients,
\[
 \sup_{\substack{i=f,g\\0\leq\tau\leq dT\\s\leq2-\eta}}
       \|(u_i,z_i)(\tau)\|_{H^s}\leq C\sqrt\eta.
\]
For sufficiently small values of $\eta$ and $2-\eta\geq7/4$. In $[7/4,2]$, using the constant \eqref{eq:algebra} yields consistent results.
\[
 \sup_{\tau,y}(|u_i|+|z_i|+|\rho_i-\rb|)\leq C\sqrt\eta .
\]
The convergent power series for density inversion, the enthalpy polynomials, and the Bernoulli relationships are provided.
\[
 \sup_\tau
 \|(\rho_i-\rb,\fh(\rho_i),\partial_\tau\Phi_i)(\tau)\|_{H^{2-\eta}}
 \leq C\sqrt\eta .
\]
The initial physical forces $L^2$ parameter is controlled by $d^{5/2}C\epsilon+\eta$. By $dT\leq2t_*$ and \eqref{eq:timepotential}, $\sup_\tau\|\Phi_i(\tau)\|_2\leq C\sqrt\eta$. It is also known from \eqref{eq:potentialnorm} $\sup_\tau\|\Phi_i(\tau)\|_{H^{3-\eta}}\leq C\sqrt\eta$. In Fourier transforms, the number of decreased steps is reduced by minus points and includes all negative steps. Take the square and get it \eqref{eq:smallmain} second order.

For the initial $f$ branch and for the entire $g$ branch, roughly defined secondary physical parameters are controlled by \eqref{eq:physicalcoarse}. By \eqref{eq:amplifyformula}, the sum of Hessian squares in the endpoints is as much as
\[
 C\Lambda^2\eta^5\leq C\eta^3 ,
\]
Since both $k_{c,f}(0)=1$ and $k_{c,g}$ are bounded by their respective boundaries. The derivatives of lower order have been controlled by \eqref{eq:subcriticalchoice}. Therefore, the velocities at these moments, along with the integer second-order squared sums of $z$, are at most $C\eta$. In $H^2$, the use of \eqref{eq:algebra} and density inversion again yields the same upper bounds for the other three second-order quantities. The third-order norm of the potential is controlled by its $L^2$ norm and the $H^2$ norm of the velocity. This proves all the conclusions of equation \eqref{eq:smallmain} and the second theorem.
\end{derivation}

\begin{lem}[Step 5. Exact ray bundles and common initial derivatives]\label{lem:step-main-5}
The central quantities $k_i,J_i$ of the exact solutions satisfy \eqref{eq:truecentral}. The exact ray maps and their Jacobians satisfy \eqref{eq:maingeometry}.
\end{lem}
\begin{derivation}
By \eqref{eq:coarsechoice}, \eqref{eq:finaltolerance}.
\begin{equation}\label{eq:truecentral}
 \begin{aligned}
 \|J_i-J_{b,i}\|_{C^1}
 +\|k_i-k_{b,i}/m_i\|_{C^1}
 +\|1/k_i-m_i/k_{b,i}\|_{C^1}
 \leq C\eta^5 .
 \end{aligned}
\end{equation}
For sufficiently small values of $\eta$,
\[
 J_{b,i}\geq\eta/2,\qquad
 m_i/k_{b,i}\geq\eta/3,\qquad k_{b,i}/m_i\geq1/2 .
\]
Therefore, the comparison above has the relative accuracy required and $k_i,J_i>0$. By \eqref{eq:mainmargin} and \eqref{eq:truecentral}, of \eqref{eq:mainaxial}. In particular, the error of $J_g$ remains at $O(\epsilon)$. By \eqref{eq:mainideal} and $J_{b,f}(L+s\omega)=\eta+O(\epsilon\omega)$, of \eqref{eq:lateaxial}.

Each coarse solution meets one of the compatibility conditions of Proposition~\ref{prop:packetgeometry}. Use the first condition on $f$ and the incoming chart on $g$. Proposition~\ref{prop:amplify} therefore gives positively oriented embeddings and relative geometric estimates for both exact position maps. By \eqref{eq:finaltolerance} and the positive lower bounds above, replacing $k_{c,i},J_{c,i}$ by $k_i,J_i$ changes these estimates by a relative $o(1)$. The scaling in \eqref{eq:rayscaling} gives \eqref{eq:maingeometry}. Proposition~\ref{prop:axis} identifies the differential on the exact center ray. The spacetime map preserves the time coordinate, so injectivity of each spatial slice gives spacetime injectivity. Its determinant is $\det D_b X_i>0$. Compactness of the domain then makes the spacetime map an embedding. Changing variables gives
\[
 |S_i(dt)|=\int_{K_d}\det D_bX_i(dt,b)\dd b .
\]
The relative error in equation ~\eqref{eq:maingeometry} is consistent with that in equation $b$. Therefore, the relative error obtained from integration remains equal to $o(1)$. This holds true even when $R$ approaches zero as the parameter does. At point $L$, $J_f\sim\eta$, and $1/k_f\sim\eta$ are satisfied. Thus, the three geometric quantities asymptotically approach $\eta,\eta^2,\eta^3$.

It's also necessary to verify the initial second-order traces. Theorem ~\ref{cor:negative} provides information regarding the unscaled time.
\[
 J_i'(0)=\partial_2u_{i,\lambda,2}(0,e_1),\qquad
 J_i''(0)=-\beta\partial_{22}\sH(z_{i,\lambda})(0,e_1).
\]
The data is based on the reference path to the data, $\partial_2u_{b,i,2}(0,e_1)=0$, $z_{b,i}(0,e_1)=0$ and $\partial_{22}z_{b,i}(0,e_1)=\epsilon$. In each of the \eqref{eq:commonlayer} $\chi_j$ and in \eqref{eq:seed} $g_0$ there is always one near the center. Thus, the initial momentum and increase $z$ near the center are not related to transverse variables. Also because $v_*(0,0)=0$ the initial $z$ value in the center remains zero. Initial growth of the end pack is zero in all central neighbourhoods. It is not a problem.
\[
 \partial_{22}\sH(z_{i,\lambda})(0,e_1)
 =\cb\partial_{22}z_{i,\lambda}(0,e_1)=\cb\epsilon .
\]
When scaling down to $D_b\widetilde X=D_aX$, the second-order right-derivatives calculated in $t=\tau/d$ are identical to those without scaling. Thus, $J_i(0)=1$, $J_i'(0)=0$, and $J_i''(0)=-\epsilon\beta\cb$ follow the same pattern. Even when only using the common initial density and $V'(1)=0$, \eqref{eq:acceleration} still yields initial values for both branches that correspond to the first two-order right-derivatives. The difference in the initial velocities of both branches at $e_1$ is zero, and their initial sound speeds are identical. Therefore, the initial propagation velocities for both centers are the same. From $k'=-(A+\alpha D)k$ and $\partial_1(u_{g,\lambda,1}-u_{f,\lambda,1})(0,e_1)=\epsilon V''(1)=-\epsilon$, we obtain $k_f'(0)-k_g'(0)=-\epsilon$.
\end{derivation}

\begin{lem}[Step 6. The integral equation for reciprocal frequency]\label{lem:step-main-6}
Subtract the exact and model equations for the inverse frequency using \eqref{eq:inverseidentity}. This gives $\int_0^T |(k_i^{-1})'+\beta M/J_i|\dd t=o(\eta)$.
\end{lem}
\begin{derivation}
Set
\[
 g_{b,i}=\partial_1u_{b,i,1}+\alpha\partial_1 z_{b,i}
\]
Take values along the reference forward ray, denoted as $H_i=m_i/k_{b,i}$. Using \eqref{eq:axis} and $m_i'=-M\beta k_{b,i}^2G_{b,i}$,
\begin{equation}\label{eq:inverseidentity}
 \begin{aligned}
 H_i'&=\frac{m_i'}{k_{b,i}}-\frac{m_i k_{b,i}'}{k_{b,i}^2}\\
     &=-\beta M k_{b,i}G_{b,i}+g_{b,i}H_i .
 \end{aligned}
\end{equation}
There are $R_i(t)\geq1+\cb t/2$ reference normal rays. Therefore, starting from \eqref{eq:radialspatial},
\[
 \int_0^T|g_{b,i}|\dd t\leq C\epsilon\log(2+T)=O(\epsilon\omega).
\]
By \eqref{eq:mainmargin}, $|H_i|\leq2$, and
\[
 k_{b,i}G_{b,i}=\frac{1+O(\epsilon\omega)}{J_{b,i}} .
\]
Also, both $MQ_i(T)<1$ and $k_{b,i}^2G_{b,i}J_{b,i}$ have positive lower bounds.
\[
 M\int_0^T\frac{\dd t}{J_{b,i}(t)}\leq C .
\]
Using \eqref{eq:truecentral} and $|J_i/J_{b,i}-1|\leq C\eta^4$, to transform the ideal equations into equations with exact solutions, add and subtract $H_i'$ and $\beta M/J_{b,i}$:
\[
 \begin{aligned}
 (1/k_i)'+\beta M/J_i
 &=((1/k_i)'-H_i')+g_{b,i}H_i\\
 &\quad+\beta M(1/J_i-1/J_{b,i})
          +\beta M(1/J_{b,i}-k_{b,i}G_{b,i}).
 \end{aligned}
\]
The maximum value of the first term's integral is $CT\eta^5$. Using $|J_i/J_{b,i}-1|\le C\eta^4$, $J_i/J_{b,i}\ge1/2$, and $|1/J_i-1/J_{b,i}|\le C\eta^4/J_{b,i}$, the difference between the last two terms is controlled by $C\epsilon\omega/J_{b,i}$. Integrating the last two terms using $M\int J_{b,i}^{-1}\dd t\le C$, we obtain
\[
 \begin{aligned}
 \int_0^T\left|(1/k_i)'+\frac{\beta M}{J_i}\right|\dd t
 &\leq C(T\eta^5+\epsilon\omega+\eta^4)\\
 &=o(\eta).
 \end{aligned}
\]
Here is $T=O(\eta^{-2})$. If $k_i^{\rm ph}(\tau)=k_i(\tau/d)$ or $J_i^{\rm ph}(\tau)=J_i(\tau/d)$ is chosen, then it will be replaced according to $\tau=dt$.
\[
 \int_0^{dT}\left|\partial_\tau(1/k_i^{\rm ph})
          +\frac{\beta (M/d)}{J_i^{\rm ph}}\right|\dd\tau
 =\int_0^T\left|(1/k_i)'+\frac{\beta M}{J_i}\right|\dd t .
\]
This proves the relationship between the actual true frequency and the actual lateral variation \eqref{eq:reciprocalmain}.
\end{derivation}

\begin{lem}[Step 7. Separation of the two integrated gradients]\label{lem:step-main-7}
$\int_0^{dL}\|\nabla_y(u_i,z_i)\|_\infty\dd\tau=(\sqrt2/\beta)\log(1/m_i(L))+o(1)$.
\end{lem}
\begin{derivation}
\[
 \left\{
 \begin{aligned}
 \tau=dt,\quad y=dx&\ \Longrightarrow\
   \nabla_y=d^{-1}\nabla_x,\quad\dd\tau=d\,\dd t,\\
 \int_0^{dL}\|\nabla_y(u_i,z_i)(\tau)\|_\infty\dd\tau
     &=\int_0^L\|\nabla_x B_{i,\lambda}(t)\|_\infty\dd t,\\
 \int_0^L\|\nabla_x B_{b,i}\|_\infty\dd t&=o(1),\\
 \int_0^L\|\nabla_x(B_{i,\lambda}-B_{c,i})\|_\infty\dd t
     &\le T\eta^5=o(1).
 \end{aligned}
 \right.
\]
Based on the bilateral gradient estimates from \eqref{eq:coarsechoice},
\[
 \begin{aligned}
 \int_0^L\|\nabla_x B_{i,\lambda}(t)\|_\infty\dd t
 &=\sqrt2\int_0^L\frac{M k_{b,i}^2G_{b,i}}{m_i}\dd t+o(1)\\
 &=\frac{\sqrt2}{\beta}\log\frac1{m_i(L)}+o(1).
 \end{aligned}
\]
\[
 \begin{gathered}
 m_i(0)=1,\qquad m_i'=-M\beta k_{b,i}^2G_{b,i},
 \qquad \|(-1,-1)\|_{\R^2}=\sqrt2,\\
 \log(1/m_i(L))=
 \begin{cases}\omega,&i=f,\\ O(\omega^{-1}),&i=g,\end{cases}
 \quad\Longrightarrow\quad \eqref{eq:gradientmain}.
 \end{gathered}
\]
\end{derivation}

\begin{lem}[Step 8. Final-packet estimates and sharp asymptotics]\label{lem:step-main-8}
On $t=L+s\omega$, the quantities in \eqref{eq:latereadings}, divided by $\Lambda$, converge to $(1-A_fs)^{-5/2}/\sqrt2$. At $s=0$ the other endpoint quantities are given by \eqref{eq:otherreadings}.
\end{lem}
\begin{derivation}
In the actual reality and throughout the entire space, according to \eqref{eq:amplifyformula} and \eqref{eq:physicalcoarse}, there is $w_f=u_f,z_f$.
\[
 \int_E|\nabla_y^2w_f(dt)|^2\dd y
 =O(\eta)+(1+o(1))\frac{\Lambda^2[\eta k_{c,f}(t)]^5}{2}.
\]
On $t=L+s\omega$ and $|s|\leq c_*$,
\[
 \eta k_{c,f}(t)=(1-A_fs)^{-1}+o(1)
\]
All conditions are met. Set $Y(s)=\tfrac12(1-A_fs)^{-5}$ and $X_\eta(s)=\Lambda^{-2}\int_E|\nabla_y^2 w_f(\tau_s)|^2\dd y$. Since $\Lambda\ge1$, and $1-A_fs$ has a fixed lower bound at the late observation window,
\[
 \inf_{|s|\le c_*}Y(s)>0,\qquad
 \sup_{|s|\le c_*}|X_\eta(s)-Y(s)|\le C\eta/\Lambda^2+o(1)\longrightarrow0 .
\]
Taking the square root of $|\sqrt X-\sqrt Y|=|X-Y|/(\sqrt X+\sqrt Y)$ gives the following result:
\[
 \frac{\|\nabla_y^2 w_f(\tau_s)\|_{L^2(E)}}{\Lambda}
 =\frac{(1-A_fs)^{-5/2}}{\sqrt2}+o(1).
\]
Based on $u_f=-\nabla_y\Phi_f$ and the concept of ordered tensor quantities, $\|\nabla_y^3\Phi_f\|_{L^2(E)}
=\|\nabla_y^2u_f\|_{L^2(E)}$. This proves \eqref{eq:latereadings}. At $s=0$, the full-space chain rule error for the lemma ~\ref{lem:step-amplify-6} is $o(\Lambda)$, and \eqref{eq:otherreadings} is also provided.
\[
 S_f(\tau_s)\subseteq E\subseteq\R^3
 \quad\Longrightarrow\quad
 \frac{\|\mathcal D_s\|_{L^2(S_f(\tau_s))}}{\Lambda}
 \le\frac{\|\mathcal D_s\|_{L^2(E)}}{\Lambda}
 \le\frac{\|\mathcal D_s\|_{L^2(\R^3)}}{\Lambda}.
\]
For each of the scaling derivative tensors $\mathcal D_s$, both endpoints approach the same limit, resulting in \eqref{eq:latereadings} and \eqref{eq:otherreadings}.

Take $\sigma=A_fs$, figure ~\ref{fig:late} against three limits. The first point of horizontal stretching in the late window remains unchanged, and the center frequency changes along the late window, with successive iterations of the formula ~\eqref{eq:latereadings} coming from five squares in the square points.

\begin{figure}[!htbp]
  \centering
  \begin{adjustbox}{max width=\linewidth}
\begin{tikzpicture}[
    x=16.2cm,y=2.72cm,font=\footnotesize ,text=acInk,
    line cap=round,line join=round,
    lateaxis/.style={draw=acInk!85,line width=.65pt,
      -{Stealth[length=1.9mm,width=1.4mm]}},
    lategrid/.style={draw=acInk!15,line width=.4pt},
    latespeed/.style={draw=acFocus,line width=1.35pt},
    latefreq/.style={draw=acCtrl,line width=1.1pt,dash pattern=on 5pt off 2.5pt},
    latewidth/.style={draw=acInk,line width=1.0pt,dash pattern=on 1pt off 2pt},
    latename/.style={anchor=west,align=left,inner sep=1.2pt}]
    \path[fill=acPale] (-.25,0) rectangle (.25,2.20);
    \foreach \v in {.5,1,1.5,2}
      \draw[lategrid] (-.25,\v) -- (.25,\v);
    \foreach \v in {-.125,.125,.25}
      \draw[lategrid] (\v,0) -- (\v,2.20);
    \draw[acGold!85,line width=.65pt,dash pattern=on 3pt off 2pt]
      (0,0) -- (0,2.20);
    \draw[lateaxis] (-.25,0) -- (.274,0);
    \draw[lateaxis] (-.25,0) -- (-.25,2.29);
    \node[anchor=south west,inner sep=1pt] at (-.25,2.32) {Normalized limit};
    \node[anchor=west] at (.279,0) {\(\sigma=A_f s\)};
    \foreach \v/\lab in {0/0,.5/{\frac12},1/1,1.5/{\frac32},2/2}{
      \draw[acInk!80,line width=.55pt] (-.254,\v) -- (-.25,\v);
      \node[anchor=east,inner sep=2.5pt] at (-.254,\v) {\(\lab\)};
    }
    \foreach \v/\lab in {-.25/{-\frac14},-.125/{-\frac18},0/0,
                         .125/{\frac18},.25/{\frac14}}{
      \draw[acInk!80,line width=.55pt] (\v,0) -- (\v,-.027);
      \node[anchor=north,inner sep=3pt] at (\v,-.027) {\(\lab\)};
    }
    \draw[latewidth] (-.25,1) -- (.25,1) coordinate (lateJ);
    \draw[latefreq]
      plot[domain=-.25:.25,samples=101,variable=\acS]
        (\acS,{1/(1-\acS)}) coordinate (lateK);
    \draw[latespeed]
      plot[domain=-.25:.25,samples=101,variable=\acS]
        (\acS,{1/((1-\acS)^2*sqrt(1-\acS))}) coordinate (lateH);
    \fill[acFocus] (lateH) circle [radius=1.9pt];
    \fill[acCtrl] ($(lateK)+(-1.6pt,-1.6pt)$) rectangle ($(lateK)+(1.6pt,1.6pt)$);
    \draw[acInk,fill=white,line width=.85pt] (lateJ) circle [radius=1.7pt];
    \draw[acFocus!75,line width=.6pt] (lateH) -- ++(.018,0);
    \draw[acCtrl!80,line width=.6pt] (lateK) -- ++(.018,.060);
    \draw[acInk!70,line width=.6pt] (lateJ) -- ++(.018,-.065);
    \node[latename] at ($(lateH)+(.022,0)$)
      {\textcolor{acFocus}{\textbf{Second-order velocity norm}}\\[2pt]
       \(\displaystyle \frac{\sqrt{2}}{\Lambda}\|\nabla^2u_f\|_2
         \longrightarrow (1-\sigma)^{-5/2}\)};
    \node[latename] at ($(lateK)+(.022,.060)$)
      {\textcolor{acCtrl}{\textbf{Central frequency}}\\[2pt]
       \(\eta k_f\longrightarrow(1-\sigma)^{-1}\)};
    \node[latename] at ($(lateJ)+(.022,-.065)$)
      {\textbf{Transverse stretching}\\[2pt]
       \(J_f/\eta\longrightarrow 1\)};
    \draw[acGold,line width=.7pt] (-.104,1.42) -- (-.065,1.42) -- (0,1);
    \node[anchor=east,align=right,fill=acPale,inner sep=2.5pt] at (-.104,1.42)
      {Center time \\[1pt] \(\tau=dL\)};
    \draw[acGold,fill=white,line width=1.05pt] (0,1) circle [radius=2.65pt];
    \fill[acGold] (0,1) circle [radius=1.0pt];
  \end{tikzpicture}
\end{adjustbox}
  \caption{Dimensionless profiles on the late observation window \(\tau=d(L+s\omega)\), plotted from the analytical limit \(\eta\downarrow0\). The exact ray tube and the whole-space velocity norm have the same limiting profile.}
  \label{fig:late}
\end{figure}
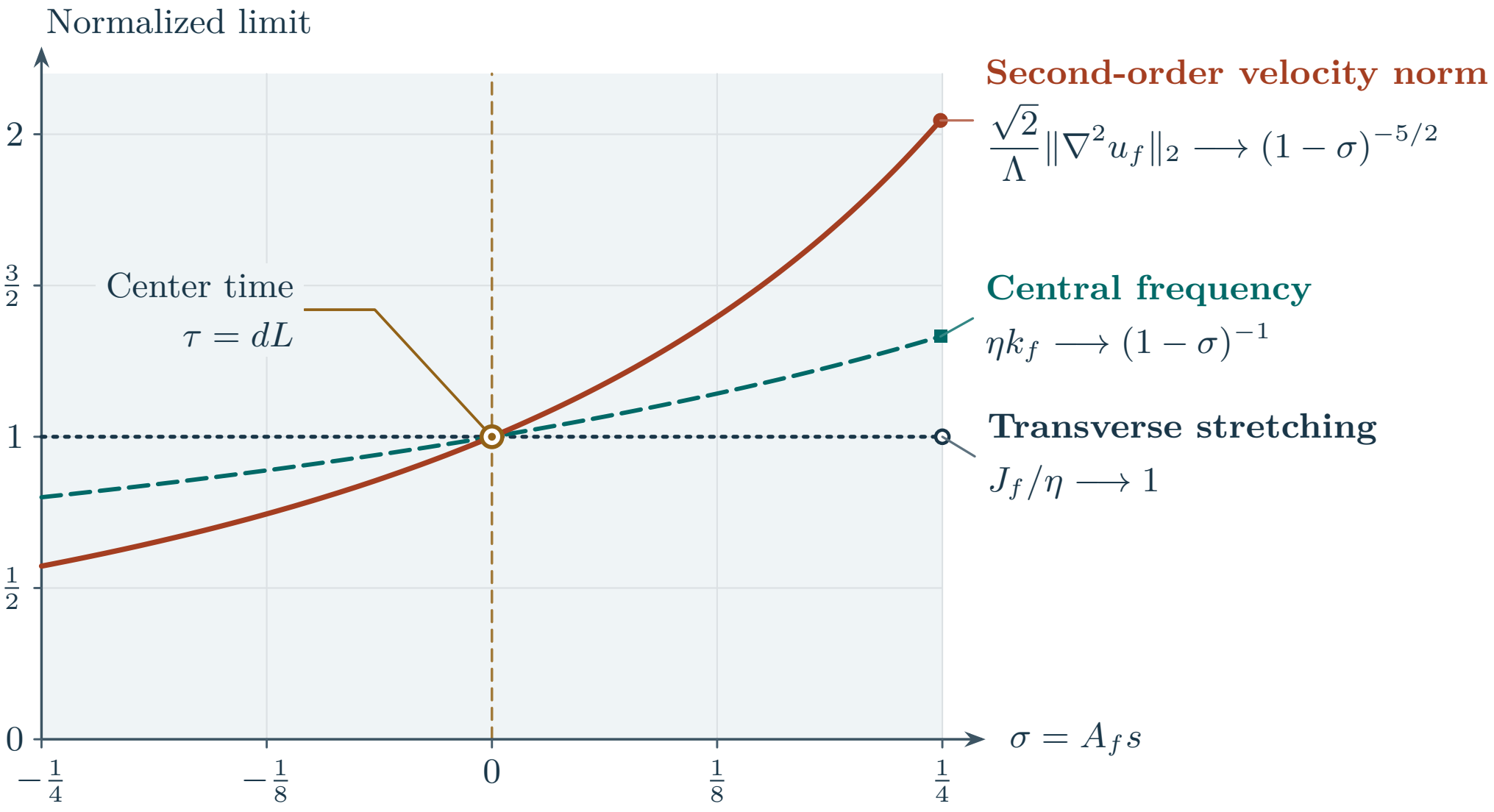

Due to $1/\sqrt2>1/2$, and for sufficiently small values of $\eta$, at $s=0$, each of the three terms in the expression ~\eqref{eq:otherreadings} is multiplied by $\Lambda$. These products are strictly greater than $\Lambda/2$ when combined with the three terms in the expression ~\eqref{eq:latereadings}.
\end{derivation}

\begin{lem}[Step 9. Uniformity of time, aperture, and quantifiers]\label{lem:step-main-9}
Once $t_*>0$ is fixed, both the smallness threshold $\eta_0$ and the vanishing errors are uniform over the four choices in \eqref{eq:choices}. In every case $0<dL<dT\le 2t_*$.
\end{lem}
\begin{derivation}
\[
 \begin{gathered}
 (\gamma,\rb,\cb,t_*,F,V)
 \longrightarrow \eta
 \longrightarrow(n,\mu_0,\ldots,\mu_{n-1})
 \longrightarrow(d,\Lambda,R,\cA_0,\lambda),\\
 \text{coarse-solution tolerances}=(\epsilon^2,\eta^5),\\
 e_{d,\Lambda,i,\ell}(\eta)\longrightarrow0
 \ \Longrightarrow\
 \sup_{0<r\le\eta}\max_{d,\Lambda,i,\ell}e_{d,\Lambda,i,\ell}(r)
       \longrightarrow0 .
 \end{gathered}
\]
Here, $e_{d,\Lambda,i,\ell}$ iterates through all possible combinations of four scales and amplitudes, as well as all possible normalized errors. The error due to inverse frequency integration is divided by $\eta$. The required constants are also assigned finite maximum values.

By \eqref{eq:physicaltimes}, both observation times lie strictly inside the smooth existence window with a positive margin $dc_*\omega$. Decreasing $\eta_0$, which depends on $t_*$, also ensures $dT\leq2t_*$. This completes the construction of the two exact smooth solutions with uniform estimates and a positive time margin.
\end{derivation}

\end{proof}

\subsection{Comparison of the focusing and control branches}

By combining the ideal parameters of \eqref{eq:mainmargin} with the exact solutions of \eqref{eq:truecentral}, we obtain
\[
 \begin{array}{c|ccc}
 \text{Branch }i&J_i(L)&MQ_i(L)&k_i(L)\\ \hline
 f&(1+o(1))\eta&1-\eta&(1+o(1))\eta^{-1}\\
 g&1+O(\epsilon)&O(\omega^{-1})&1+O(\omega^{-1})
 \end{array}
\]
Here $Q_i$ is computed on the corresponding radial background, whereas $J_i,k_i$ is evaluated on the final exact solution. The estimates are in \eqref{eq:mainmargin}, \eqref{eq:truecentral}, and \eqref{eq:lateaxial}, respectively.

\subsection{Ray contact types and principal directions}\label{sec:intro-crossing-cases}

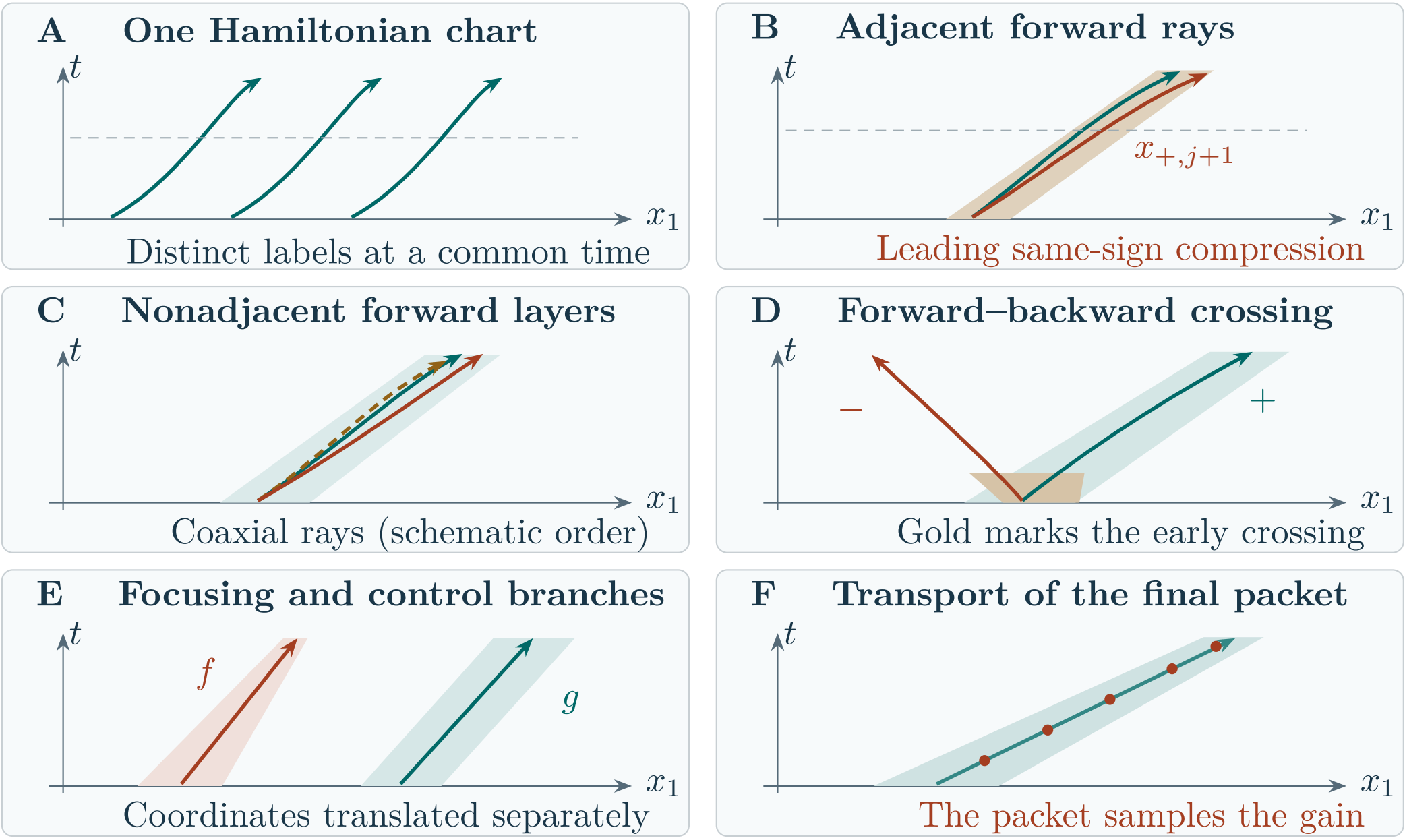
\begin{figure}[!htbp]
\centering
\begin{adjustbox}{max width=\linewidth}
\begin{tikzpicture}[x=1cm,y=1cm,font=\small,text=acInk,
 case frame/.style={draw=acInk!24,fill=acPale!47,rounded corners=3pt},
 case arrow/.style={draw=acInk!74,thin,-{Stealth[length=1.75mm]}},
 case ray/.style={line width=1.02pt,-{Stealth[length=1.82mm]}},
 case dot/.style={draw=acInk!42,densely dashed,thin}]
 \newcommand{\caseframe}[1]{
    \draw[case frame] (0,0) rectangle (6.74,2.61);
    \node[anchor=west,font=\small\bfseries] at (.20,2.35) {#1};
    \draw[case arrow] (.46,.49)--(6.18,.49) node[right] {$x_1$};
    \draw[case arrow] (.60,.42)--(.60,1.99) node[right,inner sep=1.5pt] {$t$};
 }
 \begin{scope}[shift={(0,5.56)}]
   \caseframe{A \quad One Hamiltonian chart}
   \foreach \u in {1.07,2.25,3.43}{
     \draw[case ray,acCtrl] (\u,.51) .. controls ({\u+.65},.85) and ({\u+1.13},1.67) ..
        ({\u+1.48},1.88);
   }
   \draw[case dot] (.67,1.29)--(5.65,1.29);
   \node[anchor=east] at (6.50,.18) {Distinct labels at a common time};
 \end{scope}
 \begin{scope}[shift={(7.01,5.56)}]
   \caseframe{B \quad Adjacent forward rays}
   \path[fill=acGold!29] (2.25,.49)--(2.88,.49)--(4.88,1.95)--(4.32,1.95)--cycle;
   \draw[case ray,acCtrl] (2.51,.51).. controls (3.12,.96) and (3.76,1.58)..(4.55,1.94);
   \draw[case ray,acFocus] (2.51,.51).. controls (3.22,.94) and (3.99,1.58)..(4.82,1.92);
   \draw[case dot] (.68,1.36)--(5.79,1.36);
   \node[text=acFocus,right,inner sep=2pt] at (4.02,1.12) {$x_{+,j+1}$};
   \node[anchor=east,text=acFocus] at (6.50,.18) {Leading same-sign compression};
 \end{scope}
 \begin{scope}[shift={(0,2.78)}]
   \caseframe{C \quad Nonadjacent forward layers}
   \path[fill=acCtrl!14] (2.14,.49)--(3.02,.49)--(4.89,1.94)--(4.15,1.94)--cycle;
   \draw[case ray,acCtrl] (2.51,.51).. controls (3.19,.94) and (3.95,1.65)..(4.52,1.95);
   \draw[case ray,acGold,densely dashed] (2.51,.51) .. controls (3.18,.96) and (3.67,1.54)..(4.36,1.88);
   \draw[case ray,acFocus] (2.51,.51).. controls (3.24,.92) and (4.14,1.56)..(4.72,1.95);
   \node[anchor=east] at (6.50,.18) {Coaxial rays (schematic order)};
 \end{scope}
 \begin{scope}[shift={(7.01,2.78)}]
   \caseframe{D \quad Forward--backward crossing}
   \path[fill=acCtrl!17] (2.43,.49)--(3.52,.49)--(5.62,1.97)--(4.84,1.97)--cycle;
   \path[fill=acGold!38] (2.81,.49)--(3.56,.49)--(3.61,.78)--(2.48,.78)--cycle;
   \draw[case ray,acCtrl] (3.0,.51).. controls (3.64,1.02) and (4.43,1.53)..(5.26,1.97);
   \draw[case ray,acFocus] (3.0,.51).. controls (2.72,.84) and (2.09,1.41)..(1.52,1.94);
   \node[text=acFocus] at (1.32,1.40) {$-$};
   \node[text=acCtrl] at (5.36,1.49) {$+$};
   \node[anchor=east] at (6.50,.18) {Gold marks the early crossing};
 \end{scope}
 \begin{scope}[shift={(0,0)}]
   \caseframe{E \quad Focusing and control branches}
   \path[fill=acFocus!16] (1.33,.49)--(2.16,.49)--(3.00,1.94)--(2.76,1.94)--cycle;
   \path[fill=acCtrl!16] (3.52,.49)--(4.31,.49)--(5.62,1.94)--(4.82,1.94)--cycle;
   \draw[case ray,acFocus] (1.76,.51)--(2.90,1.94);
   \draw[case ray,acCtrl] (3.91,.51)--(5.21,1.94);
   \node[text=acFocus] at (2.00,1.59) {$f$};
   \node[text=acCtrl] at (5.58,1.31) {$g$};
   \node[anchor=east] at (6.50,.18) {Coordinates translated separately};
 \end{scope}
 \begin{scope}[shift={(7.01,0)}]
   \caseframe{F \quad Transport of the final packet}
   \path[fill=acCtrl!19] (1.54,.49)--(2.77,.49)--(5.37,1.95)--(4.78,1.95)--cycle;
   \draw[case ray,acCtrl!80] (2.16,.51)--(5.09,1.94);
   \foreach \t/\u in {.74/2.63,1.04/3.25,1.34/3.86,1.64/4.47,1.86/4.90}{
      \fill[acFocus] (\u,\t) circle[radius=1.53pt];
   }
   \node[anchor=east,text=acFocus] at (6.50,.18) {The packet samples the gain};
 \end{scope}
\end{tikzpicture}
\end{adjustbox}
\caption{Six spacetime configurations in the construction. Horizontal and vertical coordinates give axial position and time. Comparisons at equal times are made along horizontal dashed lines. Colored bands show the packet cores or crossing strips, with the small interlayer offsets exaggerated. Panel E displays the $f,g$ branches in separate translated coordinates.}
\label{fig:intro-crossing-cases}
\end{figure}

Figure ~\ref{fig:intro-crossing-cases} illustrates the six geometric relationships utilized in this structure. The vertical axis represents time. At any given moment, we need to distinguish three situations: \emph{Points of intersection of rays} when the positions are equal; \emph{Wave packet overlap} when two central regions share a common point; and \emph{Compressed sampling} when the new center lies within the same zone as the old profile. Using $\mathcal C_j(t)=X_{i,j}(t,C_j)$ to represent the projection of \eqref{eq:layercore}'s core onto the main wave packet, we can omit $i$ when considering a fixed time interval.

\begin{prop}[Types of contact and their role in the estimates]\label{prop:intro-crossing-cases}
The readings are listed in the order of A--F in Figure ~\ref{fig:intro-crossing-cases}. The positive coordinates are taken within the non-degradable time window.
\begin{enumerate}
\item \textbf{Distinct labels in a single optical chart}
\[
 X_{i,j}(t,a)=X_{i,j}(t,a')\quad\Longrightarrow\quad a=a'.
\]
The focus is expressed as a decrease in the odd-valued expression $D_aX$; The right-oriented embedding is controlled by the propositions ~\ref{prop:axis} and \eqref{eq:maingeometry}.

\item \textbf{Forward centers of adjacent layers}
The new center is labeled as $(\mu_j^2p_j,0,0)$ and $p_j=O(\delta)$ in the old diagram. Therefore, it lies in the central area of $\mathcal C_j(t)$. Here is the location of the new center.
\[
 \Delta_jg=-\beta\delta k_j^2G_j+O(\delta/K+\delta^2)
\]
The value is \textbf{The main factor driving the increase in wave numbers}. At each moment in time, the rays of the new center share the same position as those of the old center marked with $(\mu_j^2p_j(t),0,0)$. This label can change over time. The condition for the two centers to coincide is $p_j(t)=0$.

\item \textbf{Nonadjacent forward layers}
Press \eqref{eq:layerstolerance} to control the absolute distance between the two layers within the range specified by $2\tau_0$. For precise intersection points, it is necessary to solve the equations given in $x_{+,j}(t)=x_{+,\ell}(t)$. For finite layers, the cross terms between adjacent axes need to be calculated individually. The cross terms in the spatial squared norm require additional absolute constraints.
\[
 \sup_t\sum_{j<n}|\langle B_j-B_b,D_j\rangle_{2,\rm ord}|
      \ \le\ nK\delta^2=M^2/\sqrt n,
 \qquad D_j=B_{j+1}-B_j .
\]
See \eqref{eq:layercross}. This budget explains why the initial norm can be small, yet the readings on the axis can still be cumulative.

\item \textbf{Forward layers and backward center rays}
The old centers that depart from the same point satisfy the condition $x_+(t)-x_-(t)\ge c_2t$. Therefore, their central intersections occur at the moment of launch. The positive central point is located along the axis, at a distance of $x_+(t)$ to $C\mu_j$ from the origin. The new negative center is located at a distance of $O(\mu_j^2)$ from the old negative center. Thus,
\[
 \text{The new negative center has reached the positive main gradient zone}\quad\Longrightarrow\quad t\lesssim\mu_j .
\]
The changes in the axis traces caused by this crossing tend to zero in $L^1_t$. Additionally, the term corresponding to the main terms of this layer is eliminated in $\ell^-=\beta(A-D)/2+\alpha b$. See Lemma ~\ref{lem:crossing} for more details.

\item \textbf{Focusing and control branches}
The same initial value increment can be applied to two independent Cauchy problems. But
\[
  Q_f(L)\asymp \frac{\beta}{\epsilon A_f}\omega,\qquad
  Q_g(L)\asymp \frac{\beta}{\epsilon A_f},\qquad
  Q_f(L)/Q_g(L)\asymp\omega .
\]
Therefore, the same $M$ generates frequencies that are close to $\eta$ in $f$. In $g$, the remaining denominators are close to one. See \eqref{eq:Qradial} and \eqref{eq:mainmargin} for more details.

\item \textbf{The final packet on the coarse flow}
The linear main points of the endpoints are transported along the roughly formed flow radius. The use of an additional ladder to the true flow \eqref{eq:finaltolerance} is controlled in $\eta^5$, while the second-order quadratic reading at the end packages is $\frac12(1+o(1))\Lambda^2\eta^5 k_i^5$. See \eqref{eq:amplifyformula}. \textbf{The main component of the driving frequency comes from the narrow layer, while the main component of the recorded endpoint range comes from the final packet}
\end{enumerate}
\end{prop}

\begin{cor}[Orthogonal decomposition of the principal axial directions]\label{cor:intro-principal-direction}
Among the readings from the adjacent positive centers, select three orthogonal components.
\[
 C_j=\frac{\Delta_jA+\Delta_jD}{\sqrt2},\qquad
 R_j=\frac{\Delta_jA-\Delta_jD}{\sqrt2},\qquad W_j=\Delta_j b .
\]
Press \eqref{eq:signed-insertion}.
\[
 \begin{aligned}
 (C_j,R_j,W_j)
   &=(-\sqrt2\,\delta k_j^2G_j,\,0,\,0)+O(\delta/K+\delta^2),\\
 \Delta_j g
   &=\frac{\beta}{\sqrt2} C_j+\frac{1-\alpha}{\sqrt2} R_j .
 \end{aligned}
\]
On a fixed background and time window, $k_j^2G_j$ shares a common positive lower bound. Take $n$ to be sufficiently large.
\[
 \frac{|R_j|+|W_j|}{|C_j|}\lesssim K^{-1}+\delta,\qquad
 \frac{|(1-\alpha)R_j|}{|\beta C_j|}
      \lesssim\frac{|1-\alpha|}{\beta}\,(K^{-1}+\delta)\qquad(\beta>0).
\]
This gives the slope of the velocity and the slope of the sound-speed variable \textbf{Same-signature main direction: $(1,1,0)$}. When $\beta=0$, $g$ the projection coefficient for this direction is zero.
\end{cor}

\clearpage
\part{Weak Solution Identification and Endpoint Theorems}

\section{Identification of Continuous Sobolev Weak Solutions on Classical Intervals}\label{sec:weak}

To transfer a lower bound from a classical solution to a weak selection, we must identify the two trajectories on their common classical interval. The Sobolev estimates in Section~\ref{sec:prelim} justify products and composition on compact positive density ranges. Lemma~\ref{lem:completion} relates the time-uniform completion to the continuous Sobolev spaces. Proposition~\ref{prop:weakstrong} then proves agreement in all three formulations by a relative-energy identity.

\subsection{The time-continuous completion}

\begin{defn}[Completion in the uniform-in-time Sobolev norm]\label{defn:completion}
Let $I=[0,T_1]$, $T_1>0$, $m\geq0$ be integers. This refers to the class of functions that are smooth.
\[
 \{f|_{I\times\R^3}\mid f\in C_c^\infty(\R\times\R^3)\}
\]
Take the norm $\sup_{\tau\in I}\|f(\tau)\|_{H^m}$, and then perform its completion process. For a vector-valued function, at each moment, we first calculate the square of the component norms, then take the square root of the result. Finally, we take the time-oriented supremum, that is, $\sup_{\tau\in I}(\sum_j\|f_j(\tau)\|_{H^m}^2)^{1/2}$.
\end{defn}

\begin{lem}[Completion and the continuous representative]\label{lem:completion}
The definition of completeness ~\ref{defn:completion} is equivalent to the distance $C(I,H^m(\R^3))$. When $m\geq2$ When each element has a unique unified succession representative whose spatial intersections disappear into infinity, and about $\tau$ In the above definite parameter, continuous.
\end{lem}

\begin{proof}
$H^m$ Complete. Therefore, $C(I,H^m)$ is also complete. The completion of limit classes results in an isometric embedding within it. Conversely, for $f\in C(I,H^m)$ and $\delta>0$, use uniform continuity to cover $(I_j)$ and $\tau_j\in I_j$ with a finite amount of time. Then, take $\|g_j-f(\tau_j)\|_{H^m}<\delta$ and $g_j\in C_c^\infty(\R^3)$. Select the compactly supported smooth unit decompositions $\chi_j\ge0$ and $\sum_j\chi_j|_I=1$ that are compatible with the covering.
\[
 \begin{gathered}
 \sup_{\tau\in I_j}\|f(\tau)-f(\tau_j)\|_{H^m}<\delta,\qquad
 f_\delta=\sum_j\chi_jg_j\in C_c^\infty(\R\times\R^3),\\
 \sup_{\tau\in I}\|f_\delta(\tau)-f(\tau)\|_{H^m}
 \le\sup_{\tau\in I}\sum_j\chi_j(\tau)
       \bigl(\|g_j-f(\tau_j)\|_{H^m}+\|f(\tau_j)-f(\tau)\|_{H^m}\bigr)
 \le2\delta .
 \end{gathered}
\]
When $m\ge2$, it is obtained by \eqref{eq:sobolev}.
\[
 f_\delta\longrightarrow f\ \text{in}C(I,C_0(\R^3)) .
\]
Its limit represents the union of continuous elements, with the space extending infinitely far away. If two continuous elements are almost identical everywhere, then they are identical everywhere.
\end{proof}

\begin{defn}[Three weak formulations]\label{defn:weak}
Take $I=[0,T_1]$. All of the following spaces are understood according to the definition in ~\ref{defn:completion}, and use the continuous representation of the lemma ~\ref{lem:completion}. In terms of density and velocity variables, the formulas for mass and momentum are as follows:
\begin{equation}\label{eq:weakmass}
 \int_0^{T_1}\!\!\int_{\R^3}
   (\rho\,\partial_\tau\chi+\rho u\cdot\nabla\chi)\dd y\dd\tau
 +\int_{\R^3}\rho(0,y)\chi(0,y)\dd y=0
\end{equation}
and
\begin{equation}\label{eq:weakmomentum}
 \begin{aligned}
 \int_0^{T_1}\!\!\int_{\R^3}
 \bigl(&\rho u\cdot\partial_\tau\zeta
  +(\rho u\otimes u):\nabla\zeta
  +p_\gamma(\rho)\Div\zeta\bigr)\dd y\dd\tau\\
 &+\int_{\R^3}\rho(0,y)u(0,y)\cdot\zeta(0,y)\dd y=0 .
 \end{aligned}
\end{equation}
Here, $\chi,\zeta$ represent scalar and vector smooth test functions, which are confined to the range of $[0,T_1)\times\R^3$. The inner products of matrices are calculated over the entire quantity.

\begin{enumerate}
\item
A weak trajectory in density variables satisfies $(\rho-\rb,u)\in C(I,H^2)$ together with \eqref{eq:weakmass} and \eqref{eq:weakmomentum}. The initial density is positive in the neighborhood of the rest state used here. For the density formulation a pressure convention outside the positive half-line may be fixed when defining the conservation tests. The comparison below only uses those tests on intervals where the densities range in a compact positive interval.

\item
The weak solution of the sound speed coordinates satisfies equation $(z,u)\in C(I,H^2)$. The pointwise positive density is defined by equation \eqref{eq:inverse}, and the condition $\cb+\alpha z>0$ is also required. Additionally, it is necessary for the density and velocity to satisfy equations \eqref{eq:weakmass}--\eqref{eq:weakmomentum}. Continuous Sobolev solutions that directly satisfy the diffusion equation \eqref{eq:symmetric} over the positive region will also be considered.

\item
The weak solution of the potential variable is a pair of independently given functions.
\[
 \Phi\in C(I,H^3),\qquad V\in C(I,H^2),
 \qquad \partial_\tau\Phi=V\quad\text{In terms of distribution meaning}.
\]
Make it equal to $u=-\nabla\Phi$. It is required that there exists a point-wise positive density that
\[
 \fh(\rho)=V-\tfrac12|\nabla\Phi|^2
\]
It has been established, and meets the requirements of quality testing specified in \eqref{eq:weakmass}. Equivalently, the right-hand side values belong to the positive density images defined in $\fh$, and also satisfy $\rho=\fh^{-1}(V-|\nabla\Phi|^2/2)$. The initial value is set to $(\Phi(0),V(0))$.
\end{enumerate}
All of the above definitions do not involve any entropy inequalities or energy inequalities.
\end{defn}

\subsection{The relative-energy identity}

\begin{prop}[Identification on the common classical interval]\label{prop:weakstrong}
Fix $\gamma\geq-1$. Let $(\rho,u)$ satisfy both mass and momentum conservation conditions on $[0,T_1]\times\R^3$. Additionally, $(\rho-\rb,u)\in C_\tau H^2$ holds true, and the density is taken to be a positive, compact interval. Denote $(R,V)$ as a smooth Euler solution. The domains of $(R-\rb,V)\in C_\tau H^2$ and $R$ lie within the positive, compact interval, and $\nabla V$ is bounded. Let
\[
 \cE'(\rho)=\fh(\rho),\qquad \cE(\rb)=0,\qquad w=u-V,
\]
And define it accordingly.
\[
 \begin{aligned}
 \cE(\rho\mid R)&=\cE(\rho)-\cE(R)-\fh(R)(\rho-R),\\
 e&=\frac12\rho|w|^2+\cE(\rho\mid R).
 \end{aligned}
\]
There exist precise distribution identities.
\begin{equation}\label{eq:relative}
 \begin{aligned}
 \partial_\tau e+
 \Div\bigl(eu+[p_\gamma(\rho)-p_\gamma(R)]w\bigr)
 &=-\rho w\cdot(\nabla V)w\\
 &\quad-(\gamma-1)\cE(\rho\mid R)\Div V .
 \end{aligned}
\end{equation}
Let $M_V(\tau)$ represent the supremum over the points of the following three quantities, in terms of space's essential limits.
\[
 0,\qquad
 -2\lambda_{\min}\left(\frac{\nabla V+(\nabla V)^t}{2}\right),
 \qquad -(\gamma-1)\Div V .
\]
then
\begin{equation}\label{eq:relativebound}
 \int_{\R^3}e(\tau)\dd y
 \leq\exp\left(\int_0^\tau M_V(s)\dd s\right)
           \int_{\R^3}e(0)\dd y .
\end{equation}
In particular, solutions with the same initial data agree throughout their common interval.

It suffices that the other solution have a positive initial lower density bound and satisfy the conservation laws on intervals where its density ranges in a compact subset of $(0,\infty)$. Equality for identical initial data then holds on the whole common interval of classical existence of the comparison solution. The same conclusion holds for $C_\tau H^2$ distributional solutions written in symmetric variables. In the potential formulation, assume that the smooth comparison solution has a potential $\Psi$ satisfying \eqref{eq:potential}, so $V=-\nabla\Psi$ and $\partial_\tau\Psi=|V|^2/2+\fh(R)$. Here $W$ denotes the scalar time derivative in Definition~\ref{defn:weak} and $V$ denotes the comparison velocity. If $(\Phi(0),W(0))=(\Psi(0),\partial_\tau\Psi(0))$, then $(\Phi,W)=(\Psi,\partial_\tau\Psi)$ on the entire common classical interval.
\end{prop}

\begin{proof}
\begin{lem}[Step 1. The chain rule on a positive density interval]\label{lem:step-weakstrong-1}
The embeddings $H^2(\R^3)\hookrightarrow L^\infty$ and $H^2\cdot H^1\subset H^1$, together with smooth composition on compact positive ranges, justify the chain rules used below.
\end{lem}
\begin{derivation}
Through Fourier inversion techniques, and using $(1+|\xi|^2)^{-1}\in L^2$ and $H^2$ to embed bounded continuous function spaces. As described in \eqref{eq:L4},
\[
 \|\nabla f\|_4^2\leq C\|f\|_\infty\|\nabla^2f\|_2 .
\]
First, prove this formula using the smooth and compact function. Then, using the approximation method described in $H^2$, we can achieve convergence of the gradient within $L^4$. The second-order product rule thus provides the algebraic properties of $H^2$.

Let $F_0$ be smooth near the common compact value set. Denote $q_\infty$ as the far-field constant. For a smooth approximation, it is given by
\[
 \begin{aligned}
  |F_0(q)-F_0(q_\infty)|&\lesssim |q-q_\infty|,\\
  \partial_\ell F_0(q)&=DF_0(q)\,\partial_\ell q,\\
  \partial_m\partial_\ell F_0(q)
    &=DF_0(q)\,\partial_m\partial_\ell q
       +D^2F_0(q)[\partial_m q,\partial_\ell q].
 \end{aligned}
\]
If $q_n-q\to0$ occurs at $H^2$, then $q_n\to q$ is consistent. Similarly, if $\nabla q_n\to\nabla q$ occurs at $L^4$, then $\nabla^2q_n\to\nabla^2q$ is consistent with $L^2$. Taking the limit term by term yields the chain rule, as well as the continuity of $q-q_\infty\mapsto F_0(q)-F_0(q_\infty)$ with respect to $H^2$. The same applies to vector inputs.

In a local spacetime context, if the first-order weak derivative of a bounded continuous function belongs to $L^2_{\mathrm{loc}}$, then the local convolution operation results in a uniformly convergent behavior over compact sets. The derivative converges within the local domain specified by $L^2$. By applying the product rule and the chain rule for smooth composition to the smoothed function, and then taking the limit, we can obtain the corresponding rules in the distribution sense.
\end{derivation}

\begin{lem}[Step 2. Material derivatives of the conservative variables]\label{lem:step-weakstrong-2}
On a common positive-density interval, the conservation laws imply the material equations \eqref{eq:materialweak}.
\end{lem}
\begin{derivation}
In any time interval where the density value lies within the positive range, it follows from the first step that $\rho u,\rho u\otimes u,p_\gamma(\rho)-p_\gamma(\rb)$ is subset of $C_\tau H^2$. Conservation of mass and momentum holds true.
\[
 \partial_\tau\rho,\ \partial_\tau(\rho u)\in C_\tau H^1 .
\]
Therefore, their first-order spatial and temporal derivatives are locally integrable. In the positive region, divided by $\rho$, according to the chain rule from the first step, $u$ also possesses the required first-order spatial and temporal derivatives. Denote $D_u=\partial_\tau+u\cdot\nabla$ as the result. This holds almost everywhere.
\begin{equation}\label{eq:materialweak}
 D_u\rho=-\rho\Div u,\qquad D_u u=-\nabla\fh(\rho).
\end{equation}
It seems that the smoothness is quite satisfactory.
\[
 D_uR=-R\Div V+w\cdot\nabla R,\qquad
 D_uV=-\nabla\fh(R)+(w\cdot\nabla)V .
\]
\end{derivation}

\begin{lem}[Step 3. The exact relative-energy equation]\label{lem:step-weakstrong-3}
Add the kinetic identity \eqref{eq:relativekinetic} and the internal-energy identity \eqref{eq:relativeinternal} to obtain the local relative-energy identity.
\end{lem}
\begin{derivation}
This step is recorded as $p=p_\gamma$. Based on the principle of conservation of mass and \eqref{eq:materialweak},
\begin{equation}\label{eq:relativekinetic}
 \begin{aligned}
 \partial_\tau(\rho|w|^2/2)+\Div((\rho|w|^2/2)u)
 &=-\rho w\cdot(\nabla V)w\\
 &\quad-w\cdot\nabla p(\rho)+\rho w\cdot\nabla\fh(R).
 \end{aligned}
\end{equation}
By calculating the derivative and checking the far-field constants, the result is $\fh'(\rho)=p'(\rho)/\rho$.
\[
 \rho\fh(\rho)-\cE(\rho)=p(\rho)-p(\rb).
\]
The partial derivatives of relative internal energy with respect to the two variables are given by $\fh(\rho)-\fh(R)$ and $-\fh'(R)(\rho-R)$, respectively. Write them as $D_u=\partial_\tau+u\cdot\nabla$. Substitute these values into the expression obtained in step two.
\[
 \begin{aligned}
 D_u\cE(\rho\mid R)+\cE(\rho\mid R)\Div u
 &=\bigl[\cE(\rho\mid R)-\rho(\fh(\rho)-\fh(R))\bigr]\Div u\\
 &\quad +\fh'(R)(\rho-R)R\Div V
               -\fh'(R)(\rho-R)w\cdot\nabla R,\\
 \cE(\rho\mid R)-\rho(\fh(\rho)-\fh(R))
 &=(\cE(\rho)-\rho\fh(\rho))-(\cE(R)-R\fh(R))
   =-[p(\rho)-p(R)] .
 \end{aligned}
\]
Then, using $R\fh'(R)=p'(R)$, the result is obtained.
\begin{equation}\label{eq:relativeinternal}
 \begin{aligned}
 &\partial_\tau\cE(\rho\mid R)+\Div(\cE(\rho\mid R)u)\\
 &\quad=-[p(\rho)-p(R)]\Div u
          +p'(R)(\rho-R)\Div V\\
 &\qquad\quad-(\rho-R)w\cdot\nabla\fh(R).
 \end{aligned}
\end{equation}
Result in $P=p(\rho)-p(R)$. When \eqref{eq:relativekinetic} and \eqref{eq:relativeinternal} are added together
\[
 \begin{aligned}
 -w\cdot\nabla p(\rho)+Rw\cdot\nabla\fh(R)&=-w\cdot\nabla P,\\
 -w\cdot\nabla P-P\Div u&=-\Div(Pw)-P\Div V .
 \end{aligned}
\]
The pressure terms are expressed using second-order derivatives and Taylor integrals (including $\gamma=0,1$):
\[
 \begin{aligned}
 p''(r)&=(\gamma-1)p'(r)/r=(\gamma-1)\cE''(r),\\
 P-p'(R)(\rho-R)
 &=(\rho-R)^2\int_0^1(1-s)p''(R+s(\rho-R))\dd s
   =(\gamma-1)\cE(\rho\mid R).
 \end{aligned}
\]
The corresponding number is \eqref{eq:relative}.
\end{derivation}

\begin{lem}[Step 4. Integration over the whole space and Gronwall's inequality]\label{lem:step-weakstrong-4}
Identical initial traces give $\int_{\R^3}e(0,y)\dd y=0$. Integrating the relative-energy identity against expanding spatial cutoffs gives $\int_{\R^3}e(\tau,y)\dd y=0$.
\end{lem}
\begin{derivation}
In the common positive interval, both $\rho$ and $\cE''(\rho)=p'(\rho)/\rho$ have a positive lower bound and a finite upper bound. The Taylor integral remainder is given as follows:
\[
 c_1(|w|^2+|\rho-R|^2)\leq e\leq
 C_1(|w|^2+|\rho-R|^2).
\]
Since $u$ is bounded and the pressure satisfies Lipschitz conditions on this interval, the absolute value of the flux is at most $Ce$. The first term on the right side depends solely on the symmetric part of $\nabla V$, so the total source term is at most $M_Ve$, with an absolute value of $C\|\nabla V\|_\infty e$. The Taylor integral expression for the relative internal energy also indicates that $e\in C_\tau L^1$; since its quadratic term is continuous on $L^2$, the coefficients are bounded and continuously dependent on the state.

Choose a spatial cutoff $\chi_j$ equal to one on $|y|\leq j$ and zero on $|y|\geq2j$, with $|\nabla\chi_j|\leq C/j$. Pair \eqref{eq:relative} with $\chi_j$. The truncated energy is continuous and has an integrable distributional time derivative, so we may integrate it in time. The boundary flux error is bounded by
\[
 (C/j)\int_0^\tau\|e(s)\|_1\dd s,
\]
This error tends to zero uniformly on the time interval. Set $J(\tau)=\int_{\R^3}e(\tau,y)\dd y$. Pass to the limit $j\to\infty$ by dominated convergence in the initial and final energies and in the source terms. This gives
\[
 0\le J(\tau)\le J(0)+\int_0^\tau M_V(\sigma)J(\sigma)\dd\sigma
 \le J(0)\exp\left(\int_0^\tau M_V(\sigma)\dd\sigma\right).
\]
The final inequality is Gronwall's estimate \eqref{eq:relativebound}. At the same initial value $J(0)=0$, it is obtained by double comparability $\|u-V\|_2^2+\|\rho-R\|_2^2\le c_1^{-1}J(\tau)=0$.
\end{derivation}

\begin{lem}[Step 5. Acoustic and potential weak trajectories]\label{lem:step-weakstrong-5}
The inverse relation \eqref{eq:inverse} and the Bernoulli relation put the acoustic and potential trajectories in conservation form, with the same initial data. The resulting identification gives equality of the potential and its time derivative.
\end{lem}
\begin{derivation}
On a time interval where $c$ is bounded away from zero and $z$ is bounded, \eqref{eq:inverse} and the composition estimate of Step 1 give $\rho-\rb\in C_\tau H^2$. In the distributional symmetric system \eqref{eq:symmetric}, the spatial gradients lie in $L^2$ and the coefficients are bounded, so the time derivatives are locally in $L^2$. Write $D_u=\partial_\tau+u\cdot\nabla$. Multiply the scalar equation of \eqref{eq:symmetric} by $\rho/c$, and use $c\nabla z=\nabla\sH(z)$ in the velocity equation. The chain and product rules yield
\[
 \begin{aligned}
 D_u\rho+\rho\Div u
 &=\rho_zD_u z+\rho\Div u
   =(\rho/c)(-c\Div u)+\rho\Div u=0,\\
 D_u u &= -c\nabla z=-\nabla\sH(z)=-\nabla\fh(\rho),\\
 \partial_\tau(\rho u)+\Div(\rho u\otimes u)
 &=\rho D_u u+u(D_u\rho+\rho\Div u)
   =-\rho\fh'(\rho)\nabla\rho=-\nabla p(\rho).
 \end{aligned}
\]
The product of each step and the chain rule are applied to the positive value domain given in the first step of this section. If two conservation test equations are provided from the beginning, then step four can be applied directly.

For potential solutions, $\fh'(\rho)=c^2/\rho>0$. Therefore, near the enthalpy range corresponding to the positive interval, $\fh^{-1}$ is smooth. As stated in the first step,
\[
 u=-\nabla\Phi,\qquad
 \rho=\fh^{-1}(W-|\nabla\Phi|^2/2)
\]
The value $(\rho-\rb,u)\in C_\tau H^2$ is given. The mass equation controls the time derivative of density. According to $\partial_\tau\Phi=W$, we have $\partial_\tau u=-\nabla W$. The symmetry of $\nabla u$ leads to $(u\cdot\nabla)u=\nabla(|u|^2/2)$. Substituting into the Bernoulli relation gives $D_u u=-\nabla\fh(\rho)$, thereby obtaining the conservative momentum equation. The same initial conditions result in the same initial state. Once the state is determined, the Bernoulli relation yields the same $\partial_\tau\Phi$. Furthermore, since the initial potential and the time derivative are the same, it follows that the potential function remains constant throughout the entire region.
\end{derivation}

\begin{lem}[Step 6. Identification throughout the interval from initial positivity]\label{lem:step-weakstrong-6}
The positive initial density bound, continuity in the sup norm, and uniqueness on intervals of positive density give equality on the entire common closed interval of classical existence.
\end{lem}
\begin{derivation}
Fix any closed initial interval of existence of the smooth comparison solution. Choose a closed interval $[r_1,r_2]\Subset(0,\infty)$ containing its density range in the interior at positive distance from both endpoints. In the three sets of variables use, respectively,
\[
 \rho,\qquad z,\qquad W-|\nabla\Phi|^2/2
\]
It is checked whether the range remains within the corresponding positive interval. These functions are continuous with respect to the upper bound norm over time. $\rho\mapsto z(\rho)$ and $\rho\mapsto\fh(\rho)$ are strictly increasing relative to $[r_1,r_2]$.

Both trajectories are initially in the prescribed state range. Let $\tau_0$ be the first possible exit time of the competing trajectory. Steps four and five give
\[
 \tau<\tau_0\ \Longrightarrow\ \text{the trajectories agree on }[0,\tau]
 \ \xRightarrow{\text{continuity in the sup norm}}\ \text{they agree at }\tau_0.
\]
The values of the comparison solution stay a fixed positive distance from the boundary, so a first exit cannot occur. Since the closed initial interval was arbitrary, the identification holds throughout the common classical interval.
\end{derivation}

\end{proof}

\section{Endpoint Ill-Posedness and the Main Theorem}\label{sec:endpoint}

We now extract the endpoint consequences from the smooth pair and strict time margin of Theorem~\ref{thm:quantitative}. Theorem~\ref{thm:sequential} gives the sequence witnessing discontinuity at the rest state. Corollary~\ref{cor:failure} yields fixed-time and short-time norm inflation in the three endpoint spaces. Proposition~\ref{prop:weakstrong} transfers these bounds to the weak selections in Corollary~\ref{cor:weak-selection}. Theorem~\ref{thm:main} collects the conclusions.

\subsection{A short-time sequence at the rest state}

\begin{thm}[$H^2$ ill-posedness for the three-dimensional irrotational isentropic Euler equations]\label{thm:sequential}
For every $\rb,\cb>0$ and $\gamma>-1$, the equations ~\eqref{eq:euler} at the rest state
\[
 U_0=(0,0),\qquad A_0(t)\equiv U_0
 \quad\bigl((u,\rho)=(0,\rb)\bigr)
\]
satisfy \eqref{eq:seqdefinition}. The perturbations may be chosen so that
\[
 U_n\in C_c^\infty(\R^3;\R^3)\times C_c^\infty(\R^3),
 \qquad
 \inf_{n\ge1}\inf_{\substack{0\le t\le T_n\\x\in\R^3}}\rho_n(t,x)
 \ \ge\ \rb/2 .
\]
Each $A_n$ is irrotational and axisymmetric about the $e_1$-axis. One sequence can be chosen with $\|\nabla^2 u_n(t_n)\|_{L^2(\R^3)}\to 1/\sqrt2$, and another with $\|A_n(t_n)-A_0(t_n)\|_{\mathcal X_2}\to+\infty$.
\end{thm}

\begin{proof}
Fix $t_*=1$ in Theorem ~\ref{thm:quantitative}, set $0<\eta_*<\min(\eta_0,1/2)$, and take
\[
 \begin{aligned}
 \eta_n&=2^{-n}\eta_*, & d_n&=\eta_n^3,\\
 t_n&=d_nL(\eta_n)=\frac{\eta_n(1-\eta_n)}{A_f},&
 T_n&=d_nT(\eta_n).
 \end{aligned}
\]
For each $n$, choose the corresponding focusing branch $A_n=(u_{f,n},\rho_{f,n}-\rb)$ and set $U_n=A_n(0)$. By \eqref{eq:smallmain}, \eqref{eq:latereadings}, and $T_n-t_n=d_nc_*\log(1/\eta_n)>0$,
\begin{align*}
 \|U_n-U_0\|_{\mathcal X_2}
 &\le C\sqrt{\eta_n}\longrightarrow0,\\
 \|A_n(t_n)-A_0(t_n)\|_{\mathcal X_2}
 &\ge \|\nabla^2 u_{f,n}(t_n)\|_{L^2(\R^3)}
   =\Lambda_n\left(\frac1{\sqrt2}+o(1)\right).
\end{align*}
The uniform density bound on the entire window gives $\sup_{[0,T_n]\times\R^3}|\rho_{f,n}-\rb|\le\rb/2$ for sufficiently small $\eta_*$. Both choices obey the parameter restrictions of the quantitative theorem.
\[
 \begin{gathered}
 d_n=\eta_n^3,\qquad \Lambda_n\in\{1,\eta_n^{-1}\},\\
 \Lambda_n=1\ \Longrightarrow\
 \liminf_n \|A_n(t_n)-A_0(t_n)\|_{\mathcal X_2}\ge 1/\sqrt2,\\
 \Lambda_n=\eta_n^{-1}\ \Longrightarrow\
 \|A_n(t_n)-A_0(t_n)\|_{\mathcal X_2}\longrightarrow+\infty .
 \end{gathered}
\]
Since $(\eta(1-\eta))'=1-2\eta>0$ holds on $(0,1/2)$, we have $t_n\downarrow0$. The same sequence establishes the endpoint statement in $(u,c-\cb)$. By $c-\cb=\alpha z$ and Theorem ~\ref{thm:quantitative}, the initial norm is at most $C(1+|\alpha|)\sqrt{\eta_n}$. At the observation time, the velocity component alone gives the lower bound
\[
 \|(u_n,c_n-\cb)(t_n)\|_{\mathcal X_2}
 \ge \|\nabla^2u_n(t_n)\|_2
 =\Lambda_n\left(\frac1{\sqrt2}+o(1)\right).
\]
This formula also covers the constant sound speed when $\gamma=1$.
\end{proof}

\begin{cor}[The solution map on a common time interval]\label{cor:sequence-common-window}
For any $S>0$, there is no classically compatible map continuous at the rest state
\[
 \mathcal S:\ \mathcal V\longrightarrow C([0,S];\mathcal X_2),
 \qquad 0\in\mathcal V\subset\mathcal X_2 ,
\]
where $\mathcal V$ is a neighborhood of the rest state, and classical compatibility means that $\mathcal S(U)(t)=A(t)$ holds on the common interval of classical existence.
\end{cor}
\begin{proof}
Theorem ~\ref{thm:sequential} furnishes $U_n\in\mathcal V$ and $t_n<S$ for sufficiently large $n$, with
\[
 \liminf_{n\to\infty}
 \|\mathcal S(U_n)-\mathcal S(U_0)\|_{C([0,S];\mathcal X_2)}
 \ge
 \liminf_{n\to\infty}\|A_n(t_n)-A_0(t_n)\|_{\mathcal X_2}>0 .
\]
\end{proof}

\subsection{Norm inflation at fixed and arbitrarily short times}

\begin{defn}[Three endpoint state spaces]\label{defn:endpoint-spaces}
We use three descriptions of the state: velocity and density perturbation, velocity and acoustic scalar, and the potential and its time derivative. Denote their normed spaces by
\[
 \mathcal X_\rho=H^2(\R^3;\R^3)\times H^2(\R^3),\qquad
 \mathcal X_z=H^2(\R^3;\R^3)\times H^2(\R^3),\qquad
 \mathcal X_\Phi=H^3(\R^3)\times H^2(\R^3).
\]
In each space, the initial trace of the rest state is $0$.
\end{defn}

\begin{cor}[Norm inflation in the three endpoint spaces]\label{cor:failure}
Fix $X\in\{\mathcal X_\rho,\mathcal X_z,\mathcal X_\Phi\}$. Write $A_U$ for the endpoint trajectory associated with smooth data $U$, and let $\mathcal D_t$ denote the set of data with classical lifespan strictly greater than $t$. Then
\begin{align}
 \forall\,t_*>0,\ \forall\,a>0,\qquad
 &\sup_{\substack{U\in\mathcal D_{t_*}\\\|U\|_X<a}}
             \|A_U(t_*)\|_X=+\infty, \label{eq:fixed-norm-inflation}\\
 \forall\,a,T_1>0,\qquad
 &\sup_{\substack{0<t<T_1,\ U\in\mathcal D_t\\\|U\|_X<a}}
             \|A_U(t)\|_X=+\infty. \label{eq:short-norm-inflation}
\end{align}
In both formulas, $U$ may be restricted to smooth, compactly supported initial perturbations.
\end{cor}
\begin{proof}
In Theorem ~\ref{thm:quantitative}, choose $\Lambda=\eta^{-1}$ and take the $f$ branch. By \eqref{eq:smallmain}, \eqref{eq:latereadings}, and \eqref{eq:otherreadings},
\[
 \|U\|_X\le C\sqrt\eta,\qquad
 \|A_U(dL)\|_X\ge c\,\eta^{-1},\qquad 0<dL<dT .
\]
Choose $d=t_*/L$ to obtain \eqref{eq:fixed-norm-inflation}, and choose $d=\eta^3$ to obtain \eqref{eq:short-norm-inflation} with $dL=\eta(1-\eta)/A_f\to0$. Local unboundedness at a fixed time implies discontinuity at the rest state.
\end{proof}

\subsection{Unboundedness of weak solution selections}

\begin{cor}[Endpoint unboundedness of weak solution selections]\label{cor:weak-selection}
Fix $a,t_*,T_1>0$ and let $X$ be as in Corollary~\ref{cor:failure}. A selection $\mathcal S$ assigns smooth data weak trajectories with the given initial trace in the sense of Definition~\ref{defn:weak}. For the first claim, assume the selected trajectories cover $t_*$ for every datum in the fixed-time construction. For the second, assume they cover $[0,T_1]$ for every datum in the short-time construction. Under these respective hypotheses,
\begin{align}
 \mathcal S\ \text{covers }t_*
 &\ \Longrightarrow\
 \sup_{\substack{U\in\mathcal D_{t_*}\\\|U\|_X<a}}
            \|\mathcal S(U)(t_*)\|_X=+\infty,\\
 \mathcal S\ \text{covers }[0,T_1]
 &\ \Longrightarrow\
 \sup_{\|U\|_X<a}\|\mathcal S(U)\|_{C([0,T_1];X)}=+\infty .
\end{align}
The first supremum is over data for which the selection is defined, including the data used in \eqref{eq:fixed-norm-inflation}. The second supremum is taken in the same way. The same unboundedness holds for a selection that records only the output norm, provided the recorded value agrees on the classical interval.
\end{cor}
\begin{proof}
By Proposition ~\ref{prop:weakstrong},
\[
 \|\mathcal S(U)(t)\|_X=\|A_U(t)\|_X
 \qquad
 \bigl(t\ \text{lies in the common classical interval}\bigr).
\]
Evaluate at the observation times in \eqref{eq:fixed-norm-inflation} and \eqref{eq:short-norm-inflation}, respectively. The smooth data may depend on the prescribed time.
\end{proof}

\clearpage
\subsection{Main theorem}

\begin{alphthm}[Paired acoustic focusing and endpoint ill-posedness]\label{thm:main}
For every $\rb,\cb>0$ and $\gamma>-1$ as in Definition~\ref{setup:gas}, the two-branch quantitative construction of Theorem ~\ref{thm:quantitative} holds. Its constants and errors are uniform over the choices of \eqref{eq:choices} at fixed $t_*$. At the rest state we obtain the following conclusions.
\begin{enumerate}
\item The velocity--density $H^2$ space has the sequential discontinuity and norm inflation stated in Theorem~\ref{thm:sequential}.
\item In each $X\in\{\mathcal X_\rho,\mathcal X_z,\mathcal X_\Phi\}$, the classical trajectories satisfy
\eqref{eq:fixed-norm-inflation} and \eqref{eq:short-norm-inflation}. At a fixed positive time, evaluation on $\mathcal D_{t_*}$, with the relative topology from $X$, is locally unbounded and hence discontinuous at the rest state.
\item For the three types of weak trajectories in Definition~\ref{defn:weak}, Corollary~\ref{cor:weak-selection} gives unboundedness of selections at a prescribed time and on a common time window.
\end{enumerate}
\end{alphthm}

\begin{proof}
Theorem ~\ref{thm:quantitative} supplies the same pair of exact smooth solutions and a margin in their lifespans. Theorem ~\ref{thm:sequential} and Corollary ~\ref{cor:failure} use $\Lambda=1$ and $\Lambda=\eta^{-1}$, respectively, to obtain the sequence lower bound and the two forms of norm inflation. The identification on the classical interval in Proposition ~\ref{prop:weakstrong} transfers these bounds to the weak trajectories in Corollary ~\ref{cor:weak-selection}.
\end{proof}

\clearpage
\appendix

\section{The Lean 4 Certificate and Correspondence of Formulations}\label{sec:lean}

This appendix identifies the formal statements corresponding to the main results, records the verification, and gives instructions for reproducing it. The analytical proof in the body of the paper proceeds independently of the formal certificate.

\subsection{Formal statements}

The certificate uses Lean 4.36.0. In the project directory \texttt{formalization}, the source file \texttt{PairedEndpoint.lean} states the following main proposition in the namespace \texttt{Acoustic}. We use mathematical symbols for the logical connectives.
\[
 \begin{aligned}
 &\texttt{Acoustic.acoustic\_endpoint}\ (g:\texttt{Gas})\\
 &\quad:\ \texttt{PairedInflation}\ g\\
 &\qquad\land
   \bigl(\forall t:\R,\ 0<t\ \longrightarrow\
                      \texttt{NormInflationAt}\ g\ t\bigr)\\
 &\qquad\land\ \texttt{RapidInflation}\ g\\
 &\qquad\land\ \texttt{FailureAtRest}\ g\\
 &\qquad\land\ \texttt{Weak.NormFailure}\ g .
 \end{aligned}
\]
Here \texttt{Gas} has parameters $\rb,\cb,\gamma$ and requires $\rb>0$, $\cb>0$, and $\gamma>-1$. The main proposition assumes neither the existence nor the stability of optical coordinates.

\subsection{Correspondence of dependencies}

Read the quantifiers in the joint estimates for the two branches of Theorem ~\ref{thm:quantitative} in the following order. Let $\mathscr O$ denote all outputs of the quantitative theorem, and let $\mathbf b$ collect the common constants and error functions tending to zero with $\eta$. The quantifier order is
\[
 \begin{gathered}
 \forall\,g,\ t_*>0,\quad \exists\,\mathbf b,\ \eta_0>0,\quad
 \forall\,0<\eta<\eta_0,\quad
 \forall\,(d,\Lambda)\ \text{satisfying \eqref{eq:choices}},\\
 \exists\,(M,R,F,G,q,q')\quad
 \mathscr O(g,t_*,\mathbf b,\eta,d,\Lambda;M,R,F,G,q,q').
 \end{gathered}
\]
Here $F,G$ are the two classical solutions and $q,q'$ their ray bundles. The common aperture and the final packet wavelength may be chosen after $(\eta,d,\Lambda)$ has been fixed. This agrees with the order in \texttt{PairedInflation} of \texttt{PairedEndpoint.lean}. The result \texttt{uniform\_paired} in \texttt{PairedLimits.lean} starts with \texttt{cauchy\_local} and ends with \texttt{outcome}. In \texttt{PairConclusion.lean}, \texttt{Outcome} puts the initial data, positive Jacobians, lower-order norms, gradients, and late-window estimates on the same pair of flows.

The following table gives the Lean entry points corresponding to the steps in the paper. All files are under \texttt{Acoustic/}.
\begin{center}
\small
\renewcommand{\arraystretch}{1.25}
\begin{tabular}{@{}p{.34\linewidth}p{.63\linewidth}@{}}
\hline
Items that need to be verified & Source code files\\ \hline
Local existence, restart, and first axial trace & \texttt{CauchyLocal.lean}, \texttt{CauchyRestart.lean}, \texttt{Axis.lean}\\
Radial separation at launch & \texttt{RadialLaunch.lean}, \texttt{RadialMatched.lean}\\
Exact layer, gradients, and iteration & \texttt{OutgoingLayer.lean}, \texttt{LayerGradient.lean}, \texttt{Layers.lean}\\
Final packet and exact ray stability & \texttt{PacketEnergy.lean}, \texttt{ProbeStability.lean}\\
Uniform constants and paired outputs & \texttt{PairedLimits.lean}, \texttt{PairConclusion.lean}\\
Vanishing time and norm inflation & \texttt{PairedEpsilon.lean}, \texttt{Endpoint.lean}, \texttt{Selection.lean}\\
Trajectories, traces, and weak selections & \texttt{WeakSelection.lean}, \texttt{WeakFailure.lean}, \texttt{PairedWeak.lean}\\
\hline
\end{tabular}
\end{center}

Lemma ~\ref{lem:comparison} gives the two criteria for passing from approximate fields to exact solutions. Let $\mathscr D_r$ denote the sum of the initial mismatch from \eqref{eq:smallresidual} and the integrated residual. In Theorem ~\ref{thm:layer} and Proposition ~\ref{prop:packet}, respectively, we have
\[
 \begin{array}{c|c|c|c}
  &r&\mathscr D_r&\mathscr D_r/r^{5/2}\\\hline
  \text{intermediate thin layer}&\mu^2&o(\mu^5)&o(1)\\
  \text{final packet}&\lambda&O(\lambda^3)&O(\lambda^{1/2}).
 \end{array}
\]
We first construct and continue the exact solution using local existence, then integrate its axial trace and take variations in position and covector. Once the number of layers is fixed, we choose each thickness small enough to meet the error bound at that step, and finally choose $\lambda$. On the final time window the absolute error in the center variation is $O(\eta^5)$, while $J_i$ and $1/k_i$ have positive lower bounds of order $\eta$ by \eqref{eq:truecentral} and the comparison that follows it. The resulting margin supports the relative estimates. The observation is then obtained by estimates on the exact image and two-sided whole-space Hessian bounds.

Set $\epsilon_n=\eta_n^2$. In Lean, \texttt{paired\_sequence} from \texttt{PairedEpsilon.lean} transfers the final effective paired statement to $\epsilon_n\to0$ and gives the short-time limit. Theorem ~\ref{thm:sequential} takes the short-time choice $d_n=\eta_n^3$ in its quantitative counterpart and reads off the corresponding endpoint norm via $\Lambda_n=1$ or $\eta_n^{-1}$:
\[
 \begin{gathered}
 U_n\longrightarrow0,\quad 0<t_n=d_n L<d_nT,\quad t_n\longrightarrow0,\\
 \frac{\|\nabla^2u_{f,n}(t_n)\|_2}{\Lambda_n}\longrightarrow\frac1{\sqrt2}
 \quad\Longrightarrow\quad
 \liminf_n\|A_n(t_n)-A_0(t_n)\|_{\mathcal X_2}
 \ge \frac{1}{\sqrt2}\quad(\Lambda_n=1).
 \end{gathered}
\]
This is the sequential specialization of \texttt{PairedInflation}. The paper then uses the paired construction and relative energy identification to obtain the fixed-time, short-time, and weak-selection conclusions. The corresponding four parts of the full certificate are provided by \texttt{focused\_endpoint} in \texttt{PulseRealization.lean}, through a separate branch of pulse estimates. The two proofs yield the endpoint conclusions stated above.

\subsection{Verification record and reproduction}

The verification record accompanying the certificate uses Lean 4.36.0. Run \texttt{cd formalization} from the project root and then \texttt{./check-source} in the resulting directory. The check combines 561 source modules and checks the explicit types in \texttt{Audit.lean} and 1,163 axiom queries. The original output is in \texttt{VERIFICATION.txt}. During revision, \texttt{./check-source} was rerun on the same source tree in a separate temporary directory. The check exited successfully, with all 1,163 axiom queries passing. Both checks list the following axioms for the main proposition:
\[
 \texttt{propext},\qquad
 \texttt{Classical.choice},\qquad
 \texttt{Quot.sound}.
\]
The verification record lists no additional analytical assumptions.

To reproduce the check, inspect the full type of the main proposition, the fields of the gas structure it uses, and the output of the axiom queries. The name of the last theorem alone does not specify the order of its quantifiers or the scope of its hypotheses.

The combined source check runs in a fresh build directory. Its last output line begins with \texttt{Source audit passed} on success. The script treats warnings as errors and checks for placeholders, additional axioms, and the axiom-query output. The combination step reorganizes imports and local scopes. To check imports on a file-by-file basis as well, run \texttt{./check} in the same directory.

\subsection{Correspondence of the mathematical formulations}

The paper uses the coordinates $t,x$ and $\tau,y$, related by $\tau=dt$ and $y=dx$. Ray positions are rescaled by \eqref{eq:rayscaling}; the unit launch normalization for covectors is preserved. In \eqref{eq:radialprofiles}, the cutoff can be taken to be \texttt{Acoustic.Seed.cutoff}, a smooth real-line cutoff centered at $1$ with inner and outer radii $1/4$ and $1/2$. The spatial functions in $F,V$ and \texttt{Seed.lean} then agree pointwise. In \texttt{PhysicalLaunch.lean}, \texttt{LaunchPair} gives the common initial density, velocity difference, potential difference, and the common added term in the initial $z$. For integer $m\ge0$, the Fourier weight for ordered derivatives satisfies
\[
 \sum_{\ell=0}^m|\xi|^{2\ell}
       \ \le\ (1+|\xi|^2)^m\ \le\
       2^m\sum_{\ell=0}^m|\xi|^{2\ell}.
\]
The two weights give equivalent spatial norms and the same notion of time continuity. The quantitative bound $1/\sqrt2$ uses the ordered tensor norm specified in the paper.

The paper uses the Fourier kernel $e^{-\ii x\cdot\xi}$ with unitary normalization. With $e^{-2\pi\ii x\cdot\xi}$, a change of frequency variables replaces the weight by $(1+4\pi^2|\xi|^2)^s$, and both formulas give the same real number. At integer orders, completion in the ordered derivative norm gives the topology in Lemma ~\ref{lem:completion}. Each approximant has compact support, which may depend on the approximant. On a closed time window, a smooth spacetime approximant with a common spatial support can be multiplied by a time cutoff. The converse density follows from the construction in the lemma using a time partition and compactly supported smooth spatial approximations.

Lemma ~\ref{lem:completion} identifies the completion of smooth compactly supported approximations, uniform in time, with the description in $C_\tau H^m$. The time derivative of the potential is represented by a separate continuous function; its agreement with the distributional time derivative is imposed by Definition ~\ref{defn:weak}. The positive-density pressure formula is used in density variables on intervals where density stays positive. Proposition ~\ref{prop:weakstrong} gives the scope of the identification on the common classical interval.

In the paper, $L^2(E)$ is evaluated on the measurable set $E$. The formal version \texttt{localMass} uses the restricted measure $\mu|_E$. For $E\supset S_f(\tau_s)$ and every integrable nonnegative squared modulus $F$,
\[
 \mu|_{S_f(\tau_s)}\le\mu|_E\le\mu
 \quad\Longrightarrow\quad
 \int F\dd(\mu|_{S_f(\tau_s)})\le\int F\dd(\mu|_E)\le\int F\dd\mu .
\]
The two endpoints in Lemma ~\ref{lem:step-main-8} therefore give the same two-sided bound.

In \texttt{Entropy.lean} the pressure is defined by $p_\gamma(r)=r\fh(r)-\int_{\rb}^{r}\fh(q)\dd q$. Its derivative on the positive half-line is $r\fh'(r)=c(r)^2$, and the pressure vanishes at $\rb$. Beyond the common positive-density interval, the formal density formulation uses the library conventions for real powers and interval integrals. In \texttt{SpaceTest.Balance}, test functions are supported in the open time interval and the initial trace is given separately. On the positive-density interval the conserved quantities and fluxes are continuous in time with values in locally integrable functions. Multiply the test function by a smooth cutoff rising from zero to one on $[h,2h]$ and let $h\downarrow0$. By continuity the term with the cutoff derivative converges to the initial trace pairing, producing the boundary terms in \eqref{eq:weakmass} and \eqref{eq:weakmomentum}. The reverse implication uses only test functions with support away from time zero. The identification on the common initial interval thus also applies to trajectories tested in the interior with a separately prescribed trace.

For the nonperiodic paraxial equation, the paper retains the time variable and treats the second time derivative with \eqref{eq:btimeduhamel} and \eqref{eq:localsmoothing}. The formal proof may use a shifted finite Duhamel expression. The two proofs allow distinct intermediate expressions for the locally time-integrable estimates. The verification reported here covers the Lean statements, dependencies, and axioms. The correspondence between the analytical proof and certificate is given by the quantifiers, coordinates, norms, and trajectory formulations in this appendix.

\clearpage
\section{Notation Index}\label{sec:notation-index}

The entries are grouped by topic. Page numbers link to the definitions or formulas in the text. When a symbol is used in more than one sense, the relevant context is indicated.

\begingroup
\small
\renewcommand{\arraystretch}{1.08}
\setlength{\LTpre}{.7\baselineskip}
\setlength{\LTpost}{.5\baselineskip}
\begin{longtable}{@{}>{\raggedright\arraybackslash}p{.205\textwidth}@{\hspace{.019\textwidth}}>{\raggedright\arraybackslash}p{.643\textwidth}@{\hspace{.019\textwidth}}>{\raggedright\arraybackslash}p{.104\textwidth}@{}}
\hline
\textbf{Symbol} & \textbf{Meaning} & \textbf{Page} \\
\hline
\endfirsthead
\hline
\textbf{Symbol} & \textbf{Meaning} & \textbf{Page} \\
\hline
\endhead
\hline
\endfoot
\hline
\endlastfoot
\multicolumn{3}{@{}l@{}}{\rule{0pt}{2.1ex}\textbf{Fluid variables and coordinates}} \\*
$(\tau,y),\ (t,x)$ & Physical and construction coordinates, related by $(\tau,y)=(dt,dx)$. & \pageref{eq:rayscaling} \\
$u,\rho,\rb$ & Velocity, density, and density at the rest state. & \pageref{setup:gas} \\
$c,\cb$ & Sound speed and its rest-state value. & \pageref{setup:gas} \\
$p_\gamma,\gamma,\ K$ & Pressure law, its exponent, and the constant in $p_\gamma' (\rho)=K\rho^{\gamma-1}$. In the layer construction $K$ is a separate scale parameter. & \pageref{setup:gas} \\
$\alpha,\beta$ & $\alpha=(\gamma-1)/2$ and $\beta=1+\alpha=(\gamma+1)/2$. & \pageref{setup:gas} \\
$\varrho,z$ & $\varrho=\log(\rho/\rb)$ and the acoustic variable $z$ with $\dd z/\dd\rho=c/\rho$ and $z(\rb)=0$. & \pageref{eq:thermo} \\
$\fh(\rho),\sH(z)$ & The specific enthalpy relative to rest, written in density and acoustic variables. & \pageref{eq:thermo} \\
$\Phi$ & Velocity potential, with $u=-\nabla_y\Phi$. & \pageref{eq:potential} \\
$D_\tau,\ N=D_t$ & Material derivative in physical and construction coordinates, respectively. & \pageref{eq:symmetric} \\
$B=(u,z)$ & State in symmetric variables. & \pageref{eq:symmetric} \\
\multicolumn{3}{@{}l@{}}{\rule{0pt}{2.1ex}\textbf{Function spaces and solution maps}} \\*
$H^s,\ \|\cdot\|_{m,\ord}$ & Fourier-defined Sobolev norm and integer-order norm summed over ordered derivatives. & \pageref{not:norm} \\
$D_r^a,\ H_r^m$ & Scaled derivative $r^{|a|}\partial_x^a$ and its associated Sobolev norm. Here $a$ is a multi-index. & \pageref{not:scaled} \\
$\cE_{\ord},\cB_s$ & Squared state norms, including the velocity potential with one extra derivative. & \pageref{not:norm} \\
$\mathcal X_\rho,\mathcal X_z,\mathcal X_\Phi$ & Endpoint spaces for $(u,\rho-\rb)$, $(u,z)$, and $(\Phi,\partial_\tau\Phi)$, respectively. & \pageref{defn:endpoint-spaces} \\
$U,\ A_U,\ \mathcal D_t$ & Initial datum, its classical trajectory, and the set of data with classical lifespan strictly greater than $t$. & \pageref{cor:failure} \\
$U_0,U_n,\ A_0,A_n$ & Rest datum, approximating data, and their respective trajectories in the discontinuity statement. & \pageref{defn:sequential} \\
$\mathcal X_2$ & The velocity--density endpoint space $\mathcal X_\rho$ in the sequential discontinuity statement. & \pageref{defn:sequential} \\
$t_n,T_n$ & Observation time and end of the chosen classical window for the $n$th solution, with $0<t_n<T_n$. & \pageref{thm:sequential} \\
$\mathcal S,\ \mathcal E(\rho\mid R)$ & Weak solution selection and relative internal energy with respect to the comparison density $R$. & \pageref{cor:weak-selection}, \pageref{prop:weakstrong} \\
\multicolumn{3}{@{}l@{}}{\rule{0pt}{2.1ex}\textbf{Acoustic rays and the center-ray equations}} \\*
$e_1,\ H_\pm$ & Unit vector along the symmetry axis and the two acoustic Hamiltonians $u\cdot\xi\pm c|\xi|$. & \pageref{defn:classical} \\
$X,P$ & Ray position and covector. Superscript $-$ denotes the backward branch. & \pageref{defn:classical}, \pageref{cor:negative} \\
$a,b=da$ & Unscaled and physical launch labels. The axial ODE uses $b$ separately for a velocity gradient. & \pageref{eq:rayscaling}, \pageref{not:axis} \\
$\ph,\zeta$ & Longitudinal phase label and the two transverse optical labels. & \pageref{setup:layer} \\
$\kappa,\nu$ & Local covector magnitude $|P|$ and unit direction $P/|P|$. & \pageref{setup:packet}, \pageref{eq:direction} \\
$k,J$ & Center-ray wavenumber factor and transverse length factor. The center position differential is $\diag(k^{-1},J,J)$. & \pageref{prop:axis} \\
$\cD,\ \sigma_{\min}$ & Ray-map determinant $\det D_aX$ in unscaled coordinates, and smallest singular value of a position differential. & \pageref{setup:layer}, \pageref{defn:classical} \\
$\cX=(U,z,A,D,b)$ & Axial trace, with $U=u_1$, $A=\partial_1u_1$, $D=\partial_1z$, and $b=\partial_2u_2$. & \pageref{not:axis} \\
$g,h,\ell$ & Coefficients of the axial system. In particular $g=A+\alpha D$ and $(\log k)'=-g$. & \pageref{eq:axcoeff}, \pageref{eq:axis} \\
$p,Z$ & In the axial system, $p=c\,\partial_{a_2}(P_2/|P|)(t,0)$ and $Z=p-\ell J$. The fast variable in a thin layer also uses $p$. & \pageref{prop:axis} \\
\multicolumn{3}{@{}l@{}}{\rule{0pt}{2.1ex}\textbf{Radial backgrounds, strength, and time scales}} \\*
$i=f,g$ & Focusing and control branches. Subscripts $b,i$ and $c,i$ mean the radial background and the coarse solution, respectively. & \pageref{thm:quantitative}, \pageref{eq:coarsechoice} \\
$F,V,\ R_i(t)$ & Radial profiles for the initial acoustic scalar and the velocity increment, and the axial position of the radial center ray. & \pageref{eq:radialprofiles}, \pageref{lem:radialpair} \\
$\eta,\epsilon,\omega$ & Small parameter, radial-data size $\epsilon=\eta^2$, and logarithmic scale $\omega=\log(1/\eta)$. & \pageref{eq:scales} \\
$A_f,c_*,L,T$ & Radial focusing rate, late-window constant, observation time, and end of the unscaled smooth window. & \pageref{eq:scales} \\
$\cG,G$ & Transported amplitude factor in the thin-layer chart and its value at the center. & \pageref{eq:chartG} \\
$Q_i,M,m_i$ & Integrated strength coefficient on branch $i$, common strength $M=(1-\eta)/Q_f(L)$, and model factor $m_i=1-MQ_i$. & \pageref{eq:mainMQ} \\
$\sigma,m_\sigma$ & Strength parameter on the ideal path and inverse frequency ratio $m_\sigma=1-\sigma Q$. & \pageref{prop:path} \\
$d,t_*,t_s,\tau_s$ & Physical scale, prescribed observation time, and late-window times $t_s=L+s\omega$ and $\tau_s=dt_s$. & \pageref{eq:choices}, \pageref{eq:lateaxial} \\
\multicolumn{3}{@{}l@{}}{\rule{0pt}{2.1ex}\textbf{Thin layers and the final packet}} \\*
$j,n,\delta$ & Layer index, number of layers, and strength per layer $\delta=M/n$. & \pageref{eq:three-scale-order} \\
$K,\mu_j,C_j$ & Transverse width parameter $K=\sqrt n$, thickness scale of layer $j$, and its core in launch labels. & \pageref{eq:three-scale-order}, \pageref{eq:layercore} \\
$p,Y$ & Fast coordinates $p=\ph/\mu^2$ and $Y=\zeta/(\mu\sqrt K)$. & \pageref{eq:layerprofile} \\
$\varsigma,a_{\rm dif},\lambda_0$ & Paraxial time, its rate $a_{\rm dif}=\varsigma'$, and coefficient of the quadratic term. & \pageref{eq:diffraction}, \pageref{eq:paraxial} \\
$\fb,v,\ p_*$ & Paraxial potential profile and slope profile $v=\partial_p\fb$, and the limiting fast label of the new center. & \pageref{eq:paraxial}, \pageref{eq:pstar} \\
$B_{\ap},\ R_z$ & Approximate Euler state and its acoustic-scalar residual. & \pageref{prop:bernoulli} \\
$\cW,\ w$ & Linearized scalar wave operator for the Bernoulli approximation and its weight $w=\rho/c^2$. The relative-energy proof uses $w$ for $u-V$. & \pageref{eq:waveop}, \pageref{prop:weakstrong} \\
$\lambda,\Lambda$ & Wavelength parameter of the final packet, and target amplitude scale in the observed endpoint norm. & \pageref{setup:packet}, \pageref{eq:finalnormalization} \\
$\cA_0,\cA$ & Launch envelope of the final packet and its transported amplitude. & \pageref{eq:amplitude} \\
$R,K_0,K_d$ & Common aperture and the closed label balls of radii $R$ and $dR$ in unscaled and physical coordinates. & \pageref{fig:proof-aperture}, \pageref{defn:classical} \\
$\Omega_\lambda(t),\ S_i(\tau)$ & Exact ray images of the launch balls before scaling and after physical scaling on branch $i$. & \pageref{eq:coverage}, \pageref{eq:rayscaling} \\
$\cI(t)$ & Leading squared Hessian mass of the unscaled final packet. & \pageref{eq:Ipacket} \\
\end{longtable}
\endgroup

\section*{Acknowledgments}
AI tools assisted with derivations, proof search, and proof checking. Appendix~\ref{sec:lean} states the scope of the Lean verification.

\end{document}